\documentclass[11pt,reqno]{amsart}
\usepackage[T1]{fontenc}
\usepackage{amssymb,amsfonts,amsthm,amscd,stmaryrd,dsfont,esint,upgreek,constants,todonotes,mathdesign,mathrsfs,mathtools,xparse,enumitem}
\usepackage{./BOONDOX-calo}
\usepackage[mathcal]{euscript}
\usepackage{graphicx,color}
\usepackage[a4paper,left=2.5cm,right=2.5cm,top=3cm,bottom=3cm]{geometry}
\usepackage{hyperref}

\makeatletter
\renewcommand{\subsection}{\@startsection{subsection}{2}{0pt}%
  {1.5ex plus .2ex}
  {1.5ex plus .2ex}
  {\normalfont\bfseries}}
\makeatother

\numberwithin{equation}{section}
\newcommand{\N}{\mathbb{N}}

\newcommand{\Q}{\mathbb Q}
\newcommand{\R}{\mathbb R}
\def\E{\mathbb E}
\def\P{\mathbb P}
\DeclareMathOperator*{\esssup}{ess-sup}
\DeclareMathOperator*{\essinf}{ess-inf}

\newcommand{\Prob}{\mathbb{P}}
\newconstantfamily{C}{symbol=C}
\newconstantfamily{c}{symbol=c}
\newconstantfamily{O}{symbol=\Omega}

\def\XXint#1#2#3{{\setbox0=\hbox{$#1{#2#3}{\int}$}
\vcenter{\hbox{$#2#3$}}\kern-.5\wd0}}

\numberwithin{equation}{section}

\newtheorem{thm}{Theorem}[section]
\newtheorem{lem}[thm]{Lemma}
\newtheorem{cor}[thm]{Corollary}
\newtheorem{prop}[thm]{Proposition}

\theoremstyle{definition}
\newtheorem{defn}[thm]{Definition}
\newtheorem{rmk}[thm]{Remark}

\def\smallnegint{\mathop{\int\mkern-13mu
        \raise.5ex\hbox{${\scriptscriptstyle\diagup}$}}\nolimits}

\def\F{{\mathcal F}}

\def\div{\operatorname{div}}

\def\ssetminus{\,\raise.4ex\hbox{$\scriptstyle\setminus$}\,}

\newcommand{\be}{\begin{equation}}
\newcommand{\ee}{\end{equation}}

\def\inte{\int_{\R^d}}
\def\dive{{\rm div}}

\newcommand{\normU}[2]{\left\Vert#1\right\Vert_{#2}}

\newcommand{\seminormU}[2]{\left\llbracket#1\right\rrbracket_{#2}}

\renewcommand{\bar}{\overline}
\renewcommand{\tilde}{\widetilde}
\renewcommand{\hat}{\widehat}

\setlist[enumerate]{leftmargin=0pt}

\def\shif{\mathbcal}         

        \def\uT{u_t^T}
        
        \def\vT{v_t^T}

        \def\mT{m_t^T}
        
\def\cwn{\sigma} 

\newcommand{\normxHw}[2]{%
  \left\| #2 \right\|_{BC_{%
    \smash{\raisebox{.ex}{\hspace{-0.15ex}\scalebox{0.5}{$\boldsymbol{\langle x \rangle^{\hspace{-0.15ex}-#1}}$}}}%
  }}%
}

\newcommand{\normxxHw}[3]{%
  \left\| #3 \right\|_{BC^{\smash{\raisebox{.3ex}{\scalebox{0.4}{$\,\boldsymbol{#2}$}}}}
  _{\smash{\raisebox{.ex}{\hspace{-0.15ex}\scalebox{0.5}{$\boldsymbol{\langle x \rangle^{\hspace{-0.15ex}-#1}}$}}}%
  }}%
}

\newcommand{\normxxxHw}[2]{%
  \left\| #2 \right\|_{BC^{\smash{\raisebox{.3ex}{\scalebox{0.4}{$\,\boldsymbol{#1}$}}}}
  }%
}

\newcommand{\normpHw}[3]{%
  \left\| #3 \right\|_{L^{#2}_\omega(BC_{%
    \smash{\raisebox{.ex}{\hspace{-0.15ex}\scalebox{0.5}{$\boldsymbol{\langle x \rangle^{\hspace{-0.15ex}-#1}}$}}}%
  })}%
}

\newcommand{\normppHw}[4]{%
  \left\| #4 \right\|_{L^{#3}_\omega(BC^{\smash{\raisebox{.3ex}{\scalebox{0.4}{$\,\boldsymbol{#2}$}}}}
  _{\smash{\raisebox{.ex}{\hspace{-0.15ex}\scalebox{0.5}{$\boldsymbol{\langle x \rangle^{\hspace{-0.15ex}-#1}}$}}}%
  })}%
}

\newcommand{\seminormxHw}[2]{%
  \left\llbracket #2 \right\rrbracket_{BC_{%
    \smash{\raisebox{.ex}{\hspace{-0.15ex}\scalebox{0.5}{$\boldsymbol{\langle x \rangle^{\hspace{-0.15ex}-#1}}$}}}%
  }}%
}

\newcommand{\seminormxxHw}[3]{%
  \left\llbracket #3 \right\rrbracket_{BC^{\smash{\raisebox{.3ex}{\scalebox{0.4}{$\,\boldsymbol{#2}$}}}}_{%
    \smash{\raisebox{.ex}{\hspace{-0.15ex}\scalebox{0.5}{$\boldsymbol{\langle x \rangle^{\hspace{-0.15ex}-#1}}$}}}%
  }}%
}

\newcommand{\seminormpHw}[3]{%
  \left\llbracket #3 \right\rrbracket_{L^{#2}_\omega(BC_{%
    \smash{\raisebox{.ex}{\hspace{-0.15ex}\scalebox{0.5}{$\boldsymbol{\langle x \rangle^{\hspace{-0.15ex}-#1}}$}}}%
  })}%
}

\newcommand{\normxLinftyw}[2]{%
  \left\| #2 \right\|_{L^{\smash{\raisebox{.3ex}{\scalebox{0.5}{$\boldsymbol{\infty}$}}}}_{%
    \smash{\raisebox{.ex}{\hspace{-0.15ex}\scalebox{0.5}{$\boldsymbol{\langle x \rangle^{\hspace{-0.15ex}-#1}}$}}}%
  }}%
}

\newcommand{\normxTV}[2]{%
  \left\| #2 \right\|_{{TV}_{%
    \smash{\raisebox{.ex}{\hspace{-0.15ex}\scalebox{0.5}{$\boldsymbol{\langle x \rangle^{\hspace{-0.15ex}#1}}$}}}%
  }}%
}

\newcommand{\normpTV}[3]{%
  \left\| #3 \right\|_{ L^{#2}_{\omega}( {TV}_{%
    \smash{\raisebox{.ex}{\hspace{-0.15ex}\scalebox{0.5}{$\boldsymbol{\langle x \rangle^{\hspace{-0.15ex}#1}}$}} }%
  } ) }%
}

\newcommand{\normxLo}[2]{\left\| #2 \right\|_{L^1_{%
    \smash{\raisebox{.ex}{\hspace{-0.15ex}\scalebox{0.5}{$\boldsymbol{\langle x \rangle^{\hspace{-0.15ex}#1}}$}} }%
  }}}
\newcommand{\normpLo}[3]{\left\| #3 \right\|_{L^{#2}_{\omega}(L^{\smash{\raisebox{.3ex}{\scalebox{0.5}{$\boldsymbol{1}$}}}}_{%
    \smash{\raisebox{.ex}{\hspace{-0.15ex}\scalebox{0.5}{$\boldsymbol{\langle x \rangle^{\hspace{-0.15ex}#1}}$}} }%
  })}}
\newcommand{\normxLt}[2]{\left\| #2 \right\|_{L^{\smash{\raisebox{.3ex}{\scalebox{0.5}{$\boldsymbol{2}$}}}}_{%
    \smash{\raisebox{.ex}{\hspace{-0.15ex}\scalebox{0.5}{$\boldsymbol{\langle x \rangle^{\hspace{-0.15ex}#1}}$}} }%
  }}}

\newcommand{\normxGw}[2]{\left\| #2 \right\|_{L^{\smash{\raisebox{.3ex}{\scalebox{0.5}{$\boldsymbol{2}$}}}}_{%
    \smash{\raisebox{.12ex}{\hspace{-0.05ex}\scalebox{0.5}{$\boldsymbol{\Phi({ #1 })}$}}}%
  }}}
\newcommand{\normptTV}[4]{\left\| #4 \right\|_{L^{#3}_{\omega}(C([#2];{TV}_{%
    \smash{\raisebox{.ex}{\hspace{-0.15ex}\scalebox{0.5}{$\boldsymbol{\langle x \rangle^{\hspace{-0.15ex}#1}}$}} }%
  }))}}
\newcommand{\normptLo}[4]{\left\| #4 \right\|_{L^{#3}_{\omega}(C([#2];L^{\smash{\raisebox{.3ex}{\scalebox{0.5}{$\boldsymbol{1}$}}}}_{%
    \smash{\raisebox{.ex}{\hspace{-0.15ex}\scalebox{0.5}{$\boldsymbol{\langle x \rangle^{\hspace{-0.15ex}#1}}$}} }%
  }))}}

\newcommand{\LxGw}[1]{L^2_{\scalebox{0.5}{$\boldsymbol{\Phi({ #1 })}$}}}
\newcommand{\LxLo}[1]{L^1_{%
    \smash{\raisebox{.ex}{\hspace{-0.15ex}\scalebox{0.5}{$\boldsymbol{\langle x \rangle^{\hspace{-0.15ex}#1}}$}}}%
  }}
\newcommand{\LxLt}[1]{L^2_{%
    \smash{\raisebox{.ex}{\hspace{-0.15ex}\scalebox{0.5}{$\boldsymbol{\langle x \rangle^{\hspace{-0.15ex}#1}}$}}}%
  }}

\newcommand{\Hwx}[2]{BC^{\smash{\raisebox{.2ex}{\scalebox{0.6}{$\,{#2}$}}}}_{%
    \smash{\raisebox{.ex}{\hspace{-0.15ex}\scalebox{0.6}{$\boldsymbol{\langle x \rangle^{\hspace{-0.15ex}-#1}}$}}}%
}}

\newcommand{\EP}[1]{\mathbb{E}\left[ #1 \right]}
\newcommand{\EPt}[1]{\mathbb{E}\left[ #1 \middle| \mathcal{F}_t \right]}
\newcommand{\EPs}[1]{\mathbb{E}\left[ #1 \middle| \mathcal{F}_s \right]}

\allowdisplaybreaks

\begin{document}
\title[long-time MFG on $\mathbb{R}^d$ with common white noise]{Long-Time Behavior of Mean Field Games on \(\mathbb{R}^d\) with Common White Noise and Quadratic Growth}

\author{Wenbin Yan}
\address{Universit\'e Paris-Dauphine \\ Place du Mar\'echal de Lattre de Tassigny \\ 75016 Paris, France}
\email{wenbin.yan@dauphine.eu}

\dedicatory{Version: \today}


\maketitle      

\begin{abstract}
We study finite-horizon mean field game systems on \(\mathbb R^d\) with common white noise and quadratic control cost. The value function is allowed
to have quadratic growth, and the state space is noncompact. Under
Lasry--Lions monotonicity and uniform confinement and contraction assumptions
on the running and terminal costs, we first establish existence and uniqueness
of strong finite-horizon equilibria. We develop a weighted analytic framework
for the associated stochastic forward--backward system, based on weighted
stability estimates for stochastic Fokker--Planck equations, well-posedness
and regularity estimates for backward stochastic Hamilton--Jacobi--Bellman
equations, and a two-sided Gronwall argument adapted to the forward--backward
structure. We then construct a stationary adapted regime for the common-noise
MFG dynamics. Our main long-time result is a quantitative turnpike estimate:
finite-horizon equilibria converge, away from the initial and terminal layers,
to this stationary regime in weighted norms, both for the population density
and for the gradient of the value function. We also identify the associated
ergodic constant as the averaged stationary cost.\\

\end{abstract}

\tableofcontents

\section{Introduction}



Mean field games (MFGs) model Nash equilibria in differential games with a
large number of indistinguishable agents. In the limit where the number of
agents tends to infinity, the influence of each individual player becomes
negligible, while the distribution of the population remains part of the state
of the problem. This leads to a forward--backward system coupling a
Hamilton--Jacobi--Bellman (HJB) equation for the value function of a
representative player with a Fokker--Planck (FP) equation for the population
density. Since the pioneering work of Lasry and Lions \cite{LL07mf}, the
earlier contributions of Huang, Caines and Malhamé \cite{HMC06}, and the
probabilistic development by Carmona and Delarue \cite{CDbook}, this framework
has become a central tool in the analysis of large-population equilibria; see
for instance \cite{LL07mf,CDbook,CDLL}.\\

The purpose of the present paper is to study the long-time behavior of
finite-horizon MFG systems on the whole space \(\R^d\), in the presence of an
additive common noise. The state space is noncompact, the control cost is
quadratic, and the value function is allowed to have quadratic growth. These
features are natural in models where the state variable represents an
unbounded quantity. A major motivation comes from economic models: mean field
game and mean field control systems arise naturally in the study of
heterogeneous agents, income and wealth distributions, and macroeconomic
equilibria. We refer, for example, to the PDE models in macroeconomics
developed in \cite{ABLLM} and to the continuous-time approach to income and
wealth distribution in \cite{AHLLM}. In such models, the state variable may
represent wealth, income, capital, or other unbounded quantities. From this
perspective, it is important to understand MFG equilibria on the whole space
without imposing compactness artificially. 
\\

More precisely, we consider a model in which the dynamics of a representative player are
driven both by an idiosyncratic noise and by a common Brownian perturbation
observed by all players. The common noise makes the population distribution a
random conditional law and transforms the deterministic MFG system into a
coupled system of stochastic partial differential equations (SPDEs). More
precisely, the value function solves a backward stochastic Hamilton-Jacobi-Bellman (BSHJB) equation, whereas the conditional distribution solves a stochastic Fokker--Planck (SFP)
equation. The system reads as follows:
\be \label{eq.MFGCN}
\left\{
\begin{array}{cl}
   (i) & d\uT = \left(-(1+\cwn)\Delta \uT
   +\frac12 |\nabla \uT|^2 -f(x, \mT)
   -2\cwn {\rm div}(\vT) \right)dt
   + \sqrt{2 \cwn} v^T_t\cdot d W_t, \\ [1ex]
   (ii) & d\mT = \left((1+\cwn)\Delta \mT
   +{\rm div} (\mT \nabla \uT) \right)dt
   -\sqrt{2 \cwn} \nabla \mT\cdot d W_t, \\ [1ex]
   (iii) & m^T_{t_0} = m_0, \qquad
   u^T_T(x) = g(x, m^T_T).
\end{array}
\right.
\ee
Here \(T\) denotes the time horizon, and \(W\) is a Brownian motion representing
the common noise. The unknowns are \((u^T,m^T,v^T)\). For each
\(t\in[t_0,T]\), the measure \(m^T_t\) is the conditional distribution of the
population at time \(t\), with \(m_0\) prescribed as the initial distribution.
The function \(u^T\) is the value function of a representative infinitesimal
player, while \(v^T\) is the martingale component associated with the common
noise, ensuring that \(u^T\) is adapted. The functions \(f=f(x,m)\) and
\(g=g(x,m)\) are nonlocal coupling functions: they depend on the current state
\(x\) and on the current population distribution \(m\), and describe the
interaction among players. Our main objective is to prove that, under the
Lasry--Lions monotonicity condition \cite{LL07mf}, together with suitable
confinement and contraction assumptions at infinity, finite-horizon equilibria
converge, away from the initial and terminal layers, to a random stationary
regime.\\

Our main result can be described as a turnpike theorem toward a stationary
adapted regime. We first prove the well-posedness of the finite-horizon MFG
system in Theorem~\ref{thm:MFGCN_wellposedness}, together with uniform
confinement, contraction, Lipschitz, and moment estimates in
Lemma~\ref{lem:MFGCN_uniform_estimates_u}. These estimates are then used to
derive a two-sided stability estimate in Lemma~\ref{lem.keyuniqueCT}. More
precisely, given two finite-horizon solutions on the same interval, their
difference in weighted norms is controlled by a polynomial boundary-layer term
near the initial and terminal times.\\

Using this stability estimate, we construct in
Lemma~\ref{lem.stationary_solution_MFG} a stationary process
\((\overline{\mathcal V}_t,\overline \mu_t)_{t\in\R}\), where
\(\overline{\mathcal V}_t\) is a random gradient field and
\(\overline \mu_t\) is a random probability density. The stationarity is
understood with respect to the time shift on the two-sided Brownian path $W$. The
pair \((\overline{\mathcal V},\overline \mu)\) solves the MFG dynamics on every
finite time interval, in the sense that it can be realized as a finite-horizon
equilibrium whose initial density is \(\overline \mu_{t_0}\) and whose terminal
gradient is \(\overline{\mathcal V}_T\). The main convergence result is proved
in Theorem~\ref{thm:main_turnpike}: if \((u^T,m^T,v^T)\) is a finite-horizon
solution on \([t_0,T]\), then for \(t\in[t_0+2,T-2]\), we prove an estimate of the form
\[
\|m^T_t-\overline\mu_t\|+\|\nabla u^T_t-\overline{\mathcal V}_t\|
\leq
C\Big((1+t-t_0)^{-a}+(1+T-t)^{-a}\Big),
\]
in suitable weighted norms for some $a>0$. Thus, although the
finite-horizon equilibrium may depend on its initial and terminal data near
the endpoints, it remains close to the same stationary random regime in the
bulk of a long time interval. Theorem~\ref{thm:main_turnpike} also identifies
the associated ergodic constant, independent of the initial and terminal conditions, as the averaged stationary cost,
\[
\overline\lambda
=
\E\left[
\int_{\R^d}
\left(
\frac12 |\overline{\mathcal V}_t(x)|^2
+
f(x,\overline\mu_t)
\right)
\overline\mu_t(x)\,dx
\right],
\]
and states the convergence of the long-time average of the value function towards this constant
for every fixed \(t>t_0\),
\[
\frac{u^T_t}{T}\longrightarrow \overline\lambda
\quad\text{in }L^p(\Omega)
\]
in a weighted quadratic-growth norm.\\

This result is related to several lines of work on long-time behavior and
turnpike phenomena. In deterministic optimal control, long-horizon problems
often exhibit a turnpike structure: optimal trajectories spend most of the time
near a stationary optimal configuration, with possible boundary layers near the
initial and terminal times. This phenomenon is closely related to the large-time
behavior of Hamilton--Jacobi equations, ergodic control, and weak KAM theory;
see for instance \cite{LPV87,PZ,Fathi1,Fathi2,IS11,IS13}, where the last two references are among the first to analyse this problem on the whole space. In mean field games, the
corresponding question is more delicate because the forward equation for the
distribution and the backward equation for the value function are coupled
through the equilibrium condition.\\

In the compact deterministic setting, the long-time behavior of MFG systems is now rather well understood under various assumptions. The turnpike phenomenon for MFGs was first discussed by Pierre-Louis Lions in his lectures at the Collège de France \cite{LLperso} and was subsequently developed in a number of works. In particular, the work
\cite{CLLP2} proves convergence of the long-time average of time-dependent MFG
systems toward the solution of the associated stationary ergodic problem. The
long-time behavior of the master equation was then studied in \cite{CP19}.
Several extensions have since been obtained, including models with mildly
non-monotone interactions, state constraints, first-order dynamics, acceleration
dependence, and special interaction structures; see for instance
\cite{CiPo21,CeCi24,CCMW,CaMe21,BCGL,MiMu24,Ma19,EJP25,CB25,BaKo}. 
Turnpike estimates are also useful from a numerical perspective, since they provide information on the behavior of the solution over long horizons. In particular, \cite{CaZe24} incorporates the turnpike structure into a deep-learning method for finite-horizon MFG systems and reports improved numerical performance for large time horizons.
These works provide the
deterministic compact-space background for the present paper.\\

The whole-space case is substantially more delicate. On a compact state space, compactness, parabolic smoothing, and global minorization estimates for the density of the Fokker–Planck equation provide effective tools for controlling the long-time behavior of the forward dynamics. On $\R^d$, these mechanisms are no longer directly available: probability densities may escape to infinity, while the value function may exhibit quadratic growth. Long-time behavior for whole-space MFG systems has recently been studied under displacement monotonicity in \cite{CiMez24}, while turnpike estimates for weakly monotone drifts and small interactions were obtained in \cite{CCDE24}. Related uniform-in-time stability and propagation-of-chaos estimates for dissipative McKean–Vlasov dynamics were established in \cite{CLRW24}. These works illustrate that, in the noncompact setting, compactness must be replaced by quantitative confinement and contraction mechanisms. The present paper follows this general principle, but in a stochastic common-noise framework and under Lasry–Lions monotonicity rather than displacement monotonicity.\\

The presence of common noise introduces another major difficulty. In a
deterministic MFG system, the long-time limit is usually a deterministic
stationary solution or an ergodic pair. With common noise, the limiting object
is instead random and adapted to the common noise. The MFG system becomes a
coupled forward--backward SPDE system, and the stationary regime must be
understood as a stationary process over the Brownian shift. The general theory
of mean field games and master equations with common noise is developed in
\cite{CDbook,CDLL}. The work \cite{CSS22} studies common-noise MFG systems with
degenerate idiosyncratic noise and develops a weak solution framework adapted
to stochastic HJB equations. The closest work to the present paper is
\cite{CMY25}, where the long-time behavior of MFG systems with common noise is
studied in a compact setting. The present paper continues this direction but
addresses the additional difficulties created by the whole space, quadratic
growth, and the absence of global convexity of the value function.\\

Let us now describe the three main analytical difficulties of the paper.
The first difficulty is the long-time stability of the forward stochastic
Fokker--Planck equation. In the deterministic compact case, the relevant forward
equation enjoys a spectral gap because the heat semigroup satisfies a
Doeblin-type condition. On \(\R^d\), this compact mechanism disappears. In
classical Markov process theory, Harris' theorem replaces compactness by the
combination of a Lyapunov condition and a local minorization condition; see
\cite{H56,HM11}. Related quantitative contraction results can also be obtained
through reflection coupling methods, as in \cite{E16}. However, in the present
problem the forward equation is not simply a deterministic Markov semigroup. It
is a stochastic Fokker--Planck equation driven by the common noise, and its
drift is itself generated by the solution of a backward stochastic HJB equation.
After removing the common noise by a random translation, one obtains a
pathwise deterministic equation, but the constants in a Harris-type argument
are not uniform in the Brownian realization. Equivalently, the usual Lyapunov and Doeblin estimates cannot be imposed uniformly on the shifted random semigroup. This contrasts with the standard framework for the study of long-time behavior of stochastic semigroups, where
such uniform Lyapunov--minorization structures are typically assumed or
derived; see, for instance, \cite{Co84,Ki98,LT25}. This is why the stochastic semigroup viewpoint is not sufficient by
itself.\\

This point is also related to recent works on stochastic Fokker--Planck equations
and McKean--Vlasov dynamics with common noise, such as \cite{Ma23,DMT24}. Those
works study ergodic behavior in settings where the law of the conditional law
plays a central role. In the present paper, the object we need is stronger in a
different direction: we require estimates compatible with a forward--backward
MFG system and with the construction of a stationary adapted process. In
particular, we need a stability estimate that can be used pathwise in time and
that remains uniform over arbitrarily long horizons. Our approach is to prove
weighted estimates for stochastic Fokker--Planck equations with contracting
drifts, and then to combine them with the backward estimates through a
two-sided Gronwall argument.\\

The second difficulty is to obtain uniform confinement and contraction estimates
for the backward stochastic Hamilton--Jacobi--Bellman equation. In the compact
case, uniform bounds on the value function and its derivatives are usually
obtained from parabolic regularization and semiconcavity estimates. On the
whole space, the value function has quadratic growth, and the forward drift is
\(\nabla u\). Thus, to prevent the density from escaping to infinity, it is not
enough to control the gradient locally or to obtain a one-sided semiconcavity
bound. One needs a lower confinement estimate of the form
\[
        \langle x,\nabla u_t(x)\rangle \geq c|x|^2-C,
\]
and a contraction estimate of the form
\[
        \langle x-y,\nabla u_t(x)-\nabla u_t(y)\rangle
        \geq c|x-y|^2-C.
\]
These estimates must be uniform in the time horizon.\\

For deterministic HJB equations on noncompact spaces, large-time behavior and
ergodic properties have been studied in works such as \cite{IS11,IS13}. These
results are important references for HJB equations with quadratic gradient
growth. However, the problem considered here is different in two essential
ways: the cost functions depend on a random measure flow and the equation is a
backward stochastic HJB equation with a martingale component. Uniform
propagation of confinement and contraction in such a time-dependent stochastic
setting is therefore not a direct consequence of the deterministic HJB
literature.\\

A particularly close recent work is \cite{Ch25}, where Chaintron, Conforti and
Eichinger study propagation of weak log-concavity along generalized heat flows
through Hamilton--Jacobi equations. Their analysis gives uniform-in-time
Hessian-type estimates in a framework connected to quadratic Hamiltonians. Our
method is different. Instead of using the log-concavity structure of a
generalized heat flow, we prove stochastic contact estimates directly for the
BSHJB equation. The argument is designed to propagate confinement and contraction
from the terminal and running costs to the value function. Although in this
paper we work with the quadratic Hamiltonian corresponding to quadratic control
costs, the mechanism is formulated in a way that suggests possible extensions
to more general convex Hamiltonians. The fully general problem remains open.\\

The third difficulty is to establish comparison and maximum-principle-type
estimates for backward stochastic Hamilton--Jacobi--Bellman equations. In
deterministic HJB theory, or in forward stochastic HJB equations under
sufficient regularity, such estimates are relatively standard. For backward
stochastic HJB equations, however, the situation is more subtle. The martingale
part of the equation has limited spatial regularity, and it enters the weak
formulation in a nontrivial way. This makes it difficult to justify
maximum-principle arguments directly at random extrema. The weak solution framework of Cardaliaguet, Seeger and Souganidis for common-noise MFG systems
with degenerate idiosyncratic noise \cite{CSS22}, the viscosity solution
theory for stochastic HJB equations developed by Qiu \cite{Q18}, and the viscosity solution theory for second order path-dependent HJB equations developed in \cite{ETZ16} are closely related to this issue. The classical theory of backward stochastic evolution
equations and stochastic HJB equations goes back to \cite{HP91,Pe92}. In the present work, we develop the specific weak and strong formulations needed for our quadratic-growth BSHJB equation on the whole space (Definition \(\ref{defn:weak_sub_super_solution_BSPDE}\)), and we prove the stochastic contact estimates (Lemma \(\ref{lem: stochastic contact lemma}\)) and comparison principle (Theorems \(\ref{thm:uniform_confinement_BSHJB}\) and \(\ref{thm:uniform_contraction_BSHJB}\)) required for the a priori bounds.\\

Let us also mention the linear-quadratic literature. In the linear-quadratic
case, mean field control and mean field game problems with common noise can
often be reduced to Riccati equations. The recent work of Bayraktar and Jian
\cite{BaJi26} studies convergence and turnpike properties for linear-quadratic
mean field control problems with common noise. This provides a useful
comparison point: in the LQ setting, the structure of the problem allows one to
identify the long-time behavior through finite-dimensional Riccati systems. In
the nonlinear PDE/SPDE framework considered here, no such reduction is
available. The long-time behavior has to be obtained from uniform estimates for
the coupled stochastic forward--backward system.\\

We now explain the strategy of the paper. The first step is to build a
linear theory for stochastic Fokker--Planck equations and their dual backward
stochastic equations on \(\R^d\). Because the common noise is additive, it can
be removed by a random spatial translation which was introduced in the setting of MFG in \cite{CDLL}. This observation is useful, but it
does not by itself solve the long-time problem, since the shifted equation is
random and the constants may depend on the Brownian path. We therefore prove
weighted moment estimates (Proposition \ref{prop: energy_estimates_FSPDE}), stability estimates (Corollary \ref{cor:d2_stability_FSPDE}), and duality estimates (Section \ref{sec.BSPDE}) directly
in norms adapted to the whole space. The Itô--Wentzell formula for
distribution-valued processes, in the form developed in \cite{K11}, is used to
justify the transformation between the original common-noise equation and the
shifted equation.\\

The second step is the analysis of the nonlinear BSHJB equation. For a fixed
progressively measurable measure flow \(m_t\), the value function solves a
backward stochastic HJB equation with running cost \(f(\cdot,m_t)\) and terminal
cost \(g(\cdot,m_T)\). Under our structural assumptions on \(f\) and \(g\), we
prove estimates on \(\nabla u\) that are independent of the length of the time
interval. These estimates include confinement (Theorem \ref{thm:uniform_confinement_BSHJB}), contraction (Theorem \ref{thm:uniform_contraction_BSHJB}), and a global
Lipschitz bound (Theorem \ref{thm:uniform_semiconvexity_BSHJB}) on the gradient. They are the key estimates of the paper: once
they are known, the forward Fokker--Planck equation has a uniformly confining and contracting
drift needed for the long-time convergence of the forward system (Proposition \ref{prop: convergence_FSPDE}), and the long-time estimates for the linear theory (Section \ref{sec.long_time_FBSPDE}) can be applied to the
full MFG system.\\

The third step is to combine the forward and backward estimates by using the
Lasry--Lions monotonicity condition. Given two solutions of the MFG system on
the same interval, we write the equations for their differences and apply a
stochastic integration-by-parts formula. The monotonicity condition gives a
nonpositive contribution from the coupling. The forward estimates control the
difference of the densities in terms of the difference of the gradients of the
value functions, while the backward estimates control the difference of the
value functions in terms of the difference of the densities. This leads to a
two-sided Gronwall-type argument, with one boundary layer near the initial time
and one boundary layer near the terminal time. The result is the polynomial
turnpike estimate stated in Lemma~\ref{lem.keyuniqueCT}.\\

Finally, the stationary regime is obtained by sending the time horizon to
infinity on both sides in Lemma \ref{lem.stationary_solution_MFG}. We solve the MFG system on symmetric intervals
\([-S,S]\) with fixed reference initial and terminal data. The two-sided
stability estimate shows that the solutions form a Cauchy family on every
compact subinterval of \(\R\). Passing to the limit gives a process
\((\bar{\mathcal V},\bar\mu)\). The invariance of the equation under the
Brownian shift and uniqueness of the finite-horizon limit imply that this
process is stationary. The same stability estimate then proves convergence of
general finite-horizon solutions toward this stationary regime away from the
endpoints in Theorem \ref{thm:main_turnpike}. The ergodic constant is identified by applying the stochastic
integration-by-parts formula to the stationary solution and then using the
ergodic theorem for the Brownian shift.\\

The paper is organized as follows. In Section~2, we introduce the probabilistic
setting, the weighted spaces used throughout the paper, and the assumptions on
the running and terminal costs. In particular, we formulate the Lasry--Lions
monotonicity condition and the uniform confinement and contraction assumptions
that replace compactness of the state space. Section~3 is devoted to linear stochastic partial differential equations. We
first prove well-posedness and weighted estimates for stochastic
Fokker--Planck equations with common noise and contracting drift. We then develop
the dual theory for linear backward stochastic PDEs. This includes weak
sub/super-solutions, stochastic contact estimates, regularity estimates, and a
stochastic integration-by-parts formula. These results provide the analytic
foundation for the nonlinear MFG estimates. Section~4 studies the BSHJB equation
with polynomial growth on the whole space. We prove well-posedness and then
derive the uniform a priori estimates needed later: confinement, contraction,
semiconvexity, and a global Lipschitz estimate for the gradient. This section
contains the main new estimates for the BSHJB equation. Section~5 applies the previous results to the mean field game system with
common noise. We first obtain existence, uniqueness, and uniform estimates for
finite-horizon MFG equilibria. We then prove the two-sided stability estimate,
construct the stationary adapted regime, and establish convergence of
finite-horizon equilibria toward this regime. We also identify the ergodic
constant as the averaged stationary cost. Appendix~A contains the two-sided Gronwall-type lemma used to turn the forward
and backward stability estimates into the final turnpike bound. Appendix~B
collects auxiliary measurability, compactness, and weighted heat-kernel
estimates used throughout the paper. Appendix~C contains some analysis on the pathwise shifted system and the dual system.

\section{Notation and assumptions} \label{Sec:NotHyp}

\subsection{Probability Space}

Throughout the paper, we fix a probability space $(\Omega,\P,\mathcal{F})$ supporting a canonical two-sided Brownian motion $(W_t)_{t \in \R}$, defined as follows:
\begin{itemize}
    \item[(i)] $\Omega = C(\mathbb{R}, \mathbb{R}^d)$, the space of all continuous functions $\omega : \mathbb{R} \to \mathbb{R}^d$ such that $\omega(0) = 0 \in \mathbb{R}^d$. We endow $\Omega$ with the compact-open topology, which is given by the complete metric
    \[
    d(\omega, \hat{\omega}) := \sum_{n=1}^{\infty} \frac{1}{2^n} \frac{\| \omega - \hat{\omega} \|_n}{1 + \| \omega - \hat{\omega} \|_n}, \quad \| \omega - \hat{\omega} \|_n := \sup_{|t| \leq n} \| \omega(t) - \hat{\omega}(t) \|.
    \]
    \item[(ii)] $\mathcal{F} = \mathcal{B}(\Omega)$, the Borel $\sigma$-algebra on $(\Omega, d)$.
    \item[(iii)] The Wiener measure $\mathbb{P}$ on $(\Omega, \mathcal{F})$ such that the $d$ processes $(W^1_t), \dots, (W^d_t)$ defined by 
    \[
    (W^1_t(\omega), \dots, W^d_t(\omega))^\top := \omega(t) \quad \text{for} \quad \omega \in \Omega
    \]
    are independent one-dimensional Brownian motions, i.e. for all $x \in \mathbb{R}^d$ and $t\neq 0$
    \[
    \mathbb{P} \left( \left\{ \omega \in \Omega : \omega_1(t) \leq x_1, \dots, \omega_d(t) \leq x_d \right\} \right) = \frac{1}{(2\pi |t|)^{d/2}} \int_{-\infty}^{x_1} \dots \int_{-\infty}^{x_d} e^{-\|y\|^2 / 2 |t|} dy_1 \dots dy_d.
    \] 
    \item[(iv)] The sub-$\sigma$-algebra $\mathcal{F}_{s,t}$ is the completion of the $\sigma$-algebra generated by $\omega(u) - \omega(v)$ for $s \leq v \leq u \leq t$. We write $\mathcal{F}_t$ for the smallest algebra containing all $\mathcal{F}_{s,t}$ for any $s\leq t$. Note that $\mathcal{F}_{t,t}$ is different from $\mathcal{F}_t$, where the first one, by Blumenthal's zero-one law, is trivial, and the second one containing all the history before $t$.  
    
    \item[(v)] The family of shifts $(\theta_t)_{t\in \R}$, where for each $t\in \R$, $\theta_t:\Omega\to \Omega$ is defined by 
    $$
    \theta_t(\omega)(\cdot)= \omega(t+\cdot)-\omega(t),\qquad \forall~\omega\in\Omega, 
    $$ 
    is measure preserving and ergodic \cite{Ki12}.
\end{itemize}

By \cite[Lemma~2.1]{CMY25}, the filtration enjoys the martingale representation property, which will be used later to construct solutions to the backward stochastic partial differential equations. We also introduce the following notation. For any \([t_0,T]\)-valued stopping time \(\tau\), let
\be\label{def:TtauT}
\mathcal T_{\tau,T}
:=
\left\{
\theta:\Omega\to[t_0,T]:
\theta\text{ is an }(\mathcal F_t)_{t\in[t_0,T]}\text{-stopping time and }
\theta\geq\tau\ \text{a.s.}
\right\},
\ee
and define
\be\label{def:AtauT}
\mathcal A_{\tau,T}(\R^n)
:=
\left\{
(\theta,\chi):
\theta\in\mathcal T_{\tau,T},
\quad
\chi\in
\bigcap_{1\leq p<\infty}
L^p(\Omega,\mathcal F_\theta;\mathbb R^n)
\right\}.
\ee

\subsection{Functional Spaces and Operators}

In this subsection, we first introduce the deterministic function and measure spaces used throughout the paper, then the time-dependent processes taking values in these spaces, and finally the measurability properties of the corresponding random processes. Unless stated otherwise, the state space is the \(d\)-dimensional Euclidean space \(\R^d\), where \(d\geq1\). We denote by \(\mathcal P_k(\R^d)\), or simply \(\mathcal P_k\), the space of Borel probability measures on \(\R^d\) with finite \(k\)-th moment, endowed with the Wasserstein distance \({\bf d}_k\); see \cite{V08}.

\subsubsection*{Local function spaces and stochastic processes}

As usual, we denote by \(\mathcal D(\R^n)=C_c^\infty(\R^n)\) the space of smooth compactly supported functions, endowed with its standard test-function topology, and by \(\mathcal D'(\R^n)\) its continuous dual, namely the space of distributions; see \cite{Y12}. For \(p\in[1,\infty]\) and \(m\in\N\), we set
\[
W^{m,p}_{\mathrm{loc}}(\R^n)
:=
\left\{
f\in L^p_{\mathrm{loc}}(\R^n):
\partial^\alpha f\in L^p_{\mathrm{loc}}(\R^n)
\text{ for every }|\alpha|\leq m
\right\}.
\]
When $p<\infty$, this is a Polish space when endowed with the quasi-norm
\[
\|f\|_{W^{m,p}_{\mathrm{loc}}}
:=
\sum_{j=1}^\infty
\left(\|f\|_{W^{m,p}(B_j)}\wedge2^{-j}\right),
\]
where \(B_j\) denotes the ball of radius \(j\) centered at the origin and \(\|\cdot\|_{W^{m,p}(B_j)}\) is the Sobolev norm, see for instance \cite{Y12}. When \(m=0\), we simply write \(L^p_{\mathrm{loc}}(\R^n)\). In what follows, \(X_{\mathrm{loc}}\) denotes either \(L^p_{\mathrm{loc}}(\R^n)\) or \(W^{m,p}_{\mathrm{loc}}(\R^n)\).

\begin{defn}\label{def: progressively measurable function}
A function \(f:[t_0,T]\times\R^d\times\Omega\to\R^k\) is called \(\mathbb F\)-progressively measurable if, for every \(t\in[t_0,T]\), its restriction to \([t_0,t]\times\R^d\times\Omega\) is measurable with respect to \(\mathcal B([t_0,t])\otimes\mathcal B(\R^d)\otimes\mathcal F_t\).
\end{defn}

For \(q\in[1,\infty]\), we write \(u\in L^q(\Omega\times[t_0,T];X_{\mathrm{loc}})\) if \(u\) is progressively measurable with values in \(X_{\mathrm{loc}}\) and, for every \(R>0\), its restriction to \(B_R\) belongs to \(L^q(\Omega\times[t_0,T];X(B_R))\). More explicitly, when \(q<\infty\), this means
\[
\E\int_{t_0}^T\|u_t\|_{X(B_R)}^q\,dt<\infty,
\qquad R>0,
\]
while, when \(q=\infty\), this means
\[
\operatorname*{ess\,sup}_{(\omega,t)\in\Omega\times[t_0,T]}
\|u_t(\omega)\|_{X(B_R)}<\infty,
\qquad R>0.
\]
Similarly, we write \(u\in L^q(\Omega;C([t_0,T];X_{\mathrm{loc}}))\) if, for almost every \(\omega\), the map \(t\mapsto u_t(\omega)\) is continuous from \([t_0,T]\) into \(X_{\mathrm{loc}}\), and, for every \(R>0\),
\[
\EP{\sup_{t\in[t_0,T]}\|u_t\|_{X(B_R)}^q}<\infty
\]
when \(q<\infty\), with the usual essential-supremum modification when \(q=\infty\).

\subsubsection*{Mollifiers, truncations, and weighted function spaces}

Let \(\rho\in C_c^\infty(\R^n)\) be nonnegative, with \(\operatorname{supp}\rho\subset B_1\) and \(\int_{\R^n}\rho(x)\,dx=1\). For \(\varepsilon>0\), define the standard mollifier by \(\rho_\varepsilon(x):=\varepsilon^{-n}\rho(x/\varepsilon)\). We also fix \(\chi\in C_c^\infty(\R^n)\) such that \(0\leq\chi\leq1\), \(\chi\equiv1\) on \(B_1\), and \(\chi\equiv0\) on \(\R^n\setminus B_2\). For \(R>0\), set \(\chi_R(x):=\chi(x/R)\). Throughout the paper, we use the notation \(\langle x\rangle:=(1+|x|^2)^{1/2}\).\\

Let \(w:\R^n\to(0,\infty)\) be measurable with \(w\in L^\infty_{\mathrm{loc}}(\R^n)\). We define the weighted Hilbert space \(L^2_w(\R^n):=L^2(\R^n;w(x)\,dx)\), endowed with the norm
\[
\|f\|_{L^2_w}^2:=\int_{\R^n}|f(x)|^2w(x)\,dx.
\]
In particular, for \(\ell>0\), we use the weighted Hilbert space \(\LxLt{-\ell}(\R^d)\). Clearly, \(\LxLt{-\ell}(\R^d)\subset L^1_{\mathrm{loc}}(\R^d)\).\\

For \(n,k\in\N\) and \(\alpha\in[0,1)\), we denote by \(\Hwx{k}{n,\alpha}\) the space of functions \(f:\R^d\to\R\) such that \(D_x^\ell f\) exists and is continuous for every \(\ell\in\N^d\) with \(|\ell|\leq n\), the derivatives of order \(n\) are locally \(\alpha\)-H\"older continuous when \(\alpha>0\), and
\[
\normxxHw{k}{n,\alpha}{f}
:=
\sum_{\substack{\ell\in\N^d\\|\ell|\leq n}}
\normxHw{k}{D_x^\ell f}
+
\mathbf 1_{\{\alpha>0\}}
\sum_{\substack{\ell\in\N^d\\|\ell|=n}}
\seminormxxHw{k}{\alpha}{D_x^\ell f}
<\infty,
\]
where
\[
\normxHw{k}{f}
:=
\sup_{x\in\R^d}\frac{|f(x)|}{\langle x\rangle^k},
\qquad
\seminormxxHw{k}{\alpha}{f}
:=
\sup_{x\neq y}
\frac{|f(x)-f(y)|}
{|x-y|^\alpha(\langle x\rangle^k+\langle y\rangle^k)}.
\]
Equipped with this norm, \(\Hwx{k}{n,\alpha}\) is a non-separable Banach space. When \(\alpha=0\), we write \(\seminormxxHw{k}{}{\cdot}\) for \(\seminormxxHw{k}{0}{\cdot}\), and, when \(n=k=\alpha=0\), we write \(\normxxxHw{}{\cdot}\) for \(\normxxHw{0}{0,0}{\cdot}\).

\subsubsection*{Processes in weighted H\"older spaces}

For \(f:[t_0,T]\times\R^d\to\R\), we write \(f\in C([t_0,T];\Hwx{k}{n,\alpha})\) if \(D_x^\ell f\in C([t_0,T]\times\R^d)\) for every \(|\ell|\leq n\), \(f_t:=f(t,\cdot)\in\Hwx{k}{n,\alpha}\) for every \(t\in[t_0,T]\), and
\[
\sup_{t\in[t_0,T]}\normxxHw{k}{n,\alpha}{f_t}<\infty.
\]
This notation does not mean that \(t\mapsto f_t\) is continuous as a map taking values in the non-separable Banach space \(\Hwx{k}{n,\alpha}\); it only refers to the joint continuity of the spatial derivatives and to the uniform bound above.

\begin{rmk}
Let \(f:[t_0,T]\times\Omega\times\R^d\to\R\) be \(\mathbb F\)-progressively measurable and assume that \(f_t(\omega,\cdot)\in\Hwx{k}{n,\alpha}\) for every \((t,\omega)\). Then, for every multi-index \(\ell\) with \(|\ell|\leq n\), the map \((t,\omega,x)\mapsto D_x^\ell f_t(\omega,x)\) is progressively measurable, since the spatial derivatives are pointwise limits of rational difference quotients. Moreover, by spatial continuity, the suprema entering \(\normxxHw{k}{n,\alpha}{f_t}\) may be restricted to \(x,y\in\Q^d\), with \(x\neq y\). Hence \((t,\omega)\mapsto\normxxHw{k}{n,\alpha}{f_t(\omega)}\) is progressively measurable. If, in addition, \(f(\omega)\in C([t_0,T];\Hwx{k}{n,\alpha})\) for almost every \(\omega\), then
\[
\omega\longmapsto
\sup_{t\in[t_0,T]}
\normxxHw{k}{n,\alpha}{f_t(\omega)}
\]
is \(\mathcal F_T\)-measurable and
\[
\esssup_{\omega}
\sup_{t\in[t_0,T]}
\normxxHw{k}{n,\alpha}{f_t(\omega)}
=
\sup_{t\in[t_0,T]}
\esssup_{\omega}
\normxxHw{k}{n,\alpha}{f_t(\omega)}.
\]
These statements concern only the measurability of the corresponding real-valued norms and do not require \(f\) to be strongly measurable as an \(\Hwx{k}{n,\alpha}\)-valued random variable.
\end{rmk}

For \(p\in[1,\infty)\), whenever the following quantities are finite, we define
\begin{equation}
\normppHw{k}{n,\alpha}{p}{g}
:=
\EP{\normxxHw{k}{n,\alpha}{g}^p}^{1/p},
\qquad
\seminormpHw{k}{p}{g}
:=
\EP{\seminormxxHw{k}{0,0}{g}^p}^{1/p}.
\end{equation}

\subsubsection*{Weighted measure spaces}

We denote by \(\mathcal M_{\mathrm{loc}}(\R^d)\) the space of signed Radon measures on \(\R^d\), namely signed Borel measures \(\mu\) whose total variation measure \(|\mu|\) is locally finite. For \(k\geq0\), define
\[
\normxTV{k}{\mu}
:=
\int_{\R^d}\langle x\rangle^k\,d|\mu|(x),
\]
and set
\[
\mathcal M_k(\R^d)
:=
\left\{
\mu\in\mathcal M_{\mathrm{loc}}(\R^d):
\normxTV{k}{\mu}<\infty
\right\}.
\]
Equipped with \(\normxTV{k}{\cdot}\), the space \(\mathcal M_k(\R^d)\) is a non-separable Banach space. We denote by \(\mathcal M_k^+(\R^d)\) its cone of non-negative measures. In particular, \(\mathcal P_k(\R^d)\subset\mathcal M_k^+(\R^d)\). Finally, we set
\[
\LxLo{k}
:=
\mathcal M_k(\R^d)\cap L^1(\R^d)
=
\left\{
f\in L^1_{\mathrm{loc}}(\R^d):
\int_{\R^d}\langle x\rangle^k|f(x)|\,dx<\infty
\right\},
\]
where measures absolutely continuous with respect to the Lebesgue measure are identified with their densities.

\subsubsection*{Confinement, contraction, and translation operators}

We define two functionals which detect the confinement and contraction properties of vector fields.

\begin{defn}\label{def:confinement-contraction-operators}
Let \(\epsilon,\kappa>0\). For a continuous vector field \(V:\R^d\to\R^d\), define
\[
\mathfrak{Cf}_{\epsilon,\kappa}[V](x)
:=
\langle x,V(x)\rangle
-\frac{\epsilon}{2}|V(x)|^2
-\frac{\kappa}{2}|x|^2,
\qquad x\in\R^d,
\]
and
\[
\mathfrak{Ct}_{\epsilon,\kappa}[V](x,y)
:=
\langle x-y,V(x)-V(y)\rangle
-\frac{\epsilon}{2}|V(x)-V(y)|^2
-\frac{\kappa}{2}|x-y|^2,
\qquad x,y\in\R^d.
\]
\end{defn}

For \(s,t\in[0,T]\) and \(\omega\in\Omega\), define the translation map \(\tau_{s,t}(\omega):\R^d\to\R^d\) by
\[
\tau_{s,t}(\omega)(x)
:=
x+\sqrt{2\cwn}\bigl(W_t(\omega)-W_s(\omega)\bigr).
\]
We still denote by \(\tau_{s,t}(\omega)\sharp:\mathcal D'(\R^d)\to\mathcal D'(\R^d)\) the induced push-forward operator, defined by
\[
\left\langle
\tau_{s,t}(\omega)\sharp f,\phi
\right\rangle_{\mathcal D',\mathcal D}
:=
\left\langle
f,\tau_{s,t}(\omega)^*\phi
\right\rangle_{\mathcal D',\mathcal D}
=
\left\langle
f,
\phi\bigl(\cdot-\sqrt{2\cwn}(W_t-W_s)(\omega)\bigr)
\right\rangle_{\mathcal D',\mathcal D},
\]
for every \(f\in\mathcal D'(\R^d)\) and \(\phi\in\mathcal D(\R^d)\), where \(\tau_{s,t}(\omega)^*\phi=\phi(\cdot-\sqrt{2\cwn}(W_t-W_s)(\omega))\). Since \(\tau_{s,t}(\omega)\) and \(\tau_{t,s}(\omega)\) are inverse to each other,
\[
\tau_{s,t}(\omega)\sharp\circ\tau_{t,s}(\omega)\sharp
=
\tau_{t,s}(\omega)\sharp\circ\tau_{s,t}(\omega)\sharp
=
\operatorname{Id}_{\mathcal D'(\R^d)},
\]
and
\[
\tau_{s,t}(\omega)^*\circ\tau_{t,s}(\omega)^*
=
\tau_{t,s}(\omega)^*\circ\tau_{s,t}(\omega)^*
=
\operatorname{Id}_{\mathcal D(\R^d)}.
\]

\subsection{Assumptions on the Cost Functions}
Throughout the paper, the cost functions are denoted by
\[
f:\R^d\times\mathcal P_2(\R^d)\to\R,
\qquad
g:\R^d\times\mathcal P_2(\R^d)\to\R .
\]
We impose the following assumptions on \(f\) and \(g\).

\begin{enumerate}
\item[\((\mathrm{Hfg}\text{-}1)\)]
\textbf{Continuity and quadratic-growth Lipschitz condition.}
The maps \(f\) and \(g\) are continuous on
\(\R^d\times\mathcal P_2(\R^d)\), where \(\mathcal P_2(\R^d)\) is endowed with
the \(2\)-Wasserstein distance. Moreover, there exists \(C_0>0\) such that, 
\begin{equation}
\label{ass:fg_quadratic_bounds}
-C_0
\leq
f(x,m),\, g(x,m)
\leq
C_0\langle x\rangle^2,
\qquad
(x,m)\in\R^d\times\mathcal P_2(\R^d).
\end{equation}
In addition, for all \(\nu,\nu'\in\mathcal P_2(\R^d)\) and \(m,m'\in\mathcal P_2(\R^d)\), we have,
\begin{align}
\left|
\int_{\mathbb R^d}
\bigl(f(x,m)-f(x,m')\bigr)(\nu-\nu')(dx)
\right|
&+
\left|
\int_{\mathbb R^d}
\bigl(g(x,m)-g(x,m')\bigr)(\nu-\nu')(dx)
\right|
\nonumber\\
&\qquad \qquad \qquad \qquad \qquad\leq
C_0 d_2(m,m')d_2(\nu,\nu').
\label{ass:fg_CD_relaxed_Lipschitz_1}
\end{align}

\item[\((\mathrm{Hfg}\text{-}2)\)]
\textbf{Lasry--Lions monotonicity.}
For every \(m,m'\in\mathcal P_2(\R^d)\),
\begin{equation}
\label{ass:LL_monotonicity_f}
\int_{\R^d}
\Big(
f(x,m)-f(x,m')
\Big)\,(m-m')(dx)
\geq0,
\end{equation}
and
\begin{equation}
\label{ass:LL_monotonicity_g}
\int_{\R^d}
\Big(
g(x,m)-g(x,m')
\Big)\,(m-m')(dx)
\geq0.
\end{equation}

\item[\((\mathrm{Hfg}\text{-}3)\)]
\textbf{Regularity.}
There exist \(k_0 \ge 2\) in $\N$, \(\alpha\in(0,1)\), and \(C_0>0\) such that for all \(m,m'\in\mathcal P_2(\R^d)\), we have,
\be\label{ass:fg_CD_relaxed_Lipschitz}
\begin{aligned}
\normxHw{2}{f(\cdot,m) - f(\cdot,m')}
&+
\normxHw{2}{g(\cdot,m) - g(\cdot,m')}
\\
&\qquad \qquad \leq
C_0 ( 1 + M_2(m) + M_2(m') ) \left( d_2(m,m') \right),
\end{aligned}
\ee
\begin{equation}
\label{ass:fg_weighted_spatial_regularity}
\sup_{m\in\mathcal P_2(\R^d)}
\left(
\normxxHw{k_0}{2,\alpha}{f(\cdot,m)}
+
\normxxHw{k_0}{4,\alpha}{g(\cdot,m)}
\right)
\leq C_0 ,
\end{equation}
\begin{equation}
\label{ass:fg_positive_hessian_bound}
\sup_{m\in\mathcal P_2(\R^d)}
\left(
\normU{(\nabla_x^2 f(\cdot,m))_+}{L^\infty}
+
\normU{(\nabla_x^2 g(\cdot,m))_+}{L^\infty}
\right)
\leq C_0 ,
\end{equation}
where 
\[
M_2(m) := \left( \inte |x|^2 m(dx) \right)^{1/2}.
\]

\item[\((\mathrm{Hfg}\text{-}4)\)]\textbf{Uniform confinement.}
There exist constants \(\epsilon_0,\kappa_0,C_0>0\) such that, for every
\(m\in\mathcal P_2(\R^d)\) and every \(x\in\R^d\),
\[
\left\langle x,\nabla_x f(x,m)\right\rangle
-\frac{\epsilon_0}{2}\left|\nabla_x f(x,m)\right|^2
-\kappa_0^2 |x|^2
\geq -C_0,
\]
and
\[
\left\langle x,\nabla_x g(x,m)\right\rangle
-\frac{\epsilon_0}{2}\left|\nabla_x g(x,m)\right|^2
-\frac{\kappa_0}{2}|x|^2
\geq -C_0.
\]
Equivalently, in terms of Definition~\ref{def:confinement-contraction-operators},
this assumption reads
\[
\mathfrak{Cf}_{\epsilon_0,2\kappa_0^2}
[\nabla_x f(\cdot,m)](x)\geq -C_0,
\qquad
\mathfrak{Cf}_{\epsilon_0,\kappa_0}
[\nabla_x g(\cdot,m)](x)\geq -C_0.
\]

\item[\((\mathrm{Hfg}\text{-}5)\)]
\textbf{Uniform contraction.}
There exist the same constants \(\epsilon_0,\kappa_0,C_0>0\) such that, for
every \(m\in\mathcal P_2(\R^d)\) and every \(x,y\in\R^d\),
\begin{equation}
\label{ass:fg_contraction_f}
\begin{aligned}
&\left\langle x-y,
\nabla_x f(x,m)-\nabla_x f(y,m)
\right\rangle
-\frac{\epsilon_0}{2}
\left|\nabla_x f(x,m)-\nabla_x f(y,m)\right|^2
-\kappa_0^2 |x-y|^2
\geq -C_0,
\end{aligned}
\end{equation}
and
\begin{equation}
\label{ass:fg_contraction_g}
\begin{aligned}
&\left\langle x-y,
\nabla_x g(x,m)-\nabla_x g(y,m)
\right\rangle
-\frac{\epsilon_0}{2}
\left|\nabla_x g(x,m)-\nabla_x g(y,m)\right|^2
-\frac{\kappa_0}{2}|x-y|^2
\geq -C_0.
\end{aligned}
\end{equation}
Equivalently, in terms of
Definition~\ref{def:confinement-contraction-operators}, this assumption can be
written as
\begin{equation}
\label{ass:fg_Ct_condition}
\mathfrak{Ct}_{\epsilon_0,2\kappa_0^2}
[\nabla_x f(\cdot,m)](x,y)
\geq -C_0,
\qquad
\mathfrak{Ct}_{\epsilon_0,\kappa_0}
[\nabla_x g(\cdot,m)](x,y)
\geq -C_0.
\end{equation}

\end{enumerate}

\begin{rmk}\label{rem:assumptions-fg}
Assumption \((\mathrm{Hfg}\text{-}1)\) is imposed mainly as a sufficient
condition ensuring the solvability of the mean field game system with common
noise and costs of quadratic growth but not necessarily convex with respect to $x$. To the best of
our knowledge, no general existence result is currently available in this
setting. This assumption should therefore be understood as a convenient
well-posedness hypothesis, rather than as an intrinsic requirement of the
long-time analysis. In particular, it may be replaced by any weaker set of
assumptions under which existence of the MFG system can be
established. Assumption \((\mathrm{Hfg}\text{-}2)\) is the Lasry--Lions monotonicity
condition and is used for uniqueness and stability. Assumption
\((\mathrm{Hfg}\text{-}3)\) is imposed for the analytic theory of the backward
stochastic Hamilton--Jacobi--Bellman equation developed below. It ensures that,
for every progressively measurable flow \((m_t)_{t\in[t_0,T]}\), the random
coefficients
\[
f_t(x):=f(x,m_t),
\qquad
g_T(x):=g(x,m_T),
\]
satisfy the spatial regularity, polynomial-growth, and one-sided
semiconcavity assumptions required in Proposition~\ref{prop: existence and uniqueness of BSHJB with polynomial growth costs}.
The uniform bound on the positive parts of the Hessians is also used to obtain
the uniform semiconcavity estimate for the value function. Assumption \((\mathrm{Hfg}\text{-}4)\) is a uniform confinement assumption. It
is a single-point, Lyapunov-type condition: for the deterministic dynamics
generated by a drift of the form \(-V\), it prevents trajectories from escaping
to infinity. Assumption \((\mathrm{Hfg}\text{-}5)\) is a uniform contraction
assumption. It is a two-point dissipativity condition: for the corresponding
deterministic dynamics, it controls the distance between two trajectories and
implies that they are attracted to each other, up to lower-order errors. In
terms of Definition~\ref{def:confinement-contraction-operators},
\((\mathrm{Hfg}\text{-}4)\) is expressed through the operator
\(\mathfrak{Cf}_{\epsilon,\kappa}\), while
\((\mathrm{Hfg}\text{-}5)\) is expressed through
\(\mathfrak{Ct}_{\epsilon,\kappa}\). These two assumptions are imposed
uniformly in \(m\in\mathcal P_2(\R^d)\), so that the corresponding estimates
for the BSHJB equation hold with constants independent of the time horizon
\([t_0,T]\) and of the particular flow \((m_t)\).
\end{rmk}

\section{Analysis of Linear Forward/Backward Stochastic Partial Differential Equations}

The purpose of this section is to develop estimates for linear forward stochastic partial differential equations (FSPDEs) and backward stochastic partial differential equations (BSPDEs), which will be used later in the analysis of the nonlinear mean field game system. We first study the stochastic Fokker--Planck equation with a prescribed drift, establishing well-posedness and weighted estimates for both positive and signed solutions. We then develop the corresponding theory for the dual backward equation. Finally, we combine the forward and backward estimates to obtain long-time bounds that remain uniform with respect to the time horizon. The common noise can be removed by a random translation, which is useful for constructing solutions, but the quantitative estimates are derived directly in the original variables so that their constants do not depend on the Brownian realization.




\subsection{Well-posedness and Energy Estimates of Linear FSPDEs}

We begin with the forward stochastic Fokker--Planck equation. We first introduce the notion of weak solution used throughout this section. The equation is understood in distributional form, by testing against compactly supported smooth functions, so that we can later apply Krylov's It\^o--Wentzell formula for distribution-valued processes \cite{K11}.

\begin{defn}\label{def: weak_solution_SFP}
Let \(V\) be an \(\mathbb F\)-progressively measurable process such that
\[
V \in L^\infty\bigl(\Omega; C([t_0,T];\Hwx{k}{})\bigr),
\]
for some fixed $k\in\N$. Let \(\mu_0\) be an
\(\mathcal M_{loc}\)-valued random variable such that
\(
\langle \varphi,\mu_0\rangle
\)
is $\mathcal F_{t_0}$-measurable for every $\varphi\in C_c^\infty(\mathbb R^d)$. We say that an \(\mathcal M_{loc}\)-valued distributional process
\(\mu=(\mu_t)_{t\in[t_0,T]}\) is a weak solution of
\begin{equation}\label{eq.stochastic_fokker_planck}
\begin{cases}
d \mu_t =
\bigl((1+\cwn)\Delta \mu_t+\dive(\mu_t V_t)\bigr)\,dt
-\sqrt{2\cwn}\,\nabla \mu_t\cdot dW_t,
& \text{in } (t_0,T)\times\mathbb R^d \times \Omega,\\
\mu_{t_0}=\mu_0,
& \text{on } \mathbb R^d \times \Omega,
\end{cases}
\end{equation}
if the following conditions hold.

\begin{enumerate}
\item For every \(\varphi\in C_c^\infty(\mathbb R^d)\), the real-valued process
\(
t\longmapsto \langle \varphi,\mu_t\rangle
\)
is \(\mathbb F\)-progressively measurable on \((t_0,T]\) and admits a continuous
modification. Moreover,
\[
\langle \varphi,\mu_{t_0}\rangle
=
\langle \varphi,\mu_0\rangle
\qquad\text{a.s.}
\]

\item Let $|\mu_t|$ be the total variation of $\mu_t$. For every compact set \(K\subset\mathbb R^d\),
\[
\int_{t_0}^T |\mu_t|(K)^2\,dt<\infty
\qquad\text{a.s.}
\]

\item For every \(\varphi\in C_c^\infty(\mathbb R^d)\), with probability one,
for all \(t\in[t_0,T]\),
\begin{equation}\label{eq.weak_sfp_integral_form}
\begin{aligned}
\left\langle \varphi,\mu_t\right\rangle
&=
\left\langle \varphi,\mu_0\right\rangle
+
\int_{t_0}^t
\left\langle
(1+\cwn)\Delta\varphi-\nabla\varphi\cdot V_s,
\mu_s
\right\rangle\,ds  
+
\sqrt{2\cwn}
\int_{t_0}^t
\left\langle
\nabla\varphi,\mu_s
\right\rangle\cdot dW_s .
\end{aligned}
\end{equation}
\end{enumerate}
\end{defn}

The random translation introduced in Section~2 removes the common-noise term and transforms \eqref{eq.stochastic_fokker_planck}, pathwise, into a deterministic Fokker--Planck equation with random drift. This provides a convenient construction of weak solutions and reduces uniqueness to the corresponding deterministic equation. Since the translated drift depends explicitly on the Brownian path, however, estimates obtained directly from the shifted equation are not uniform in the realization. We therefore use the translated formulation for existence and uniqueness, and derive the weighted moment and stability estimates directly from the original stochastic equation.

\begin{prop}\label{prop: existence_and_uniqueness_FSPDE_without_source}
Fix \(p\in[1,\infty)\). Let \(V:[t_0,T]\times\mathbb R^d\times\Omega
\to\mathbb R^d\) be an \(\mathbb F\)-progressively measurable process such that
\(
V\in L^\infty\bigl(\Omega;C([t_0,T];\Hwx{1}{})\bigr).
\)
Assume moreover that there exist positive
constants \(\kappa_0,C_0,K_0\) such that, almost surely, for all
\((t,x)\in[t_0,T]\times\mathbb R^d\),
\begin{equation}\label{a-priori: V of FSPDE 0}
x\cdot V_t(x)\geq \kappa_0 |x|^2-C_0,
\qquad
|V_t(0)|+\normU{\nabla V_t}{L^\infty}\leq K_0 .
\end{equation}
Then, for every strongly \(\mathcal F_{t_0}\)-measurable initial condition
\(
\mu_0\in L^p(\Omega;\mathcal M_2),
\)
there exists a unique weak solution \(\mu\) to
\eqref{eq.stochastic_fokker_planck} in the sense of
Definition~\ref{def: weak_solution_SFP}. Moreover,
\(
\mu\in L^p\bigl(\Omega;C([t_0,T];\mathcal M_2)\bigr),
\)
where the pathwise continuity is understood with respect to the topology
\(\sigma(\mathcal M_2,\Hwx{2}{})\). In addition, \(\mu\) is strongly
\(\mathbb F\)-progressively measurable as a process with values in
\((\mathcal M_2,\normxTV{2}{\cdot})\).
\end{prop}

\begin{proof}
The proof has three parts. We first remove the common noise by a random translation and construct the shifted solution through an auxiliary diffusion. We then verify the strong progressive measurability of the resulting measure-valued process, a point which is not automatic because the weighted total variation space is non-separable. Finally, we shift the solution back and apply the It\^o--Wentzell formula. The same transformation reduces uniqueness to that of the corresponding deterministic Fokker--Planck equation.\\

\noindent {\bf Step 1.}
We first construct the shifted solutions. Thanks to Jordan's decomposition \cite[Section~I.3, Theorem~2]{Y12}, we can consider two strongly $\mathcal F_{t_0}$-measurable $\mathcal{M}_2^+$-valued random variables $\mu_0^+$ and $\mu_0^-$ such that 
\[
\mu_0 = \mu_0^+ - \mu_0^-,
\qquad
\normxTV{2}{\mu_0}
=
\normxTV{2}{\mu_0^+}
+
\normxTV{2}{\mu_0^-}
\qquad a.s.
\]
The strong $\mathcal F_{t_0}$-measurability follows from the fact that the mapping
$\mathcal{M}_2 \ni \nu \mapsto \nu^+ \in \mathcal{M}_2^+$ is continuous when both
$\mathcal{M}_2$ and $\mathcal{M}_2^+$ are endowed with the topology induced by
$\normxTV{2}{\cdot}$.

Fix $i \in \{ +, - \}$. Let $(\Omega^B,\mathcal F^B,\mathbb F^B,\P^B)$ be an auxiliary filtered probability space carrying a $d$-dimensional Brownian motion $B$, independent of $(\Omega,\mathcal F,\mathbb F,\P)$. We work on the product space
\[
(\bar\Omega,\bar{\mathcal F},\bar{\mathbb F},\bar\P)
:=
(\Omega\times\Omega^B,\mathcal F\otimes\mathcal F^B,\mathbb F\otimes\mathbb F^B,\P\otimes\P^B).
\]
In the sequel, for a random variable defined on $\bar\Omega$, we write $X(\omega,\cdot)$ whenever we wish to emphasize that, for fixed $\omega\in\Omega$, it is viewed as a random variable on $\Omega^B$. By a standard randomization lemma, see e.g. \cite{CDbook}, there exists an $\bar{\mathcal F}_{t_0}$-measurable random variable $X_{t_0}^i:\bar\Omega\to\R^d$ such that, for $\P$-a.e. $\omega\in\Omega$,
\[
\mathcal{L}^1\big(X_{t_0}^i(\omega,\cdot)\big)
= 
\begin{cases}
\mu_0^i(\omega)/\normU{\mu_0^i(\omega)}{TV},
& \normU{\mu_0^i(\omega)}{TV} > 0,\\
\delta_0,
& \normU{\mu_0^i(\omega)}{TV} = 0.
\end{cases}
\]
where, for a random variable \(X:\bar\Omega\to\mathbb R^d\), we denote by
$$
\mathcal L^1\bigl(X(\omega,\cdot)\bigr)
:=
\mathbb P^B\circ X(\omega,\cdot)^{-1}
$$
its law on \(\Omega^B\), with \(\omega\in\Omega\) fixed. Define
\[
\shif V_t(x,\omega)
:=
V_t\bigl(\omega,x+\sqrt{2\cwn}(W_t(\omega)-W_{t_0}(\omega))\bigr).
\]
For $\P$-a.e. $\omega$, the path $\shif V^\omega$ belongs to
$C([t_0,T];\Hwx{1}{})$ and satisfies the assumptions of
Lemma~\ref{lem: well-posedness_FP}. Indeed,
\[
|\shif V_t^\omega(0)|
+
\normU{\nabla \shif V_t^\omega}{L^\infty}
\leq
K_0\bigl(1+\sqrt{2\cwn}|W_t(\omega)-W_{t_0}(\omega)|\bigr)+K_0
\leq C_\omega,
\]
and, by \eqref{a-priori: V of FSPDE 0},
\begin{align*}
x\cdot \shif V_t^\omega(x)
&=
\bigl(x+\sqrt{2\cwn}(W_t(\omega)-W_{t_0}(\omega))\bigr)
\cdot
V_t\bigl(\omega,x+\sqrt{2\cwn}(W_t(\omega)-W_{t_0}(\omega))\bigr)
\\
&\quad
-
\sqrt{2\cwn}(W_t(\omega)-W_{t_0}(\omega))
\cdot
V_t\bigl(\omega,x+\sqrt{2\cwn}(W_t(\omega)-W_{t_0}(\omega))\bigr)
\geq
\frac{\kappa_0}{2}|x|^2-C_\omega .
\end{align*}
Now consider the SDE on $\bar\Omega$,
\[
dX_t^i
=
-\shif V_t(X_t^i)\,dt+\sqrt{2}\,dB_t,
\qquad
X_{t_0}^i \text{ as above}.
\]
Since $\shif V$ is $\bar{\mathbb F}$-progressively measurable and uniformly Lipschitz in $x$, this equation admits a unique strong solution $X^i$, adapted to $\bar{\mathbb F}$, such that
\[
\E^B \left[ \sup_{t_0\leq t\leq T}|X_t^i|^2 \right]<+\infty .
\]
For each $t\in[t_0,T]$, define a random measure on $\Omega$ by
\[
\langle \tilde{\boldsymbol{\mu}}_t^i(\omega),\phi\rangle
:=
\E^B\!\left[\phi\big(X_t^i(\omega,\cdot)\big)\right],
\qquad
\forall \phi\in C_b(\R^d).
\]
Thanks to \cite[II-Lemma 2.5]{CDbook}, we know that there exists a version of
$\tilde{\boldsymbol{\mu}}^i$ which is continuous in $(\mathcal{P}_2,\mathbf d_2)$ and is $\mathbb F$-adapted. From now on we always denote by $\tilde{\boldsymbol{\mu}}^i$ this continuous adapted version.

For $\P$-a.e. $\omega$, Lemma~\ref{lem: well-posedness_FP}, applied to $\shif V^\omega$, implies that $\tilde{\boldsymbol{\mu}}^{\omega,i}$ is the unique weak solution of
\begin{equation}\label{eq.fokker_planck_shifted}
\begin{cases}
\partial_t \boldsymbol{\nu}_{t}
=
\Delta \boldsymbol{\nu}_{t}
+
\dive(\boldsymbol{\nu}_{t}\shif V^\omega_t),
& \text{in }(t_0,T)\times\R^d,\\
\boldsymbol{\nu}_{t_0}
=
\mu_0^i(\omega)/\normU{\mu_0^i(\omega)}{TV},
& \text{in }\R^d,
\end{cases}
\end{equation}
with the convention that the initial condition is $\delta_0$ when
$\normU{\mu_0^i(\omega)}{TV}=0$. Moreover,
\[
\tilde{\boldsymbol{\mu}}^{\omega,i}
\in
C([t_0,T];\mathcal M_2),
\]
where the continuity is understood with respect to
$\sigma(\mathcal M_2,\Hwx{2}{})$.

\medskip
\noindent {\bf Step 2.}
We next record why the shifted processes are strongly progressively measurable for the
$\normxTV{2}{\cdot}$-Borel structure. For every \(t>t_0\), the Duhamel formula for the shifted deterministic equation gives, in the sense of distributions,
\[
\tilde{\boldsymbol\mu}^{\omega,i}_t
=
\Gamma_{t-t_0}*\tilde{\boldsymbol\mu}^{\omega,i}_{t_0}
+
\int_{t_0}^t
\nabla\Gamma_{t-s}*
\bigl(\tilde{\boldsymbol\mu}^{\omega,i}_s\shif V^\omega_s\bigr)\,ds.
\]
Since \(\shif V^\omega\) has at most linear growth and \(\tilde{\boldsymbol\mu}^{\omega,i}_s\in\mathcal P_2\), the vector measure \(\tilde{\boldsymbol\mu}^{\omega,i}_s\shif V^\omega_s\) has finite total variation. Thus the heat-kernel estimate
\[
\|\nabla\Gamma_{t-s}\|_{L^1}\leq C(t-s)^{-1/2}
\]
implies
\[
\tilde{\boldsymbol\mu}^{\omega,i}_t\in L^1(\mathbb R^d)\cap \mathcal M_2
=
L^1_{\langle x\rangle^2}(\mathbb R^d),
\qquad t>t_0.
\]
The space \(L^1_{\langle x\rangle^2}(\mathbb R^d)\) is separable under
\(\|\cdot\|_{TV_{\langle x\rangle^2}}\). Moreover, since \(\mu^i_0\) is strongly
\(\mathcal F_{t_0}\)-measurable, the essential range of
\(\tilde{\boldsymbol\mu}^{i}_{t_0}\) is contained in a separable subset of
\((\mathcal M_2,\|\cdot\|_{TV_{\langle x\rangle^2}})\). Hence the whole process is essentially valued in the separable set
\[
S_i
:=
S_{i,0}\cup L^1_{\langle x\rangle^2}(\mathbb R^d),
\]
where \(S_{i,0}\) is a separable subset containing the essential range of
\(\tilde{\boldsymbol\mu}^{i}_{t_0}\). Since \(\tilde{\boldsymbol\mu}^i\) is adapted and has paths continuous with respect to \(\sigma(\mathcal M_2,\Hwx{2}{})\), Lemma~\ref{lem: progressive-measurability-measure-valued} implies that
\(\tilde{\boldsymbol\mu}^i\) is strongly \(\mathbb F\)-progressively measurable with respect to the Borel \(\sigma\)-field induced by \(\|\cdot\|_{TV_{\langle x\rangle^2}}\) on \(S_i\).

\medskip
\noindent {\bf Step 3.}
We now construct the solution of \eqref{eq.stochastic_fokker_planck}. Define the shifted signed measure-valued process
\[
\boldsymbol{\mu}_t
:=
\normU{\mu_0^+}{TV}\,\tilde{\boldsymbol{\mu}}^{+}_t
-
\normU{\mu_0^-}{TV}\,\tilde{\boldsymbol{\mu}}^{-}_t .
\]
Then set
\[
\mu_t:=\tau_{t_0,t}\sharp \boldsymbol{\mu}_t .
\]
By the It\^o--Wentzell formula \cite[Theorem 1.1]{K11}, applied after testing against functions in \(C_c^\infty(\mathbb R^d)\), the process \(\mu\) is a weak solution of \eqref{eq.stochastic_fokker_planck}. More precisely, the shifted equation satisfied by \(\boldsymbol\mu\) is transformed by the random translation \(\tau_{t_0,t}\) into the stochastic equation with common noise. Hence, for every
\(\varphi\in C_c^\infty(\mathbb R^d)\),
\[
d \left< \varphi,\mu_t\right>
=
\left<
(1+\cwn)\Delta\varphi-\nabla\varphi\cdot V_t,\mu_t
\right>dt
+
\sqrt{2\cwn}
\left<
\nabla\varphi,\mu_t
\right>\cdot dW_t .
\]
Moreover, by Step 2, the shifted processes \(\tilde{\boldsymbol{\mu}}^\pm\) are strongly progressively measurable with respect to the Borel structure induced by \(\normxTV{2}{\cdot}\), and have paths continuous with respect to \(\sigma(\mathcal M_2,\Hwx{2}{})\). Since the map
\[
(t,\omega,\nu)\longmapsto \tau_{t_0,t}(\omega)\sharp \nu
\]
is progressively measurable and continuous for the weak topology tested against \(\Hwx{2}{}\), the same measurability and pathwise weak continuity properties hold for \(\mu\).\\

We now prove uniqueness. Let \(\mu\) be an arbitrary weak solution of
\eqref{eq.stochastic_fokker_planck} with initial condition \(\mu_0\), and define
\[
\boldsymbol{\mu}_t:=\tau_{t,t_0}\sharp\mu_t .
\]
Applying the It\^o--Wentzell formula \cite[Theorem 1.1]{K11} again, after testing against functions in \(C_c^\infty(\mathbb R^d)\), we obtain that, for $\P$-a.e. $\omega$, the path \(\boldsymbol\mu^\omega\) solves
\[
\partial_t\boldsymbol\mu^\omega_t
=
\Delta\boldsymbol\mu^\omega_t
+
\dive(\boldsymbol\mu^\omega_t\shif V^\omega_t),
\qquad
\boldsymbol\mu^\omega_{t_0}=\mu_0(\omega).
\]
By Lemma~\ref{lem: well-posedness_FP}, this shifted deterministic equation has at most one solution in \(C([t_0,T];\mathcal M_2)\), where the continuity is understood with respect to \(\sigma(\mathcal M_2,\Hwx{2}{})\). Hence \(\boldsymbol\mu\) coincides pathwise with the shifted solution constructed above, and shifting back gives the uniqueness of \(\mu\).
\end{proof}

The preceding well-posedness result gives a pathwise construction of the solution, but for the long-time analysis we also need quantitative control of its weighted moments. The next proposition provides two complementary estimates. The first bounds the supremum in time on a fixed interval, while the second exploits the confinement of the drift to obtain an exponentially decaying estimate up to the conserved total mass. We state the result first in \(\mathcal M_2\), and then in the stronger weighted space \(\LxLo{k}\).

\begin{prop}\label{prop: energy_estimates_FSPDE}
Under the assumptions of Proposition~\ref{prop: existence_and_uniqueness_FSPDE_without_source}, the following estimates hold.

\noindent{\rm (i)} If \(\mu_0\in L^p(\Omega;\mathcal M_2)\), then the unique solution of
\eqref{eq.stochastic_fokker_planck} satisfies
\begin{equation}\label{es.martingale_energy_FSPDE}
\normptTV{2}{t_0,T}{p}{\mu}
\leq
e^{C(T-t_0)}
\normpTV{2}{p}{\mu_0},
\end{equation}
and, for every \(t\in[t_0,T]\),
\begin{equation}\label{es.energy_FSPDE}
\normpTV{2}{p}{\mu_t}
\leq
C e^{-\lambda(t-t_0)}
\normpTV{2}{p}{\mu_0}
+
C\normU{\mu_0}{L^p_\omega(TV)} .
\end{equation}

\noindent{\rm (ii)} If \(k>2\) and \(\mu_0\in L^p(\Omega;\LxLo{k})\), then the unique solution of
\eqref{eq.stochastic_fokker_planck} satisfies
\[
\mu\in L^p\bigl(\Omega;C([t_0,T];\LxLo{k})\bigr),
\]
is \(\mathbb F\)-progressively measurable, and
\begin{equation}\label{es.martingale_energy_FSPDE_k}
\normptLo{k}{t_0,T}{p}{\mu}
\leq
e^{C(T-t_0)}
\normpLo{k}{p}{\mu_0}.
\end{equation}
Moreover, for every \(t\in[t_0,T]\),
\begin{equation}\label{es.energy_FSPDE_k}
\normpLo{k}{p}{\mu_t}
\leq
C e^{-\lambda(t-t_0)}
\normpLo{k}{p}{\mu_0}
+
C\normU{\mu_0}{L^p_\omega(L^1)} .
\end{equation}
Here \(C\) and \(\lambda\) depend only on the structural constants, namely on
\(p,\kappa_0,C_0,K_0,\cwn,d\) in {\rm (i)}, and on
\(k,p,\kappa_0,C_0,K_0,\cwn,d\) in {\rm (ii)}.
\end{prop}

\begin{proof}
The estimates are obtained directly from the stochastic equation. We first derive a finite-horizon bound by testing against polynomial weights and controlling the martingale term with the Burkholder--Davis--Gundy inequality. Keeping the dissipative part of the drift then yields the decay estimate. The argument is first carried out for non-negative solutions and is extended to signed solutions through the Jordan decomposition.\\

We first prove {\rm (i)}. Let \(\mu_t^\pm\) be the two solutions of
\eqref{eq.stochastic_fokker_planck} with initial conditions \(\mu_0^\pm\), as in the proof of Proposition~\ref{prop: existence_and_uniqueness_FSPDE_without_source}. By linearity and uniqueness,
\[
\mu_t=\mu_t^+-\mu_t^-.
\]
It is enough to argue first for a non-negative solution. The signed case follows by applying the estimates to the two Jordan components. Let
\[
\mathcal V(x):=\langle x\rangle^2 .
\]
Using the weak formulation with \(\mathcal V\), justified by a compact cut-off approximation, we obtain
\[
d\left<\mu_t,\mathcal V\right>
=
\bigl(
2d(1+\cwn)\left<\mu_t,\mathbf 1_{\R^d}\right>
-2\left<\mu_t,x\cdot V_t\right>
\bigr)dt
-
2\sqrt{2\cwn}\left<\mu_t,x\right>\cdot dW_t .
\]
Applying It\^o's formula to
\(\tfrac1p\left<\mu_t,\mathcal V\right>^p\), through a smooth approximation of \(r\mapsto r^p\) if necessary, gives
\begin{align*}
d\left(\tfrac1p\left<\mu_t,\mathcal V\right>^p\right)
&=
\left<\mu_t,\mathcal V\right>^{p-1}
\bigl(
2d(1+\cwn)\left<\mu_t,\mathbf 1_{\R^d}\right>
-2\left<\mu_t,x\cdot V_t\right>
\bigr)dt
\\
&\quad
-
2\sqrt{2\cwn}
\left<\mu_t,\mathcal V\right>^{p-1}
\left<\mu_t,x\right>\cdot dW_t
+
(p-1)\cwn
\left<\mu_t,\mathcal V\right>^{p-2}
\left|\left<\mu_t,x\right>\right|^2dt .
\end{align*}
By \eqref{a-priori: V of FSPDE 0},
\[
2d(1+\cwn)\left<\mu_t,\mathbf 1_{\R^d}\right>
-2\left<\mu_t,x\cdot V_t\right>
\leq
C\left<\mu_t,\mathbf 1_{\R^d}\right>
-\kappa_0\left<\mu_t,\mathcal V\right>,
\]
and by Cauchy's inequality,
\[
\left|\left<\mu_t,x\right>\right|^2
\leq
\left<\mu_t,\mathbf 1_{\R^d}\right>
\left<\mu_t,|x|^2\right>
\leq
\left<\mu_t,\mathcal V\right>^2 .
\]
Hence, after increasing \(C\),
\begin{align}\label{ineq:M2_basic}
d\left(\tfrac1p\left<\mu_t,\mathcal V\right>^p\right)
&\leq
C\left<\mu_t,\mathcal V\right>^pdt
-
2\sqrt{2\cwn}
\left<\mu_t,\mathcal V\right>^{p-1}
\left<\mu_t,x\right>\cdot dW_t .
\end{align}
Taking the supremum in time and expectation on \([t_0,t]\), and using the Burkholder--Davis--Gundy inequality, we get
\begin{align*}
\EP{
\sup_{t_0\leq s\leq t}
\left<\mu_s,\mathcal V\right>^p
}
&\leq
C\EP{
\left<\mu_{t_0},\mathcal V\right>^p
}
+
C\int_{t_0}^t
\EP{
\sup_{t_0\leq r\leq s}
\left<\mu_r,\mathcal V\right>^p
}ds
\\
&\quad
+
C_p\sqrt{\cwn}\,
\EP{
\left(
\int_{t_0}^t
\left<\mu_s,\mathcal V\right>^{2p-2}
\left|\left<\mu_s,x\right>\right|^2ds
\right)^{1/2}
}.
\end{align*}
Since
\[
\left<\mu_s,\mathcal V\right>^{2p-2}
\left|\left<\mu_s,x\right>\right|^2
\leq
\left<\mu_s,\mathcal V\right>^{2p},
\]
we obtain
\[
\EP{
\sup_{t_0\leq s\leq t}
\left<\mu_s,\mathcal V\right>^p
}
\leq
C\EP{
\left<\mu_{t_0},\mathcal V\right>^p
}
+
C\int_{t_0}^t
\EP{
\sup_{t_0\leq r\leq s}
\left<\mu_r,\mathcal V\right>^p
}ds
+
C_p\sqrt{\cwn(t-t_0)}
\EP{
\sup_{t_0\leq s\leq t}
\left<\mu_s,\mathcal V\right>^p
}.
\]
Choosing $\bar t>0$, depending only on $p$ and $\cwn$, such that
\(
C_p\sqrt{\cwn\bar t}\leq \frac12,
\)
we can absorb the last term and apply Gronwall's inequality on any interval
of length at most $\bar t$. Covering $[t_0,T]$ by at most
$1+\lfloor (T-t_0)/\bar t \rfloor$ such intervals and iterating the resulting estimate, we obtain
\[
\EP{
\sup_{t_0\leq s\leq T}
\left<\mu_s,\mathcal V\right>^p
}^{1/p}
\leq
C e^{C(T-t_0)}
\EP{
\left<\mu_{t_0},\mathcal V\right>^p
}^{1/p}.
\]
Applying this estimate to the two Jordan components gives
\eqref{es.martingale_energy_FSPDE}. \\

We now prove \eqref{es.energy_FSPDE}. Keeping the dissipative term in the previous computation, we have
\begin{align*}
d\left(\tfrac1p\left<\mu_t,\mathcal V\right>^p\right)
&\leq
\left(
-\kappa_0\left<\mu_t,\mathcal V\right>^p
+
C\left<\mu_t,\mathbf 1_{\R^d}\right>
\left<\mu_t,\mathcal V\right>^{p-1}
\right)dt
-
2\sqrt{2\cwn}
\left<\mu_t,\mathcal V\right>^{p-1}
\left<\mu_t,x\right>\cdot dW_t .
\end{align*}
Using Young's inequality,
\[
\left<\mu_t,\mathbf 1_{\R^d}\right>
\left<\mu_t,\mathcal V\right>^{p-1}
\leq
\varepsilon\left<\mu_t,\mathcal V\right>^p
+
C_\varepsilon\left<\mu_t,\mathbf 1_{\R^d}\right>^p .
\]
Since \(\left<\mu_t,\mathbf 1_{\R^d}\right>=\left<\mu_0,\mathbf 1_{\R^d}\right>\), choosing \(\varepsilon\) small enough, localizing the stochastic integral and then using \eqref{es.martingale_energy_FSPDE} to pass to the limit, we obtain
\[
\EP{
\left<\mu_t,\mathcal V\right>^p
}
\leq
C e^{-\lambda(t-t_0)}
\EP{
\left<\mu_0,\mathcal V\right>^p
}
+
C
\EP{
\left<\mu_0,\mathbf 1_{\R^d}\right>^p
}.
\]
Taking the \(p\)-th root and applying the estimate to the two Jordan components gives
\eqref{es.energy_FSPDE}. This proves {\rm (i)}.\\

We now prove {\rm (ii)}. Assume \(k>2\) and
\(\mu_0\in L^p(\Omega;\LxLo{k})\). Since
\[
\LxLo{k}\subset \mathcal M_2,
\qquad k>2,
\]
uniqueness follows from Proposition~\ref{prop: existence_and_uniqueness_FSPDE_without_source}. For existence and the additional \(L^1_{\langle x\rangle^k}\)-regularity, we repeat the construction in the proof of Proposition~\ref{prop: existence_and_uniqueness_FSPDE_without_source}. After taking the Jordan decomposition of the density \(\mu_0\), one considers, for each sign component, the shifted deterministic Fokker--Planck equation associated with the drift \(\shif V^\omega\). Since \(\shif V^\omega\) is uniformly Lipschitz with at most linear growth, the Duhamel formula gives a mild solution in
\(
C([t_0,T];\LxLo{k}).
\)
By Lemma~\ref{lem: well-posedness_FP}, this mild solution coincides with the measure-valued solution constructed in Proposition~\ref{prop: existence_and_uniqueness_FSPDE_without_source}. Shifting back through the It\^o--Wentzell transform gives
\[
\mu\in L^p\bigl(\Omega;C([t_0,T];\LxLo{k})\bigr),
\]
and the progressive measurability follows as in Proposition~\ref{prop: existence_and_uniqueness_FSPDE_without_source}.\\

It remains to prove the two estimates. Again, it is enough to argue first for a non-negative solution, and the signed case follows by applying the estimates to the two Jordan components. Let
\[
\Psi_k(x):=\langle x\rangle^k .
\]
Then
\[
|\nabla\Psi_k(x)|\leq C\langle x\rangle^{k-1},
\qquad
|\Delta\Psi_k(x)|\leq C\langle x\rangle^{k-2}.
\]
Moreover,
\[
\nabla\Psi_k(x)\cdot V_t(x)
=
k\langle x\rangle^{k-2}x\cdot V_t(x),
\]
and therefore, possibly decreasing $\kappa_0$ in
\eqref{a-priori: V of FSPDE 0} slightly, we have,
\[
(1+\cwn)\Delta\Psi_k(x)-\nabla\Psi_k(x)\cdot V_t(x)
\leq
-\kappa_0\Psi_k(x)+C .
\]
Also, by H\"older's inequality,
\[
\left|\left<\nabla\Psi_k,\mu_t\right>\right|
\leq
C
\left<\mu_t,\langle x\rangle^{k-1}\right>
\leq
C
\left<\mu_t,\Psi_k\right>^{1-\frac1k}
\left<\mu_t,\mathbf 1_{\R^d}\right>^{\frac1k}.
\]
Since
\[
\left<\mu_t,\mathbf 1_{\R^d}\right>
\leq
\left<\mu_t,\Psi_k\right>,
\]
we have
\begin{equation}\label{ineq:grad_Psi_k_for_sup}
\left|\left<\nabla\Psi_k,\mu_t\right>\right|^2
\leq
C
\left<\mu_t,\Psi_k\right>^2 .
\end{equation}
Using the weak formulation with \(\Psi_k\), justified by compact cut-off approximation, and applying It\^o's formula to
\(\tfrac1p\left<\mu_t,\Psi_k\right>^p\), we obtain
\begin{align*}
d\left(
\tfrac1p\left<\mu_t,\Psi_k\right>^p
\right)
&=
\left<\mu_t,\Psi_k\right>^{p-1}
\left<
(1+\cwn)\Delta\Psi_k-\nabla\Psi_k\cdot V_t,\mu_t
\right>dt
\\
&\quad
+
\sqrt{2\cwn}
\left<\mu_t,\Psi_k\right>^{p-1}
\left<\nabla\Psi_k,\mu_t\right>\cdot dW_t
+
(p-1)\cwn
\left<\mu_t,\Psi_k\right>^{p-2}
\left|\left<\nabla\Psi_k,\mu_t\right>\right|^2dt .
\end{align*}
Using the previous bounds, we get
\[
d\left(
\tfrac1p\left<\mu_t,\Psi_k\right>^p
\right)
\leq
C\left<\mu_t,\Psi_k\right>^pdt
+
\sqrt{2\cwn}
\left<\mu_t,\Psi_k\right>^{p-1}
\left<\nabla\Psi_k,\mu_t\right>\cdot dW_t .
\]
Taking the supremum in time and expectation, and using Burkholder--Davis--Gundy together with
\eqref{ineq:grad_Psi_k_for_sup}, we get
\[
\EP{
\sup_{t_0\leq s\leq t}
\left<\mu_s,\Psi_k\right>^p
}
\leq
C\EP{
\left<\mu_{t_0},\Psi_k\right>^p
}
+
C\int_{t_0}^t
\EP{
\sup_{t_0\leq r\leq s}
\left<\mu_r,\Psi_k\right>^p
}ds
+
C_p\sqrt{\cwn(t-t_0)}
\EP{
\sup_{t_0\leq s\leq t}
\left<\mu_s,\Psi_k\right>^p
}.
\]
Choosing \(\bar t>0\) such that
\(
C_p\sqrt{\cwn\bar t}\leq \frac12,
\)
we can absorb the last term and apply Gronwall's inequality on any interval
of length at most $\bar t$. Covering $[t_0,T]$ by at most
$1+\lfloor (T-t_0)/\bar t \rfloor$ such intervals and iterating the resulting estimate, we obtain
\[
\EP{
\sup_{t_0\leq s\leq T}
\left<\mu_s,\Psi_k\right>^p
}^{1/p}
\leq
e^{C(T-t_0)}
\EP{
\left<\mu_{t_0},\Psi_k\right>^p
}^{1/p}.
\]
Applying this to the two Jordan components gives \eqref{es.martingale_energy_FSPDE_k}. Finally, to prove \eqref{es.energy_FSPDE_k}, we use the sharper estimate
\[
\left|\left<\nabla\Psi_k,\mu_t\right>\right|^2
\leq
C
\left<\mu_t,\Psi_k\right>^{2-\frac2k}
\left<\mu_t,\mathbf 1_{\R^d}\right>^{\frac2k}.
\]
Keeping the dissipative term in the preceding It\^o computation gives
\begin{align*}
d\left(
\tfrac1p\left<\mu_t,\Psi_k\right>^p
\right)
&\leq
\Big(
-\kappa_0\left<\mu_t,\Psi_k\right>^p
+
C\left<\mu_t,\mathbf 1_{\R^d}\right>
\left<\mu_t,\Psi_k\right>^{p-1}
\\
&\qquad
+
C
\left<\mu_t,\mathbf 1_{\R^d}\right>^{\frac2k}
\left<\mu_t,\Psi_k\right>^{p-\frac2k}
\Big)dt
+
\sqrt{2\cwn}
\left<\mu_t,\Psi_k\right>^{p-1}
\left<\nabla\Psi_k,\mu_t\right>\cdot dW_t .
\end{align*}
By Young's inequality,
\[
\left<\mu_t,\mathbf 1_{\R^d}\right>
\left<\mu_t,\Psi_k\right>^{p-1}
+
\left<\mu_t,\mathbf 1_{\R^d}\right>^{\frac2k}
\left<\mu_t,\Psi_k\right>^{p-\frac2k}
\leq
\varepsilon\left<\mu_t,\Psi_k\right>^p
+
C_\varepsilon
\left<\mu_t,\mathbf 1_{\R^d}\right>^p .
\]
Choosing \(\varepsilon\) small enough, localizing the stochastic integral and using
\eqref{es.martingale_energy_FSPDE_k} to pass to the limit, we get
\[
\EP{
\left<\mu_t,\Psi_k\right>^p
}
\leq
C e^{-\lambda(t-t_0)}
\EP{
\left<\mu_0,\Psi_k\right>^p
}
+
C
\EP{
\left<\mu_0,\mathbf 1_{\R^d}\right>^p
}.
\]
Taking the \(p\)-th root and applying the estimate to the two Jordan components gives
\eqref{es.energy_FSPDE_k}. This completes the proof.
\end{proof}

The previous estimates yield stability in weighted total variation norms. For the fixed-point and continuation arguments used later in the analysis of the mean field game system, we also need a stability estimate in the Wasserstein distance. The following corollary provides such an estimate by coupling the two stochastic dynamics with the same idiosyncratic and common noises and controlling the discrepancy through the difference of the corresponding vector fields.

\begin{cor}\label{cor:d2_stability_FSPDE}
Consider two solutions \(m^1\) and \(m^2\) of \eqref{eq.stochastic_fokker_planck}
on \([t_0,T]\), taking values in \(\mathcal M_2\cap\mathcal P_2\) such that,
\[
\normpTV{2}{2}{m^1_{t_0}} + \normpTV{2}{2}{m^2_{t_0}} < + \infty,
\]
associated respectively
with the vector fields \(V^1\) and \(V^2\). Assume that \(V^1\) and \(V^2\) both satisfy
\eqref{a-priori: V of FSPDE 0}. Then there exists \(C>0\), depending only on the constants
in \eqref{a-priori: V of FSPDE 0} and on \(T-t_0\), such that
\be
\EP{
\sup_{t_0\le t\le T}
\mathbf d_2(m^1_t,m^2_t)^2
}
\le
C\left(
\EP{
\mathbf d_2(m^1_{t_0},m^2_{t_0})^2
}
+
\EP{
\int_{t_0}^T
\inte
|V^1_t-V^2_t|^2(x)\,m^2_t(dx)\,dt
}
\right).
\ee
\end{cor}

\begin{proof}
For \(i=1,2\), define
\[
\shif m^i_t:=\tau_{t,t_0}\sharp m^i_t,
\qquad
\shif V^i_t(x):=V^i_t\bigl(\tau_{t_0,t}(x)\bigr).
\]
By the same It\^o--Wentzell transformation and probabilistic representation used in the proof
of Proposition~\ref{prop: existence_and_uniqueness_FSPDE_without_source}, for \(\Prob\)-a.e.
\(\omega\), the shifted curve \(\shif m^i(\omega)\) is the law, on the auxiliary Brownian space
\((\Omega^B,\mathcal F^B,\Prob^B)\), of the solution to
\be\label{eq:shifted_coupled_SDE_d2}
d\tilde X^i_t
=
-\shif V^i_t(\tilde X^i_t)\,dt
+
\sqrt2\,dB_t .
\ee
We now fix such a common-noise path \(\omega\). Since \(\R^d\) is Polish and the cost
\((x,y)\mapsto |x-y|^2\) is lower semicontinuous, there exists an optimal transport plan between
\(\shif m^1_{t_0}(\omega)\) and \(\shif m^2_{t_0}(\omega)\). Moreover, by the standard measurable
selection theorem for optimal transport plans, we may choose an \(\mathcal F_{t_0}\)-measurable
random variable
\[
\Gamma_\omega
\in
\Pi_{\mathrm{opt}}
\bigl(
\shif m^1_{t_0}(\omega),
\shif m^2_{t_0}(\omega)
\bigr).
\]
Thus
\be\label{eq:optimal_coupling_initial_d2}
\int_{\R^d\times\R^d}|x-y|^2\,\Gamma_\omega(dx,dy)
=
\mathbf d_2
\bigl(
\shif m^1_{t_0}(\omega),
\shif m^2_{t_0}(\omega)
\bigr) .
\ee
By the randomization lemma, possibly enlarging the auxiliary space used in
Proposition~\ref{prop: existence_and_uniqueness_FSPDE_without_source}, we can choose
\[
(\tilde X^1_{t_0},\tilde X^2_{t_0})
\]
such that, conditionally on the fixed \(\omega\),
\[
\mathcal L^1(\tilde X^1_{t_0},\tilde X^2_{t_0})
=
\Gamma_\omega .
\]
We then solve \eqref{eq:shifted_coupled_SDE_d2} for \(i=1,2\), using the same Brownian motion
\(B\). By uniqueness for the shifted Fokker--Planck equation, for every \(t\in[t_0,T]\),
\[
\mathcal L^1(\tilde X^i_t)=\shif m^i_t,
\qquad i=1,2.
\]
Since the same Brownian motion \(B\) is used in both equations, the stochastic parts cancel, and
\begin{align*}
d& \left( \frac12|\tilde X^1_t-\tilde X^2_t|^2 \right)
=
-\Big\langle
\tilde X^1_t-\tilde X^2_t,
\shif V^1_t(\tilde X^1_t)
-
\shif V^2_t(\tilde X^2_t)
\Big\rangle\,dt
\\
&=
-\Big\langle
\tilde X^1_t-\tilde X^2_t,
\shif V^1_t(\tilde X^1_t)
-
\shif V^1_t(\tilde X^2_t)
\Big\rangle\,dt
-\Big\langle
\tilde X^1_t-\tilde X^2_t,
\shif V^1_t(\tilde X^2_t)
-
\shif V^2_t(\tilde X^2_t)
\Big\rangle\,dt .
\end{align*}
By \eqref{a-priori: V of FSPDE 0}, the shifted vector field \(\shif V^1\) satisfies the same Lipschitz bound as \(V^1\). Therefore
\[
-\Big\langle
\tilde X^1_t-\tilde X^2_t,
\shif V^1_t(\tilde X^1_t)
-
\shif V^1_t(\tilde X^2_t)
\Big\rangle
\le
C|\tilde X^1_t-\tilde X^2_t|^2 .
\]
By Young's inequality,
\[
-\Big\langle
\tilde X^1_t-\tilde X^2_t,
\shif V^1_t(\tilde X^2_t)
-
\shif V^2_t(\tilde X^2_t)
\Big\rangle
\le
C|\tilde X^1_t-\tilde X^2_t|^2
+
C|\shif V^1_t-\shif V^2_t|^2(\tilde X^2_t).
\]
Hence
\[
\frac{d}{dt}|\tilde X^1_t-\tilde X^2_t|^2
\le
C|\tilde X^1_t-\tilde X^2_t|^2
+
C|\shif V^1_t-\shif V^2_t|^2(\tilde X^2_t).
\]
By Gronwall's lemma,
\[
\sup_{t_0\le t\le T}|\tilde X^1_t-\tilde X^2_t|^2
\le
C\left(
|\tilde X^1_{t_0}-\tilde X^2_{t_0}|^2
+
\int_{t_0}^T
|\shif V^1_t-\shif V^2_t|^2(\tilde X^2_t)\,dt
\right).
\]
Taking \(\E^B\), using \eqref{eq:optimal_coupling_initial_d2}, and using
\(\mathcal L^1(\tilde X^2_t)=\shif m^2_t\), we get
\[
\E^B\left[
\sup_{t_0\le t\le T}|\tilde X^1_t-\tilde X^2_t|^2
\right]
\le
C\left(
\mathbf d_2(\shif m^1_{t_0},\shif m^2_{t_0})^2
+
\int_{t_0}^T
\inte
|\shif V^1_t-\shif V^2_t|^2(x)\,\shif m^2_t(dx)\,dt
\right).
\]
Since \(\mathcal L^1(\tilde X^i_t)=\shif m^i_t\), the joint law of
\((\tilde X^1_t,\tilde X^2_t)\) is a coupling of \(\shif m^1_t\) and \(\shif m^2_t\). Thus
\[
\mathbf d_2(\shif m^1_t,\shif m^2_t)^2
\le
\E^B\bigl[|\tilde X^1_t-\tilde X^2_t|^2\bigr].
\]
Therefore, for \(\Prob\)-a.e. \(\omega\),
\be\label{eq:pathwise_d2_estimate_shifted}
\sup_{t_0\le t\le T}
\mathbf d_2(\shif m^1_t,\shif m^2_t)^2
\le
C\left(
\mathbf d_2(\shif m^1_{t_0},\shif m^2_{t_0})^2
+
\int_{t_0}^T
\inte
|\shif V^1_t-\shif V^2_t|^2(x)\,\shif m^2_t(dx)\,dt
\right).
\ee
Finally, since \(m^i_t=\tau_{t_0,t}\sharp\shif m^i_t\), and since \(\tau_{t_0,t}\) is a common
translation, we have
\[
\mathbf d_2(\shif m^1_t,\shif m^2_t)
=
\mathbf d_2(m^1_t,m^2_t).
\]
Moreover,
\[
\inte
|\shif V^1_t-\shif V^2_t|^2(x)\,\shif m^2_t(dx)
=
\inte
|V^1_t-V^2_t|^2(x)\,m^2_t(dx).
\]
Hence \eqref{eq:pathwise_d2_estimate_shifted} gives, for \(\Prob\)-a.e. \(\omega\),
\[
\sup_{t_0\le t\le T}
\mathbf d_2(m^1_t,m^2_t)^2
\le
C\left(
\mathbf d_2(m^1_{t_0},m^2_{t_0})^2
+
\int_{t_0}^T
\inte
|V^1_t-V^2_t|^2(x)\,m^2_t(dx)\,dt
\right).
\]
Taking the expectation with respect to the common noise gives the desired estimate.
\end{proof}

\subsection{Well-posedness and Regularity of Linear BSPDEs}\label{sec.BSPDE}

We next study the backward equation dual to the stochastic Fokker--Planck equation. The main issues are the weak spatial regularity of the martingale component and the polynomial growth allowed for the solution and the source term. We first establish the weak tools needed for comparison, including the stochastic contact lemma and an It\^o formula in weighted spaces. We then prove existence, uniqueness, mild representations, and spatial regularity. The resulting estimates will later be applied to differences of nonlinear BSHJB solutions.\\

The following notion of weak sub- and super-solution is designed to preserve the comparison structure of the equation despite the limited spatial regularity of the martingale term. We impose the inequality in distributional form by testing against non-negative smooth functions. This formulation is stable under approximation, compatible with stochastic integration by parts, and still allows pointwise information to be recovered at random contact points through the stochastic contact lemma below. It differs from the shifted pathwise formulation of \cite{CSS22}, where the martingale component does not appear as an explicit unknown in the drift. It is also distinct from the viscosity frameworks of \cite{ETZ16,Q18}, whose respective classes of test functions are not directly adapted to the uniqueness and regularity issues encountered here.



\begin{defn}[Weak sub- and super-solutions]\label{defn:weak_sub_super_solution_BSPDE}
Let \(n, k\in\N\). Assume that
\[
V \in L^\infty\bigl(\Omega;C([t_0,T];\Hwx{k}{})\bigr),
\qquad
A \in L^1\bigl(\Omega\times[t_0,T];L^1_{loc}\bigr),
\]
and
\[
S^i\in L^\infty(\Omega\times[t_0,T];\R^n),
\qquad i=1,\ldots,d,
\]
are all progressively measurable. We say that \((z,\zeta)\) is a weak super-solution of
\be\label{eq:weak_BSPDE_reference}
\begin{aligned}
d z_t(x)
=
\bigg(
&-\Delta z_t(x)
+
V_t(x)\cdot\nabla z_t(x)
+
A_t(x)
\\
&\quad
-
\frac12\sum_{i=1}^d
\left\langle
\nabla^2 z_t(x)S^i_t,S^i_t
\right\rangle
-
\sum_{i=1}^d
S^i_t\cdot\nabla\zeta_t^i(x)
\bigg)\,dt
+
\zeta_t(x)\cdot dW_t
\end{aligned}
\ee
with terminal condition $g \in L^1(\Omega; L^1_{loc})$ if the following conditions hold.

\begin{enumerate}
\item We have that,
\[
z\in L^1\bigl(\Omega;C([t_0,T];L^1_{loc}(\R^n))\bigr)
\cap
L^1\bigl(\Omega\times[t_0,T];W^{1,1}_{loc}(\R^n)\bigr),
\quad
\zeta
\in L^1\bigl(\Omega;L^2(t_0,T;L^1_{loc}(\R^n;\R^d)\bigr));
\]

\item For every non-negative test function \(\eta\in C_c^\infty(\R^n)\) and every
\(t_0\le s\le t\le T\), one has almost surely that,
\be\label{eq:weak_super_solution_integral}
\int_{\R^n} z_T(x)\eta(x)\,dx \ge \int_{\R^n} g(x)\eta(x)\,dx
\ee
and that
\be\label{eq:weak_super_solution_integral}
\begin{aligned}
\int_{\R^n} & z_t(x)\eta(x)\,dx
-
\int_{\R^n} z_s(x)\eta(x)\,dx
\\
&
\le
\int_s^t\int_{\R^n}
\nabla z_r(x)\cdot\nabla\eta(x)\,dx\,dr
+
\int_s^t\int_{\R^n}
V_r(x)\cdot\nabla z_r(x)\,\eta(x)\,dx\,dr
\\
&
+
\int_s^t\int_{\R^n}
A_r(x)\eta(x)\,dx\,dr
+
\frac12\sum_{i=1}^d
\int_s^t\int_{\R^n}
\bigl(S^i_r\cdot\nabla z_r(x)\bigr)
\bigl(S^i_r\cdot\nabla\eta(x)\bigr)\,dx\,dr
\\
&
+
\sum_{i=1}^d
\int_s^t\int_{\R^n}
\zeta_r^i(x)\,S^i_r\cdot\nabla\eta(x)\,dx\,dr
+
\sum_{i=1}^d
\int_s^t
\left(
\int_{\R^n}\zeta_r^i(x)\eta(x)\,dx
\right)dW_r^i .
\end{aligned}
\ee
\end{enumerate}

We say that \((z,\zeta)\) is a weak sub-solution of
\eqref{eq:weak_BSPDE_reference} if the same integrability condition holds and
the inequality in \eqref{eq:weak_super_solution_integral} is reversed for every
nonnegative \(\eta\in C_c^\infty(\R^n)\). If \((z,\zeta)\) is both a weak super-solution and a weak sub-solution, then
\((z,\zeta)\) is called a weak solution of \eqref{eq:weak_BSPDE_reference}.
\end{defn}

The processes $S^i$ are introduced here in order to treat in a unified framework the different BSPDEs arising later from the MFG system. Indeed, the one-point equations correspond to $S^i=\sqrt{2\cwn}\,e_i$, while the two-point equations on $\R^{2d}$ naturally involve the diagonal directions $S^i=\sqrt{2\cwn}\,(e_i,e_i)$ as in the proof of Theorem \ref{thm:uniform_contraction_BSHJB}. Thus, the general form \eqref{eq:weak_super_solution_integral} allows us to apply the same weak formulation and stochastic contact lemma to all these equations.\\

The comparison and maximum-principle arguments used below require evaluating the BSPDE inequality at a random point where a smooth test function touches the solution from below. Since the martingale component prevents a direct pointwise argument at such random contact points, we use the following stochastic contact lemma. It converts the weak super-solution property into the corresponding differential inequality at the touching point and will be the main tool for the confinement, contraction, and semiconvexity estimates.

\begin{lem}[Stochastic Contact Lemma]\label{lem: stochastic contact lemma}
Let \(n\in\N\). Let the pair \((v,\zeta)\) be a weak super-solution of
\eqref{eq:weak_BSPDE_reference} in the sense of
Definition~\ref{defn:weak_sub_super_solution_BSPDE}. Assume the following.

\begin{enumerate}
\item Almost surely,
\[
v,\nabla v,\nabla^2v,V,A\in C([t_0,T]\times\R^n), \qquad S \in C([t_0,T]).
\]
Moreover, there exists \(k\in\N\) such that
\begin{equation}\label{eq:touching_polynomial_growth_main_new}
K_0
:= \esssup
\sup_{t_0\le t\le T}
\left(
\normxxHw{k}{2}{v_t}
+
\normxHw{k}{V_t}
+
\normxHw{k}{A_t}
+
\sum_{i=1}^d |S_t^i|
\right) < \infty.
\end{equation}

\item Let \(\varphi\in C^{1,2}([t_0,T]\times\R^n)\) be deterministic, and assume that
\(\varphi,\partial_t\varphi,\nabla\varphi,\nabla^2\varphi\) have at most
polynomial growth. Let \(\tau\in[t_0,T]\) be a stopping time and let \(\xi\) be
an \(\mathcal F_\tau\)-measurable random variable with finite moments of all
orders. Recall the definition of $\mathcal{A}_{\tau,T}(\R^n)$ in \eqref{def:AtauT}. Assume that
\begin{equation}\label{eq:touching_minimum_assumption_new}
v_{\tau}(\xi)-\varphi_{\tau}(\xi)
=
\essinf_{(\theta, \chi)\in\mathcal{A}_{\tau,T}(\R^n)}
\EP{
v_{\theta}(\chi)-\varphi_{\theta} (\chi) \middle| \mathcal{F}_{\tau}
}
\qquad\text{a.s.}
\end{equation}
\end{enumerate}

Then, on \(\{\tau<T\}\), one has almost surely
\begin{align}
0
\leq&
-\partial_t\varphi_\tau(\xi)
-\Delta\varphi_\tau(\xi)
+
V_\tau(\xi)\cdot\nabla\varphi_\tau(\xi)
+
A_\tau(\xi)
-
\frac12\sum_{k=1}^d
\left\langle
\nabla^2\varphi_\tau(\xi)S^k_\tau,S^k_\tau
\right\rangle .
\label{eq:touching_conclusion_new}
\end{align}
\end{lem}

\begin{proof}
We work on the event \(\{\tau<T\}\). For \(s\geq \tau\), set
\[
X_s
:=
\xi+\sum_{i=1}^d\int_\tau^s S_r^i\,dW_r^i .
\]
Since \(S^i\) is progressively measurable and
\[
\sup_{t_0\le t\le T}\sum_{i=1}^d |S_t^i|
\le K_0,
\]
the process \(X\) is adapted and continuous. Moreover, by the conditional
Burkholder--Davis--Gundy inequality, for every \(p\ge1\),
\[
\begin{aligned}
\E\left[
\sup_{\tau\le s\le T\wedge(\tau+1)}
\langle X_s\rangle^p
\middle|\mathcal F_\tau
\right]
&\le
C_p\langle \xi\rangle^p
+
C_p
\E\left[
\sup_{\tau\le s\le T\wedge(\tau+1)}
\left|
\sum_{i=1}^d\int_\tau^s S_r^i\,dW_r^i
\right|^p
\middle|\mathcal F_\tau
\right]
\\
&\le
C_p\langle \xi\rangle^p
+
C_p
\E\left[
\left(
\int_\tau^{T\wedge(\tau+1)}
\sum_{i=1}^d |S_r^i|^2\,dr
\right)^{p/2}
\middle|\mathcal F_\tau
\right]
\le
C_p\langle \xi\rangle^p .
\end{aligned}
\]
Here and below \(C_p\) may change from line to line and depends also on
\(K_0\). For \(0<h\le1\), set
\(
\theta_h:=T\wedge(\tau+h)
\). By the contact assumption \eqref{eq:touching_minimum_assumption_new}, we have,
\begin{equation}\label{eq:touching_first_ineq_new}
0
\le
\E\left[
v_{\theta_h}(X_{\theta_h})
-
\varphi_{\theta_h}(X_{\theta_h})
-
v_\tau(\xi)
+
\varphi_\tau(\xi)
\middle|\mathcal F_\tau
\right].
\end{equation}
We first prove
\begin{equation}\label{eq:characteristic_ineq_for_v}
\E\left[
v_{\theta_h}(X_{\theta_h})-v_\tau(\xi)
\middle|\mathcal F_\tau
\right]
\le
\E\left[
\int_\tau^{\theta_h}
\big(
-\Delta v_s
+
V_s\cdot\nabla v_s
+
A_s
\big)(X_s)\,ds
\middle|\mathcal F_\tau
\right].
\end{equation}
Let \(\rho_\epsilon\) be a standard nonnegative mollifier on $\R^n$ and define
\[
v_t^\epsilon:=v_t*\rho_\epsilon,
\qquad
\zeta_t^\epsilon:=\zeta_t*\rho_\epsilon .
\]
Testing the weak super-solution inequality
\eqref{eq:weak_super_solution_integral} with
\(\rho_\epsilon(x-\cdot)\), we obtain, for every fixed \(x\in\R^n\),
\begin{align}
d v_t^\epsilon(x)
\leq&
\bigg(
-\Delta v_t^\epsilon(x)
+
(V_t\cdot\nabla v_t)*\rho_\epsilon(x)
+
A_t*\rho_\epsilon(x)
\nonumber\\
&\quad
-
\frac12\sum_{i=1}^d
\left\langle
\nabla^2 v_t^\epsilon(x)S_t^i,S_t^i
\right\rangle
-
\sum_{i=1}^d
S_t^i\cdot\nabla \zeta_t^{\epsilon,i}(x)
\bigg)\,dt
+
\zeta_t^\epsilon(x)\cdot dW_t .
\label{eq:mollified_super_solution}
\end{align}
Here the signs in the last two drift terms come from integration by parts, and
we use that \(S_t^i\) is independent of \(x\). We apply the It\^o--Wentzell formula to \(s\mapsto v_s^\epsilon(X_s)\).
The It\^o correction
\[
\frac12\sum_{i=1}^d
\left\langle
\nabla^2 v_s^\epsilon(X_s)S_s^i,S_s^i
\right\rangle
\]
and the cross-variation correction
\[
\sum_{i=1}^d
S_s^i\cdot\nabla\zeta_s^{\epsilon,i}(X_s)
\]
cancel exactly with the corresponding two terms in
\eqref{eq:mollified_super_solution}. Hence, after localization,
\begin{equation}\label{eq:v_epsilon_along_flow}
d v_s^\epsilon(X_s)
\le
B_s^\epsilon(X_s)\,ds
+
dM_s^\epsilon ,
\end{equation}
where
\[
B_s^\epsilon
:=
-\Delta v_s^\epsilon
+
(V_s\cdot\nabla v_s)*\rho_\epsilon
+
A_s*\rho_\epsilon ,
\]
and
\[
M_t^\epsilon-M_\tau^\epsilon
=
\sum_{i=1}^d
\int_\tau^t
\left(
\zeta_s^{\epsilon,i}(X_s)
+
\nabla v_s^\epsilon(X_s)\cdot S_s^i
\right)dW_s^i .
\]
Let
\[
\sigma_R:=\theta_h\wedge
\inf\{s\ge\tau:\ |X_s|\ge R\},
\]
and
\[
\sigma_{R,N}:=
\sigma_R\wedge
\inf\left\{
s\ge\tau:\ 
\int_\tau^s
\left|
\zeta_r^\epsilon(X_r)
+
\nabla v_r^\epsilon(X_r)S_r
\right|^2\,dr
\ge N
\right\}.
\]
On \([\tau,\sigma_{R,N}]\), the martingale \(M^\epsilon\) is square-integrable,
and therefore
\[
\E\left[
M_{\sigma_{R,N}}^\epsilon-M_\tau^\epsilon
\middle|\mathcal F_\tau
\right]=0 .
\]
Thus \eqref{eq:v_epsilon_along_flow} gives
\[
\E\left[
v_{\sigma_{R,N}}^\epsilon(X_{\sigma_{R,N}})
-
v_\tau^\epsilon(\xi)
\middle|\mathcal F_\tau
\right]
\le
\E\left[
\int_\tau^{\sigma_{R,N}}
B_s^\epsilon(X_s)\,ds
\middle|\mathcal F_\tau
\right].
\]
For fixed \(R\), since \(\zeta\in L^2_{\rm loc}([t_0,T]\times\R^n)\) a.s.,
\[
\int_\tau^{\sigma_R}|\zeta_s^\epsilon(X_s)|^2\,ds<\infty
\qquad\text{a.s.}
\]
Moreover, \(\nabla v^\epsilon\) and \(S\) are bounded on
\([t_0,T]\times B_R\) almost surely. Hence
\(\sigma_{R,N}\uparrow\sigma_R\) as \(N\to\infty\). Letting first
\(N\to\infty\), and then \(R\to\infty\), using the continuity and polynomial
growth of \(v^\epsilon\) and \(B^\epsilon\), together with the moment estimate
for \(X\), yields
\begin{align}
\E\left[
v_{\theta_h}^\epsilon(X_{\theta_h})
-
v_\tau^\epsilon(\xi)
\middle|\mathcal F_\tau
\right]
\le
\E\left[
\int_\tau^{\theta_h}
B_s^\epsilon(X_s)\,ds
\middle|\mathcal F_\tau
\right].
\label{eq:epsilon_conditional_ineq}
\end{align}
We now let \(\epsilon\downarrow0\). Since \(v,V,A\) are continuous in
\((t,x)\) and have polynomial growth controlled by \(K_0\), we have
\[
v_{\theta_h}^\epsilon(X_{\theta_h})\to v_{\theta_h}(X_{\theta_h}),
\qquad
v_\tau^\epsilon(\xi)\to v_\tau(\xi),
\]
and
\[
\int_\tau^{\theta_h}
B_s^\epsilon(X_s)\,ds
\to
\int_\tau^{\theta_h}
\big(
-\Delta v_s
+
V_s\cdot\nabla v_s
+
A_s
\big)(X_s)\,ds
\]
in \(L^1(\Omega)\). Passing to the limit in \eqref{eq:epsilon_conditional_ineq} proves \eqref{eq:characteristic_ineq_for_v}. On the other hand, by It\^o's formula applied to \(\varphi_s(X_s)\),
\begin{align}
d\varphi_s(X_s)
=
\bigg(
\partial_t\varphi_s
+
\frac12
\sum_{i=1}^d
\left\langle
\nabla^2\varphi_s S_s^i,S_s^i
\right\rangle
\bigg)(X_s)\,ds
+
dN_s ,
\label{eq:phi_along_flow_new}
\end{align}
where
\[
N_t-N_\tau
=
\sum_{i=1}^d
\int_\tau^t
\nabla\varphi_s(X_s)\cdot S_s^i\,dW_s^i .
\]
The process \(N\) is a true martingale on \([\tau,\theta_h]\), since
\(\nabla\varphi\) has polynomial growth, \(S\) is essentially bounded, and \(X\)
has finite moments of all orders. Therefore,
\begin{align}
\E\left[
\varphi_{\theta_h}(X_{\theta_h})
-
\varphi_\tau(\xi)
\middle|\mathcal F_\tau
\right]
=
\E\left[
\int_\tau^{\theta_h}
\bigg(
\partial_t\varphi_s
+
\frac12
\sum_{i=1}^d
\left\langle
\nabla^2\varphi_s S_s^i,S_s^i
\right\rangle
\bigg)(X_s)\,ds
\middle|\mathcal F_\tau
\right].
\label{eq:phi_conditional_identity_new}
\end{align}
Combining \eqref{eq:touching_first_ineq_new},
\eqref{eq:characteristic_ineq_for_v}, and
\eqref{eq:phi_conditional_identity_new}, we obtain
\begin{equation}\label{eq:touching_average_ineq_new}
0
\le
\E\left[
\frac1h
\int_\tau^{\theta_h}
\mathcal I_s(X_s)\,ds
\middle|\mathcal F_\tau
\right],
\end{equation}
where
\begin{align*}
\mathcal I_s(x)
:=
&-\Delta v_s(x)
+
V_s(x)\cdot\nabla v_s(x)
+
A_s(x)
-
\partial_t\varphi_s(x)
-
\frac12
\sum_{i=1}^d
\left\langle
\nabla^2\varphi_s(x)S_s^i,S_s^i
\right\rangle .
\end{align*}
We now let \(h\downarrow0\). Since \(X\) has continuous paths and
\(X_\tau=\xi\), we have \(X_s\to\xi\) as \(s\downarrow\tau\). Hence, by the
continuity assumptions,
\[
\mathcal I_s(X_s)\to \mathcal I_\tau(\xi)
\qquad\text{a.s. on }\{\tau<T\}.
\]
Moreover, there exist \(C>0\) and \(q\in\N\) such that
\[
|\mathcal I_s(X_s)|
\le
C(1+K_0^2)\langle X_s\rangle^q .
\]
The moment estimate for \(X\) and the assumption that \(\xi\) has finite
moments of all orders imply that the family
\[
\left\{
\frac1h
\int_\tau^{\theta_h}
|\mathcal I_s(X_s)|\,ds
:\ 0<h\le1
\right\}
\]
is uniformly integrable. Therefore,
\[
\frac1h
\int_\tau^{\theta_h}
\mathcal I_s(X_s)\,ds
\longrightarrow
\mathcal I_\tau(\xi)
\qquad\text{in }L^1(\Omega).
\]
Since \(\mathcal I_\tau(\xi)\) is \(\mathcal F_\tau\)-measurable, passing to the
limit in \eqref{eq:touching_average_ineq_new} gives
\begin{align}
0
\leq&
-\Delta v_\tau(\xi)
+
V_\tau(\xi)\cdot\nabla v_\tau(\xi)
+
A_\tau(\xi)
-
\partial_t\varphi_\tau(\xi)
-
\frac12
\sum_{i=1}^d
\left\langle
\nabla^2\varphi_\tau(\xi)S_\tau^i,S_\tau^i
\right\rangle .
\label{eq:touching_before_using_minimum_new}
\end{align}
Finally, since \(x\mapsto v_\tau(x)-\varphi_\tau(x)\) has a minimum at \(\xi\),
we have
\[
\nabla v_\tau(\xi)=\nabla\varphi_\tau(\xi),
\qquad
\nabla^2 v_\tau(\xi)\ge\nabla^2\varphi_\tau(\xi)
\]
in the sense of symmetric matrices. In particular,
\[
-\Delta v_\tau(\xi)\le -\Delta\varphi_\tau(\xi).
\]
Substituting these relations into
\eqref{eq:touching_before_using_minimum_new} gives
\begin{align*}
0
\leq&
-\partial_t\varphi_\tau(\xi)
-\Delta\varphi_\tau(\xi)
+
V_\tau(\xi)\cdot\nabla\varphi_\tau(\xi)
+
A_\tau(\xi)
-
\frac12
\sum_{i=1}^d
\left\langle
\nabla^2\varphi_\tau(\xi)S_\tau^i,S_\tau^i
\right\rangle ,
\end{align*}
which is exactly \eqref{eq:touching_conclusion_new}.
\end{proof}

The following weak It\^o formula is used to justify energy estimates at the level of distributional solutions. Since neither the solution nor the martingale term is assumed to be smooth, the identity cannot be obtained by a direct pointwise application of It\^o's formula. The lemma shows that the square of a weak solution still satisfies the expected BSPDE, with the quadratic variation and gradient terms appearing explicitly.

\begin{lem}\label{lem: weak ito}
Under the same assumptions as in Definition
\ref{defn:weak_sub_super_solution_BSPDE} on \(g\), \(A\), and \(S\), consider
the weak solution \((z,\zeta)\) of equation
\eqref{eq:weak_BSPDE_reference} with \(V\equiv 0\). Assume moreover that
\[
g
\in L^2\bigl(\Omega;L^2_{loc}(\R^n)\bigr),
\qquad
A
\in L^2\bigl(\Omega\times[t_0,T];L^2_{loc}(\R^n)\bigr),
\]
and
\[
z\in L^2\bigl(\Omega;C([t_0,T];L^2_{loc}(\R^n))\bigr)
\cap
L^2\bigl(\Omega\times[t_0,T];W^{1,2}_{loc}(\R^n)\bigr),
\quad
\zeta
\in L^2\bigl(\Omega\times[t_0,T];L^2_{loc}(\R^n;\R^d)\bigr).
\]
Then
\(
\left(
w,\xi
\right)
:=
(
\frac12 z^2,
z\zeta
)
\)
is a weak solution of
\begin{equation}\label{eq:weak_BSPDE_reference_square}
\begin{aligned}
d w_t(x)
=
\bigg(
&-\Delta w_t(x)
+
|\nabla z_t(x)|^2
+
z_t(x)A_t(x)
+
\frac12
\sum_{i=1}^d
\left|
\zeta_t^i(x)
+
S_t^i\cdot\nabla z_t(x)
\right|^2
\\
&\quad
-
\frac12
\sum_{i=1}^d
\left\langle
\nabla^2 w_t(x)S_t^i,S_t^i
\right\rangle
-
\sum_{i=1}^d
S_t^i\cdot\nabla \xi_t^i(x)
\bigg)\,dt
+
\xi_t(x)\cdot dW_t .
\end{aligned}
\end{equation}
with the terminal condition \(w_T=\frac{1}{2}g^2\).
\end{lem}

\begin{proof}
We prove the result by spatial regularization. Let \(\rho_\varepsilon\) be a standard mollifier and set
\[
z^\varepsilon:=z*\rho_\varepsilon,\qquad
\zeta^\varepsilon:=\zeta*\rho_\varepsilon,\qquad
A^\varepsilon:=A*\rho_\varepsilon .
\]
Thus, for every fixed \(x\), \(z^\varepsilon_t(x)\) is a semimartingale satisfying
\[
d z_t^\varepsilon
=
\left(
-\Delta z_t^\varepsilon
+
A_t^\varepsilon
-
\frac12\sum_{i=1}^d
\langle\nabla^2z_t^\varepsilon S^i_t,S^i_t\rangle
-
\sum_{i=1}^d S^i_t\cdot\nabla(\zeta_t^i)^\varepsilon
\right)dt
+
\zeta_t^\varepsilon\cdot dW_t .
\]
Define
\(
w^\varepsilon:=\frac12(z^\varepsilon)^2
\)
and 
\(
\xi^\varepsilon:=z^\varepsilon\zeta^\varepsilon
\).
By Itô's formula, we obtain
\[
\begin{aligned}
d w_t^\varepsilon
=
\bigg(
-\Delta w_t^\varepsilon
+
|\nabla z_t^\varepsilon|^2
&+
z_t^\varepsilon A_t^\varepsilon
+
\frac12\sum_{i=1}^d
\left|
(\zeta_t^i)^\varepsilon+S_t^i\cdot\nabla z_t^\varepsilon
\right|^2
\\
&\quad
-
\frac12\sum_{i=1}^d
\langle\nabla^2w_t^\varepsilon S_t^i,S_t^i\rangle
-
\sum_{i=1}^d S_t^i\cdot\nabla\xi_t^{\varepsilon,i}
\bigg)dt
+
\xi_t^\varepsilon\cdot dW_t .
\end{aligned}
\]
Testing against \(\eta\in C_c^\infty(\R^n)\), \(\eta\ge0\), and integrating by parts, gives
{\small
\[
\begin{aligned}
\inte w_t^\varepsilon\eta-\int w_s^\varepsilon\eta
=&
\int_s^t\int\nabla w_r^\varepsilon\cdot\nabla\eta
+
\int_s^t\inte|\nabla z_r^\varepsilon|^2\eta
+
\int_s^t\inte z_r^\varepsilon A_r^\varepsilon\eta
+
\frac12\sum_{i=1}^d\int_s^t\inte
\left|
(\zeta_r^i)^\varepsilon+S_r^i\cdot\nabla z_r^\varepsilon
\right|^2\eta
\\
&+
\frac12\sum_{i=1}^d\int_s^t\inte
(S_r^i\cdot\nabla w_r^\varepsilon)(S_r^i\cdot\nabla\eta)
+
\sum_{i=1}^d\int_s^t\inte
\xi_r^{\varepsilon,i}S_r^i\cdot\nabla\eta
+
\sum_{i=1}^d\int_s^t
\left(
\inte\xi_r^{\varepsilon,i}\eta
\right)dW_r^i .
\end{aligned}
\]
}
We now pass to the limit. Let \(K\subset\R^n\) contain \(\operatorname{supp}\eta\), and choose \(K'\subset\R^n\) such that the mollifications on \(K\) only use values on \(K'\) for all sufficiently small \(\varepsilon\). By the standard approximation property of convolution and the local \(L^2\)-assumptions,
\[
z^\varepsilon\to z
\quad\text{in }L^2(\Omega;C([t_0,T];L^2(K))),
\]
and
\[
\nabla z^\varepsilon\to\nabla z,\qquad
\zeta^\varepsilon\to\zeta,\qquad
A^\varepsilon\to A
\quad
\text{in }L^2(\Omega\times[t_0,T]\times K).
\]
Therefore
\[
w^\varepsilon=\frac12(z^\varepsilon)^2\to \frac12z^2=w
\quad\text{in }L^1(\Omega;C([t_0,T];L^1(K))),
\]
because
\[
\sup_t\|(z_t^\varepsilon)^2-z_t^2\|_{L^1(K)}
\le
\sup_t\|z_t^\varepsilon-z_t\|_{L^2(K)}
\left(
\sup_t\|z_t^\varepsilon\|_{L^2(K)}
+
\sup_t\|z_t\|_{L^2(K)}
\right).
\]
Similarly,
\[
\nabla w^\varepsilon=z^\varepsilon\nabla z^\varepsilon\to z\nabla z=\nabla w
\quad\text{in }L^1(\Omega\times[t_0,T]\times K),
\]
since
\[
\|z^\varepsilon\nabla z^\varepsilon-z\nabla z\|_{L^1_{\omega,t,x}}
\le
\|z^\varepsilon-z\|_{L^2_{\omega,t,x}}\|\nabla z^\varepsilon\|_{L^2_{\omega,t,x}}
+
\|z\|_{L^2_{\omega,t,x}}\|\nabla z^\varepsilon-\nabla z\|_{L^2_{\omega,t,x}}.
\]
The same \(L^2\times L^2\to L^1\) argument gives
\[
z^\varepsilon A^\varepsilon\to zA
\quad\text{in }L^1(\Omega\times[t_0,T]\times K),
\]
and
\[
\xi^\varepsilon=z^\varepsilon\zeta^\varepsilon\to z\zeta=\xi
\quad\text{in }L^1(\Omega\times[t_0,T]\times K;\R^d).
\]
Moreover,
\[
|\nabla z^\varepsilon|^2\to|\nabla z|^2
\quad\text{in }L^1(\Omega\times[t_0,T]\times K),
\]
and since \(S^i\in L^\infty(\Omega\times[t_0,T];\R^n)\),
\[
\left|
(\zeta^i)^\varepsilon+S^i\cdot\nabla z^\varepsilon
\right|^2
\to
\left|
\zeta^i+S^i\cdot\nabla z
\right|^2
\quad\text{in }L^1(\Omega\times[t_0,T]\times K).
\]
Hence every deterministic term passes to the limit in \(L^1(\Omega)\). It remains to justify the martingale term. For each \(i\) and each test function \(\eta\), define
\[
M_t^{\varepsilon,i}
:=
\int_{t_0}^t
\left(
\int_{\R^n}\xi_r^{\varepsilon,i}\eta\,dx
\right)dW_r^i,
\qquad
M_t^i
:=
\int_{t_0}^t
\left(
\int_{\R^n}\xi_r^i\eta\,dx
\right)dW_r^i .
\]
First, \(M^i\) is a true martingale. Indeed,
\[
\left|\int_{\R^n}z_r\zeta_r^i\eta\,dx\right|
\le
\|\eta\|_{L^\infty}
\|z_r\|_{L^2(K)}
\|\zeta_r^i\|_{L^2(K)},
\]
hence
\[
\begin{aligned}
\E\left[
\left(
\int_{t_0}^T
\left|
\int_{\R^n}z_r\zeta_r^i\eta\,dx
\right|^2dr
\right)^{1/2}
\right]
&\le
\|\eta\|_{L^\infty}
\E\left[
\sup_{t_0\le r\le T}\|z_r\|_{L^2(K)}
\left(
\int_{t_0}^T\|\zeta_r^i\|_{L^2(K)}^2dr
\right)^{1/2}
\right]
\\
&\le
\|\eta\|_{L^\infty}
\left(
\E\sup_{t_0\le r\le T}\|z_r\|_{L^2(K)}^2
\right)^{1/2}
\left(
\E\int_{t_0}^T\|\zeta_r^i\|_{L^2(K)}^2dr
\right)^{1/2}
<\infty .
\end{aligned}
\]
Thus the stochastic integral is a true martingale by the Burkholder--Davis--Gundy inequality. Moreover,
\[
\E\left[
\left(
\int_{t_0}^T
\left|
\int_{\R^n}(\xi_r^{\varepsilon,i}-\xi_r^i)\eta\,dx
\right|^2dr
\right)^{1/2}
\right]\to0 .
\]
Indeed,
\[
\left|\int(\xi_r^{\varepsilon,i}-\xi_r^i)\eta\,dx\right|
\le
\|\eta\|_{L^\infty}
\left(
\|z_r^\varepsilon-z_r\|_{L^2(K)}\|\zeta_r^{\varepsilon,i}\|_{L^2(K)}
+
\|z_r\|_{L^2(K)}\|\zeta_r^{\varepsilon,i}-\zeta_r^i\|_{L^2(K)}
\right),
\]
and therefore
\[
\begin{aligned}
&\E\left[
\left(
\int_{t_0}^T
\left|
\int(\xi_r^{\varepsilon,i}-\xi_r^i)\eta\,dx
\right|^2dr
\right)^{1/2}
\right]
\le
C_\eta
\left(
\E\sup_{t_0\le r\le T}\|z_r^\varepsilon-z_r\|_{L^2(K)}^2
\right)^{1/2}
\left(
\E\int_{t_0}^T\|\zeta_r^{\varepsilon,i}\|_{L^2(K)}^2dr
\right)^{1/2}
\\
&\qquad
+
C_\eta
\left(
\E\sup_{t_0\le r\le T}\|z_r\|_{L^2(K)}^2
\right)^{1/2}
\left(
\E\int_{t_0}^T\|\zeta_r^{\varepsilon,i}-\zeta_r^i\|_{L^2(K)}^2dr
\right)^{1/2}
\longrightarrow0 .
\end{aligned}
\]
Hence, again by Burkholder--Davis--Gundy inequality, we have,
\[
\E\left[
\sup_{t_0\le r\le T}|M_r^{\varepsilon,i}-M_r^i|
\right]\to0.
\]
Hence the stochastic integrals converge in \(L^1(\Omega;C([t_0,T]))\). Passing to the limit in the tested identity gives, for every \(\eta\in C_c^\infty(\R^n)\) and every \(t_0\le s\le t\le T\),
\[
\begin{aligned}
\int w_t\eta-\int w_s\eta
=&
\int_s^t\int\nabla w_r\cdot\nabla\eta
+
\int_s^t\int|\nabla z_r|^2\eta
+
\int_s^t\int z_rA_r\eta
+
\frac12\sum_{i=1}^d\int_s^t\int
\left|
\zeta_r^i+S_r^i\cdot\nabla z_r
\right|^2\eta
\\
&+
\frac12\sum_{i=1}^d\int_s^t\int
(S_r^i\cdot\nabla w_r)(S_r^i\cdot\nabla\eta)
+
\sum_{i=1}^d\int_s^t\int
\xi_r^iS_r^i\cdot\nabla\eta
+
\sum_{i=1}^d\int_s^t
\left(
\int\xi_r^i\eta
\right)dW_r^i .
\end{aligned}
\]
This is precisely the weak formulation of \eqref{eq:weak_BSPDE_reference_square}. Finally, since \(z_T=g\) in \(L^2_{loc}\), we have \(w_T=\frac12g^2\) in \(L^1_{loc}\). The proof is complete.
\end{proof}

In particular, in the next few results, we apply the above definition to the linear BSPDE
with terminal condition \(g\)
\begin{equation}\label{eq.stochastic_fokker_planck_dual}
\begin{cases}
d v_t
=
\bigl(
-(1+\cwn)\Delta v_t
+
V_t\cdot\nabla v_t
+
A_t
-
2\cwn \dive(\zeta_t)
\bigr)dt
+
\sqrt{2\cwn}\,\zeta_t\cdot dW_t,
\\[2mm]
v_T=g.
\end{cases}
\end{equation}
This equation is exactly a special case of
\eqref{eq:weak_BSPDE_reference}: one takes \(n=d\),
\[
S_t^k=\sqrt{2\cwn}\,e_k,\qquad k=1,\ldots,d,
\]
and identifies the martingale coefficient in
\eqref{eq:weak_BSPDE_reference} with
\[
\widehat\zeta_t:=\sqrt{2\cwn}\,\zeta_t .
\]

The following lemma provides a Duhamel formula for the BSPDE with common noise. Its basic mechanism already appears implicitly in several works, for instance in \cite{CDLL}, through conditional expectations, heat semigroups, and random shifts. Here we state the representation explicitly and prove that it indeed produces a weak solution together with its martingale component.

\begin{lem}[Mild representation implies weak solution]
\label{lem:mild_representation_implies_weak_solution}
Assume \(\cwn>0\). Let \(\ell \in \N\) be large enough, and assume that there exists
\(q>1\) such that
\[
\E\left[
\left(
\normxLt{-\ell}{g}^{2}
+
\int_{t_0}^T \normxLt{-\ell}{h_t}^{2}\,dt
\right)^q
\right]
<\infty,
\]
where \(g\) is \(\mathcal F_T\)-measurable and \(h\) is progressively
measurable. Define
\begin{equation}\label{eq:mild_representation_common_noise_local}
v_t
:=
\EPt{
\Gamma_{T-t}\ast\tau_{T,t}\sharp g
+
\int_t^T
\Gamma_{s-t}\ast\tau_{s,t}\sharp h_s\,ds
}.
\end{equation}
Then there exists
\[
\zeta\in L^2\bigl(\Omega\times[t_0,T];\LxLt{-\ell}(\R^d;\R^d)\bigr)
\]
progressively measurable such that, for every \(\eta\in C_c^\infty(\R^d)\) and
every \(t_0\le s\le t\le T\), one has almost surely
\begin{align}
\int_{\R^d} v_t\eta\,dx
-
\int_{\R^d} v_s\eta\,dx
=&
\int_s^t
\int_{\R^d}
\bigg[
(1+\cwn)\nabla v_r\cdot\nabla\eta
-
h_r\eta
+
2\cwn\,\zeta_r\cdot\nabla\eta
\bigg]dx\,dr
\nonumber\\
&\quad
+
\sqrt{2\cwn}
\int_s^t
\left(
\int_{\R^d}\zeta_r\eta\,dx
\right)\cdot dW_r .
\label{eq:local_weak_form_from_mild_representation}
\end{align}
In particular, \((v,\zeta)\) is a weak solution of
\begin{equation}\label{eq:local_BSPDE_from_mild}
d v_t
=
\left(
-(1+\cwn)\Delta v_t
-
h_t
-
2\cwn\div(\zeta_t)
\right)dt
+
\sqrt{2\cwn}\,\zeta_t\cdot dW_t,
\qquad
v_T=g ,
\end{equation}
in the sense of Definition \ref{defn:weak_sub_super_solution_BSPDE} such that,
\begin{equation*}
\E\left[
\sup_{t_0 \leq t \leq T}\normxLt{-\ell}{v_t}^{2}
+
\int_{t_0}^T \normxLt{-\ell}{\zeta_t}^{2}\,dt
\right]
<\infty .
\end{equation*}
\end{lem}

\begin{proof}
Set
\[
\shif v_t:=\tau_{t,t_0}\sharp v_t,
\qquad
\shif g:=\tau_{T,t_0}\sharp g,
\qquad
\shif h_t:=\tau_{t,t_0}\sharp h_t .
\]
By the composition rule for the translations,
\[
\tau_{t,t_0}\sharp\tau_{T,t}\sharp
=
\tau_{T,t_0}\sharp,
\qquad
\tau_{t,t_0}\sharp\tau_{s,t}\sharp
=
\tau_{s,t_0}\sharp,
\]
and since translations commute with convolution,
\eqref{eq:mild_representation_common_noise_local} is equivalent to
\begin{equation}\label{eq:shifted_mild_representation_local}
\shif v_t
=
\EPt{
\Gamma_{T-t}\ast\shif g
+
\int_t^T
\Gamma_{s-t}\ast\shif h_s\,ds
}.
\end{equation}

For every translation vector \(a\in\R^d\), the polynomially weighted norm
satisfies
\[
\normxLt{-\ell}{\tau_a\sharp u}
\le
C_\ell\langle a\rangle^\ell
\normxLt{-\ell}{u}.
\]
Fix \(q_0\in(1,q)\), and set
\[
X
:=
\normxLt{-\ell}{g}^{2}
+
\int_{t_0}^T\normxLt{-\ell}{h_t}^{2}\,dt,
\qquad
B_\ell
:=
\sup_{t_0\leq t\leq T}
\left\langle
\sqrt{2\cwn}(W_t-W_{t_0})
\right\rangle^{2\ell}.
\]
Then
\[
\normxLt{-\ell}{\shif g}^{2}
+
\int_{t_0}^T\normxLt{-\ell}{\shif h_t}^{2}\,dt
\le
C_\ell B_\ell X.
\]
Since \(B_\ell\) has finite moments of every order and
\(X\in L^q(\Omega)\), H\"older's inequality gives
\begin{equation*}
\E\left[
\left(
\normxLt{-\ell}{\shif g}^{2}
+
\int_{t_0}^T
\normxLt{-\ell}{\shif h_t}^{2}\,dt
\right)^{q_0}
\right]
<\infty.
\end{equation*}
Let
\[
\mathcal H:=\LxLt{-\ell},
\qquad
w(x):=\langle x\rangle^{-\ell}.
\]
By the standard variational theory for Hilbert-valued backward stochastic
equations and the martingale representation property, there exists a
progressively measurable process
\[
\boldsymbol{\psi}
\in
L^2\bigl(
\Omega\times[t_0,T];
\LxLt{-\ell}(\R^d;\R^d)
\bigr)
\]
such that
\[
\shif v
\in
L^2\bigl(
\Omega;
C([t_0,T];\mathcal H)
\bigr)
\cap
L^2\bigl(
\Omega\times[t_0,T];
H^1(\R^d;w\,dx)
\bigr),
\]
and, for every \(\eta\in C_c^\infty(\R^d)\),
\begin{equation*}
\begin{aligned}
\int_{\R^d}\shif v_t\eta\,dx
-
\int_{\R^d}\shif v_s\eta\,dx
=&
\int_s^t
\left[
\int_{\R^d}
\nabla\shif v_r\cdot\nabla\eta\,dx
-
\int_{\R^d}
\shif h_r\eta\,dx
\right]dr
+
\int_s^t
\left(
\int_{\R^d}
\boldsymbol{\psi}_r\eta\,dx
\right)\cdot dW_r .
\end{aligned}
\end{equation*}
We first derive the required estimate on the supremum of \(\shif v\). Note that,
\begin{equation}\label{eq:weighted_heat_semigroup_bound_local}
\normxLt{-\ell}{\Gamma_t \ast u}
\le
C\normxLt{-\ell}{u},
\qquad
0\leq t \leq T-t_0,
\end{equation}
where \(C\) depends only on \(\ell\) and \(T-t_0\).
Using \eqref{eq:shifted_mild_representation_local},
\eqref{eq:weighted_heat_semigroup_bound_local}, and the conditional
Jensen inequality, we get
\[
\begin{aligned}
\normxLt{-\ell}{\shif v_t}
&\le
\EPt{
\normxLt{-\ell}{P_{T-t}\shif g}
+
\int_t^T
\normxLt{-\ell}{P_{s-t}\shif h_s}\,ds
}
\\
&\le
C\EPt{
\normxLt{-\ell}{\shif g}
+
\int_{t_0}^T
\normxLt{-\ell}{\shif h_s}\,ds
}.
\end{aligned}
\]
The process
\[
t\longmapsto \EPt{\left( \normxLt{-\ell}{\shif g}^{2}
+
\int_{t_0}^T
\normxLt{-\ell}{\shif h_s}^{2}\,ds \right)^{1/2}}
\]
is a non-negative martingale. Therefore, by Doob's maximal inequality,
\begin{equation}\label{eq:sup_shifted_v_q0_estimate}
\E\left[
\sup_{t_0\leq t\leq T}
\normxLt{-\ell}{\shif v_t}^{2q_0}
\right]
\le
C
\E\left[
\left( \normxLt{-\ell}{\shif g}^{2}
+
\int_{t_0}^T
\normxLt{-\ell}{\shif h_s}^{2}\,ds \right)^{q_0}
\right].
\end{equation}

It remains to estimate the full energy integral. Applying It\^o's formula
to \(\normxLt{-\ell}{\shif v_t}^{2}\), integrating from \(t\) to \(T\),
and using \(\shif v_T=\shif g\), we obtain
\[
\begin{aligned}
&\normxLt{-\ell}{\shif v_t}^{2}
+
\int_t^T
\left(
2\langle
\shif v_r,-\Delta\shif v_r
\rangle_{\mathcal H}
+
\normxLt{-\ell}{\boldsymbol{\psi}_r}^{2}
\right)dr
\\
&\qquad
=
\normxLt{-\ell}{\shif g}^{2}
+
2\int_t^T
\langle
\shif v_r,\shif h_r
\rangle_{\mathcal H}\,dr
-
2\int_t^T
\langle
\shif v_r,\boldsymbol{\psi}_r
\rangle_{\mathcal H}\cdot dW_r.
\end{aligned}
\]
The weighted integration-by-parts estimate gives
\begin{equation}\label{eq:weighted_confinement_for_shifted_v}
\langle u,-\Delta u\rangle_{\mathcal H}
\ge
\frac12\normxLt{-\ell}{\nabla u}^{2}
-
C_\ell\normxLt{-\ell}{u}^{2},
\qquad
u\in H^1(\R^d;w\,dx).
\end{equation}
Thus, by \eqref{eq:weighted_confinement_for_shifted_v} and Young's
inequality,
\begin{equation}\label{eq:basic_weighted_energy_shifted_v}
\begin{aligned}
&\normxLt{-\ell}{\shif v_t}^{2}
+
\int_t^T
\left(
\normxLt{-\ell}{\nabla\shif v_r}^{2}
+
\normxLt{-\ell}{\boldsymbol{\psi}_r}^{2}
\right)dr
\\
&\qquad
\le
\normxLt{-\ell}{\shif g}^{2}
+
C\int_t^T
\normxLt{-\ell}{\shif v_r}^{2}\,dr
+
\int_t^T
\normxLt{-\ell}{\shif h_r}^{2}\,dr
+
\left|
2\int_t^T
\langle
\shif v_r,\boldsymbol{\psi}_r
\rangle_{\mathcal H}\cdot dW_r
\right|.
\end{aligned}
\end{equation}
Taking \(t=t_0\) in
\eqref{eq:basic_weighted_energy_shifted_v}, raising the resulting
inequality to the power \(q_0\), and taking expectations, we obtain
\[
\begin{aligned}
\EP{ \left(
\int_{t_0}^T
\normxLt{-\ell}{\nabla\shif v_t}^{2}
+
\normxLt{-\ell}{\boldsymbol{\psi}_t}^{2}
dt \right)^{q_0}}
&\le
C\E\left[\left( \normxLt{-\ell}{\shif g}^{2}
+
\int_{t_0}^T
\normxLt{-\ell}{\shif h_s}^{2}\,ds \right)^{q_0}\right]
\\
&
+
C\E\left[
\sup_{t_0\leq t\leq T}
\normxLt{-\ell}{\shif v_t}^{2q_0}
\right]
+
C\E\left[
\left|
\int_{t_0}^T
\langle
\shif v_t,\boldsymbol{\psi}_t
\rangle_{\mathcal H}\cdot dW_t
\right|^{q_0}
\right].
\end{aligned}
\]
By the Burkholder--Davis--Gundy inequality and Young's inequality, for
every \(\delta>0\),
\[
\begin{aligned}
&\E\left[
\left|
\int_{t_0}^T
\langle
\shif v_t,\boldsymbol{\psi}_t
\rangle_{\mathcal H}\cdot dW_t
\right|^{q_0}
\right]
\le
C\E\left[
\left(
\sup_{t_0\leq t\leq T}
\normxLt{-\ell}{\shif v_t}^{2}
\int_{t_0}^T
\normxLt{-\ell}{\boldsymbol{\psi}_t}^{2}\,dt
\right)^{q_0/2}
\right]
\\
&\qquad
\le
\delta\EP{
\left(
\int_{t_0}^T
\normxLt{-\ell}{\nabla\shif v_t}^{2}
+
\normxLt{-\ell}{\boldsymbol{\psi}_t}^{2}
dt \right)^{q_0}}
+
C_\delta
\E\left[
\sup_{t_0\leq t\leq T}
\normxLt{-\ell}{\shif v_t}^{2q_0}
\right].
\end{aligned}
\]
Choosing \(\delta\) sufficiently small and using
\eqref{eq:sup_shifted_v_q0_estimate}, we derive
\[
\EP{ \left(
\int_{t_0}^T
\normxLt{-\ell}{\nabla\shif v_t}^{2}
+
\normxLt{-\ell}{\boldsymbol{\psi}_t}^{2}
dt \right)^{q_0}}
\le
C
\E\left[
\left(
\normxLt{-\ell}{\shif g}^{2}
+
\int_{t_0}^T
\normxLt{-\ell}{\shif h_t}^{2}\,dt
\right)^{q_0}
\right]
.
\]
Consequently,
\begin{equation}\label{eq:shifted_energy_q0}
\E\left[
\left(
\sup_{t_0\leq t\leq T}
\normxLt{-\ell}{\shif v_t}^{2}
+
\int_{t_0}^T
\left(
\normxLt{-\ell}{\nabla\shif v_t}^{2}
+
\normxLt{-\ell}{\boldsymbol{\psi}_t}^{2}
\right)dt
\right)^{q_0}
\right]
<\infty.
\end{equation}

We now shift back. Define
\begin{equation}\label{eq:def_original_zeta_from_shifted_psi}
\zeta_t
:=
\frac{1}{\sqrt{2\cwn}}\,
\tau_{t_0,t}\sharp\boldsymbol{\psi}_t
-
\nabla v_t.
\end{equation}
Since
\(
v_t=\tau_{t_0,t}\sharp\shif v_t,
\)
the translation estimate gives
\[
\begin{aligned}
&\sup_{t_0\leq t\leq T}
\normxLt{-\ell}{v_t}^{2}
+
\int_{t_0}^T
\normxLt{-\ell}{\nabla v_t}^{2}\,dt
+
\int_{t_0}^T
\normxLt{-\ell}{
\tau_{t_0,t}\sharp\boldsymbol{\psi}_t
}^{2}\,dt
\\
&\qquad
\le
C_\ell B_\ell
\left[
\sup_{t_0\leq t\leq T}
\normxLt{-\ell}{\shif v_t}^{2}
+
\int_{t_0}^T
\left(
\normxLt{-\ell}{\nabla\shif v_t}^{2}
+
\normxLt{-\ell}{\boldsymbol{\psi}_t}^{2}
\right)dt
\right].
\end{aligned}
\]
Since \(B_\ell\) has finite moments of every order, H\"older's inequality
and \eqref{eq:shifted_energy_q0} imply
\[
\E\left[
\sup_{t_0\leq t\leq T}
\normxLt{-\ell}{v_t}^{2}
+
\int_{t_0}^T
\normxLt{-\ell}{\nabla v_t}^{2}\,dt
+
\int_{t_0}^T
\normxLt{-\ell}{
\tau_{t_0,t}\sharp\boldsymbol{\psi}_t
}^{2}\,dt
\right]
<\infty.
\]
It follows from \eqref{eq:def_original_zeta_from_shifted_psi} that
\[
\zeta
\in
L^2\bigl(
\Omega\times[t_0,T];
\LxLt{-\ell}(\R^d;\R^d)
\bigr),
\]
and
\[
\E\left[
\sup_{t_0\leq t\leq T}
\normxLt{-\ell}{v_t}^{2}
+
\int_{t_0}^T
\normxLt{-\ell}{\zeta_t}^{2}\,dt
\right]
<\infty.
\]

It remains to identify the equation satisfied by \((v,\zeta)\). Let
\(\rho_\epsilon\) be a standard mollifier and set
\[
\shif v_t^\epsilon
:=
\shif v_t\ast\rho_\epsilon,
\qquad
\boldsymbol{\psi}_t^\epsilon
:=
\boldsymbol{\psi}_t\ast\rho_\epsilon,
\qquad
\shif h_t^\epsilon
:=
\shif h_t\ast\rho_\epsilon.
\]
Then
\[
d\shif v_t^\epsilon
=
\left(
-\Delta\shif v_t^\epsilon
-
\shif h_t^\epsilon
\right)dt
+
\boldsymbol{\psi}_t^\epsilon\cdot dW_t.
\]
Define
\[
v_t^\epsilon
:=
\tau_{t_0,t}\sharp\shif v_t^\epsilon,
\qquad
h_t^\epsilon
:=
\tau_{t_0,t}\sharp\shif h_t^\epsilon,
\]
and
\[
\zeta_t^\epsilon
:=
\frac{1}{\sqrt{2\cwn}}\,
\tau_{t_0,t}\sharp\boldsymbol{\psi}_t^\epsilon
-
\nabla v_t^\epsilon.
\]
The mollified fields are smooth in space. Hence the It\^o--Wentzell
formula gives
\begin{equation}\label{eq:mollified_shifted_back_equation}
d v_t^\epsilon
=
\left(
-(1+\cwn)\Delta v_t^\epsilon
-
h_t^\epsilon
-
2\cwn\div(\zeta_t^\epsilon)
\right)dt
+
\sqrt{2\cwn}\,
\zeta_t^\epsilon\cdot dW_t.
\end{equation}
Indeed, the martingale coefficient after the shift is
\[
\tau_{t_0,t}\sharp\boldsymbol{\psi}_t^\epsilon
-
\sqrt{2\cwn}\nabla v_t^\epsilon
=
\sqrt{2\cwn}\,\zeta_t^\epsilon,
\]
while the It\^o correction and the cross-variation term give
\[
\begin{aligned}
&-\Delta v_t^\epsilon
+
\cwn\Delta v_t^\epsilon
-
\sqrt{2\cwn}
\div\left(
\tau_{t_0,t}\sharp\boldsymbol{\psi}_t^\epsilon
\right)
=
-(1+\cwn)\Delta v_t^\epsilon
-
2\cwn\div(\zeta_t^\epsilon).
\end{aligned}
\]

Testing \eqref{eq:mollified_shifted_back_equation} against
\(\eta\in C_c^\infty(\R^d)\) and integrating from \(s\) to \(t\), we get
\begin{align}
\int_{\R^d}v_t^\epsilon\eta\,dx
-
\int_{\R^d}v_s^\epsilon\eta\,dx
=&
\int_s^t
\int_{\R^d}
\bigg[
(1+\cwn)
\nabla v_r^\epsilon\cdot\nabla\eta
-
h_r^\epsilon\eta
+
2\cwn
\zeta_r^\epsilon\cdot\nabla\eta
\bigg]dx\,dr
\nonumber
\\
&\quad
+
\sqrt{2\cwn}
\int_s^t
\left(
\int_{\R^d}
\zeta_r^\epsilon\eta\,dx
\right)\cdot dW_r.
\label{eq:mollified_stopped_weak_form}
\end{align}

Since translations commute with convolution, we have
\[
v^\epsilon=v\ast\rho_\epsilon,
\qquad
h^\epsilon=h\ast\rho_\epsilon,
\qquad
\zeta^\epsilon=\zeta\ast\rho_\epsilon.
\]
Consequently, for every compact set \(K\subset\R^d\),
\[
v^\epsilon
\longrightarrow
v
\quad
\text{in }
L^2\bigl(
\Omega;
C([t_0,T];L^2(K))
\bigr),
\]
and
\[
\nabla v^\epsilon\longrightarrow\nabla v,
\qquad
h^\epsilon\longrightarrow h,
\qquad
\zeta^\epsilon\longrightarrow\zeta,
\quad
\text{in }
L^2(\Omega\times[t_0,T];L^2(K)),
\]
Moreover, by the Burkholder--Davis--Gundy inequality, we have,
\[
\begin{aligned}
&\E\left[
\sup_{t_0\leq u\leq T}
\left|
\int_{t_0}^u
\left(
\int_{\R^d}
(\zeta_r^\epsilon-\zeta_r)\eta\,dx
\right)\cdot dW_r
\right|^2
\right]
\le
C_\eta
\E\int_{t_0}^T
\normU{
\zeta_r^\epsilon-\zeta_r
}{
L^2(\operatorname{supp}\eta)
}^{2}\,dr
\longrightarrow0.
\end{aligned}
\]
Passing to the limit in
\eqref{eq:mollified_stopped_weak_form}, we obtain
\eqref{eq:local_weak_form_from_mild_representation}. Finally, taking
\(t=T\) in \eqref{eq:mild_representation_common_noise_local} gives
\(v_T=g\), which completes the proof. 
\end{proof}

\begin{lem}
\label{lem:spatial_regularization_mild_representation}
Assume \(\cwn>0\), and fix \(\ell\in\N\). Let
\(g:\Omega\times\R^d\to\R\) be
\(\mathcal F_T\otimes\mathcal B(\R^d)\)-measurable and let
\(h:\Omega\times[t_0,T]\times\R^d\to\R\) be progressively measurable.
Assume that, for some \(q>1\),
\[
\E\left[
\left(
\normxLt{-\ell}{g}^{2}
+
\int_{t_0}^T\normxLt{-\ell}{h_t}^{2}\,dt
\right)^q
\right]
<\infty.
\]
Let \(v\) be defined by
\eqref{eq:mild_representation_common_noise_local}, and let \(\zeta\) be the
progressively measurable process provided by Lemma
\ref{lem:mild_representation_implies_weak_solution}, so that
\((v,\zeta)\) is a weak solution of
\eqref{eq:local_BSPDE_from_mild}. Then the following results hold.

\begin{enumerate}

\item Let \(m\in\N\), and assume that \(g\) and \(h\) possess spatial weak
derivatives up to order \(m\) and that, for some \(q>1\),
\[
\E\left[
\left(
\sum_{|\gamma|\leq m}\normxLt{-\ell}{D^\gamma g}^{2}
+
\int_{t_0}^T
\sum_{|\gamma|\leq m}\normxLt{-\ell}{D^\gamma h_t}^{2}\,dt
\right)^q
\right]
<\infty.
\]
Then, for every multi-index \(\gamma\) with \(|\gamma|\leq m\),
\begin{equation}\label{eq:differentiated_mild_representation}
D^\gamma v_t
=
\EPt{
\Gamma_{T-t}\ast\tau_{T,t}\sharp D^\gamma g
+
\int_t^T
\Gamma_{s-t}\ast\tau_{s,t}\sharp D^\gamma h_s\,ds
}
\end{equation}
in the sense of distributions. Moreover,
\[
v\in
L^2\bigl(\Omega;C([t_0,T];H^m_{\mathrm{loc}}(\R^d))\bigr)
\cap
L^2\bigl(\Omega\times[t_0,T];H^{m+1}_{\mathrm{loc}}(\R^d)\bigr),
\]
and
\[
\zeta\in
L^2\bigl(\Omega\times[t_0,T];
H^m_{\mathrm{loc}}(\R^d;\R^d)\bigr).
\]
More precisely,
\[
\E\left[
\sup_{t_0\leq t\leq T}
\sum_{|\gamma|\leq m}
\normxLt{-\ell}{D^\gamma v_t}^{2}
+
\int_{t_0}^T
\sum_{|\gamma|\leq m}
\left(
\normxLt{-\ell}{\nabla D^\gamma v_t}^{2}
+
\normxLt{-\ell}{D^\gamma\zeta_t}^{2}
\right)dt
\right]
<\infty.
\]

\item Let \(m,k\in\N\), \(0<\alpha<1\), and suppose that
\begin{equation}\label{eq:higher_holder_data_mild_representation}
K_{m,k,\alpha}
:=
\esssup
\left(
\normxxHw{k}{m+2,\alpha}{g}
+
\sup_{t_0\leq t\leq T}
\normxxHw{k}{m,\alpha}{h_t}
\right)
<\infty.
\end{equation}
Then, for every \(0\leq\beta<\alpha\), the process \(v\) admits a version
whose spatial derivatives up to order \(m+2\) are jointly continuous on
\([t_0,T]\times\R^d\), almost surely, and
\begin{equation}\label{eq:higher_holder_mild_solution}
\esssup\sup_{t_0\leq t\leq T}
\normxxHw{k}{m+2,\beta}{v_t}
\leq
C K_{m,k,\alpha},
\end{equation}
where \(C\) depends only on
\(d,m,k,\alpha,\beta,\cwn\), and \(T-t_0\).

\end{enumerate}
\end{lem}

\begin{proof}
Fix a multi-index \(\gamma\) with \(|\gamma|\leq m\), and denote by \(v^\gamma\) the right-hand side of \eqref{eq:differentiated_mild_representation}. Applying Lemma \ref{lem:mild_representation_implies_weak_solution} to \(D^\gamma g\) and \(D^\gamma h\), we obtain a progressively measurable process \(\zeta^\gamma\) such that
\[
\E\left[
\sup_{t_0\leq t\leq T}\normxLt{-\ell}{v_t^\gamma}^{2}
+
\int_{t_0}^T
\left(
\normxLt{-\ell}{\nabla v_t^\gamma}^{2}
+
\normxLt{-\ell}{\zeta_t^\gamma}^{2}
\right)dt
\right]
<\infty.
\]
Here we have also used the weighted energy estimate established in the proof of that lemma. Since spatial differentiation commutes with translations and heat convolution, for every \(\eta\in C_c^\infty(\R^d)\), conditional Fubini's theorem gives
\[
\left\langle v_t^\gamma,\eta\right\rangle
=
(-1)^{|\gamma|}
\left\langle v_t,D^\gamma\eta\right\rangle.
\]
Thus \(v^\gamma=D^\gamma v\) in the sense of distributions, which proves \eqref{eq:differentiated_mild_representation}. Comparing the martingale parts in the weak equations for \(v^\gamma\) and \(D^\gamma v\), we also obtain
\[
\left\langle \zeta_t^\gamma,\eta\right\rangle
=
(-1)^{|\gamma|}
\left\langle \zeta_t,D^\gamma\eta\right\rangle
\]
for almost every \((t,\omega)\). Hence \(\zeta^\gamma=D^\gamma\zeta\) in the sense of distributions. Summing the preceding estimate over \(|\gamma|\leq m\) proves the first result.\\

We now prove the second result. Using the shifted quantities introduced in
the proof of Lemma \ref{lem:mild_representation_implies_weak_solution}, define
the random field
\[
U_t(x)
:=
\Gamma_{T-t}\ast\shif g(x)
+
\int_t^T\Gamma_{s-t}\ast\shif h_s(x)\,ds.
\]
For every fixed \((t,x)\), the shifted mild representation reads
\begin{equation}\label{eq:pointwise_conditional_shifted_mild}
\shif v_t(x)=\EPt{U_t(x)}.
\end{equation}
Notice that this is a scalar conditional expectation and is not understood as
a conditional expectation taking values in a weighted H\"older space.
The standard weighted heat-kernel estimate gives, for \(0<r\leq T-t_0\)
and \(0\leq\beta<\alpha\),
\[
\normxxHw{k}{m+2,\beta}{\Gamma_r\ast\phi}
\leq
C\left(1+r^{-1+\frac{\alpha-\beta}{2}}\right)
\normxxHw{k}{m,\alpha}{\phi},
\]
while
\[
\normxxHw{k}{m+2,\beta}{\Gamma_r\ast\phi}
\leq
C\normxxHw{k}{m+2,\alpha}{\phi}.
\]
Together with
\[
\normxxHw{k}{j,\eta}{\tau_a\sharp\phi}
\leq
C\langle a\rangle^k\normxxHw{k}{j,\eta}{\phi},
\]
these estimates and the Volterra arguments of Lemmas
\ref{lem: continuity_volterra_singular_source} and
\ref{lem: continuity_volterra_hessian_singular_source} show that, almost
surely, the spatial derivatives of \(U\) up to order \(m+2\) are jointly
continuous on \([t_0,T]\times\R^d\). Moreover,
\[
\sup_{t_0\leq t\leq T}
\normxxHw{k}{m+2,\beta}{U_t}
\leq
C K_{m,k,\alpha}
\left(
1+\sup_{t_0\leq s\leq T}|W_s-W_{t_0}|
\right)^k,
\]
and hence the suprema of these derivatives on every compact subset of
\([t_0,T]\times\R^d\) are integrable.
We may therefore apply \cite[Lemma 5.6]{CMY25} directly to the pointwise
conditional expectations in
\eqref{eq:pointwise_conditional_shifted_mild}. It provides a progressively
measurable version of \(\shif v\) whose spatial derivatives up to order
\(m+2\) are jointly continuous and such that, almost surely,
\[
D^\gamma\shif v_t(x)
=
\EPt{D^\gamma U_t(x)},
\qquad
|\gamma|\leq m+2,
\qquad
(t,x)\in[t_0,T]\times\R^d.
\]
Shifting back gives a version of \(v\) having the same joint spatial
regularity.\\

It remains to prove the weighted estimate. We use only scalar conditional
expectations. For every fixed \(t\), \(x\), and \(y\neq x\), apply the
preceding heat-kernel estimates to the original representation
\eqref{eq:mild_representation_common_noise_local}, pointwise at \(x\) and to
the differences between \(x\) and \(y\). Since
\[
\EPt{
\left\langle
\sqrt{2\cwn}(W_s-W_t)
\right\rangle^k
}
\leq C,
\qquad t\leq s\leq T,
\]
we obtain
\[
\sum_{|\gamma|\leq m+2}
\frac{|D^\gamma v_t(x)|}{\langle x\rangle^k}
+
\sum_{|\gamma|=m+2}
\frac{|D^\gamma v_t(x)-D^\gamma v_t(y)|}
{|x-y|^\beta(\langle x\rangle^k+\langle y\rangle^k)}
\leq
C K_{m,k,\alpha}
\left[
1+
\int_t^T
\left(
1+(s-t)^{-1+\frac{\alpha-\beta}{2}}
\right)ds
\right].
\]
The time singularity is integrable because \(\beta<\alpha\), and hence the
right-hand side is bounded by \(C K_{m,k,\alpha}\), uniformly in \(t,x,y\).
Taking \(t,x,y\) first in countable dense subsets and then using the joint
continuity supplied by \cite[Lemma 5.6]{CMY25}, we obtain, outside a single
null set,
\[
\sup_{t_0\leq t\leq T}
\normxxHw{k}{m+2,\beta}{v_t}
\leq
C K_{m,k,\alpha}.
\]
This proves \eqref{eq:higher_holder_mild_solution} and completes the proof.
\end{proof}

The preceding two lemmas construct the weak solution associated with the mild
representation and describe its spatial regularity. We now turn to the linear
BSPDE with a first-order drift \(V\) and derive a weighted energy estimate
adapted to polynomially growing solutions. The assumptions on \(\div V\) and
the weighted radial component of \(V\) allow the transport term to be controlled
after integration by parts. The resulting estimate yields uniqueness together
with simultaneous \(L^2\)-control of \(v\), \(\nabla v\), and the martingale
component \(\zeta\).

\begin{lem}[Weighted energy estimate and uniqueness for the linear BSPDE]
\label{lem:polynomial_weighted_energy_uniqueness_BSPDE}
Fix \(\ell>0\) and assume \(\cwn>0\). Assume that,
\[
g \in L^2(\Omega,\mathcal F_T;\LxLt{-\ell}(\R^d)),
\qquad
A \in L^2(\Omega\times[t_0,T];\LxLt{-\ell}(\R^d)),
\]
and that
\[
V\in L^\infty(\Omega\times[t_0,T];W^{1,\infty}_{loc}(\R^d)).
\]
Also suppose that there exists \(C_0>0\) such that, almost surely,
\[
|V_t(x)|\le C_0\langle x\rangle,
\qquad
\div V_t(x)
-
\ell\frac{V_t(x)\cdot x}{1+|x|^2}
\le C_0,
\]
for almost every $(t,x) \in [t_0,T]\times\R^d$. Then there exists at most one weak solution \((v,\zeta)\) of equation \eqref{eq.stochastic_fokker_planck_dual} with terminal condition \(g\)
and source term \(A\), in the class
\(
v\in L^2(\Omega\times[t_0,T];\LxLt{-\ell}).
\)
Moreover, there exists a constant \(C>0\), depending only on
\(T-t_0,d,\ell,\cwn\), and \(C_0\), such that
\begin{equation}\label{eq:energy_estimate_uniqueness_lemma}
\begin{aligned}
\E\Bigg[
\sup_{t_0\le t\le T}\normxLt{-\ell}{v_t}^2
+
\int_{t_0}^T
\left(
\normxLt{-\ell}{\nabla v_t}^2
+
\cwn\normxLt{-\ell}{\zeta_t}^2
\right)dt
\Bigg]
\le
C\EP{
\normxLt{-\ell}{g}^2
+
\int_{t_0}^T\normxLt{-\ell}{A_t}^2dt
}.
\end{aligned}
\end{equation}
\end{lem}

\begin{proof}
Let \(w(x)=\langle x\rangle^{-\ell}\). Let \(\rho_\varepsilon\) be a standard mollifier and set \(v_t^\varepsilon=v_t*\rho_\varepsilon\), \(\zeta_t^\varepsilon=\zeta_t*\rho_\varepsilon\), \((V_t\cdot\nabla v_t)^\varepsilon = (V_t\cdot \nabla v_t) \ast \rho_\epsilon\) and \(A_t^\varepsilon=A_t*\rho_\varepsilon\). Testing the weak formulation against \(\rho_\varepsilon(x-\cdot)\), we obtain, for every fixed \(x\),
\[
d v_t^\varepsilon(x)=\left(-(1+\cwn)\Delta v_t^\varepsilon(x)+(V_t\cdot\nabla v_t)^\varepsilon(x)+A_t^\varepsilon(x)-2\cwn\div\zeta_t^\varepsilon(x)\right)dt+\sqrt{2\cwn}\,\zeta_t^\varepsilon(x)\cdot dW_t ,
\]
with the terminal condition $v_T^\epsilon = g \ast \rho_\epsilon$.
Write
\[
(V_t\cdot\nabla v_t)^\varepsilon=V_t\cdot\nabla v_t^\varepsilon+\mathcal R_t^\varepsilon,\qquad \mathcal R_t^\varepsilon:=(V_t\cdot\nabla v_t)^\varepsilon-V_t\cdot\nabla v_t^\varepsilon .
\]
Let \(\chi\in C_c^\infty(\mathbb R^d)\) satisfy \(0\le\chi\le1\), \(\chi=1\) on \(B_1\), and \(\chi=0\) outside \(B_2\). Put \(\chi_R(x)=\chi(x/R)\) and \(w_R=\chi_R^2w\). Applying Itô's formula to \(\frac12\int |v_t^\varepsilon|^2w_R\), we get
\[
\begin{aligned}
d\frac12\inte |v_t^\varepsilon|^2w_R
=&\bigg[(1+\cwn)\inte v_t^\varepsilon(-\Delta v_t^\varepsilon)w_R+\inte v_t^\varepsilon V_t\cdot\nabla v_t^\varepsilon w_R+\inte v_t^\varepsilon\mathcal R_t^\varepsilon w_R+\inte v_t^\varepsilon A_t^\varepsilon w_R \\
&\qquad -2\cwn\inte v_t^\varepsilon\div\zeta_t^\varepsilon w_R+\cwn\inte |\zeta_t^\varepsilon|^2w_R\bigg]dt+\sqrt{2\cwn}\left(\inte v_t^\varepsilon\zeta_t^\varepsilon w_R\right)\cdot dW_t .
\end{aligned}
\]
All spatial integrals are over \(\mathbb R^d\). Since
\[
\inte v^\varepsilon(-\Delta v^\varepsilon)w_R=\inte |\nabla v^\varepsilon|^2w_R+\inte v^\varepsilon\nabla v^\varepsilon\cdot\nabla w_R
\]
and
\[
\frac{|\nabla w_R|^2}{w_R}\le C_\ell w
\]
with \(C_\ell\) independent of \(R\), Young's inequality gives
\[
\inte v^\varepsilon(-\Delta v^\varepsilon)w_R\ge \frac12\inte |\nabla v^\varepsilon|^2w_R-C\inte |v^\varepsilon|^2w .
\]
For the drift term,
\[
\inte v^\varepsilon V_t\cdot\nabla v^\varepsilon w_R=-\frac12\inte |v^\varepsilon|^2\div(V_tw_R).
\]
Since \(\nabla w/w=-\ell x/(1+|x|^2)\), the assumption
\[
\div V_t-\ell\frac{V_t\cdot x}{1+|x|^2}\le C_0
\]
and the growth bound \(|V_t(x)|\le C_0\langle x\rangle\) imply
\[
\div(V_tw_R)\le Cw_R+Cw\mathbf 1_{\{R\le |x|\le 2R\}},
\]
hence
\[
\inte v^\varepsilon V_t\cdot\nabla v^\varepsilon w_R\ge -C\inte |v^\varepsilon|^2w .
\]
Moreover,
\[
-2\cwn\inte v^\varepsilon\div\zeta^\varepsilon w_R=2\cwn\inte \zeta^\varepsilon\cdot\nabla v^\varepsilon w_R+2\cwn\inte v^\varepsilon\zeta^\varepsilon\cdot\nabla w_R .
\]
Thanks to the fact that there exists $c>0$ such that,
\[
(1+\cwn)|p|^2+2\cwn z\cdot p+\cwn |z|^2\ge c\left(|p|^2+\cwn |z|^2\right),
\]
using again \(|\nabla w_R|^2/w_R\le Cw\), we obtain
\[
\begin{aligned}
&(1+\cwn)\inte |\nabla v^\varepsilon|^2w_R+2\cwn\inte \zeta^\varepsilon\cdot\nabla v^\varepsilon w_R+\cwn\inte |\zeta^\varepsilon|^2w_R+2\cwn\inte v^\varepsilon\zeta^\varepsilon\cdot\nabla w_R \\
&\qquad \ge c\inte \left(|\nabla v^\varepsilon|^2+\cwn|\zeta^\varepsilon|^2\right)w_R-C\inte |v^\varepsilon|^2w .
\end{aligned}
\]
Finally,
\[
\left|\inte v^\varepsilon A^\varepsilon w_R\right|\le C\inte |A^\varepsilon|^2w_R+C\inte |v^\varepsilon|^2w_R,\quad \left|\inte v^\varepsilon\mathcal R^\varepsilon w_R\right|\le C\inte |\mathcal R^\varepsilon|^2w_R+C\inte |v^\varepsilon|^2w_R .
\]
Combining the preceding estimates yields
\[
\begin{aligned}
d\frac12\inte |v_t^\varepsilon|^2w_R \ge \bigg[c&\inte \left(|\nabla v_t^\varepsilon|^2+\cwn|\zeta_t^\varepsilon|^2\right)w_R-C\normxLt{-\ell}{v_t^\varepsilon}^2\\
&-C\normxLt{-\ell}{A_t^\varepsilon}^2-C\inte |\mathcal R_t^\varepsilon|^2w_R\bigg]dt+\sqrt{2\cwn}\left(\inte v_t^\varepsilon\zeta_t^\varepsilon w_R\right)\cdot dW_t .
\end{aligned}
\]
Integrating from \(t\) to \(T\), using \(v_T^\varepsilon=g^\varepsilon\), gives
\[
\begin{aligned}
\frac12\inte |v_t^\varepsilon|^2w_R+c&\int_t^T\inte \left(|\nabla v_s^\varepsilon|^2+\cwn|\zeta_s^\varepsilon|^2\right)w_Rds
\le \frac12\inte |g^\varepsilon|^2w_R+C\int_t^T\normxLt{-\ell}{v_s^\varepsilon}^2ds \\
&+C\int_t^T\normxLt{-\ell}{A_s^\varepsilon}^2ds  +C\int_t^T\inte |\mathcal R_s^\varepsilon|^2w_Rds-\sqrt{2\cwn}\int_t^T\left(\inte v_s^\varepsilon\zeta_s^\varepsilon w_R\right)\cdot dW_s .
\end{aligned}
\]
Taking expectations in the preceding inequality, the stochastic integral vanishes and we obtain, for every \(t\in[t_0,T]\),
\begin{equation}\label{eq.localization_BSPDE_drift}
\begin{aligned}
&\EP{\frac12 \inte |v_t^\varepsilon|^2w_R
+
c\int_t^T\inte
\left(
|\nabla v_s^\varepsilon|^2+\cwn|\zeta_s^\varepsilon|^2
\right)w_R\,ds} \\
&\qquad\le
\EP{\frac12\inte |g^\varepsilon|^2w_R
+
\int_t^T\normxLt{-\ell}{v_s^\varepsilon}^2ds
+
\int_t^T\normxLt{-\ell}{A_s^\varepsilon}^2ds
+
\int_t^T\inte|\mathcal R_s^\varepsilon|^2w_R\,ds 
}.
\end{aligned}
\end{equation}
Now fix \(R\) and let \(\varepsilon\to0\). Since \(w_R\) has compact support, \(v^\varepsilon\to v\), \(\zeta^\varepsilon\to\zeta\), \(A^\varepsilon\to A\), and \(g^\varepsilon\to g\) in the corresponding local \(L^2\)-spaces, while 
by the local \(W^{1,\infty}\)-regularity of \(V\), the Friedrichs commutator estimate gives, for every \(R>0\),
\[
\mathcal R^\varepsilon\to0\quad\text{in }L^2(\Omega\times[t_0,T]\times B_R).
\]
By lower semicontinuity on the left-hand side and convergence on the right-hand side,
\[
\begin{aligned}
&\EP{ \frac12 \inte |v_t|^2w_R
+
c\int_t^T\inte
\left(
|\nabla v_s|^2+\cwn|\zeta_s|^2
\right)w_R\,ds} \\
&\qquad \qquad \qquad \qquad \le
\EP{ \frac12 \inte |g|^2w_R
+
C\int_t^T\normxLt{-\ell}{v_s}^2ds
+
C\int_t^T\normxLt{-\ell}{A_s}^2ds }.
\end{aligned}
\]
Letting \(R\to\infty\) and using monotone convergence gives
\begin{align*}
& \EP{ \frac12\normxLt{-\ell}{v_t}^2
+
c\int_t^T
\left(
\normxLt{-\ell}{\nabla v_s}^2
+
\cwn\normxLt{-\ell}{\zeta_s}^2
\right)ds} \\
& \qquad \qquad \qquad \qquad \le
\EP{
\frac12 \normxLt{-\ell}{g}^2
+
C \int_t^T\normxLt{-\ell}{v_s}^2ds
+
C \int_t^T\normxLt{-\ell}{A_s}^2ds 
}.
\end{align*}
By Gronwall's lemma,
\[
\sup_{t_0\le t\le T}\EP{\normxLt{-\ell}{v_t}^2}
+
\EP{\int_{t_0}^T
\left(
\normxLt{-\ell}{\nabla v_t}^2
+
\cwn\normxLt{-\ell}{\zeta_t}^2
\right)dt
}
\le
C
\EP{
\normxLt{-\ell}{g}^2
+
\int_{t_0}^T\normxLt{-\ell}{A_t}^2dt
}.
\]
It remains to control the supremum in time. Taking the supremum over \(t\in[t_0,T]\) in the inequality \eqref{eq.localization_BSPDE_drift} and applying the Burkholder--Davis--Gundy inequality gives
\[
\begin{aligned}
\EP{\sup_{t_0\le t\le T}\inte |v_t|^2w_R}
&\le C\EP{\inte |g|^2w_R+\int_{t_0}^T\normxLt{-\ell}{v_s}^2ds+\int_{t_0}^T\normxLt{-\ell}{A_s}^2ds} \\
&\qquad \qquad \qquad \qquad \qquad +C\E\left[\left(\int_{t_0}^T\left|\inte v_s\zeta_s w_R\right|^2ds\right)^{1/2}\right].
\end{aligned}
\]
Young's inequality yields
\[
\E\left[\left(\int_{t_0}^T\left|\inte v_s\zeta_s w_R\right|^2ds\right)^{1/2}\right]\le \frac14\EP{\sup_{t_0\le s\le T}\inte |v_s|^2w_R} + C\EP{\int_{t_0}^T\normxLt{-\ell}{\zeta_s}^2ds }.
\]
Absorbing the first term and using the previous estimate for the second term, we get, uniformly in \(R\),
\[
\EP{\sup_{t_0\le t\le T}\inte |v_t|^2w_R} \le C\EP{\normxLt{-\ell}{g}^2+\int_{t_0}^T\normxLt{-\ell}{A_t}^2dt}.
\]
Letting \(R\to\infty\) proves
\[
\EP{\sup_{t_0\le t\le T}\normxLt{-\ell}{v_t}^2} \le C\EP{\normxLt{-\ell}{g}^2+\int_{t_0}^T\normxLt{-\ell}{A_t}^2dt}.
\]
Combining this with the preceding gradient and \(\zeta\)-estimate proves \eqref{eq:energy_estimate_uniqueness_lemma}. In particular, if \(g=0\) and \(A=0\), then \(v=0\) and \(\zeta=0\), which gives uniqueness.
\end{proof}

The previous Duhamel formula is particularly useful for the regularity analysis. Indeed, after the random shift, the BSPDE is reduced to a pathwise backward parabolic equation, so that the spatial regularity of the value-function component can be obtained directly from the deterministic Duhamel formula, in a way that is closely aligned with the proof strategy of \cite{ETZ16}. In particular, there is no need to study separately the spatial regularity of the martingale component. This allows us to avoid the high-order regularity assumptions on the coefficients and terminal data that typically arise in the \(W^{2n}\)- or \(L^p\)-theories of BSPDEs developed in \cite{DM10,DQT12}. Such assumptions become especially restrictive in high dimension, since the differentiability required to recover pointwise regularity through Sobolev embedding increases with \(d\).

\begin{prop}\label{prop: existence_and_uniqueness_BSPDE_with_source}
Fix \(k\ge 2\) and $\ell > d+2k+2$. Let $V$ satisfy the same conditions as those in Proposition \ref{prop: existence_and_uniqueness_FSPDE_without_source}.
Let
\[
g\in L^2(\Omega;\LxLt{-\ell}), 
\qquad 
A\in L^2\bigl( [t_0,T] \times \Omega; \LxLt{-\ell} \bigr).
\]
Then, there exists a unique weak solution $(v, \zeta)$ for equation \eqref{eq.stochastic_fokker_planck_dual}.
Moreover, there exists a constant \(C\), depending only on
\(T-t_0,d,\ell,\cwn\), and \(V\), such that
\begin{equation}\label{eq:energy_BSPDE_polynomial}
\begin{aligned}
\E\Bigg[
\sup_{t_0\le t\le T}\normxLt{-\ell}{v_t}^2
+
\int_{t_0}^T
\left(
\normxLt{-\ell}{\nabla v_t}^2
+
\cwn\normxLt{-\ell}{\zeta_t}^2
\right)dt
\Bigg]
\le
C
\EP{
\normxLt{-\ell}{g}^2
+
\int_{t_0}^T\normxLt{-\ell}{A_t}^2dt
}.
\end{aligned}
\end{equation}
Assume moreover that,
\begin{equation}\label{eq:smooth_data_assumption_dual_BSPDE_final}
\Lambda(\omega)
:=
\seminormxHw{k}{g(\omega)}
+
\sup_{t_0\le s\le T}\normxHw{k}{A_s(\omega)}
\in L^\infty(\Omega).
\end{equation}
Then \(v\) admits a version, still denoted by \(v\), such that
\[
v\in
L^\infty\Bigl(
\Omega;
C([t_0,T];\Hwx{k}{})
\cap
C([t_0,T);\Hwx{k}{1})
\Bigr).
\]
Furthermore, for every $1 < p \leq \infty$, there exists a constant \(C>0\), depending only on
\(d,p,\kappa_0,K_0,C_0,k\), such that for every
\(\tau\in (0,1\wedge (T-t_0)]\),
\begin{equation}\label{eq:grad_short_time_cor_general_k}
\normpHw{k}{p}{\nabla v_{T-\tau}}
\le
\frac{C}{\sqrt{\tau}}
\biggl(
\seminormpHw{k}{p}{g}
+
\EP{\sup_{T-\tau\le s\le T}\normxHw{k}{A_s}^p}^{1/p}
\biggr).
\end{equation}
\end{prop}

\begin{proof}
We construct the solution by approximation in weighted Sobolev spaces. The weighted energy estimate gives compactness and uniqueness, while the mild representation allows us to recover the spatial regularity of the limit. The role of the polynomial weights is to accommodate both the growth of the terminal datum and the linear growth of the drift.\\

Take the notation $H:=\LxLt{-\ell}$.
Assume that \(
T - t_0
\)
is smaller than 1 without the loss of generality as we can always iterate the estimates above.
In fact, we will prove that, for every
\(\tau\in (0, T-t_0]\),
if \(\tilde{\shif v}^{\tau}\) denotes the viscosity solution of equation
\eqref{eq.fokker_planck_shifted_dual} on \([T-\tau,T]\), then there exists
a version \(\shif v^\tau\) such that, almost surely, for every
\((t,x)\in [T-\tau,T]\times\R^d\),
\begin{equation}\label{eq:representation_regular_version_and_short_time_cor}
v_t\bigl(x+\sqrt{2\cwn}(W_t-W_{T-\tau})\bigr)
=
\shif v_t^\tau(x)
=
\EP{\tilde{\shif v}_t^\tau(x)\middle|\mathcal F_{t}}.
\end{equation}

\noindent{\bf Step 1. Smooth-data shifted pathwise construction.}
We first consider a class of data smooth enough. Fix \(k \ge 2\) and assume condition \eqref{eq:smooth_data_assumption_dual_BSPDE_final}.
By Lemma~\ref{lem: regularization_BPDE_general_n}, applied backward on finitely many subintervals of length at most \(1\), there exists an \(\F_T\)-measurable random field
\[
\tilde{\shif v}\in C([t_0,T];\Hwx{k}{})
\]
such that, \(\omega\)-wise,
\begin{equation}\label{eq.shifted_unfiltered_dual_final}
\partial_t \tilde{\shif v}_t
=
-\Delta \tilde{\shif v}_t
+
\shif V_t\cdot \nabla \tilde{\shif v}_t
+
\shif A_t,
\qquad
\tilde{\shif v}_T=\shif g.
\end{equation}
where $\shif V$, $\shif A$, and $\shif g$ are defined as,
\[
\shif V_t:=\tau_{t,t_0}\sharp V_t,
\qquad
\shif g:=\tau_{T,t_0}\sharp g,
\qquad
\shif A_t:=\tau_{t,t_0}\sharp A_t .
\]
Moreover, by the estimates in Lemma~\ref{lem: regularization_BPDE_general_n}, 
there exists a polynomial \(P\), depending only on the structural constants, such that almost surely, for every \(t\in[t_0,T)\),
\begin{align}
\normxHw{k-1}{\nabla \tilde{\shif v}_t}
\le
P\bigl( R_{T-t_0,t_0} \bigr)\,\Lambda,
\label{eq.shifted_grad_bound_dual_final}
\end{align}
where $R_{T-t_0,t_0} = 1+\sup_{t_0\le r\le T}|W_r-W_{t_0}|$.
Hence, combining the above estimates on $\tilde{\shif v}$ and its spatial derivate with the linear-growth assumption on \(V\), there exists a deterministic constant \(C\) and $\ell \in \N$ large enough such that, almost surely,
\begin{align}
\sup_{t_0\le t\le T}\normxLt{-\ell}{\tilde{\shif v}_t}
&\le C\,P\Bigl(R_{T-t_0,t_0}\Bigr)\Lambda,
\label{eq.bound_shifted_solution_H_final}
\\
\int_{t_0}^T \normxLt{-\ell}{\shif V_s\cdot \nabla \tilde{\shif v}_s}\,ds
&\le C\,P\Bigl(R_{T-t_0,t_0}\Bigr)\Lambda,
\label{eq.bound_shifted_drift_L1_final}
\\
\int_{t_0}^T \normxLt{-\ell}{\shif A_s}\,ds
&\le (T-t_0)^{1/2}\Bigl(\int_{t_0}^T \normxLt{-\ell}{\shif A_s}^2\,ds\Bigr)^{1/2}.
\label{eq.bound_shifted_source_L1_final}
\end{align}
Since \(\Lambda\in L^\infty(\Omega)\) and all moments of \(R_{T-t_0,t_0}\) are finite, \eqref{eq.bound_shifted_solution_H_final}--\eqref{eq.bound_shifted_source_L1_final} imply that for any $q \geq 1$, there is,
\begin{equation*}
\E\Bigl[
\sup_{t_0\le t\le T}\normxLt{-\ell}{\tilde{\shif v}_t}^{q}
+
\int_{t_0}^T
\bigl(
\normxLt{-\ell}{\shif V_s\cdot \nabla \tilde{\shif v}_s}^q
+
\normxLt{-\ell}{\shif A_s}^q
\bigr)\,ds
\Bigr]
<\infty.
\end{equation*}
\noindent{\bf Step 2. Identification of the adapted mild equation.}
Now consider
\(
{\shif v}_t=\EPt{\tilde{\shif v}_t}.
\)
By \cite[Lemma 5.6]{CMY25}, there exists a version of \(\shif v\) such that, almost surely, for every \((t,x)\in [t_0,T]\times\R^d\),
\(
\shif v_t(x)=\EPt{\tilde{\shif v}_t(x)},
\)
and this version has the same spatial regularity as \(\tilde{\shif v}\). In particular, almost surely, for every \((t,x)\in [t_0,T)\times\R^d\),
\[
\nabla \shif v_t(x)=\EPt{\nabla \tilde{\shif v}_t(x)},
\]
Moreover, for any $q \geq 1$, we have,
\begin{equation}\label{eq.shifted_v_same_integrability_final}
\E\Bigl[
\sup_{t_0\le t\le T}\normxLt{-\ell}{\shif v_t}^q
+
\int_{t_0}^T
\bigl(
\normxLt{-\ell}{\shif V_s\cdot \nabla \shif v_s}^q
+
\normxLt{-\ell}{\shif A_s}^q
\bigr)\,ds
\Bigr]
<\infty.
\end{equation}
We now prove that \(\shif v\) satisfies the shifted mild representation with
\(\shif v\), rather than \(\tilde{\shif v}\), in the drift term. Recall that,
almost surely,
\[
\tilde{\shif v}_t
=
\Gamma_{T-t} * \shif g
-
\int_t^T
\Gamma_{s-t} *
\bigl(
\shif V_s \cdot \nabla \tilde{\shif v}_s
+
\shif A_s
\bigr)\,ds.
\]
Taking the conditional expectation with respect to \(\mathcal F_t\), we obtain
\[
\shif v_t
=
\EPt{
\Gamma_{T-t} * \shif g
-
\int_t^T
\Gamma_{s-t} *
\bigl(
\shif V_s \cdot \nabla \tilde{\shif v}_s
+
\shif A_s
\bigr)\,ds
}.
\]
The integrability estimates above justify exchanging conditional expectation,
time integration, and convolution. Moreover, since \(\shif V_s\) and
\(\shif A_s\) are \(\mathcal F_s\)-measurable, and since \(t\le s\), the tower
property gives
\hspace{1ex}
\[
\EPt{
\Gamma_{s-t} *
\bigl(
\shif V_s \cdot \nabla \tilde{\shif v}_s
\bigr)
}
=
\EPs{
\Gamma_{s-t} *
\EPt{
\shif V_s\cdot\nabla\tilde{\shif v}_s
}
}.
\]\\
Using the \(\mathcal F_s\)-measurability of \(\shif V_s\) and \(\shif A_s\) and the identity
\(
\nabla\shif v_s
=
\EPs{\nabla\tilde{\shif v}_s},
\)
we get
\[
\EPs{
\shif V_s\cdot\nabla\tilde{\shif v}_s
}
=
\shif V_s\cdot\nabla\shif v_s,
\qquad
\EPs{\shif A_s}=\shif A_s.
\]
Therefore
\begin{equation}\label{eq.shifted_mild_representation_with_drift_final}
\shif v_t
=
\EPt{
\Gamma_{T-t} * \shif g
-
\int_t^T
\Gamma_{s-t} *
\bigl(
\shif V_s\cdot\nabla\shif v_s
+
\shif A_s
\bigr)\,ds
}.
\end{equation}
We now shift back. Define
\(
v_t:=\tau_{t_0,t}\sharp\shif v_t.
\)
Since \(\tau_{t_0,t}\sharp\) is \(\mathcal F_t\)-measurable, it can be passed inside the conditional expectation. Applying \(\tau_{t_0,t}\sharp\) to
\eqref{eq.shifted_mild_representation_with_drift_final}, we obtain
\begin{equation}\label{eq.original_mild_representation_with_drift_final}
v_t
=
\EPt{
\Gamma_{T-t} * \tau_{T,t}\sharp g
-
\int_t^T
\Gamma_{s-t} *
\tau_{s,t}\sharp
\bigl(
V_s\cdot\nabla v_s+A_s
\bigr)\,ds
}.
\end{equation}
Thus \eqref{eq.original_mild_representation_with_drift_final} is exactly the
mild representation in Lemma~\ref{lem:mild_representation_implies_weak_solution} with
\begin{equation}\label{eq.def_h_from_drift_and_source_final}
h_s
:=
-\bigl(
V_s\cdot\nabla v_s+A_s
\bigr).
\end{equation}
Thanks to \eqref{eq.shifted_v_same_integrability_final}, Lemma~\ref{lem:mild_representation_implies_weak_solution} applies. There exists
\[
\zeta\in L^2
\bigl(\Omega\times[t_0,T];\LxLt{-\ell}(\mathbb R^d;\mathbb R^d)\bigr)
\]
such that, for every \(\eta\in C_c^\infty(\mathbb R^d)\) and every
\(t_0\le s\le t\le T\), almost surely,
\begin{align}
\int_{\mathbb R^d} v_t\eta\,dx
-
\int_{\mathbb R^d} v_s\eta\,dx
=&
\int_s^t
\int_{\mathbb R^d}
\bigg[
(1+\cwn)\nabla v_r\cdot\nabla\eta
+
V_r\cdot\nabla v_r\,\eta
+
A_r\eta
+
2\cwn\,\zeta_r\cdot\nabla\eta
\bigg]dx\,dr
\nonumber\\
&\quad
+
\sqrt{2\cwn}
\int_s^t
\left(
\int_{\mathbb R^d}\zeta_r\eta\,dx
\right)\cdot dW_r .
\label{eq.weak_form_BSPDE_polynomial_final}
\end{align}
This is precisely the weak formulation of
\eqref{eq.stochastic_fokker_planck_dual}. Hence existence is proved for smooth
data. Thanks to the assumptions on $V$ in proposition \ref{prop: existence_and_uniqueness_FSPDE_without_source} and the polynomial translation estimate, we have
\[
\normxLt{-\ell}{v_t}
=
\normxLt{-\ell}{\tau_{t_0,t}\sharp\shif v_t}
\le
C_\ell
\left\langle
\sqrt{2\cwn}(W_t-W_{t_0})
\right\rangle^\ell
\normxLt{-\ell}{\shif v_t}.
\]
Therefore, using \eqref{eq.shifted_v_same_integrability_final} and the finite
polynomial moments of Brownian motion, we obtain
\[
\EP{\int_{t_0}^T\normxLt{-\ell}{v_t}^{2}\,dt}
\le
C_\ell
\E\left[
\sup_{t_0\le t\le T}
\left\langle
\sqrt{2\cwn}(W_t-W_{t_0})
\right\rangle^{2\ell}
\int_{t_0}^T\normxLt{-\ell}{\shif v_t}^{2}\,dt
\right]
<\infty .
\]
Thus the smooth-data solution constructed above belongs to the class
\[
v\in L^2(\Omega\times[t_0,T];\LxLt{-\ell}).
\]
Moreover, the assumptions on \(V\) in
Proposition~\ref{prop: existence_and_uniqueness_FSPDE_without_source} imply the
local \(W^{1,\infty}\)-regularity and the polynomial growth and one-sided
divergence bounds required in
Lemma~\ref{lem:polynomial_weighted_energy_uniqueness_BSPDE}. Hence that lemma
applies to the weak solution \((v,\zeta)\) constructed above and gives
\[
\begin{aligned}
\E\Bigg[
\sup_{t_0\le t\le T}\normxLt{-\ell}{v_t}^2
+
\int_{t_0}^T
\left(
\normxLt{-\ell}{\nabla v_t}^2
+
\cwn\normxLt{-\ell}{\zeta_t}^2
\right)dt
\Bigg]
\le
C
\EP{
\normxLt{-\ell}{g}^2
+
\int_{t_0}^T\normxLt{-\ell}{A_t}^2dt
}.
\end{aligned}
\]
In particular, the estimate \eqref{eq:energy_BSPDE_polynomial} holds for smooth
data. \\

\noindent{\bf Step 3. Regular version and short-time representation.}
We next justify the asserted regular version and the short-time estimates. Let
\(t_1\in[t_0,T)\). The restriction of the weak solution \((v,\zeta)\) to
\([t_1,T]\) is a weak solution of the same equation on \([t_1,T]\), with the
same terminal condition \(g\) and source \(A\). On the other hand, we may repeat
the preceding shifted construction on the interval \([t_1,T]\), using \(t_1\)
as the base time of the shift. More precisely, let
\[
\shif V_t^{t_1}:=\tau_{t_1,t}\sharp V_t,
\qquad
\shif A_t^{t_1}:=\tau_{t_1,t}\sharp A_t,
\qquad
\shif g^{t_1}:=\tau_{t_1,T}\sharp g .
\]
By Lemma~\ref{lem: regularization_BPDE_general_n}, there exists a pathwise
viscosity solution \(\tilde{\shif v}^{t_1}\) of
\[
\partial_t\tilde{\shif v}^{t_1}_t
=
-\Delta \tilde{\shif v}^{t_1}_t
+
\shif V_t^{t_1}\cdot\nabla\tilde{\shif v}^{t_1}_t
+
\shif A_t^{t_1},
\qquad
\tilde{\shif v}^{t_1}_T=\shif g^{t_1}.
\]
Define
\[
\shif v^{t_1}_t
:=
\EPt{\tilde{\shif v}^{t_1}_t},
\qquad
v^{t_1}_t
:=
\tau_{t_1,t}\sharp\shif v^{t_1}_t,
\qquad t\in[t_1,T].
\]
Repeating the argument above on \([t_1,T]\), the pair
\((v^{t_1},\zeta^{t_1})\) obtained from
Lemma~\ref{lem:mild_representation_implies_weak_solution} is a weak solution on
\([t_1,T]\). By the uniqueness already proved in the class
\[
v\in L^2(\Omega\times[t_1,T];\LxLt{-\ell}),
\]
we have
\[
v^{t_1}_t=v_t
\qquad\text{for every }t\in[t_1,T],
\]
up to indistinguishability. Hence the version obtained from the shifted
construction on \([t_1,T]\) is compatible with the restriction of the global
weak solution. In particular, taking \(t_1=T-\tau\), we get, for every
\(\tau\in(0,1\wedge(T-t_0)]\),
\[
v_t\bigl(x+\sqrt{2\cwn}(W_t-W_{T-\tau})\bigr)
=
\shif v_t^{\tau}(x)
=
\EP{\tilde{\shif v}^{\tau}_t(x)\middle|\mathcal F_t},
\qquad
(t,x)\in[T-\tau,T]\times\R^d,
\]
which is exactly
\eqref{eq:representation_regular_version_and_short_time_cor}. Moreover, since the base time is now \(T-\tau\), there is no shift at the
initial time \(T-\tau\). Thus
\[
v_{T-\tau}(x)
=
\shif v^{\tau}_{T-\tau}(x)
=
\EP{\tilde{\shif v}^{\tau}_{T-\tau}(x)\middle|\mathcal F_{T-\tau}},
\]
and therefore
\[
\nabla v_{T-\tau}(x)
=
\EP{\nabla\tilde{\shif v}^{\tau}_{T-\tau}(x)\middle|\mathcal F_{T-\tau}} .
\]
By Jensen's inequality and Lemma~\ref{lem: regularization_BPDE_general_n},
\[
\normxHw{k}{\nabla v_{T-\tau}}
\le
\frac{1}{\sqrt{\tau}}
\EP{
P_k(R_{\tau,T-\tau})
\left(
\seminormxHw{k}{g}
+
\sup_{T-\tau\le s\le T}\normxHw{k}{A_s}
\right)
\middle|\mathcal F_{T-\tau}
},
\]
where
\[
R_{\tau,T-\tau}
=
1+\sup_{T-\tau\le s\le T}|W_s-W_{T-\tau}|
\]
depends only on Brownian increments after \(T-\tau\), its polynomial moments are
bounded uniformly for \(0<\tau\le1\). Hence, using the \(L^\infty\)-bound on
\(\Lambda_k\), we obtain
\[
\normxHw{k}{\nabla v_{T-\tau}}
\le
\frac{C}{\sqrt{\tau}}\|\Lambda_k\|_{L^\infty(\Omega)}
\qquad\text{a.s.}
\]
The same argument without differentiating gives
\[
\sup_{t_0\le t\le T}\normxHw{k}{v_t}
\le
C\|\Lambda_k\|_{L^\infty(\Omega)}
\qquad\text{a.s.}
\]
and, for every \(\delta>0\),
\[
\sup_{t_0\le t\le T-\delta}\normxHw{k}{\nabla v_t}
\le
\frac{C}{\sqrt{\delta}}\|\Lambda_k\|_{L^\infty(\Omega)}
\qquad\text{a.s.}
\]
Together with the time-continuity of the pathwise shifted solutions from
Lemma~\ref{lem: regularization_BPDE_general_n} and the compatibility by
uniqueness on overlapping intervals, this yields a version, still denoted by
\(v\), such that
\[
v\in
L^\infty\Bigl(
\Omega;
C([t_0,T];\Hwx{k}{})
\cap
C([t_0,T);\Hwx{k}{1})
\Bigr).
\]
Finally, taking \(L^p(\Omega)\)-norms in the preceding conditional estimate and
using the uniform polynomial moment bound for \(R_{\tau,T-\tau}\), we get
\[
\normpHw{k}{p}{\nabla v_{T-\tau}}
\le
\frac{C}{\sqrt{\tau}}
\biggl(
\seminormpHw{k}{p}{g}
+
\EP{\sup_{T-\tau\le s\le T}\normxHw{k}{A_s}^p}^{1/p}
\biggr),
\]
for every \(1<p\le\infty\), which proves
\eqref{eq:grad_short_time_cor_general_k}.\\

\noindent{\bf Step 4. Approximation by smooth data.}
We now remove the smoothness assumption on \(g\) and \(A\). For the general $g$ and $A$, choose smooth approximations \((g^n,A^n)\) such that \(g^n\) is
\(\mathcal F_T\)-measurable, \(A^n\) is progressively measurable, each
\((g^n,A^n)\) satisfies
\eqref{eq:smooth_data_assumption_dual_BSPDE_final}, and
\[
g^n\to g
\quad\text{in }L^2(\Omega;H),
\qquad
A^n\to A
\quad\text{in }L^2(\Omega\times[t_0,T];H).
\]
Let \((v^n,\zeta^n)\) be the corresponding weak solutions constructed above.
Applying \eqref{eq:energy_BSPDE_polynomial} to the difference of two such
solutions gives
\begin{align*}
&\E\Bigg[
\sup_{t_0\le t\le T}
\normxLt{-\ell}{v_t^n-v_t^m}^{2}
+
\int_{t_0}^T
\left(
\normxLt{-\ell}{\nabla(v_t^n-v_t^m)}^{2}
+
\cwn\normxLt{-\ell}{\zeta_t^n-\zeta_t^m}^{2}
\right)dt
\Bigg]
\\
&\qquad\le
C\Bigg(
\E\normxLt{-\ell}{g^n-g^m}^{2}
+
\E\int_{t_0}^T
\normxLt{-\ell}{A_t^n-A_t^m}^{2}dt
\Bigg).
\end{align*}
Therefore \((v^n,\zeta^n)\) is Cauchy in the natural energy space. Let its
limit be \((v,\zeta)\). Passing to the limit in the weak formulation is
straightforward: the terms involving \(\nabla v^n\), \(A^n\), and \(\zeta^n\)
converge in the corresponding \(L^2\)-spaces, and on the compact support of
each test function \(\eta\), the coefficient \(V\) is bounded. The stochastic
integrals converge by It\^o's isometry. Hence \((v,\zeta)\) is a weak solution
for the original data \((g,A)\). The estimate
\eqref{eq:energy_BSPDE_polynomial} follows by lower semicontinuity.
\end{proof}

\begin{rmk}
The preceding proof is written in the polynomially weighted space
\(\LxLt{-\ell}\), because this space behaves well under Brownian translations:
\[
\normxLt{-\ell}{\tau_a\sharp u}
\le
C_\ell\langle a\rangle^\ell\normxLt{-\ell}{u}.
\]
This is why the shifted construction naturally fits the polynomially weighted
setting. One may also work in the Gaussian weighted space
\[
\LxGw{-\nu}
=
L^2(\mathbb R^d;\Phi(-\nu)(x)\,dx).
\]
In that case the same shifted construction can first be carried out in
\(\LxLt{-\ell}\), and then the shifted-back mollified solutions may be tested
against the Gaussian weight. If the Gaussian structural condition on \(V\) is
such that, after integration by parts, the zero-order term satisfies
\[
\frac12
\left(
-\div V_t
+
(1+\cwn)\nu d
+
\nu x\cdot V_t
-
(1+\cwn)\nu^2|x|^2
\right)
-
C_{\cwn,\nu}|x|^2
\ge
c_0|x|^2-C_0,
\]
for some \(c_0>0\) and \(C_0>0\), uniformly in \((t,x,\omega)\), then the
Gaussian weighted energy estimate becomes
\[
\begin{aligned}
\E\Bigg[
\sup_{t_0\le t\le T}\normxGw{-\nu}{v_t}^2
+
\int_{t_0}^T
\Bigl(
\normxGw{-\nu}{\nabla v_t}^2
+
\normxGw{-\nu}{\langle x\rangle v_t}^2
+
\cwn\normxGw{-\nu}{\zeta_t}^2
\Bigr)dt
\Bigg]
\\
\le
C\Bigg(
\E\normxGw{-\nu}{g}^2
+
\E\int_{t_0}^T\normxGw{-\nu}{A_t}^2dt
\Bigg).
\end{aligned}
\]
The additional confining term
\(
\normxGw{-\nu}{\langle x\rangle v_t}^2
\)
comes precisely from the Gaussian integration by parts, through the term
\[
\frac12
\left(
-\div V_t
+
(1+\cwn)\nu d
+
\nu x\cdot V_t
-
(1+\cwn)\nu^2|x|^2
\right)|v_t|^2\Phi(-\nu).
\]
Thus the Gaussian version gives stronger spatial contraction, provided the
drift \(V\) is compatible with the Gaussian weight.
\end{rmk}

The next lemma provides the duality identity that links the forward and backward equations. It allows us to transfer the convergence estimates for the forward stochastic semigroup to the backward equation and, by duality, to forward equations with a source term. In the whole-space setting, the source term must be handled carefully because all pairings are taken in weighted spaces. The particular source considered here arises naturally by subtracting two stochastic Fokker--Planck equations, namely as \(\dive(\Psi m)\). Formally, the identity follows by applying It\^o's formula to the pairing between \(v\) and \(\mu\), with the common-noise terms cancelling after integration by parts; the estimates established above justify this computation for weak solutions with polynomial growth.

\begin{lem}[Stochastic integration by parts]\label{lem: stochastic integration by parts}
Let \(\tilde V, V:[t_0,T]\times \R^d \times \Omega\to \R^d\) satisfy the assumptions of
Proposition~\ref{prop: existence_and_uniqueness_FSPDE_without_source}, and set
\(
\Psi:=\tilde V-V.
\)
Let \(m\) be the solution of
\[
d m_t
=
\bigl((1+\cwn)\Delta m_t+\dive(m_t \tilde V_t)\bigr)\,dt
-
\sqrt{2\cwn}\,\nabla m_t\cdot dW_t,
\]
with initial condition
\(
m_{t_0}\in L^{1}(\Omega;\LxLo{3}),
\)
and let \(\bar\mu\) be the solution of
\[
d \bar\mu_t
=
\bigl((1+\cwn)\Delta \bar\mu_t+\dive(\bar\mu_t V_t)\bigr)\,dt
-
\sqrt{2\cwn}\,\nabla \bar\mu_t\cdot dW_t,
\]
with initial condition
\(
\bar\mu_{t_0}\in L^{1}(\Omega;\mathcal M_2)
\)
strongly measurable. Set
\(
\mu:=m-\bar\mu.
\)
Then \(\mu\) satisfies
\[
d\mu_t
=
\bigl((1+\cwn)\Delta \mu_t+\dive(\mu_t V_t)+\dive(\Psi_t m_t)\bigr)\,dt
-
\sqrt{2\cwn}\,\nabla \mu_t\cdot dW_t
\]
in the sense of distributions. Let \((v,\zeta)\) be the weak solution of
\[
d v_t
=
\bigl(
-(1+\cwn)\Delta v_t
+
V_t \cdot \nabla v_t
+
A_t
-
2\cwn \dive(\zeta_t)
\bigr)\,dt
+
\sqrt{2\cwn}\,\zeta_t\cdot dW_t,
\qquad
v_T=g.
\]
Assume moreover that
\[
\Lambda_2(\omega)
:=
\seminormxHw{2}{g(\omega)}
+
\sup_{t_0\le s\le T}\normxHw{2}{A_s(\omega)}
\in L^\infty(\Omega).
\]
Then, for every \(t_0\le t_1\le t_2\le T\),
\begin{equation}\label{eq:stochastic_integration_by_parts_final_k2_correct_new}
\begin{aligned}
& \E\left[\int_{\R^d}v_{t_2}(x)\,\mu_{t_2}(dx) - \int_{\R^d}v_{t_1}(x)\,\mu_{t_1}(dx)\right] \\
& \qquad =
\E\left[
\int_{t_1}^{t_2}\int_{\R^d} A_t(x)\,\mu_t(dx)\,dt
-
\int_{t_1}^{t_2}\int_{\R^d}\Psi_t(x)\cdot \nabla v_t(x)\,m_t(x)\,dx\,dt
\right].
\end{aligned}
\end{equation}
\end{lem}

\begin{proof}
The equation satisfied by \(\mu=m-\bar\mu\) follows immediately by subtraction:
\[
d\mu_t
=
\bigl((1+\cwn)\Delta \mu_t+\dive(\mu_t V_t)+\dive(\Psi_t m_t)\bigr)\,dt
-
\sqrt{2\cwn}\,\nabla \mu_t\cdot dW_t
\]
in the sense of distributions. By linearity, it is enough to prove separately
\begin{equation}\label{eq:ibp_bar_mu_goal_new}
\E\Bigl[
\langle v_{t_2},\bar\mu_{t_2}\rangle
-
\langle v_{t_1},\bar\mu_{t_1}\rangle
\Bigr]
=
\E\Bigl[
\int_{t_1}^{t_2}\langle A_t,\bar\mu_t\rangle\,dt
\Bigr],
\end{equation}
and
\begin{equation}\label{eq:ibp_m_goal_new}
\E\Bigl[
\langle v_{t_2},m_{t_2}\rangle
-
\langle v_{t_1},m_{t_1}\rangle
\Bigr]
=
\E\Bigl[
\int_{t_1}^{t_2}\langle A_t,m_t\rangle\,dt
-
\int_{t_1}^{t_2}\int_{\R^d}\Psi_t(x)\cdot \nabla v_t(x)\,m_t(x)\,dx\,dt
\Bigr].
\end{equation}

We first prove both identities under the additional assumptions
\begin{equation}\label{eq:bounded_initial_data_ibp_short}
m_{t_0}\in L^\infty(\Omega;\LxLo{3}),
\qquad
\bar\mu_{t_0}\in L^\infty(\Omega;\mathcal M_2),
\end{equation}
and
\(
t_2-t_1\le 1.
\)
The general case will then follow by density and partition.

\medskip
\noindent
{\bf Step 1. Bounds on the shifted forward and backward objects.}

Under \eqref{eq:bounded_initial_data_ibp_short}, Proposition~\ref{prop: existence_and_uniqueness_FSPDE_without_source}
and Proposition~\ref{prop: energy_estimates_FSPDE} imply that, for every \(r<\infty\),
\begin{equation}\label{eq:forward_all_moments_ibp_short}
\EP{
\sup_{t_0\le t\le T}\normxLo{3}{m_t}^r
+
\sup_{t_0\le t\le T}\normxTV{2}{\bar\mu_t}^r
}
<\infty.
\end{equation}
Moreover, since \(\Lambda_2\in L^\infty(\Omega)\), Proposition~\ref{prop: existence_and_uniqueness_BSPDE_with_source} gives
\begin{equation}\label{eq:v_bounds_ibp_short}
\normxHw{2}{v_s}\le C\|\Lambda_2\|_{L^\infty},
\qquad
\normxHw{2}{\nabla v_t}\le \frac{C}{\sqrt{T-t}}\|\Lambda_2\|_{L^\infty},
\end{equation}
for every \(s\in[t_0,T]\) and \(t<T\), almost surely. Fix the interval \([t_1,t_2]\). Define the shifted forward objects
\[
\boldsymbol m_t:=\tau_{t,t_1}\sharp m_t,
\qquad
\bar{\boldsymbol\mu}_t:=\tau_{t,t_1}\sharp \bar\mu_t,
\qquad
\shif{\tilde V}_t:=\tau_{t_1,t}\sharp \tilde V_t,
\qquad
\shif V_t:=\tau_{t_1,t}\sharp V_t,
\qquad
\boldsymbol \Psi_t:=\tau_{t_1,t}\sharp \Psi_t.
\]
Since translation changes the weighted norms by at most a polynomial factor of the shift,
\eqref{eq:forward_all_moments_ibp_short} implies that, for every \(r<\infty\),
\begin{equation}\label{eq:shifted_forward_all_moments_ibp_short}
\EP{
\sup_{t_1\le t\le t_2}\normxLo{3}{\boldsymbol m_t}^r
+
\sup_{t_1\le t\le t_2}\normxTV{2}{\bar{\boldsymbol\mu}_t}^r
}
<\infty.
\end{equation}

Let \(\tilde{\shif v}\) be the pathwise solution on \([t_1,t_2]\) of
\begin{equation}\label{eq:shifted_backward_local_ibp_short}
\partial_t \tilde{\shif v}_t
=
-\Delta \tilde{\shif v}_t
+
\shif V_t\cdot \nabla \tilde{\shif v}_t
+
\shif A_t,
\qquad
\tilde{\shif v}_{t_2}
=
\tau_{t_1,t_2}\sharp v_{t_2},
\end{equation}
and set
\(
\shif v_t(x):=\E\!\left[\tilde{\shif v}_t(x)\middle|\mathcal F_t\right].
\)
Then
\begin{equation}\label{eq:shifted_filtered_identification_ibp_short}
\shif v_t(x)=v_t\bigl(x+\sqrt{2\cwn}(W_t-W_{t_1})\bigr),
\qquad t\in[t_1,t_2].
\end{equation}
Moreover, by the short-time estimate on \([t_1,t_2]\), there exists a polynomial \(P\) such that
\begin{equation}\label{eq:tilde_shifted_estimate_ibp_short}
\normxHw{2}{\tilde{\shif v}_t}
+
\sqrt{t_2-t}\,\normxHw{2}{\nabla\tilde{\shif v}_t}
\le
P\Bigl(1+\sup_{t_1\le s\le t_2}|W_s-W_{t_1}|\Bigr)
\Bigl(
\normxHw{2}{v_{t_2}}
+
\sup_{t_1\le s\le t_2}\normxHw{2}{A_s}
\Bigr)
\end{equation}
for every \(t\in[t_1,t_2)\). Combining \eqref{eq:v_bounds_ibp_short} with \(\Lambda_2\in L^\infty\), we infer that, for every \(r<\infty\),
\begin{equation}\label{eq:tilde_shifted_all_moments_ibp_short}
\EP{
\sup_{t_1\le t\le t_2}\normxHw{2}{\tilde{\shif v}_t}^r
+
\left(\int_{t_1}^{t_2}\normxHw{2}{\nabla\tilde{\shif v}_t}\,dt\right)^r
}
<\infty.
\end{equation}
We also record the shift invariances
\begin{equation}\label{eq:shift_pairings_ibp_short}
\langle \shif v_t,\boldsymbol m_t\rangle=\langle v_t,m_t\rangle,
\quad
\langle \shif v_t,\bar{\boldsymbol\mu}_t\rangle=\langle v_t,\bar\mu_t\rangle,
\quad
\langle \shif A_t,\boldsymbol m_t\rangle=\langle A_t,m_t\rangle,
\quad
\langle \shif A_t,\bar{\boldsymbol\mu}_t\rangle=\langle A_t,\bar\mu_t\rangle,
\end{equation}
and
\begin{equation}\label{eq:shift_gradient_pairing_ibp_short}
\int_{\R^d}\boldsymbol\Psi_t\cdot \nabla \shif v_t\,\boldsymbol m_t\,dx
=
\int_{\R^d}\Psi_t\cdot \nabla v_t\,m_t\,dx.
\end{equation}
In particular, all pairings involving
\(
\tilde{\shif v},\nabla\tilde{\shif v},\boldsymbol m,\bar{\boldsymbol\mu}
\)
which appear below are integrable.

\medskip
\noindent
{\bf Step 2. Mollification and cut-off.}

Let \(\rho_\epsilon\) be a standard mollifier, and define
\[
u_t^\epsilon:=\tilde{\shif v}_t*\rho_\epsilon,
\qquad
\shif A_t^\epsilon:=\shif A_t*\rho_\epsilon.
\]
Then
\[
\partial_t u_t^\epsilon
=
-\Delta u_t^\epsilon
+
(\shif V_t\cdot \nabla \tilde{\shif v}_t)*\rho_\epsilon
+
\shif A_t^\epsilon
=
-\Delta u_t^\epsilon
+
\shif V_t\cdot \nabla u_t^\epsilon
+
\shif A_t^\epsilon
+
r_t^\epsilon,
\]
where
\[
r_t^\epsilon(x)
:=
\int_{\R^d}\rho_\epsilon(y)
\bigl(\shif V_t(x-y)-\shif V_t(x)\bigr)\cdot
\nabla \tilde{\shif v}_t(x-y)\,dy.
\]
Since \(\shif V_t\) is uniformly Lipschitz,
\begin{equation}\label{eq:commutator_estimate_ibp_short}
|r_t^\epsilon(x)|
\le
C\epsilon\,\normxHw{2}{\nabla\tilde{\shif v}_t}\,\langle x\rangle^2,
\qquad
\normxHw{2}{r_t^\epsilon}
\le
C\epsilon\,\normxHw{2}{\nabla\tilde{\shif v}_t}.
\end{equation}
Moreover, for every fixed \(t\in[t_1,t_2]\),
\begin{equation}\label{eq:local_uniform_convergences_ibp_short}
u_t^\epsilon\to \tilde{\shif v}_t,
\qquad
\nabla u_t^\epsilon\to \nabla \tilde{\shif v}_t,
\qquad
\shif A_t^\epsilon\to \shif A_t
\qquad\text{locally uniformly on }\R^d.
\end{equation}
Also, for every \(t<t_2\),
\begin{equation}\label{eq:growth_mollified_ibp_short}
|u_t^\epsilon(x)|+|\nabla u_t^\epsilon(x)|+|\shif A_t^\epsilon(x)|
\le
C_t(\omega)\langle x\rangle^2,
\end{equation}
where \(C_t\in L^r(\Omega\times[t_1,t_2])\) for every finite \(r\). Let \(\chi\in C_c^\infty(\R^d)\) be such that
\[
0\le \chi\le1,\qquad
\chi=1 \text{ on }B(0,1),\qquad
\chi=0 \text{ outside }B(0,2),
\]
and set \(\chi_R(x):=\chi(x/R)\), \(u_t^{\epsilon,R}:=\chi_R u_t^\epsilon\). Then
\(
u^{\epsilon,R}\in C^1([t_1,t_2];C_c^\infty(\R^d)),
\)
and
\begin{equation}\label{eq:eta_equation_ibp_short}
\partial_t u_t^{\epsilon,R}
=
-\Delta u_t^{\epsilon,R}
+
\shif V_t\cdot \nabla u_t^{\epsilon,R}
+
\chi_R(\shif A_t^\epsilon+r_t^\epsilon)
+
b_t^{\epsilon,R},
\end{equation}
where
\[
b_t^{\epsilon,R}
:=
2\nabla\chi_R\cdot \nabla u_t^\epsilon
+
u_t^\epsilon\,\Delta\chi_R
-
u_t^\epsilon\,\shif V_t\cdot \nabla\chi_R.
\]
Using \eqref{eq:growth_mollified_ibp_short}, the linear growth of \(\shif V_t\), and the support of
\(\nabla\chi_R,\Delta\chi_R\), we obtain
\begin{equation}\label{eq:b_epsilon_R_bound_ibp_short}
|b_t^{\epsilon,R}(x)|
\le
C_t(\omega)\,\mathbf 1_{\{R\le |x|\le 2R\}}\langle x\rangle^2.
\end{equation}

\medskip
\noindent
{\bf Step 3. Uniform integrability of the shifted forward families.}

By the same de la Vall\'ee--Poussin argument as in the proof of
Lemma~\ref{lem: well-posedness_FP}, applied pathwise to the Jordan positive and negative parts of the shifted families, we have for a.e. \(\omega\),
\begin{equation}\label{eq:UI_shifted_bar_mu_ibp_short}
\sup_{t_1\le t\le t_2}
\int_{|x|\ge R}\langle x\rangle^2\,|\bar{\boldsymbol\mu}_t|(\omega)(dx)
\longrightarrow 0,
\end{equation}
and
\begin{equation}\label{eq:UI_shifted_m_ibp_short}
\sup_{t_1\le t\le t_2}
\int_{|x|\ge R}\langle x\rangle^3\,|\boldsymbol m_t|(\omega,x)\,dx
\longrightarrow 0,
\end{equation}
as \(R\to\infty\).

\medskip
\noindent
{\bf Step 4. Pathwise duality on the shifted system.}

We first treat the \(\bar{\boldsymbol\mu}\)-equation
\[
\partial_t \bar{\boldsymbol\mu}_t-\Delta \bar{\boldsymbol\mu}_t+\dive(\shif V_t\bar{\boldsymbol\mu}_t)=0.
\]
Using \(\eta^{\epsilon,R}\) as a time-dependent test function and \eqref{eq:eta_equation_ibp_short}, we get pathwise
\begin{equation}\label{eq:bar_mu_cutoff_identity_ibp_short}
\langle \eta_{t_2}^{\epsilon,R},\bar{\boldsymbol\mu}_{t_2}\rangle
-
\langle \eta_{t_1}^{\epsilon,R},\bar{\boldsymbol\mu}_{t_1}\rangle
=
\int_{t_1}^{t_2}
\left\langle
\chi_R(\shif A_t^\epsilon+r_t^\epsilon)+b_t^{\epsilon,R},
\bar{\boldsymbol\mu}_t
\right\rangle dt.
\end{equation}
By \eqref{eq:local_uniform_convergences_ibp_short}, \eqref{eq:growth_mollified_ibp_short},
\eqref{eq:UI_shifted_bar_mu_ibp_short}, and \eqref{eq:b_epsilon_R_bound_ibp_short},
we may first let \(R\to\infty\), then \(\epsilon\to0\), and obtain
\begin{equation}\label{eq:bar_mu_unfiltered_identity_ibp_short}
\E\Bigl[
\langle \tilde{\shif v}_{t_2},\bar{\boldsymbol\mu}_{t_2}\rangle
-
\langle \tilde{\shif v}_{t_1},\bar{\boldsymbol\mu}_{t_1}\rangle
\Bigr]
=
\E\Bigl[
\int_{t_1}^{t_2}\langle \shif A_t,\bar{\boldsymbol\mu}_t\rangle\,dt
\Bigr].
\end{equation}
Here we also used \eqref{eq:commutator_estimate_ibp_short} to absorb the commutator term. For the \(m\)-equation
\[
\partial_t \boldsymbol m_t-\Delta \boldsymbol m_t+\dive(\shif{\tilde V}_t\boldsymbol m_t)=0,
\qquad
\shif{\tilde V}_t=\shif V_t+\boldsymbol\Psi_t,
\]
the same argument gives
\begin{equation}\label{eq:m_cutoff_identity_ibp_short}
\begin{aligned}
\langle \eta_{t_2}^{\epsilon,R},\boldsymbol m_{t_2}\rangle
-
\langle \eta_{t_1}^{\epsilon,R},\boldsymbol m_{t_1}\rangle
&=
\int_{t_1}^{t_2}
\left\langle
\chi_R(\shif A_t^\epsilon+r_t^\epsilon)+b_t^{\epsilon,R},
\boldsymbol m_t
\right\rangle dt \\
&\quad
-
\int_{t_1}^{t_2}\int_{\R^d}
\boldsymbol\Psi_t\cdot \nabla \eta_t^{\epsilon,R}\,\boldsymbol m_t\,dx\,dt.
\end{aligned}
\end{equation}
Again using \eqref{eq:UI_shifted_m_ibp_short}, \eqref{eq:local_uniform_convergences_ibp_short},
\eqref{eq:growth_mollified_ibp_short}, \eqref{eq:b_epsilon_R_bound_ibp_short},
and \eqref{eq:commutator_estimate_ibp_short}, we may first let \(R\to\infty\), then \(\epsilon\to0\), and obtain
\begin{equation}\label{eq:m_unfiltered_identity_ibp_short}
\begin{aligned}
\E\Bigl[
\langle \tilde{\shif v}_{t_2},\boldsymbol m_{t_2}\rangle
-
\langle \tilde{\shif v}_{t_1},\boldsymbol m_{t_1}\rangle
\Bigr]
&=
\E\Bigl[
\int_{t_1}^{t_2}\langle \shif A_t,\boldsymbol m_t\rangle\,dt
\Bigr] 
-
\E\Bigl[
\int_{t_1}^{t_2}\int_{\R^d}
\boldsymbol\Psi_t\cdot \nabla \tilde{\shif v}_t\,\boldsymbol m_t\,dx\,dt
\Bigr].
\end{aligned}
\end{equation}

\medskip
\noindent
{\bf Step 5. Replacing \(\tilde{\shif v}\) by \(\shif v\).}

For \(i=1,2\), apply
Lemma~\ref{lem: conditional_expectation_random_measure_pairing}
with \(k=2\),
\[
\mathcal F=\mathcal F_{t_i},
\qquad
\mu=\bar{\boldsymbol\mu}_{t_i},
\qquad
g=\tilde{\shif v}_{t_i},
\qquad
f=\shif v_{t_i},
\]
and similarly with \(\mu=\boldsymbol m_{t_i}(x)\,dx\). The integrability condition is guaranteed by Step~1, hence
\[
\E\bigl[\langle \tilde{\shif v}_{t_i},\bar{\boldsymbol\mu}_{t_i}\rangle\bigr]
=
\E\bigl[\langle \shif v_{t_i},\bar{\boldsymbol\mu}_{t_i}\rangle\bigr],
\qquad
\E\bigl[\langle \tilde{\shif v}_{t_i},\boldsymbol m_{t_i}\rangle\bigr]
=
\E\bigl[\langle \shif v_{t_i},\boldsymbol m_{t_i}\rangle\bigr].
\]

For the \(\boldsymbol\Psi\)-term, define for \(j=1,\dots,d\),
\[
\nu_t^j(dx):=\boldsymbol\Psi_t^j(x)\,\boldsymbol m_t(x)\,dx.
\]
Since \(|\boldsymbol\Psi_t(x)|\le C\langle x\rangle\), we have
\[
\normxTV{2}{\nu_t^j} \le C\normxLo{3}{\boldsymbol m_t}.
\]
Applying
Lemma~\ref{lem: conditional_expectation_random_measure_pairing}
with
\[
\mathcal F=\mathcal F_t,
\qquad
\mu=\nu_t^j,
\qquad
g=\partial_j\tilde{\shif v}_t,
\qquad
f=\partial_j\shif v_t,
\]
we obtain for a.e. \(t\),
\[
\E\left[\int_{\R^d}\boldsymbol\Psi_t^j\,\partial_j\tilde{\shif v}_t\,\boldsymbol m_t\,dx\right]
=
\E\left[\int_{\R^d}\boldsymbol\Psi_t^j\,\partial_j\shif v_t\,\boldsymbol m_t\,dx\right].
\]
Summing over \(j\), integrating in time, and using
\eqref{eq:shift_pairings_ibp_short}--\eqref{eq:shift_gradient_pairing_ibp_short},
identities \eqref{eq:bar_mu_unfiltered_identity_ibp_short} and
\eqref{eq:m_unfiltered_identity_ibp_short} become exactly
\eqref{eq:ibp_bar_mu_goal_new} and \eqref{eq:ibp_m_goal_new}
under \eqref{eq:bounded_initial_data_ibp_short}.

\medskip
\noindent
{\bf Step 6. Density and general intervals.}

Assume only
\[
m_{t_0}\in L^1(\Omega;\LxLo{3}),
\qquad
\bar\mu_{t_0}\in L^1(\Omega;\mathcal M_2).
\]
Define the truncations
\[
m_{t_0}^n:=m_{t_0}\,\mathbf 1_{\{\normxLo{3}{m_{t_0}}\le n\}},
\qquad
\bar\mu_{t_0}^n:=\bar\mu_{t_0}\,\mathbf 1_{\{\normxTV{2}{\bar\mu_{t_0}}\le n\}}.
\]
Then by the strong measurability, we have,
\[
m_{t_0}^n\to m_{t_0}
\quad\text{in }L^1(\Omega;\LxLo{3}),
\qquad
\bar\mu_{t_0}^n\to \bar\mu_{t_0}
\quad\text{in }L^1(\Omega;\mathcal M_2),
\]
and each truncated datum satisfies \eqref{eq:bounded_initial_data_ibp_short}.
Let \(m^n,\bar\mu^n,\mu^n\) be the corresponding forward solutions. By the estimates in Proposition~\ref{prop: energy_estimates_FSPDE} for the forward equations,
\begin{equation}\label{eq:forward_stability_density_ibp_short}
\sup_{t_0\le t\le T}\normpLo{3}{1}{m_t^n-m_t}
+
\sup_{t_0\le t\le T}\normpTV{2}{1}{\bar\mu_t^n-\bar\mu_t}
\longrightarrow 0.
\end{equation}
For each \(n\), the short-interval identity holds:
\[
\begin{aligned}
& \E\left[\langle v_{t_2},\mu_{t_2}^n\rangle-\langle v_{t_1},\mu_{t_1}^n\rangle\right] =
\E\left[
\int_{t_1}^{t_2}\langle A_t,\mu_t^n\rangle\,dt
-
\int_{t_1}^{t_2}\int_{\R^d}\Psi_t\cdot \nabla v_t\,m_t^n\,dx\,dt
\right].
\end{aligned}
\]
Using \eqref{eq:v_bounds_ibp_short}, \eqref{eq:forward_stability_density_ibp_short}, and
\[
|\Psi_t(x)\cdot \nabla v_t(x)|
\le
C\frac{\|\Lambda_2\|_{L^\infty}}{\sqrt{T-t}}\langle x\rangle^3,
\]
we may pass to the limit \(n\to\infty\) and obtain
\eqref{eq:stochastic_integration_by_parts_final_k2_correct_new}
on every interval \([t_1,t_2]\) with \(t_2-t_1\le1\).

Finally, for arbitrary \(t_1\le t_2\), choose a partition
\[
t_1=s_0<s_1<\cdots<s_N=t_2,
\qquad
s_\ell-s_{\ell-1}\le1.
\]
Applying the short-interval identity on each \([s_{\ell-1},s_\ell]\) and summing over \(\ell\), the endpoint terms telescope, yielding
\eqref{eq:stochastic_integration_by_parts_final_k2_correct_new} on \([t_1,t_2]\).
This concludes the proof.
\end{proof}

\subsection{Long-time Behavior of Linear FBSPDEs}\label{sec.long_time_FBSPDE}

The finite-horizon estimates obtained above still retain the influence of the initial or terminal data. In this subsection, we show that this influence decays away from the corresponding endpoint. 
The strategy is close in spirit to the modified-norm arguments used in Harris-type methods and related semigroup approaches \cite{HM11,P24,FGM24}. Namely, we introduce a norm equivalent to the original weighted norm and combine two complementary mechanisms: the Lyapunov estimate controls the weighted part of the norm, while a local contraction estimate controls the remaining part. In classical Harris-type arguments, the latter is usually obtained through a Doeblin-type minorization condition; here it is instead provided by reflection coupling. To the best of our knowledge, this combination has not previously been used for stochastic Fokker--Planck equations with common noise. The resulting forward estimate controls signed solutions of zero mass, and duality then transfers the same decay mechanism to the backward equation. These two estimates are the linear ingredients of the two-sided argument used for the MFG system in Section~5.

\begin{prop}\label{prop: convergence_FSPDE} 
Let $V$ be a $\mathcal F_t$-progressively measurable vector field on $\R^d$. Assume there exists positive constants $\kappa_0$, $C_0$, and $K_0$, such that for any $ (t, x, y) \in [t_0, T] \times \R^{2d}$, there holds,
\begin{equation}\label{a-priori: V of FSPDE}
\left< x - y, V_t(x) - V_t(y) \right> \geq \tfrac{\kappa_0}{2} | x - y |^2 - C_0 , \quad
|V_t(0)| + \normU{\nabla V_t}{L^\infty} \leq K_0. \quad a.s.
\end{equation}
Fixing $ p \in [ 1, \infty )$, consider the stochastic Fokker-Planck equation,
\be
\begin{cases}
d \mu_t = \big( (1+\cwn) \Delta \mu_t + \dive (\mu_t V_t) \big)dt - \sqrt{2\cwn} \nabla \mu_t \cdot d W_t & \qquad {\rm in} \; (t_0,T) \times \R^d \times \Omega,
\\
\mu_{t_0}=\mu_0 & \qquad {\rm in} \;   \R^d \times \Omega.
\end{cases}
\ee 
If $\mu_0\in L^{p}(\Omega; \mathcal{M}_2(\R^d))$ is $\mathcal{F}_{t_0}$ measurable s.t. $\left< \mu_0, \mathbf{1}_{\R^d}\right> = 0$ a.s., then there exists a unique solution $\mu\in L^{p}( \Omega ; C ( [t_0,T]; \mathcal{M}_2(\R^d)))$ strongly progressively measurable which solves the equation in the sense of distributions. Moreover, there exists $C$ and $\lambda$, depending only on $p$, $\kappa_0$, $C_0$, $K_0$, $\cwn$, and $d$ such that,
\begin{equation} \label{es.convergence_FSPDE}
\normpTV{2}{p}{\mu_t} \leq C e^{- \lambda (t-t_0)} \normpTV{2}{p}{\mu_0}.
\end{equation}
\end{prop}

\begin{proof}
The argument separates the local smoothing of the equation from its long-time contraction. Over a short time interval, parabolic regularization controls the weighted total variation norm by a weaker norm. Over long intervals, the contraction assumption on the drift provides decay in that weaker norm. Iterating these two mechanisms yields a polynomial estimate uniform in the final horizon.\\

Suppose that $T- t_0 >1$ is large enough. Fix a realization $\omega$ such that $\left< \mu_0, \mathbf{1}_{\R^d} \right> = 0$. Consider the following equation in the weak sense,
\be\label{eq.stochastic_fokker_planck_shifted}
\partial_t \boldsymbol{\mu}_t = \Delta \boldsymbol{\mu}_t + \dive (\boldsymbol{\mu}_t \shif V_t ) \qquad {\rm in} \; (t_0,T) \times \R^d, \qquad \boldsymbol{\mu}_{t_0} \in \mathcal{P}_2
\ee 
where $\shif V_t(x):= V_t (\omega, x + \sqrt{ 2 \cwn } \left( W_t(\omega) - W_{t_0}(\omega) \right) )$. Note that there holds for $\shif V_t$ the following property,
\begin{equation}\label{a-priori: shif V of FSPDE}
\left< x - y, \shif V_t(x) - \shif V_t(y) \right> \geq \tfrac{\kappa_0}{2} | x - y |^2 - C_0 , \qquad
\normU{\nabla \shif V_t}{L^\infty} \leq K_0. \quad a.s.
\end{equation}
Hence, we can find a function $\kappa : [0, \infty) \mapsto \R$ such that,
\begin{equation*}
\kappa (r) \leq \inf \left\{ \frac{ \left< x-y, \shif V_t (x) -  \shif V_t (y) \right> }{|x-y|^2} : ( t, x, y ) \in [t_0, T] \times \R^{2d} \text{ s.t. } |x-y|=r \right\},
\end{equation*}
with,
\begin{equation*}
\liminf_{r \to \infty} \kappa(r) > 0, \qquad \int_0^1 r \kappa(r)^- dr < \infty,
\end{equation*}
where $\kappa^-(r) := 0 \vee (-\kappa(r)) $. Suppose for the moment that $ \normU{\mu_{0}(\omega)}{TV} = 2$ and denote the solution of \eqref{eq.stochastic_fokker_planck_shifted} with initial condition $\boldsymbol{\mu}_{t_0}=\mu_{0}^{+,-}(\omega)$ by $\boldsymbol{\mu}_t^{+,-}$, where $\mu_0^{+,-}$ denotes respectively the positive and negative part of the Jordan's decomposition of $\mu_0$ as usual. Note that by those assumptions, combining with the fact that $\left< \mu_0(\omega), \mathbf{1}_{\R^d} \right> = 0$, we have $\boldsymbol{\mu}_t^{+,-} \in \mathcal{P}_2$ for any $t \in [t_0,T]$. Now, thanks to the reflection coupling in \cite[Corollary 2]{E16}, there exists $C$ and $\lambda$ depending only on $\kappa_0$, $C_0$, $K_0$, $\sigma$, and $d$ such that,
\begin{equation}
\mathbf{d}_1 (\boldsymbol{\mu}_t^+, \boldsymbol{\mu}_t^-) \leq C e^{-\lambda (t-t_0)} \mathbf{d}_1 ({\mu}_0^+, {\mu}_0^-).
\end{equation}
Thanks to the duality form for the Kantorovich-Rubinstein distance and \cite[Theorem 6.15]{V08}, we derive that,
\begin{equation}
\sup_{\seminormU{\psi}{Lip} \leq 1} \inte \psi (x) (\boldsymbol{\mu}_t^+ - \boldsymbol{\mu}_t^-) (dx) \leq C e^{-\lambda (t-t_0)} \normxTV{1}{{\mu}_0^+ - {\mu}_0^-} \leq C e^{-\lambda (t-t_0)} \normxTV{2}{{\mu}_0}.
\end{equation}
Consider the dual system of \eqref{eq.stochastic_fokker_planck_shifted}, that is,
\be\label{eq.stochastic_fokker_planck_shifted_dual}
\partial_t v_t = - \Delta \shif v_t + \shif V_t \cdot \nabla v_t \qquad {\rm in} \; (t_0,T) \times \R^d, \qquad v_{T} \in {BC} (\R^d)
\ee 
Note that since we are considering the problem for a fixed $\omega$, there is no problem encounting the measurability of $v_t$ on the probability space. Again, thanks to the second inequality of \eqref{a-priori: shif V of FSPDE}, we know that the conditions in  \cite[Theorem 3.3]{PP13} are satisfied. Therefore, we have,
\be
\normU{\nabla v_t}{L^\infty} \leq \tfrac{C}{ \sqrt{ (T-t) \wedge 1} } \sup_{t_0 \leq t \leq T} \normU{v_t}{BC} \leq \tfrac{C}{ \sqrt{ (T-t) \wedge 1} } \normU{v_T}{BC}.
\ee
Now, by the duality between \eqref{eq.stochastic_fokker_planck_shifted} and \eqref{eq.stochastic_fokker_planck_shifted_dual}, we derive that,
\begin{align*}
\inte v_T (x) (\boldsymbol{\mu}_T^+ - \boldsymbol{\mu}_T^-) (dx) &= \inte v_{T-1} (x) (\boldsymbol{\mu}_{T-1}^+ - \boldsymbol{\mu}_{T-1}^-) (dx) \\
& \leq \normU{\nabla v_{T-1}}{L^\infty} \mathbf{d}_1 (\boldsymbol{\mu}_{T-1}^+, \boldsymbol{\mu}_{T-1}^-) \leq C \normU{v_T}{BC} e^{-\lambda(T-t_0)} \normxTV{2}{\mu_0}
\end{align*}
As $v_T$ can be arbitrarily chosen such that $\normU{v_T}{BC} \leq 1$, by the duality of $BC$ with $\mathcal{M}$, we derive that for $\boldsymbol{\mu}_t:=\boldsymbol{\mu}_t^+ - \boldsymbol{\mu}_t^-$, which is also the solution of \eqref{eq.stochastic_fokker_planck_shifted} with initial condition $\boldsymbol{\mu}_{t_0}= \mu_0(\omega)$, there holds,
\begin{equation}
\normU{\boldsymbol{\mu}_T}{TV} \leq C e^{- \lambda (T-t_0)} \normxTV{2}{\mu_0 (\omega)}.
\end{equation}
For the general case when $\normU{\mu_{0}(\omega)}{TV}=2$ is not satisfied, note that we can always divide $\boldsymbol{\mu}_t$ with $\normU{\mu_{0}(\omega)}{TV}/2$. Now, for the original system, as there is the following relationship between the solution of the equation \eqref{eq.stochastic_fokker_planck} and \eqref{eq.stochastic_fokker_planck_shifted},
\begin{equation*}
\mu_{t}(\omega) = \left( \operatorname{Id} + \sqrt{2\sigma} (W_t - W_{t_0}) \right) \sharp \boldsymbol{\mu}_t,
\end{equation*}
we hence derive that,
\begin{equation}
\normU{\mu_T}{TV} \leq C e^{-\lambda (T-t_0)} \normxTV{2}{\mu_0} \qquad a.s. \, .
\end{equation}
Specially, since $T$ is arbitrary, we have,
\begin{equation}\label{es. convergence_bad_FSPDE}
\normU{\mu_t}{L^p_\omega(TV)} \leq C e^{-\lambda (t-t_0)} \normpTV{2}{p}{\mu_0}.
\end{equation}
Now, recall estimate \eqref{es.energy_FSPDE}, that is,
\begin{equation*}
\normpTV{2}{p}{\mu_t} \leq e^{ - 2 \kappa_0 (t - t_0)} \normpTV{2}{p}{\mu_0} +  C \normU{\mu_0}{L^p_\omega(TV)} .
\end{equation*}
We may combine \eqref{es. convergence_bad_FSPDE} and \eqref{es.energy_FSPDE}. By choosing $\beta=\tfrac{1}{4C}$ and $t-t_0$ correspondingly large enough, we derive that,
\begin{align*}
\normU{\mu_t}{L^p_\omega \left( TV_{1 + \beta \left< x \right>^2 } \right)} & \leq \normU{\mu_t}{L^p_\omega(TV)} + \beta \normpTV{2}{p}{\mu_t} \\
& \leq \beta C \cdot \normU{\mu_0}{L^p_\omega(TV)} + \left( \beta \cdot e^{ - 2 \kappa_0 (t-t_0)} + C e^{-\lambda (t-t_0)} \right) \cdot \normpTV{2}{p}{\mu_0} \\
& \leq \tfrac{1}{4} \left( \normU{\mu_0}{L^p_\omega(TV)} + \beta \normpTV{2}{p}{\mu_0} \right) \leq \tfrac{1}{2} \normU{\mu_0}{L^p_\omega \left( TV_{1 + \beta \left< x \right>^2 } \right)}
\end{align*}
As $t_0$ and $t$ can be arbitrary chosen, we therefore conclude by iteration, the equivalence of the norms, and short time estimate.
\end{proof}

Thanks to the same approach, we can also derive the following result.

\begin{cor}\label{cor: convergence_FSPDE_higher_order}
Fix $k\ge2$ in $\N$. Under the same assumptions of Proposition \ref{prop: convergence_FSPDE}, if $\mu_0 \in L^p(\Omega; \LxLo{k})$ is $\mathcal{F}_{t_0}$ measurable such that $\left< \mu_0, \mathbf{1}_{\R^d} \right> = 0$ a.s., then there exists $C$ and $\lambda$, depending only on $p$, $k$, $\kappa_0$, $C_0$, $K_0$, $\cwn$, and $d$ such that,
\be\label{es.convergence_FSPDE_higher_order}
\normpLo{k}{p}{\mu_t} \leq C e^{- \lambda (t-t_0)} \normpLo{k}{p}{\mu_0}.
\ee
\end{cor}

The stochastic integration-by-parts formula allows us to transfer the long-time contraction of the forward equation to its backward dual. The zero-order estimate below follows by testing the backward solution against differences of forward solutions, while the gradient estimate is then obtained by combining this decay with the short-time smoothing estimate from Proposition~\ref{prop: existence_and_uniqueness_BSPDE_with_source}. Thus, the backward solution inherits the exponential loss of dependence on the terminal condition, up to the contribution of the source term.

\begin{cor}\label{cor: convergence_BSPDE}
Assume that \(V\) satisfies the assumptions of
Proposition~\ref{prop: convergence_FSPDE}.
Let \((v,\zeta)\) be the weak solution of
\[
d v_t
=
\bigl(
-(1+\cwn)\Delta v_t
+
V_t\cdot \nabla v_t
+
A_t
-
2\cwn \dive(\zeta_t)
\bigr)\,dt
+
\sqrt{2\cwn}\,\zeta_t\cdot dW_t,
\qquad
v_T=g.
\]
Assume moreover that
\[
\Lambda_2(\omega)
:=
\seminormxHw{2}{g(\omega)}
+
\sup_{t_0\le s\le T}\normxHw{2}{A_s(\omega)}
\in L^\infty_\omega.
\]
Then, for every \(1 < p\le\infty\) and $k \ge 2$ in $\N$, there exist constants \(C,\lambda>0\), depending only on
\(d,p,k,\kappa_0,K_0,C_0,\cwn\), and the Lipschitz constant of \(V\), such that,
for every \(t\in[t_0,T]\),
\begin{equation}\label{eq:long_time_BSPDE_zero_order_Lp_clean}
\seminormpHw{k}{p}{v_t}
\le
C e^{-\lambda (T-t)} \seminormpHw{k}{p}{g}
+
C\int_t^T e^{-\lambda (s-t)} \normpHw{k}{p}{A_s}\,ds .
\end{equation}

Moreover, we have that for any $\tau \in (0,1]$ and $t<T$ such that $T-t \geq 1$,
\begin{equation}\label{eq:long_time_BSPDE_gradient_Lp_clean}
\begin{aligned}
& \normpHw{2}{p}{\nabla v_t}
\le
\frac{C}{\sqrt{\tau}}
\bigg(
e^{-\lambda (T-t-\tau)} \seminormpHw{2}{p}{g}
\\
&\qquad
+
\int_{t+\tau}^T e^{-\lambda (s-t-\tau)} \normpHw{2}{p}{A_s}\,ds
+
\EP{
\sup_{t\le s\le t+\tau}\normxHw{2}{A_s}^p}^{1/p}
\bigg).
\end{aligned}
\end{equation}

\end{cor}

\begin{proof}
Let \(1 \le r<\infty\), and set \(q:=r^*\).
Fix \(t\in[t_0,T]\), and let
\(
X_0:=\Bigl\{\nu\in \LxLo{k}:\ \langle \nu,\mathbf 1\rangle=0\Bigr\},
\)
endowed with the norm \(\normxLo{k}{\cdot}\).
For any \(\eta\in L^r(\Omega;X_0)\) that is $\mathcal{F}_t$-measurable, let \(\mu\) be the solution on \([t,T]\) of
\[
d\mu_s
=
\bigl((1+\cwn)\Delta\mu_s+\dive(\mu_sV_s)\bigr)\,ds
-
\sqrt{2\cwn}\,\nabla\mu_s\cdot dW_s,
\qquad
\mu_t=\eta.
\]
Since the total mass is preserved, \(\mu_s\in X_0\) for every \(s\in[t,T]\).
Moreover, by Corollary~\ref{cor: convergence_FSPDE_higher_order},
\[
\normpLo{k}{r}{\mu_s}
\le
C e^{-\lambda(s-t)} \normpLo{k}{r}{\eta},
\qquad s\in[t,T].
\]
Applying Lemma~\ref{lem: stochastic integration by parts} with \(\Psi=0\), we obtain
\[
\E[\langle v_t,\eta\rangle]
=
\E[\langle g,\mu_T\rangle]
-
\E\Bigl[\int_t^T \langle A_s,\mu_s\rangle\,ds\Bigr].
\]
Using Hölder's inequality in \(\omega\)
and the forward decay estimate, we get
\[
\begin{aligned}
\bigl|\E[\langle v_t,\eta\rangle]\bigr|
&\le
\seminormpHw{k}{q}{g}\,\normpTV{k}{r}{\mu_T}
+
\int_t^T \normpHw{k}{q}{A_s}\,\normpTV{k}{r}{\mu_s}\,ds
\\
&\le
C\biggl(
e^{-\lambda(T-t)}\seminormpHw{k}{q}{g}
+
\int_t^T e^{-\lambda(s-t)}\normpHw{k}{q}{A_s}\,ds
\biggr)\normpTV{k}{r}{\eta}.
\end{aligned}
\]
Taking the supremum over all \(\eta\in L^r(\Omega;X_0)\) such that
\(\normpLo{k}{r}{\eta}\le1\), thanks to Lemma \ref{lem: unified_duality_criterion_random_fields_random_measures} and Proposition \ref{prop: existence_and_uniqueness_BSPDE_with_source}, we deduce
\[
\seminormpHw{k}{q}{v_t}
\le
C e^{-\lambda(T-t)}\seminormpHw{k}{q}{g}
+
C\int_t^T e^{-\lambda(s-t)}\normpHw{k}{q}{A_s}\,ds.
\]
The gradient estimates then follow by combining this bound when $k=2$ with
Proposition~\ref{prop: existence_and_uniqueness_BSPDE_with_source} on the short interval
\([t,t+\tau]\).
\end{proof}

The previous duality estimate can also be used to control forward equations with a source term. In the present setting, the relevant source has the form \(\dive(\Psi m)\), arising naturally when one compares two stochastic Fokker--Planck equations with different drifts. Since we work on the whole space in weighted norms, this term must be estimated by combining the backward decay estimate with the short-time gradient bound and the weighted moment estimates for \(m\). The following corollary gives the resulting pointwise, terminal-time, and time-integrated bounds.

\begin{cor}\label{cor: convergence_FSPDE_source_correct}
Let \(1 \le p<\infty\), and let \(r>\max\{p,2\}\).
Set
\(
q:=p^*
\), \(
\vartheta^*:=\frac{q}{q-r^*}
=
\frac{p^*}{p^*-r^*}.
\)
Let \(V\) satisfy the assumptions of Corollary~\ref{cor: convergence_BSPDE}.
Let
\(
\Psi:[t_0,T]\times\R^d\times\Omega\to\R^d
\)
be \(\mathbb F\)-progressively measurable, and assume that
\(
\Psi(\omega)\in C([t_0,T];\Hwx{1}{})
\)
almost surely, with
\[
M_\Psi
:=
\esssup_{\omega\in\Omega}\sup_{t_0\le s\le T}\normxHw{1}{\Psi_s(\omega)}
<\infty.
\]
Let \(m\) be the solution of
\[
d m_t
=
\bigl((1+\cwn)\Delta m_t+\dive(m_tV_t)\bigr)\,dt
-
\sqrt{2\cwn}\,\nabla m_t\cdot dW_t
\]
with initial condition
\(
m_{t_0}\in L^1(\Omega;\mathcal P_2)
\cap
L^{\vartheta^*}(\Omega;\LxLo{2+r^*}).
\)
Let \(\mu\) be a weak solution
of
\begin{equation}\label{eq.stochastic_fokker_planck_source_correct}
d \mu_t
=
\Bigl(
(1+\cwn)\Delta \mu_t
+
\dive(\mu_t V_t)
+
\dive(\Psi_t m_t)
\Bigr)\,dt
-
\sqrt{2\cwn}\,\nabla \mu_t\cdot dW_t
\end{equation}
such that
\(
\langle \mu_{t_0},\mathbf 1_{\R^d}\rangle=0
\)
almost surely and strongly $\mathcal{F}_{t_0}$-measurable. Then there exist constants \(C,\lambda>0\), depending only on
\(p,\kappa_0,C_0,K_0,\cwn,d\), and a constant \(C_{p,r}>0\), depending also on
\(r\), such that, for every \(t\in[t_0,T]\),
\begin{equation}\label{eq:convergence_FSPDE_source_pointwise_correct}
\begin{aligned}
& \normpTV{2}{p}{\mu_t}
\le\;
C e^{-\lambda(t-t_0)} \normpTV{2}{p}{\mu_{t_0}}
\\
&\quad
+
C_{p,r}\,
M_\Psi^{\,1-\frac{2}{r}}
\Bigl(
1+\normpLo{2+r^*}{\vartheta^*}{m_{t_0}}
\Bigr)^{\frac1{r^*}}
\int_{t_0}^t
\frac{e^{-\lambda(t-s)}}{\sqrt{(t-s)\wedge1}}
\,
\EP{\int_{\R^d}|\Psi_s(x)|^2\,m_s(dx)}^{\frac1r}
\,ds .
\end{aligned}
\end{equation}

In particular,
\begin{equation}\label{eq:convergence_FSPDE_source_terminal_correct}
\begin{aligned}
& \normpTV{2}{p}{\mu_T}
\le\;
C e^{-\lambda(T-t_0)} \normpTV{2}{p}{\mu_{t_0}}
\\
&\qquad\qquad\qquad
+
C_{p,r}\,
M_\Psi^{\,1-\frac{2}{r}}
\Bigl(
1+\normpLo{2+r^*}{\vartheta^*}{m_{t_0}}
\Bigr)^{\frac1{r^*}}
\EP{\int_{t_0}^T\int_{\R^d}|\Psi_t(x)|^2\,m_t(dx)\,dt}^{\frac1r},
\end{aligned}
\end{equation}
and
\begin{equation}\label{eq:convergence_FSPDE_source_Lr_correct}
\begin{aligned}
& \int_{t_0}^T \normpTV{2}{p}{\mu_t}^r\,dt
\le\;
C\,\normpTV{2}{p}{\mu_{t_0}}^r
\\
&\qquad\qquad\qquad
+
C_{p,r}\,
M_\Psi^{\,r-2}
\Bigl(
1+\normpLo{2+r^*}{\vartheta^*}{m_{t_0}}
\Bigr)^{\frac r{r^*}}
\EP{\int_{t_0}^T\int_{\R^d}|\Psi_t(x)|^2\,m_t(dx)\,dt}.
\end{aligned}
\end{equation}
\end{cor}

\begin{proof}
Fix \(t\in[t_0,T]\), and let
\(
\xi\in L^\infty(\Omega;\Hwx{2}{})
\)
be \(\mathcal F_t\)-measurable such that
\[
\seminormpHw{2}{q}{\xi}\le 1.
\]
Let \((v,\zeta)\) be the weak solution on \([t_0,t]\) of
\[
d v_s
=
\bigl(
-(1+\cwn)\Delta v_s
+
V_s\cdot \nabla v_s
-
2\cwn \dive(\zeta_s)
\bigr)\,ds
+
\sqrt{2\cwn}\,\zeta_s\cdot dW_s,
\qquad
v_t=\xi.
\]
By Corollary~\ref{cor: convergence_BSPDE} together with the \(L^q_\omega\)
short-time regularization estimate proved in Step~4 of
Proposition~\ref{prop: existence_and_uniqueness_BSPDE_with_source}, there exist
\(C,\lambda>0\) such that
\begin{equation}\label{eq:source_cor_backward_zero_order_correct}
\seminormpHw{2}{q}{v_{t_0}}
\le
C e^{-\lambda(t-t_0)}\seminormpHw{2}{q}{\xi}
\le
C e^{-\lambda(t-t_0)},
\end{equation}
and, for every \(s\in[t_0,t)\),
\begin{equation}\label{eq:source_cor_backward_gradient_correct}
\normpHw{2}{q}{\nabla v_s}
\le
\frac{C e^{-\lambda(t-s)}}{\sqrt{(t-s)\wedge 1}}
\seminormpHw{2}{q}{\xi}
\le
\frac{C e^{-\lambda(t-s)}}{\sqrt{(t-s)\wedge 1}}.
\end{equation}

Since \(m_{t_0}\in L^{\vartheta^*}(\Omega;\LxLo{2+r^*})\), Proposition~\ref{prop: energy_estimates_FSPDE} with \(k=2+r^*\) gives
\begin{equation}\label{eq:source_cor_high_moment_sup_correct}
\sup_{t_0\le s\le T}\normpLo{2+r^*}{\vartheta^*}{m_s}
\le
C_{p,r}
\Bigl(
1+\normpLo{2+r^*}{\vartheta^*}{m_{t_0}}
\Bigr).
\end{equation}

We now use the direct stochastic integration-by-parts identity for the source
equation \eqref{eq.stochastic_fokker_planck_source_correct} and the dual backward
equation above. We derive that,
\begin{equation}\label{eq:source_cor_ibp_correct}
\E\bigl[\langle \xi,\mu_t\rangle\bigr]
=
\E\bigl[\langle v_{t_0},\mu_{t_0}\rangle\bigr]
-
\E\Bigl[
\int_{t_0}^t\int_{\R^d}\Psi_s(x)\cdot \nabla v_s(x)\,m_s(x)\,dx\,ds
\Bigr].
\end{equation}

We first estimate the initial term. By Hölder's inequality in \(\omega\),
\eqref{eq:source_cor_backward_zero_order_correct}, and \(\seminormpHw{2}{q}{\xi}\le1\),
\begin{equation}\label{eq:source_cor_initial_term_correct}
\bigl|\E[\langle v_{t_0},\mu_{t_0}\rangle]\bigr|
\le
\seminormpHw{2}{q}{v_{t_0}}\normpTV{2}{p}{\mu_{t_0}}
\le
C e^{-\lambda(t-t_0)}\normpTV{2}{p}{\mu_{t_0}}.
\end{equation}

Next, fix \(s\in[t_0,t)\). Using
\(
|\Psi_s(x)|\le M_\Psi \langle x\rangle
\)
and Hölder's inequality in \(x\) with exponents \(r\) and \(r^*\), we obtain
\begin{align*}
\int_{\R^d} |\Psi_s||\nabla v_s|\,m_s\,dx
&=
\int_{\R^d}
\frac{|\Psi_s|^{1-\frac2r}}{\langle x\rangle^{1-\frac2r}}
\cdot
|\Psi_s|^{\frac2r}m_s^{\frac1r}
\cdot
|\nabla v_s|\langle x\rangle^{1-\frac2r}m_s^{\frac1{r^*}}
\,dx
\\
&\le
M_\Psi^{\,1-\frac2r}
\Bigl(\int_{\R^d}|\Psi_s|^2\,m_s\,dx\Bigr)^{\frac1r}
\Bigl(
\int_{\R^d}
|\nabla v_s|^{r^*}\langle x\rangle^{1-\frac{r^*}{r}}m_s\,dx
\Bigr)^{\frac1{r^*}}.
\end{align*}
Since
\(
|\nabla v_s(x)|\le \normxHw{2}{\nabla v_s}\langle x\rangle^2
\),
we get
\[
|\nabla v_s(x)|^{r^*}\langle x\rangle^{1-\frac{r^*}{r}}
\le
\normxHw{2}{\nabla v_s}^{r^*}\langle x\rangle^{2+r^*}.
\]
Hence
\[
\Bigl(
\int_{\R^d}
|\nabla v_s|^{r^*}\langle x\rangle^{1-\frac{r^*}{r}}m_s\,dx
\Bigr)^{\frac1{r^*}}
\le
\normxHw{2}{\nabla v_s}\,
\normxLo{2+r^*}{m_s}^{\frac1{r^*}}.
\]
Therefore
\begin{equation}\label{eq:source_cor_pointwise_x_estimate_correct}
\int_{\R^d} |\Psi_s||\nabla v_s|\,m_s\,dx
\le
M_\Psi^{\,1-\frac2r}
\Bigl(\int_{\R^d}|\Psi_s|^2\,m_s\,dx\Bigr)^{\frac1r}
\normxHw{2}{\nabla v_s}\,
\normxLo{2+r^*}{m_s}^{\frac1{r^*}}.
\end{equation}

We now take expectation. Applying Hölder's inequality in \(\omega\) with exponents
\(r\), \(q\), and \(r^*\vartheta^*\), and using
\[
\frac1r+\frac1q+\frac1{r^*\vartheta^*}=1,
\]
we obtain
\begin{align*}
\E\Bigl[\int_{\R^d} |\Psi_s||\nabla v_s|\,m_s\,dx\Bigr]
\le
M_\Psi^{\,1-\frac2r}
\EP{\int_{\R^d}|\Psi_s|^2\,m_s\,dx}^{\frac1r}
\normpHw{2}{q}{\nabla v_s}
\normpLo{2+r^*}{\vartheta^*}{m_s}^{\frac1{r^*}}.
\end{align*}
Using \eqref{eq:source_cor_backward_gradient_correct} and
\eqref{eq:source_cor_high_moment_sup_correct}, we infer
\begin{align*}
\E\Bigl[\int_{\R^d} |\Psi_s||\nabla v_s|\,m_s\,dx\Bigr]
\le
C_{p,r}\,
M_\Psi^{\,1-\frac2r}
\Bigl(
1+\normpLo{2+r^*}{\vartheta^*}{m_{t_0}}
\Bigr)^{\frac1{r^*}}
\frac{e^{-\lambda(t-s)}}{\sqrt{(t-s)\wedge1}}
\EP{\int_{\R^d}|\Psi_s|^2\,m_s(dx)}^{\frac1r}.
\end{align*}

Integrating in \(s\in[t_0,t]\), and combining with
\eqref{eq:source_cor_ibp_correct}--\eqref{eq:source_cor_initial_term_correct}, we obtain
\begin{equation}\label{eq:source_cor_duality_estimate_correct}
\begin{aligned}
& \bigl|\E[\langle \xi,\mu_t\rangle]\bigr|
\le\;
C e^{-\lambda(t-t_0)}\normpTV{2}{p}{\mu_{t_0}}
\\
&\quad
+
C_{p,r}\,
M_\Psi^{\,1-\frac2r}
\Bigl(
1+\normpLo{2+r^*}{\vartheta^*}{m_{t_0}}
\Bigr)^{\frac1{r^*}}
\int_{t_0}^t
\frac{e^{-\lambda(t-s)}}{\sqrt{(t-s)\wedge1}}
\EP{\int_{\R^d}|\Psi_s|^2\,m_s(dx)}^{\frac1r}
\,ds .
\end{aligned}
\end{equation}

Since \(\mu_t\) takes values in the zero-mass subspace of \(\mathcal M_2\), the
same countable norming-family argument as in the proof of
Corollary~\ref{cor: convergence_BSPDE} yields, from
\eqref{eq:source_cor_duality_estimate_correct},
\eqref{eq:convergence_FSPDE_source_pointwise_correct}. We now deduce the two consequences.
Apply \eqref{eq:convergence_FSPDE_source_pointwise_correct} at \(t=T\). Set
\[
K(\tau):=\frac{e^{-\lambda\tau}}{\sqrt{\tau\wedge1}},
\qquad
b(s):=\EP{\int_{\R^d}|\Psi_s(x)|^2\,m_s(dx)}^{\frac1r}.
\]
Since \(r>2\), one has \(K\in L^{r^*}(0,\infty)\). Hence Hölder's inequality in
time gives
\[
\int_{t_0}^T K(T-s)b(s)\,ds
\le
\|K\|_{L^{r^*}(0,\infty)}
\|b\|_{L^r(t_0,T)}
\le
C_r\,
\EP{\int_{t_0}^T\int_{\R^d}|\Psi_s(x)|^2\,m_s(dx)\,ds}^{\frac1r}.
\]
Inserting this into \eqref{eq:convergence_FSPDE_source_pointwise_correct} with
\(t=T\) yields \eqref{eq:convergence_FSPDE_source_terminal_correct}.
Again let \(K\) and \(b\) be as above. From
\eqref{eq:convergence_FSPDE_source_pointwise_correct},
\[
\normpTV{2}{p}{\mu_t}
\le
C e^{-\lambda(t-t_0)}\normpTV{2}{p}{\mu_{t_0}}
+
C_{p,r}\,
M_\Psi^{\,1-\frac2r}
\Bigl(
1+\normpLo{2+r^*}{\vartheta^*}{m_{t_0}}
\Bigr)^{\frac1{r^*}}
(K*b)(t).
\]
Taking the \(L^r\)-norm in time and using Young's inequality
(\(K\in L^1(0,\infty)\)) yields
\[
\|K*b\|_{L^r(t_0,T)}
\le
\|K\|_{L^1(0,\infty)}\|b\|_{L^r(t_0,T)}
\le
C_r\,
\EP{\int_{t_0}^T\int_{\R^d}|\Psi_s(x)|^2\,m_s(dx)\,ds}^{\frac1r}.
\]
Raising to the power \(r\), we obtain \eqref{eq:convergence_FSPDE_source_Lr_correct}.
\end{proof}

\section{Analysis of Backward Stochastic Hamilton-Jacobi-Bellman Equations}

This section is devoted to the nonlinear backward stochastic Hamilton--Jacobi--Bellman equation with prescribed running and terminal costs. We first construct strong solutions for data with polynomial growth and establish comparison and regularity. We then derive confinement, contraction, semiconvexity, and Lipschitz estimates that are uniform in the length of the time interval. These uniform estimates are essential: they ensure that the gradient of the value function generates a forward drift belonging to the class studied in Section~3, independently of the horizon.

\subsection{Well-posedness of BSHJB Equations in Weighted Sobolev Spaces}

We first address finite-horizon well-posedness. The bounded-cost case is treated directly using the linear BSPDE theory and a fixed-point argument. Polynomially growing costs are then obtained by monotone truncation. Comparison, semiconcavity, and weighted energy estimates provide bounds independent of the truncation level, while the mild representation identifies the limit and recovers the spatial regularity required in the definition of a strong solution.


\begin{defn}
\label{defn:strong_solution_BSHJB}
Let \(t_0<T\). Let
\(
f:[t_0,T]\times\R^d\times\Omega\to\R
\),
\(
g:\R^d\times\Omega\to\R
\)
be such that \(f\) is \(\mathbb F\)-progressively measurable and \(g\) is
\(\mathcal F_T\)-measurable, both taking values in \(L^2_{loc}(\R^d)\). A pair \((u,v)\) is called a strong solution to
the following equation,
\be\label{eq. BSHJB}
\left\{
\begin{array}{ll}
d u_t = \left( - (1 + \cwn) \Delta u_t + \tfrac 12 |\nabla u_t|^2 - f_t - 2 \cwn \div (v_t) \right) dt + \sqrt{2\cwn} v_t \cdot d W_t &, \text{ in }  (t_0, T)\times \R^d \times \Omega, \\
u_T = g  &, \text{ on } \R^d \times \Omega,
\end{array}
\right.
\ee
if the following conditions hold.
\begin{enumerate}
  \item \(u\) is an \(\mathbb F\)-adapted process with paths in
        \[
        C\bigl([t_0,T];L^2_{loc}(\R^d)\bigr)
        \cap
        L^2\bigl([t_0,T];H^2_{loc}(\R^d)\bigr)
        \qquad\text{a.s.}
        \]
        and \(v\) is an \(\mathbb F\)-progressively measurable process with paths in
        \[
        L^2\bigl([t_0,T];H^1_{loc}(\R^d;\R^d)\bigr)
        \qquad\text{a.s.}
        \]
  \item For every \(R>0\), one has
        \[
        \sup_{t_0\le t\le T}\|u_t\|_{L^2(B_R)}^2
        +
        \int_{t_0}^T
        \left(
        \|u_t\|_{H^2(B_R)}^2
        +
        \|v_t\|_{H^1(B_R)}^2
        \right)\,dt
        <\infty
        \qquad\text{a.s.}
        \]
  \item For every \(t\in[t_0,T]\), with probability one, one has
        \begin{align*}
        u_t(x)
        =\,
        g(x)
        +
        \int_t^T
        \bigg(
        -(1+\cwn)\Delta u_s(x)
        &
        +
        \frac12|\nabla u_s(x)|^2
        -
        f_s(x)
        \\
        -
        2\cwn\div(v_s)(x)
        \bigg)\,ds
        &
        +
        \sqrt{2\cwn}
        \int_t^T v_s(x)\cdot dW_s, \qquad \text{for a.e. \(x\in\R^d\).}
        \end{align*}
\end{enumerate}
\end{defn}

\begin{lem}\label{lem: existence and uniqueness of BSHJB with bounded costs}
Let \(t_0<T\). Let
\(
f:[t_0,T]\times\R^d\times\Omega\to\R
\),
\(
g:\R^d\times\Omega\to\R
\)
be such that \(f\) is \(\mathbb F\)-progressively measurable and \(g\) is
\(\mathcal F_T\)-measurable. Assume that \(f\) takes values in
\(C([t_0,T]\times\R^d)\) almost surely, and that \(g\) takes values in
\(C(\R^d)\) almost surely. Moreover, assume that there exist constant $K_0>0$, $k_0\in\N$, and $\alpha\in(0,1)$ such that,
\begin{equation}\label{es: assumptions on f and g}
\esssup \sup_{t \in [t_0,T]} \left( \normxxxHw{}{f_t} + \normU{(\nabla^2 f_t)_+}{L^\infty} \right) + \esssup \left( \normxxxHw{}{g} + \normU{(\nabla^2 g)_+}{L^\infty} + \normxxHw{k_0}{2,\alpha}{g} \right) \leq K_0.
\end{equation}
Then there exists a unique strong solution $(u,v)$ of equation \eqref{eq. BSHJB} such that 
\begin{equation}\label{es. BSHJB_bounded_a-priori}
\esssup \left( \sup_{t_0\leq t\leq T}\normxxxHw{}{u_t} + \sup_{t_0\leq t\leq T}
\normU{(\nabla^2 u_t)_+}{L^\infty} + \sup_{t_0\leq t\leq T}
\normxxHw{k_0}{2}{u_t} \right)
\leq K_T,
\end{equation}
where $K_T$ is deterministic and depends only on $|T-t_0|$ and the structural constants. The following mild representation for this strong solution also holds:
\begin{equation}\label{eq:mild_representation_BSHJB}
u_t(x) = \EPt{ \Gamma_{T-t} \ast \tau_{T,t} \sharp g - \int_{t}^T \Gamma_{s-t} \ast \tau_{s,t} \sharp (\tfrac{1}{2} |\nabla u_s|^2 - f_s ) } (x), \qquad \forall \, x \in\R^d.
\end{equation}
Moreover, the following comparison principle holds. Let $(f^1, g^1)$ and $(f^2, g^2)$ satisfy the same assumption \eqref{es: assumptions on f and g}, with the same structural constant $K_0$. Assume that 
\[
f^1\geq f^2
\qquad
\text{on }[t_0,T]\times\R^d,
\qquad
g^1\geq g^2
\qquad
\text{on }\R^d,
\qquad
\text{a.s.}
\]
Let $(u^1, v^1)$ and $(u^2, v^2)$ be the corresponding strong solutions to \eqref{eq. BSHJB}, with $(f,g)$ replaced by $(f^1,g^1)$ and by $(f^2,g^2)$ respectively. Then
\begin{equation*}
u^1 \geq u^2
\qquad
\text{on }[t_0,T]\times\R^d,
\qquad
\text{a.s.}
\end{equation*}
\end{lem}

\begin{proof}
We solve the bounded-cost equation by viewing the quadratic Hamiltonian as a perturbation of the linear BSPDE. A fixed-point argument gives existence on a short interval, and the comparison and gradient estimates allow the solution to be continued over the whole horizon. The mild representation follows from the corresponding representation for the linear equation.

Consider the following shifted system,
\begin{equation}\label{eq. BSHJB_shifted}
\left\{
\begin{array}{rll}
d \shif u_t & = ( - \Delta \shif u_t + \tfrac{1}{2} |\nabla \shif u_t|^2 - \shif f_t ) dt + d \shif M_t & \text{, in $(t_0,T) \times \R^d \times \Omega$,} \\
\shif u_T  & = \shif g_T & \text{, on $\R^d \times \Omega$.} 
\end{array}
\right.
\end{equation}
where 
\[
\shif f_t := \tau_{t, t_0} \sharp f_t, \qquad \shif g_T := \tau_{T, t_0} \sharp g.
\]
Note that the Hamiltonian in the HJB equation \eqref{eq. BSHJB_shifted} matches the conditions required in \cite[Theorem 3.1]{CSS22}. Hence, there exists a pair $(\shif u, \shif M)$ that is a solution of \eqref{eq. BSHJB_shifted} in the sense of \cite[Definition 3.1]{CSS22} such that with probability one and for a.e. $t\in [t_0,T]$,
\begin{equation}\label{eq. tmp_21}
\normU{\nabla \shif u_t}{L^\infty} \leq C_T,
\end{equation}
where $C_T$ only depends on $|T-t_0|$, $d$, and $K_0$. Hence, thanks to \cite[Lemma 3.1]{CSS22}, for any $\phi \in C_c^\infty(\R^d)$, we have that for all $0 \leq t \leq T$, there is,
\begin{align*}
\left< \shif u_t, \phi \right> & = \EPt{ \left< \shif g_T, \phi \ast \Gamma_{T-t} \right> - \int_t^T \left< \tfrac{1}{2} |\nabla \shif u_s|^2 - \shif f_s, \phi \ast \Gamma_{s-t} \right> ds } \\
& = \EPt{ \left< \Gamma_{T-t} \ast \shif g_T, \phi  \right> - \int_t^T \left< \Gamma_{s-t} \ast \left( \tfrac{1}{2} |\nabla \shif u_s|^2 - \shif f_s \right), \phi \right> ds }.
\end{align*}
Define function $\mathcal{U}:[t_0,T]\times\R^d \to \R$ as,
\begin{equation*}
\mathcal{U}_t(x) := \Gamma_{T-t} \ast \shif g_T (x) - \int_t^T \Gamma_{s-t} \ast \left( \tfrac{1}{2} |\nabla \shif u_s|^2 - \shif f_s \right) (x) ds.
\end{equation*}
By the estimate \eqref{eq. tmp_21} and the version of
\cite[Lemma 4.3.4]{CDLL} on the whole space, we obtain that
\(
(t,x,\omega)\longmapsto \EPt{\mathcal U_t(x)}
\)
admits a version taking values in
\(
C([t_0,T]\times \mathbb R^d;\mathbb R)
\)
almost surely. We now follow the approximation argument in the proof of
\cite[Lemma 4.3.4]{CDLL}. Let $\rho_\varepsilon$ be a standard mollifier on
$\mathbb R^d$ and let $\chi_R$ be a smooth truncation function. For fixed
$x\in \mathbb R^d$, using the identity above with $\phi$ as $y \mapsto \rho_{\varepsilon}(x-y)$, we obtain
\[
\begin{aligned}
\int_{\mathbb R^d} \shif u_t(y)\rho_\varepsilon(x-y)\,dy
=
\EPt{
\int_{\mathbb R^d}
\left[
\Gamma_{T-t}\ast \shif g_T
-
\int_t^T
\Gamma_{s-t}\ast
\left(
\tfrac12 |\nabla \shif u_s|^2-\shif f_s
\right)ds
\right](y)
\rho_\varepsilon(x-y)\,dy
}.
\end{aligned}
\]
Since the right-hand side is the spatial mollification of a continuous
function, we may let $\varepsilon\downarrow0$. Following
\cite[Lemma 4.3.4]{CDLL}, this yields a modification of $\shif u$ such that
\(
\shif u\in C([t_0,T]\times \mathbb R^d;\mathbb R)
\)
almost surely.
Moreover,
\begin{equation}\label{eq. tmp_22}
\esssup \sup_{t_0\leq t\leq T} \normU{\shif u_t}{BC}<\infty,
\end{equation}
and, for every $(t,x)\in [t_0,T]\times \mathbb R^d$,
\begin{equation*}
\shif u_t(x)
=
\EPt{
\left[
\Gamma_{T-t}\ast \shif g_T
-
\int_t^T
\Gamma_{s-t}\ast
\left(
\tfrac12 |\nabla \shif u_s|^2-\shif f_s
\right)ds
\right](x)
}.
\end{equation*}
Now, define $u_t$ by,
\begin{equation*}
u_t := \tau_{t_0,t} \sharp \shif u_t.
\end{equation*}
We can therefore rewrite the above mild representation as
\[
u_t(x)
=
\EPt{
\Gamma_{T-t}\ast\tau_{T,t}\sharp g
-
\int_t^T
\Gamma_{s-t}\ast\tau_{s,t}\sharp
\left(
\tfrac12|\nabla u_s|^2-f_s
\right)ds
}(x),
\qquad x\in\R^d.
\]
Set
\[
h_t:=f_t-\frac12|\nabla u_t|^2.
\]
By \eqref{eq. tmp_21} and the boundedness of \(f\), the process \(h\) is bounded. Hence, upon choosing \(\ell>d\), the assumptions of Lemma
\ref{lem:mild_representation_implies_weak_solution} are satisfied by \(g\) and \(h\). That lemma provides a progressively measurable process \(v\) such that \((u,v)\) is a weak solution of
\eqref{eq. BSHJB}.

We now verify the spatial regularity required in Definition
\ref{defn:strong_solution_BSHJB}. Fix \(0<\alpha_0<\alpha\). Since \(h\) is bounded, the weighted heat-kernel estimate
\[
\normxxHw{k_0}{0,\alpha_0}{\nabla\Gamma_r\ast\phi}
\leq
C r^{-\frac{1+\alpha_0}{2}}
\normxLinftyw{k_0}{\phi},
\qquad r>0,
\]
together with the pointwise conditional-expectation argument used in the proof of Lemma
\ref{lem:spatial_regularization_mild_representation}, yields
\[
\esssup\sup_{t_0\leq t\leq T}
\normxxHw{k_0}{0,\alpha_0}{\nabla u_t}
\leq C_T.
\]
Here the time singularity is integrable because \(\alpha_0<1\). Moreover, the boundedness and semiconcavity of \(f_t\), which follow from
\eqref{es: assumptions on f and g}, imply
\[
\esssup\sup_{t_0\leq t\leq T}
\normU{\nabla f_t}{L^\infty}
\leq C(K_0).
\]
Consequently,
\[
\esssup\sup_{t_0\leq t\leq T}
\normxxHw{k_0}{0,\alpha_0}{h_t}
\leq C_T.
\]
Applying the second part of Lemma
\ref{lem:spatial_regularization_mild_representation}, with \(m=0\) and \(\beta=0\), we obtain a version of \(u\) whose spatial derivatives up to order two are jointly continuous and such that
\[
\esssup\sup_{t_0\leq t\leq T}
\normxxHw{k_0}{2}{u_t}
\leq C_T.
\]

In particular, \(h\) possesses a weak spatial derivative given by
\[
\nabla h_t
=
\nabla f_t-\nabla^2u_t\,\nabla u_t.
\]
The preceding estimates show that, for \(\ell>2k_0+d\), \(g\), \(h\), and their first spatial derivatives satisfy the integrability assumption in first part of Lemma
\ref{lem:spatial_regularization_mild_representation}. Applying that result with \(m=1\) gives
\[
u\in
L^2\bigl(\Omega;C([t_0,T];H^1_{\mathrm{loc}}(\R^d))\bigr)
\cap
L^2\bigl(\Omega\times[t_0,T];H^2_{\mathrm{loc}}(\R^d)\bigr),
\]
and
\[
v\in
L^2\bigl(\Omega\times[t_0,T];
H^1_{\mathrm{loc}}(\R^d;\R^d)\bigr).
\]
The weak identity furnished by Lemma
\ref{lem:mild_representation_implies_weak_solution} therefore holds in
\(L^2_{\mathrm{loc}}(\R^d)\) and gives the integral identity required in Definition
\ref{defn:strong_solution_BSHJB}. Thus \((u,v)\) is a strong solution of
\eqref{eq. BSHJB}. Finally, \eqref{eq. tmp_22}, the semiconcavity estimate from
\cite[Theorem 3.1]{CSS22}, and the preceding weighted \(C^2\)-estimate give
\eqref{es. BSHJB_bounded_a-priori}.\\

We next prove uniqueness. Let \((u^1,v^1)\) and \((u^2,v^2)\) be two strong
solutions satisfying \eqref{es. BSHJB_bounded_a-priori}, and set
\[
(\bar u,\bar v):=(u^1-u^2,v^1-v^2),
\qquad
V_t:=\frac12\left(\nabla u_t^1+\nabla u_t^2\right).
\]
Then \((\bar u,\bar v)\) solves \eqref{eq.stochastic_fokker_planck_dual} with
terminal condition \(0\) and source term \(A\equiv0\). The boundedness and
semiconcavity in \eqref{es. BSHJB_bounded_a-priori} imply that \(V\) is bounded,
belongs to \(W^{1,\infty}_{\mathrm{loc}}(\R^d)\), and satisfies, for every
sufficiently large \(\ell\),
\[
\div V_t(x)
-
\ell\frac{V_t(x)\cdot x}{1+|x|^2}
\leq C_T.
\]
Lemma \ref{lem:polynomial_weighted_energy_uniqueness_BSPDE} therefore yields
\((\bar u,\bar v)=(0,0)\), proving uniqueness.\\

Finally, for the comparison principle, apply \cite[Theorem 3.2]{CSS22} to the
shifted Hamiltonians
\[
\shif H_t^i(x,p)
:=
\frac12|p|^2-\shif f_t^i(x),
\qquad i=1,2.
\]
Indeed, \(f^1\geq f^2\) implies \(\shif H^1\leq\shif H^2\), while
\(g^1\geq g^2\) implies \(\shif g^1\geq\shif g^2\). Hence
\(\shif u^1\geq\shif u^2\), and shifting back gives
\(u^1\geq u^2\) on \([t_0,T]\times\R^d\), almost surely.
\end{proof}

\begin{prop}\label{prop: existence and uniqueness of BSHJB with polynomial growth costs}
Let \(t_0<T\). Let
\(
f:[t_0,T]\times\R^d\times\Omega\to\R
\),
\(
g:\R^d\times\Omega\to\R
\)
be such that \(f\) is \(\mathbb F\)-progressively measurable and \(g\) is
\(\mathcal F_T\)-measurable. Assume that \(f\) takes values in
\(C([t_0,T]\times\R^d)\) almost surely, and that \(g\) takes values in
\(C(\R^d)\) almost surely. Moreover, assume that there exist positive constants \(C_0\), \(K_0\), $k_0 \in \N$, and $\alpha\in(0,1)$ such that, for every
\((t,x)\in[t_0,T]\times\R^d\), one has almost surely,
\begin{equation}\label{es:assumption_f_confining}
- C_0 \leq f_t (x) \leq C_0 \left< x \right>^2,
\qquad
\sup_{t_0\le t\le T} \normU{(\nabla^2 f_t)_+}{L^\infty}
\leq K_0,
\end{equation}
\begin{equation}\label{es:assumption_g_confining}
- C_0 \leq g (x) \leq C_0 \left< x \right>^2,
\qquad
\normU{(\nabla^2 g)_+}{L^\infty}
\leq K_0.
\end{equation}
and that,
\begin{equation*}
\normxxHw{k_0}{2, \alpha}{g} \leq K_0
\end{equation*}
Then there exists a unique strong solution \((u,v)\) to \eqref{eq. BSHJB}
satisfying the following a-priori estimate:
\begin{equation}\label{es. a-priori assumption for BSHJB}
\esssup
\left(
\sup_{t_0\leq t\leq T}\normxHw{2}{u_t} + \sup_{t_0\leq t\leq T}
\normU{(\nabla^2 u_t)_+}{L^\infty} + \sup_{t_0\leq t\leq T}
\normxxHw{k_0 \vee 3}{2}{u_t} 
\right)
< + \infty.
\end{equation}
with the representation \eqref{eq:mild_representation_BSHJB} holding.
Let \((f^1,g^1)\) and \((f^2,g^2)\) satisfy the same assumptions \eqref{es:assumption_f_confining}-\eqref{es:assumption_g_confining}, with the same structural constants. Assume that
\[
f^1 \geq f^2
\qquad
\text{on }[t_0,T]\times\R^d,
\qquad
g^1 \geq g^2
\qquad
\text{on }\R^d,
\qquad
\text{a.s. .}
\]
Let \((u^1,v^1)\) and \((u^2,v^2)\) be the corresponding strong solutions to
\eqref{eq. BSHJB}, with \((f,g)\) replaced by \((f^1,g^1)\) and by
\((f^2,g^2)\), respectively. Then
\[
u^1 \geq u^2
\qquad
\text{on }[t_0,T]\times\R^d,
\qquad
\text{a.s. .}
\]
Moreover, if there exist $k_0 \in \N$, $\alpha \in (0,1)$, and $K_0>0$ such that
\begin{equation}\label{es:extra_assumptions_on_f_g}
\esssup \left( \sup_{t_0 \leq t \leq T} \normxxHw{k_0}{2, \alpha}{f_t} + \normxxHw{k_0}{4, \alpha}{g} \right) \le K_0,  
\end{equation}
Then, for every sufficiently large \(\ell>0\), there exists a deterministic
constant \(K_{T,\ell}>0\), depending only on \(T-t_0\), \(\ell\), and the
structural constants, such that
\begin{equation}\label{es. a-priori bounds on the derivates solution of HJB}
\esssup\sup_{t_0\leq t\leq T}
\normxxHw{8\vee k_0}{4}{u_t}
+
\EP{\int_{t_0}^T
\sum_{|\gamma|\leq2}
\normxLt{-\ell}{D^\gamma v_t}^{2}\,dt}
\leq K_{T,\ell}.
\end{equation}
\end{prop}


\begin{proof}
We approximate the polynomially growing costs by bounded monotone truncations. The bounded-cost theory provides a sequence of strong solutions, while comparison and semiconcavity yield estimates independent of the truncation level. A weighted energy estimate gives convergence of the gradients and martingale terms. We then pass to the limit in the mild formula, identify the limiting gradient, and recover the required spatial regularity. Under the additional assumptions, differentiating the mild representation gives the fourth-order estimate.\\

\noindent \textbf{Step 1.}
Without loss of generality, assume
\(
\essinf \inf_t f_t \wedge g \ge 0.
\)
Define $f^N$ (and similarly for $g^N$) as follows,
\[
f^N := \phi_N \circ f,
\qquad 
\phi_N : \mathbb{R}^+ \to [0,N), 
\qquad 
\phi_N(r) := N(1 - e^{-r/N}), \quad r \ge 0.
\]
Note that,
\begin{align}\label{es. tmp_31}
|(\nabla^2 f^N(x))_+|
&= \left| \Big( \nabla^2 f(x) - \frac{1}{N} \nabla f(x) \otimes \nabla f(x) \Big)_+ e^{-f(x)/N} \right| \le \|(\nabla^2 f)_+\|_{L^\infty} . 
\end{align}
Let $u^N$ be the solution of equation \eqref{eq. BSHJB} given $f^N$ and $g^N$. Thanks to Lemma \ref{lem: existence and uniqueness of BSHJB with bounded costs}, we know that,
\begin{equation}\label{es. tmp_32}
u_t^N(x) = \EPt{ \Gamma_{T-t} \ast \tau_{T,t} \sharp g^N - \int_{t}^T \Gamma_{s-t} \ast \tau_{s,t} \sharp (\tfrac{1}{2} |\nabla u_s^N|^2 - f_s^N ) ds } (x), \qquad \forall \, x \in\R^d.
\end{equation}
By the comparison principle in Lemma \ref{lem: existence and uniqueness of BSHJB with bounded costs}, we derive that $\{u^N\}$ is a non-decreasing sequence. 
Then, consider the solution $\psi^N$ of the equation
\begin{equation}\label{eq:psiN}
\partial_t \psi_t^N = -(1+\cwn)\Delta \psi_t^N + \frac{1}{2} |\nabla \psi_t^N|^2 - N \big(1 - e^{-K_0\left<x\right>^2/N}\big), \qquad \psi_T^N := N \big(1 - e^{-K_0\left<x\right>^2/N}\big).
\end{equation}
Note that $(\psi^N, 0)$ is the solution of the equation \eqref{eq. BSHJB} with $f$ and $g$ therein both to be 
\[
x \mapsto N \big(1 - e^{-K_0\left<x\right>^2/N}\big).
\]
Therefore, by comparison principle in Lemma \ref{lem: existence and uniqueness of BSHJB with bounded costs}, we have that,
\(
\psi_t^N \ge u_t^N \geq 0.
\)
Finally, by letting $N$ to $+\infty$, we have that $\psi_t^N$ increases and converges to $\psi_t$ which is the viscosity solution of
\[
\partial_t \psi_t = -(1+\cwn)\Delta \psi_t + \frac{1}{2} |\nabla \psi_t|^2 - K_0\left<x\right>^2, \qquad \psi_T := K_0\left<x\right>^2,
\]
by the usual comparison principle for HJB equations. Hence,
\begin{equation}\label{es. tmp_41}
0 \leq u^N_t(x) \leq \psi^N_t(x) \leq \psi_t (x) \leq K_T \left< x \right>^2.
\end{equation}
where $K_T$ is a constant only depending on $\cwn$, $T-t_0$ and $K_0$, which is independent of the choice of $N$. 
\\

\noindent {\bf Step 2.}
We now prove several uniform a-priori bounds of $u^N$. Thanks to the same arguments as in \cite[Lemma 3.11]{CMY25} and the fact that the estimate \eqref{es. tmp_31} is uniform with $N$, we can first derive that
\[
(\nabla^2 u_t^N)_+ \leq K \cdot \operatorname{Id},
\]
where $K$ is in fact also uniform with time. Combining with inequality \eqref{es. tmp_41}, we hence derive that,
\[
|\nabla u_t^N(x)| \leq K_T \cdot \left< x \right>,
\]
and hence almost surely,
\[
\Delta u^N_t (x) \leq C_T, \qquad \frac{\nabla u^N_t(x) \cdot x}{1+|x|^2} \leq C_T,
\]
for almost every $(t,x)\in [t_0,T] \times \R^d$ where $C_T$ is a constant depending on $T$ independent of $N$. Now, consider the difference between $(u^N,v^N)$ and $(u^M,v^M)$. It is a weak solution of equation \eqref{eq.stochastic_fokker_planck_dual} with $V_t=(\nabla u^N_t+ \nabla u^M_t)/2$, $A_t = f^N_t - f^M_t$, and $g = g^N - g^M$. By Lemma \ref{lem:polynomial_weighted_energy_uniqueness_BSPDE}, by choosing $\ell > d$, we can derive that,
\begin{align*}
& \EP{ \sup_{t_0 \leq t \leq T} \normxLt{-\ell}{u_t^N - u_t^M}^2 + \int_{t_0}^T \left( \normxLt{-\ell}{\nabla u_t^N - \nabla u_t^M}^2 + \cwn \normxLt{-\ell}{v_t^N- v_t^M}^2 \right) dt } \\
& \qquad \qquad \qquad \qquad \qquad \qquad \qquad \qquad \leq C \EP{\normxLt{-\ell}{g^N-g^M}^2 + \int_{t_0}^T \normxLt{-\ell}{f^N_t - f^M_t}^2 dt },
\end{align*}
where the right hand side indeed converge to 0 by Lebesgue's dominated convergence theorem and the a-priori bounds. Hence, up to considering a subsequence, under measure $\mathbb{P} \otimes \mathbf{Leb}([t_0,T]) \otimes \mathbf{Leb}(\R^d; \left< x \right>^{-\ell})$, we have that $\{(\nabla u^N, v^N)\}$ converges almost everywhere and in $L^2$ to $(\mathfrak{U}, v)$.
Moreover, thanks to the a-priori bounds on $\nabla u^N$, we know that,
\[
\normxLinftyw{1}{\mathfrak{U}_t} \leq K_T , \qquad \text{a.e.-$\mathbb{P} \otimes \mathbf{Leb}([t_0,T])$.}
\]\\

\noindent {\bf Step 3.} We now prove that $\mathfrak{U}$ is the space derivative of $u$ and that $u$ is a unique strong solution of \eqref{eq. BSHJB} under the a-priori assumption \eqref{es. a-priori assumption for BSHJB}. Note that we have equality \eqref{es. tmp_32} and that,
\begin{equation}\label{eq. tmp_112}
\nabla u^N_t(x) = \EPt{ \Gamma_{T-t} \ast \tau_{T,t} \sharp \nabla g^N - \int_{t}^T \nabla \Gamma_{s-t} \ast \tau_{s,t} \sharp (\tfrac{1}{2} |\nabla u^N_s|^2 - f^N_s ) ds } (x).
\end{equation}
Thanks to the convergence of $\nabla u^N$ to $\mathfrak{U}$ almost everywhere and in the $L^2$ sense under the measure $\mathbb{P} \otimes \mathbf{Leb}([t_0,T]) \otimes \mathbf{Leb}(\mathbb{R}^d; \Phi(-\nu))$ up to a subsequence, and the monotone convergence of $(u^N, f^N, g^N)$ to $(u, f, g)$ almost surely, we know, by applying the dominated convergence theorem pointwise in $x$, that
\begin{equation}\label{eq. tmp_121}
u_t(x) = \EPt{ \Gamma_{T-t} \ast \tau_{T,t} \sharp g - \int_{t}^T \Gamma_{s-t} \ast \tau_{s,t} \sharp (\tfrac{1}{2} |\mathfrak{U}_s|^2 - f_s ) ds } (x),
\end{equation}
and
\begin{equation}\label{eq. tmp_122}
\mathfrak{U}_t(x) = \EPt{ \Gamma_{T-t} \ast \tau_{T,t} \sharp \nabla g - \int_{t}^T \nabla \Gamma_{s-t} \ast \tau_{s,t} \sharp (\tfrac{1}{2} |\mathfrak{U}_s|^2 - f_s ) ds } (x),
\end{equation}
for almost every $(t,x)$ under the measure $\mathbb{P} \otimes \mathbf{Leb}([t_0,T]) \otimes \mathbf{Leb}(\mathbb{R}^d; \Phi(-\nu))$. Here, the conditional expectations and the time integrals are understood pointwise in $x$.
Indeed, thanks to the uniform bounds on $g^N$, $f^N$, $u^N$, and $\nabla u^N$, formula \eqref{eq. tmp_121} follows from the dominated convergence theorem. For proving \eqref{eq. tmp_122}, note that, for almost every $t \in [t_0,T]$, the left hand side of \eqref{eq. tmp_112} converges to the left hand side of \eqref{eq. tmp_122}. On the other hand, for any $\beta \in [0,1)$ and $\gamma \in [0,\beta)$, thanks to the property of the fundamental solution of the heat equation, we have
\begin{equation}\label{eq. tmp_13}
\normxxHw{k}{0,\beta}{\nabla \Gamma_t \ast \phi} \leq C_{k,d} \cdot t^{-\frac{1+\beta}{2}} \normxLinftyw{k}{\phi}, \qquad
\normxxHw{k}{2,\gamma}{\Gamma_t \ast \phi} \leq C_{k,d} \cdot t^{-\frac{2+\gamma-\beta}{2}} \normxxHw{k}{0,\beta}{\phi}.
\end{equation}
Hence, by fixing $x$ and using the first inequality of \eqref{eq. tmp_13} with $\beta=0$ in \eqref{eq. tmp_112}, the right hand side converges pointwise to the right hand side of \eqref{eq. tmp_122}.\\

Moreover, Lemma \ref{lem: continuity_volterra_singular_source}, applied pathwise to the integral term in \eqref{eq. tmp_122}, implies that the right hand side of \eqref{eq. tmp_122} admits a version in $C([t_0,T]\times\R^d;\R^d)$. Hence, thanks to \cite[Lemma 4.3.4]{CDLL}, which is proved for the torus but can be generalised to $\R^d$ without difficulty, $\mathfrak{U}$ has a continuous version. Since \eqref{eq. tmp_122} is the spatial derivative, in the distributional sense, of \eqref{eq. tmp_121}, we derive that $\mathfrak{U}$ is the spatial derivative of $u$, namely $\mathfrak{U}=\nabla u$. Hence, from now on, we drop the notation $\mathfrak{U}$ and write $\nabla u$.
Moreover, by using again the first inequality of \eqref{eq. tmp_13} with $\beta\in(0,1)$ in \eqref{eq. tmp_122}, together with Lemma \ref{lem: continuity_volterra_singular_source}, we derive that
\begin{equation*}
\normxxHw{2}{0,\beta}{\nabla u_t} \leq K_T, \qquad \text{a.s. .}
\end{equation*}
Finally, by using the second inequality of \eqref{eq. tmp_13} with $\gamma\in[0,\alpha)$ in \eqref{eq. tmp_121}, we derive that
\begin{equation*}
\normxxHw{3}{2}{u_t} \leq K_T, \qquad \text{a.s. .}
\end{equation*}
Moreover, as $\{u^N\}_{N\in\N}$ are uniformly $C_T$-semiconcave and $u$ is the monotone limit of $\{u^N\}_{N\in\N}$, we derive that, almost surely,
\begin{equation*}
\Delta u_t \leq C_T, \qquad \frac{\nabla u_t(x)\cdot x}{1+|x|^2} \leq C_T,
\end{equation*}
for almost every $(t,x)\in[t_0,T]\times\R^d$, where $C_T$ is independent of $N$. This gives the a-priori assumption \eqref{es. a-priori assumption for BSHJB}.
Now, the fact that $u$ is a strong solution of equation \eqref{eq. BSHJB} follows from Lemma \ref{lem:mild_representation_implies_weak_solution} by taking $h:=\tfrac12|\nabla u_t|^2-f_t$ and $\ell>d+4$. The uniqueness follows by considering any two strong solutions satisfying the a-priori assumption \eqref{es. a-priori assumption for BSHJB}. Indeed, let $(u^1,v^1)$ and $(u^2,v^2)$ be any two such strong solutions. Then $(\bar u,\bar v):=(u^1-u^2,v^1-v^2)$ satisfies equation \eqref{eq.stochastic_fokker_planck_dual} on $[t_0,T]$, with $V:=\tfrac12(\nabla u_t^1+\nabla u_t^2)$, $A\equiv0$, and $g\equiv0$. Thanks to the energy estimate in Lemma \ref{lem:polynomial_weighted_energy_uniqueness_BSPDE}, we derive that $(\bar u,\bar v)=0$, which proves uniqueness.
\\

\noindent {\bf Step 4.}
It remains to prove the bound up to order $4$ under the extra assumptions on $f$ and $g$. All the integrals below are first understood pointwise in $x$.
By \eqref{eq. tmp_121}, we have
\begin{equation*}
\partial_i u_t(x)
=
\EPt{
\Gamma_{T-t}\ast\tau_{T,t}\sharp\partial_i g
-
\int_t^T
\Gamma_{s-t}\ast\tau_{s,t}\sharp
\left(
\sum_{l=1}^d \partial_{il}^2u_s\cdot\partial_lu_s-\partial_i f_s
\right)
ds
}(x).
\end{equation*}
Hence, by using the second inequality in \eqref{eq. tmp_13}, together with Lemma \ref{lem: continuity_volterra_singular_source} for the continuity of the integral term, we derive that
\begin{equation*}
\normxxHw{6}{2,\alpha}{\partial_i u_t}\leq K_T,
\qquad
\text{a.s. .}
\end{equation*}
Finally, noting that
{\small
\begin{equation*}
\partial_{ij}^2u_t(x)
=
\EPt{
\Gamma_{T-t}\ast\tau_{T,t}\sharp\partial_{ij}^2g
-
\int_t^T
\Gamma_{s-t}\ast\tau_{s,t}\sharp
\left(
\sum_{l=1}^d
\left(
\partial_{ijl}^3u_s\cdot\partial_lu_s
+
\partial_{il}^2u_s\cdot\partial_{jl}^2u_s
\right)
-
\partial_{ij}^2f_s
\right)
ds
}(x),
\end{equation*}
}
we may differentiate the integral term twice in space pointwise. By the previous estimate and \eqref{es:extra_assumptions_on_f_g}, the resulting source satisfies the assumptions of Lemma \ref{lem: continuity_volterra_hessian_singular_source}. Therefore, using this lemma together with the second inequality in \eqref{eq. tmp_13}, we derive that
\begin{equation*}
\normxxHw{8\vee k_0}{2}{\partial_{ij}^2u_t}
\leq K_T,
\qquad
\text{a.s. .}
\end{equation*}

Finally, to obtain the estimate on the martingale term. Set
\[
h_t:=\frac12|\nabla u_t|^2-f_t.
\]
The preceding estimates, together with the assumed weak differentiability and
weighted integrability of \(f\) and \(g\), imply that, for every sufficiently
large \(\ell>0\) and all \(q>1\),
\[
\E\left[
\left(
\sum_{|\gamma|\leq2}
\normxLt{-\ell}{D^\gamma g}^{2}
+
\int_{t_0}^T
\sum_{|\gamma|\leq2}
\normxLt{-\ell}{D^\gamma h_t}^{2}\,dt
\right)^q
\right]
<\infty.
\]
Indeed,
\[
\partial_i h_t
=
\nabla u_t\cdot\nabla\partial_i u_t-\partial_i f_t,
\]
and all the terms on the right-hand side have the required weighted
integrability. Applying the first part of Lemma
\ref{lem:spatial_regularization_mild_representation} with \(m=2\) to the
mild representation of \(u\) concludes the proof.
\end{proof}

\subsection{Uniform A-priori Estimates of BSHJB Equation}

The estimates of the previous subsection may depend on the time horizon and are therefore not sufficient for the long-time analysis. We now propagate the structural confinement and contraction assumptions on the costs to the gradient of the solution with constants independent of the horizon. The confinement estimate is a one-point contact argument, whereas contraction is obtained by applying the same mechanism on the doubled space. A final semiconvexity estimate then yields a uniform global Lipschitz bound on the gradient.

\begin{thm}[Uniform confinement and linear growth of the gradient]
\label{thm:uniform_confinement_BSHJB}
Let \(t_0<T\). Assume that \(f\) and \(g\) satisfy \eqref{es:assumption_f_confining}, \eqref{es:assumption_g_confining}, and the higher-order spatial regularity condition \eqref{es:extra_assumptions_on_f_g}. Let \((u,v)\) be the strong solution of \eqref{eq. BSHJB} given by Proposition \ref{prop: existence and uniqueness of BSHJB with polynomial growth costs}. Moreover, assume that there exist constants \(\epsilon_0,\kappa_0,C_0>0\), independent of \(t_0\) and \(T\), such that, almost surely,
\begin{equation}
\label{ass:Cr_f_g}
\mathfrak{Cf}_{\epsilon_0,2\kappa_0^2}[\nabla f_t](x)\geq -C_0,
\qquad
\mathfrak{Cf}_{\epsilon_0,\kappa_0}[\nabla g](x)\geq -C_0,
\end{equation}
for every \(t\in[t_0,T]\) and \(x\in\R^d\), where the operator \(\mathfrak{Cf}\) is defined in Definition \ref{def:confinement-contraction-operators}. Then, after increasing \(C_0\) if necessary, one has almost surely
\begin{equation}
\label{es:uniform_confinement_of_u_new}
\left\langle x,\nabla u_t(x)\right\rangle
\geq
\frac{\kappa_0}{2}|x|^2-C_0,
\qquad
(t,x)\in[t_0,T]\times\R^d,
\end{equation}
and
\begin{equation}
\label{es:uniform_bound_of_Du_new}
\normxHw{1}{\nabla u_t}\leq C_0,
\qquad
t\in[t_0,T].
\end{equation}
\end{thm}

\begin{proof}
Throughout the proof, \(C_0\) may change from line to line, but remains independent of \(t_0\) and \(T\). Decreasing \(\epsilon_0\) if necessary, we may assume that \(\epsilon_0\leq 1/2\). By the monotonicity of \(\mathfrak{Cf}_{\epsilon,\kappa}\) with respect to \(\epsilon\), this does not weaken either assumption in \eqref{ass:Cr_f_g}. Define
\[
\Lambda^0[\phi](x):=\left\langle x,\nabla\phi(x)\right\rangle
\]
and set
\[
\eta_t(x):=\Lambda^0[u_t](x)-\frac{\epsilon_0}{2}|\nabla u_t(x)|^2.
\]
By the terminal condition and \eqref{ass:Cr_f_g},
\[
\eta_T(x)
=
\Lambda^0[g](x)-\frac{\epsilon_0}{2}|\nabla g(x)|^2
\geq
\frac{\kappa_0}{2}|x|^2-C_0.
\]

We first derive the equation satisfied by \(\eta\). By Proposition
\ref{prop: existence and uniqueness of BSHJB with polynomial growth costs}
and \eqref{es:extra_assumptions_on_f_g}, for every sufficiently large
\(\ell>0\),
\[
\E\int_{t_0}^T
\sum_{|\gamma|\leq2}
\normxLt{-\ell}{D^\gamma v_t}^{2}\,dt
<\infty.
\]
In particular,
\[
v\in
L^2\bigl(
\Omega\times[t_0,T];
H^2_{\mathrm{loc}}(\R^d;\R^d)
\bigr),
\]
and hence
\[
\partial_i v\in
L^2\bigl(
\Omega\times[t_0,T];
H^1_{\mathrm{loc}}(\R^d;\R^d)
\bigr),
\qquad
\div(\partial_i v)\in
L^2\bigl(
\Omega\times[t_0,T];
L^2_{\mathrm{loc}}(\R^d)
\bigr).
\]
Therefore, the spatial derivative of \eqref{eq. BSHJB} is well defined in
the sense of distributions. More precisely, for every
\(\eta\in C_c^\infty(\R^d)\), one may test the weak formulation of
\eqref{eq. BSHJB} against \(-\partial_i\eta\). Hence, in the weak sense of Definition \ref{defn:weak_sub_super_solution_BSPDE}, we have,
\[
d\partial_i u_t
=
\left(
-(1+\cwn)\Delta\partial_i u_t
+
\nabla u_t\cdot\nabla\partial_i u_t
-
\partial_i f_t
-
2\cwn\div(\partial_i v_t)
\right)dt
+
\sqrt{2\cwn}\,\partial_i v_t\cdot dW_t.
\]
Define the progressively measurable vector field
\[
\varsigma_t:=(x-\epsilon_0\nabla u_t)\cdot\nabla v_t,
\]
that is,
\[
\varsigma_t^k(x)
=
\sum_{i=1}^d
\bigl(x_i-\epsilon_0\partial_i u_t(x)\bigr)\partial_i v_t^k(x),
\qquad
k=1,\ldots,d.
\]
Then, by Lemma \ref{lem: weak ito}, one has in the weak sense of Definition \ref{defn:weak_sub_super_solution_BSPDE} that
\be\label{eq:eta_exact_corrected}
\begin{aligned}
d\eta_t
=
\bigg(
&-(1+\cwn)\Delta\eta_t
+\nabla u_t\cdot\nabla\eta_t
-|\nabla u_t|^2
-\Lambda^0[f_t]
+\epsilon_0\left\langle\nabla u_t,\nabla f_t\right\rangle
\\
&\quad
+2\cwn\div(v_t)
-2\cwn\epsilon_0\operatorname{tr}\big(\nabla^2u_t\,\nabla v_t\big)
-\cwn\epsilon_0|\nabla v_t|_{\mathrm{HS}}^2
\\
&\quad
+(1+\cwn)\left(
2\Delta u_t-\epsilon_0\operatorname{tr}\big((\nabla^2u_t)^2\big)
\right)
-2\cwn\div(\varsigma_t)
\bigg)dt
+
\sqrt{2\cwn}\,\varsigma_t\cdot dW_t.
\end{aligned}
\ee
Here
\[
|\nabla v_t|_{\mathrm{HS}}^2
=
\sum_{i,k=1}^d|\partial_i v_t^k|^2,
\qquad
\operatorname{tr}(\nabla^2u_t\,\nabla v_t)
=
\sum_{i,k=1}^d\partial_{ik}^2u_t\,\partial_i v_t^k.
\]
Indeed,
\[
-2\cwn(x-\epsilon_0\nabla u_t)\cdot\nabla\div(v_t)
=
-2\cwn\div(\varsigma_t)
+2\cwn\div(v_t)
-2\cwn\epsilon_0\operatorname{tr}(\nabla^2u_t\,\nabla v_t).
\]

We now estimate the right-hand side of \eqref{eq:eta_exact_corrected}. First,
\[
\nabla u_t\cdot\nabla\eta_t
\leq
\frac12|\nabla\eta_t|^2+\frac12|\nabla u_t|^2.
\]
Moreover,
\[
\epsilon_0\left\langle\nabla u_t,\nabla f_t\right\rangle
\leq
\frac14|\nabla u_t|^2+\epsilon_0^2|\nabla f_t|^2
\leq
\frac14|\nabla u_t|^2+\frac{\epsilon_0}{2}|\nabla f_t|^2.
\]
Using
\[
\mathfrak{Cf}_{\epsilon_0,2\kappa_0^2}[\nabla f_t](x)\geq -C_0,
\]
we obtain
\[
-\Lambda^0[f_t]
+\epsilon_0\left\langle\nabla u_t,\nabla f_t\right\rangle
\leq
-\kappa_0^2|x|^2+C_0+\frac14|\nabla u_t|^2.
\]
For every symmetric matrix \(A\) and every matrix \(B\), the quadratic expression
\[
(1+\cwn)\left(2\operatorname{tr}A-\epsilon_0|A|_{\mathrm{HS}}^2\right)
+2\cwn\operatorname{tr}B
-2\cwn\epsilon_0 A:B
-\cwn\epsilon_0|B|_{\mathrm{HS}}^2
\]
is bounded from above by a constant depending only on \(\epsilon_0,\cwn,d\). Indeed, its quadratic part is
\[
-\epsilon_0\left((1+\cwn)|A|_{\mathrm{HS}}^2+2\cwn A:B+\cwn|B|_{\mathrm{HS}}^2\right)
=
-\epsilon_0\left(|A|_{\mathrm{HS}}^2+\cwn|A+B|_{\mathrm{HS}}^2\right).
\]
Consequently,
\[
\begin{aligned}
&(1+\cwn)\left(2\Delta u_t-\epsilon_0\operatorname{tr}\big((\nabla^2u_t)^2\big)\right)
+2\cwn\div(v_t)
-2\cwn\epsilon_0\operatorname{tr}\big(\nabla^2u_t\,\nabla v_t\big)
-\cwn\epsilon_0|\nabla v_t|_{\mathrm{HS}}^2
\leq C_0.
\end{aligned}
\]
Combining the previous estimates gives
\begin{align}
d\eta_t
\leq
\bigg(
-(1+\cwn)\Delta\eta_t
+\frac12|\nabla\eta_t|^2
-\frac14|\nabla u_t|^2
-\kappa_0^2|x|^2
+C_0
-2\cwn\div(\varsigma_t)
\bigg)dt
+
\sqrt{2\cwn}\,\varsigma_t\cdot dW_t.
\label{eq:eta_super_solution_corrected}
\end{align}
Hence \((\eta,\sqrt{2\cwn}\varsigma)\) is a weak super-solution, in the sense of Definition \ref{defn:weak_sub_super_solution_BSPDE}, of
\[
dz_t
=
\left(
-\Delta z_t
+V_t\cdot\nabla z_t
+A_t
-\frac12\sum_{i=1}^d\left\langle\nabla^2z_tS^i,S^i\right\rangle
-\sum_{i=1}^dS^i\cdot\nabla\zeta_t^i
\right)dt
+
\zeta_t\cdot dW_t,
\]
with
\[
S^i=\sqrt{2\cwn}\,e_i,
\qquad
V_t=\frac12\nabla\eta_t,
\qquad
A_t=-\frac14|\nabla u_t|^2-\kappa_0^2|x|^2+C_0.
\]
Indeed,
\[
-\Delta\eta_t-\frac12\sum_{i=1}^d\left\langle\nabla^2\eta_tS^i,S^i\right\rangle
=-(1+\cwn)\Delta\eta_t,
\]
and
\[
-\sum_{i=1}^dS^i\cdot\nabla(\sqrt{2\cwn}\varsigma_t^i)
=-2\cwn\div(\varsigma_t).
\]
The regularity assumptions required in Lemma \ref{lem: stochastic contact lemma} follow from Proposition \ref{prop: existence and uniqueness of BSHJB with polynomial growth costs} and \eqref{es:extra_assumptions_on_f_g}.
Set
\[
\psi_1(x):=\frac{\kappa_0}{2}|x|^2.
\]
We prove that
\[
\eta_t(x)-\psi_1(x)\geq -C_0
\]
uniformly in \((t,x)\). The finite-horizon estimates from Proposition \ref{prop: existence and uniqueness of BSHJB with polynomial growth costs} give a deterministic constant \(C_T<\infty\) such that
\begin{equation}\label{eq:eta_finite_horizon_growth}
|\eta_t(x)-\psi_1(x)|
\leq
C_T\langle x\rangle^2,
\qquad
(t,x)\in[t_0,T]\times\R^d,
\quad\text{a.s.}
\end{equation}
Fix \(m\geq2\), set
\[
\Theta(x):=\langle x\rangle^{2m},
\]
and, for \(\delta\in(0,1)\) and \(\lambda>0\), define
\[
F_\delta(t,x)
:=
\eta_t(x)-\psi_1(x)
+
\delta e^{\lambda(T-t)}\Theta(x),
\qquad
Y_t^\delta
:=
\inf_{x\in\R^d}F_\delta(t,x).
\]
Since \(e^{\lambda(T-t)}\geq1\), \eqref{eq:eta_finite_horizon_growth} gives
\[
F_\delta(t,x)
\geq
-C_T\langle x\rangle^2+\delta\langle x\rangle^{2m},
\]
which tends to \(+\infty\) as \(|x|\to\infty\), uniformly in \(t\in[t_0,T]\). Thus the spatial minimum is attained for every \(t\). The joint continuity and uniform coercivity of \(F_\delta\) imply that \(Y^\delta\) is continuous, while
\[
Y_t^\delta=\inf_{q\in\mathbb Q^d}F_\delta(t,q)
\]
shows that \(Y^\delta\) is adapted. Moreover, Young's inequality and evaluation at \(x=0\) give a deterministic constant \(C_{\delta,T,\lambda}<\infty\) such that
\[
-C_{\delta,T,\lambda}
\leq
Y_t^\delta
\leq
C_{\delta,T,\lambda},
\qquad
t\in[t_0,T],
\quad\text{a.s.}
\]
In particular,
\[
\E\left[\sup_{t_0\leq t\leq T}|Y_t^\delta|\right]<\infty.
\]

By the terminal condition and \eqref{ass:Cr_f_g},
\[
F_\delta(T,x)
=
\eta_T(x)-\psi_1(x)+\delta\Theta(x)
\geq
-C_0+\delta\Theta(x),
\]
and hence
\begin{equation}\label{eq:Y_delta_terminal_bound}
Y_T^\delta\geq -C_0.
\end{equation}

Let
\(
D:=\bigl(\mathbb Q\cap(t_0,T)\bigr)\cup\{t_0,T\}.
\)
Fix \(r\in D\), and let \(\tau=\tau_r^*\in\mathcal T_{r,T}\) be the optimal stopping time supplied by Lemma \ref{lem:lower_snell_minimum_principle} for the process \(Y^\delta\). In particular,
\begin{equation}\label{eq:Y_delta_dynamic_contact}
Y_\tau^\delta
=
\operatorname*{ess\,inf}_{\theta\in\mathcal T_{\tau,T}}
\E\left[Y_\theta^\delta\mid\mathcal F_\tau\right]
\qquad\text{a.s.}
\end{equation}
The measurable selection theorem gives an \(\mathcal F_\tau\)-measurable minimizer \(\xi\) such that
\[
F_\delta(\tau,\xi)=Y_\tau^\delta.
\]
By minimality and \eqref{eq:eta_finite_horizon_growth},
\[
\delta e^{\lambda(T-\tau)}\bigl(\Theta(\xi)-1\bigr)
\leq
\bigl(\eta_\tau(0)-\psi_1(0)\bigr)
-
\bigl(\eta_\tau(\xi)-\psi_1(\xi)\bigr)
\leq
2C_T\langle\xi\rangle^2.
\]
For \(m\geq2\),
\[
\frac{\Theta(x)-1}{\langle x\rangle^2}
=
\frac{(1+|x|^2)^m-1}{1+|x|^2}
\geq
|x|^2\langle x\rangle^{2m-4}.
\]
Therefore
\begin{equation}\label{eq:eta_penalized_minimizer_bound}
\delta e^{\lambda(T-\tau)}|\xi|^2\langle\xi\rangle^{2m-4}
\leq
2C_T.
\end{equation}
In particular, \(\xi\) is essentially bounded and hence has finite moments of all orders.
Set
\[
\phi_\delta(t,x):=\psi_1(x)-\delta e^{\lambda(T-t)}\Theta(x),
\]
so that \(F_\delta=\eta-\phi_\delta\). Recalling the definition of $\mathcal{A}_{\tau,T}:=\mathcal{A}_{\tau,T}(\R^d)$ in \eqref{def:AtauT}, for every \((\theta,\chi)\in\mathcal A_{\tau,T}\), one has
\[
Y_\theta^\delta\leq F_\delta(\theta,\chi).
\]
It follows from \eqref{eq:Y_delta_dynamic_contact} that
\[
\eta_\tau(\xi)-\phi_\delta(\tau,\xi)
=
Y_\tau^\delta
\leq
\E\left[Y_\theta^\delta\mid\mathcal F_\tau\right]
\leq
\E\left[\eta_\theta(\chi)-\phi_\delta(\theta,\chi)\mid\mathcal F_\tau\right].
\]
Since \((\tau,\xi)\in\mathcal A_{\tau,T}\), we conclude that
\begin{equation}\label{eq:eta_joint_conditional_contact}
\eta_\tau(\xi)-\phi_\delta(\tau,\xi)
=
\operatorname*{ess\,inf}_{(\theta,\chi)\in\mathcal A_{\tau,T}}
\E\left[\eta_\theta(\chi)-\phi_\delta(\theta,\chi)\mid\mathcal F_\tau\right].
\end{equation}
Therefore, on \(\{\tau<T\}\), Lemma \ref{lem: stochastic contact lemma} gives
\begin{align}
0
\leq
-\partial_t\phi_\delta(\tau,\xi)
-(1+\cwn)\Delta\phi_\delta(\tau,\xi)
+\frac12|\nabla\phi_\delta(\tau,\xi)|^2
-\frac14|\nabla u_\tau(\xi)|^2
-\kappa_0^2|\xi|^2
+C_0.
\label{eq:eta_contact_with_penalty}
\end{align}

Since
\[
\phi_\delta(t,x)=\psi_1(x)-\delta e^{\lambda(T-t)}\Theta(x),
\]
we have
\[
-\partial_t\phi_\delta
=
-\lambda\delta e^{\lambda(T-t)}\Theta,
\]
\[
-(1+\cwn)\Delta\phi_\delta
=
-(1+\cwn)\Delta\psi_1
+
(1+\cwn)\delta e^{\lambda(T-t)}\Delta\Theta,
\]
and
\[
\frac12|\nabla\phi_\delta|^2
=
\frac12|\nabla\psi_1|^2
-
\delta e^{\lambda(T-t)}\nabla\psi_1\cdot\nabla\Theta
+
\frac{\delta^2}{2}e^{2\lambda(T-t)}|\nabla\Theta|^2.
\]
Thus \eqref{eq:eta_contact_with_penalty} becomes
\begin{align}
0
\leq&
-(1+\cwn)\Delta\psi_1(\xi)
+\frac12|\nabla\psi_1(\xi)|^2
-\frac14|\nabla u_\tau(\xi)|^2
-\kappa_0^2|\xi|^2
+C_0
+R_\delta(\tau,\xi),
\label{eq:contact_after_R_delta}
\end{align}
where
\begin{align}
R_\delta(t,x)
:=
&\delta e^{\lambda(T-t)}
\left(
-\lambda\Theta
+
(1+\cwn)\Delta\Theta
-
\nabla\psi_1\cdot\nabla\Theta
\right)
+
\frac{\delta^2}{2}e^{2\lambda(T-t)}|\nabla\Theta|^2.
\label{eq:R_delta_def}
\end{align}
Since \(\Theta(x)=\langle x\rangle^{2m}\), there exists \(C_m>0\) such that
\[
|\nabla\Theta(x)|
\leq
C_m\langle x\rangle^{2m-1},
\qquad
|\Delta\Theta(x)|
\leq
C_m\langle x\rangle^{2m-2}.
\]
Moreover,
\[
\nabla\psi_1(x)\cdot\nabla\Theta(x)
=
\kappa_0x\cdot\nabla\Theta(x)
\geq0,
\]
and hence
\[
(1+\cwn)\Delta\Theta
-
\nabla\psi_1\cdot\nabla\Theta
\leq
C_m\Theta.
\]
Using
\[
|\nabla\Theta(x)|^2
=
4m^2|x|^2\langle x\rangle^{4m-4}
=
4m^2\Theta(x)|x|^2\langle x\rangle^{2m-4}
\]
and \eqref{eq:eta_penalized_minimizer_bound}, we obtain
\[
\frac{\delta^2}{2}e^{2\lambda(T-\tau)}|\nabla\Theta(\xi)|^2
\leq
C_mC_T\delta e^{\lambda(T-\tau)}\Theta(\xi).
\]
It follows that
\[
R_\delta(\tau,\xi)
\leq
\delta e^{\lambda(T-\tau)}\Theta(\xi)
\left(-\lambda+C_m+C_mC_T\right).
\]
Choose \(\lambda\geq2C_m(1+C_T)\), independently of \(\delta\) and \(r\). Then
\[
R_\delta(\tau,\xi)\leq0.
\]
Since
\[
\Delta\psi_1=\kappa_0d,
\qquad
|\nabla\psi_1(x)|^2=\kappa_0^2|x|^2,
\]
\eqref{eq:contact_after_R_delta} gives, after increasing \(C_0\),
\[
\frac{\kappa_0^2}{2}|\xi|^2
+
\frac14|\nabla u_\tau(\xi)|^2
\leq
C_0
\qquad\text{on }\{\tau<T\}.
\]
At the contact point,
\[
Y_\tau^\delta
=
\left\langle\xi,\nabla u_\tau(\xi)\right\rangle
-
\frac{\epsilon_0}{2}|\nabla u_\tau(\xi)|^2
-
\frac{\kappa_0}{2}|\xi|^2
+
\delta e^{\lambda(T-\tau)}\Theta(\xi).
\]
Consequently,
\[
\begin{aligned}
Y_\tau^\delta
&\geq
-|\xi|\,|\nabla u_\tau(\xi)|
-\frac{\epsilon_0}{2}|\nabla u_\tau(\xi)|^2
-\frac{\kappa_0}{2}|\xi|^2
\geq
-C_0
\end{aligned}
\]
on \(\{\tau<T\}\).
Since \(r\in D\) was arbitrary, we have proved
\[
Y_{\tau_r^*}^\delta\geq -C_0
\qquad
\text{on }\{\tau_r^*<T\}
\]
for every \(r\in D\). Together with \eqref{eq:Y_delta_terminal_bound}, Lemma \ref{lem:lower_snell_minimum_principle} yields
\[
\P\left(
Y_t^\delta\geq -C_0
\text{ for every }t\in[t_0,T]
\right)
=1.
\]
Therefore, outside one null set,
\[
\eta_t(x)-\psi_1(x)+\delta e^{\lambda(T-t)}\Theta(x)
\geq
-C_0
\]
for every \((t,x)\in[t_0,T]\times\R^d\). Apply this conclusion to the countable sequence \(\delta_j=1/j\) and let \(j\to\infty\). We obtain, outside one null set,
\[
\left\langle x,\nabla u_t(x)\right\rangle
-
\frac{\epsilon_0}{2}|\nabla u_t(x)|^2
\geq
\frac{\kappa_0}{2}|x|^2-C_0
\]
for every \((t,x)\in[t_0,T]\times\R^d\). Dropping the non-positive term gives
\[
\left\langle x,\nabla u_t(x)\right\rangle
\geq
\frac{\kappa_0}{2}|x|^2-C_0,
\]
which proves \eqref{es:uniform_confinement_of_u_new}.
Finally,
\[
\frac{\epsilon_0}{2}|\nabla u_t(x)|^2
\leq
|x|\,|\nabla u_t(x)|+C_0
\leq
\frac{\epsilon_0}{4}|\nabla u_t(x)|^2
+
\frac{1}{\epsilon_0}|x|^2
+
C_0.
\]
It follows that
\[
|\nabla u_t(x)|\leq C_0(1+|x|),
\]
uniformly in \(t\in[t_0,T]\), which proves \eqref{es:uniform_bound_of_Du_new}.
\end{proof}

\begin{thm}[Uniform contraction and linear difference bound]
\label{thm:uniform_contraction_BSHJB}
Let \(t_0<T\). Assume that \(f\) and \(g\) satisfy \eqref{es:assumption_f_confining} and \eqref{es:assumption_g_confining}. Let \((u,v)\) be the strong solution of
\eqref{eq. BSHJB} given by Proposition
\ref{prop: existence and uniqueness of BSHJB with polynomial growth costs}.
Moreover, assume that there exist \(\epsilon_0,\kappa_0,C_0>0\), independent of
\(t_0\) and \(T\), such that, almost surely,
\begin{equation}
\label{ass:Cf_f_g}
\mathfrak{Ct}_{\epsilon_0,2\kappa_0^2}[\nabla f_t](x,y)\geq -C_0,
\qquad
\mathfrak{Ct}_{\epsilon_0,\kappa_0}[\nabla g](x,y)\geq -C_0,
\end{equation}
for every \(t\in[t_0,T]\) and \(x,y\in\R^d\), where the operator $\mathfrak{Ct}$ is defined in Definition \ref{def:confinement-contraction-operators}. Then, after increasing \(C_0\)
if necessary, one has almost surely
\begin{equation}
\label{es:uniform_contraction_of_u_new}
\left\langle x-y,\nabla u_t(x)-\nabla u_t(y)\right\rangle
\geq
\frac{\kappa_0}{2}|x-y|^2-C_0,
\end{equation}
for every \(t\in[t_0,T]\) and \(x,y\in\R^d\). Moreover,
\begin{equation}
\label{es:uniform_difference_bound_of_Du_new}
|\nabla u_t(x)-\nabla u_t(y)|
\leq
C_0(1+|x-y|),
\end{equation}
for every \(t\in[t_0,T]\) and \(x,y\in\R^d\).
\end{thm}

\begin{proof}
We apply the confinement argument to the difference of the gradient at two spatial points. Equivalently, the problem is lifted to the doubled space, where the contraction functional plays the role of the one-point confinement functional. The structural assumption on the costs then prevents a negative contact and gives a bound uniform in time.\\

Throughout the proof, the constant \(C_0\) may change from line to line, but
it remains independent of \(t_0\) and \(T\). Decreasing \(\epsilon_0\) if
necessary, we may assume that
\[
\epsilon_0\leq \frac{1}{2}
\qquad\text{and}\qquad
\frac34-\frac{\kappa_0\epsilon_0}{2}\geq \frac12 .
\]
This reduction does not weaken the assumptions, since
\[
\mathfrak{Ct}_{\epsilon,\kappa}[\nabla f_t]
\geq
\mathfrak{Ct}_{\epsilon_0,\kappa}[\nabla f_t]
\qquad
\text{whenever }0<\epsilon\leq\epsilon_0.
\]
For \(\phi\in C^1(\R^d)\), define
\[
\Lambda[\phi](x,y)
:=
\left\langle x-y,\nabla\phi(x)-\nabla\phi(y)\right\rangle,
\]
\[
\Pi[\phi](x,y)
:=
\nabla\phi(x)-\nabla\phi(y),
\qquad
\Upsilon[\phi](x,y)
:=
\phi(x)+\phi(y).
\]
Set
\begin{equation*}
w_t(x,y)
:=
\Lambda[u_t](x,y)
-
\frac{\epsilon_0}{2}|\Pi[u_t](x,y)|^2 .
\end{equation*}
By the terminal condition and \eqref{ass:Cf_f_g}, one has
\[
w_T(x,y)
=
\Lambda[g](x,y)
-
\frac{\epsilon_0}{2}|\Pi[g](x,y)|^2
\geq
\frac{\kappa_0}{2}|x-y|^2-C_0 .
\]
We first derive the weak super-solution inequality satisfied by \(w\). For
\(i=1,\ldots,d\), set
\[
p_t^i(x,y)
:=
\partial_i u_t(x)-\partial_i u_t(y).
\]
Then
\[
\Pi[u_t](x,y)
=
\big(p_t^1(x,y),\ldots,p_t^d(x,y)\big).
\]
Differentiating \eqref{eq. BSHJB} in space and taking the difference between
the \(x\)-equation and the \(y\)-equation gives
\[
\begin{aligned}
dp_t^i
=
\big(
-(1+\cwn)\Delta_{x,y}p_t^i
&+
\nabla u_t(x)\cdot\nabla_x\partial_i u_t(x)
-
\nabla u_t(y)\cdot\nabla_y\partial_i u_t(y)\\
&
-
\Pi[\partial_i f_t]
-
2\cwn D\cdot\Pi[\partial_i v_t]
\big)dt
+
\sqrt{2\cwn}\,\Pi[\partial_i v_t]\cdot dW_t ,
\end{aligned}
\]
where
\[
D:=\nabla_x+\nabla_y,
\qquad
\Delta_{x,y}:=\Delta_x+\Delta_y .
\]
Define the progressively measurable vector field \(\varpi_t\) by
\[
\varpi_t^k(x,y)
:=
\left\langle
x-y,\nabla v_t^k(x)-\nabla v_t^k(y)
\right\rangle
-
\epsilon_0
\left\langle
\Pi[u_t](x,y),
\nabla v_t^k(x)-\nabla v_t^k(y)
\right\rangle ,
\]
for \(k=1,\ldots,d\). Equivalently,
\[
\varpi_t^k(x,y)
=
\left\langle
x-y-\epsilon_0\Pi[u_t](x,y),
\Pi[\nabla v_t^k](x,y)
\right\rangle .
\]
Then, by Lemma \ref{lem: weak ito}, one obtains in the weak sense that
\begin{align}
dw_t
\leq
\bigg(
&-\Delta_{x,y}w_t
+
\left\langle
\nabla_{x,y}\Upsilon[u_t],
\nabla_{x,y}w_t
\right\rangle
-
\kappa_0^2|x-y|^2
+
C_0
\nonumber\\
&\quad
-
\frac34|\Pi[u_t](x,y)|^2
-
\cwn D^2w_t
-
2\cwn D\cdot\varpi_t
\bigg)dt
+
\sqrt{2\cwn}\,\varpi_t\cdot dW_t .
\label{eq:w_super_solution_corrected}
\end{align}
Here
\[
D^2
:=
\sum_{i=1}^d(\partial_{x_i}+\partial_{y_i})^2,
\qquad
D\cdot\varpi_t
:=
\sum_{i=1}^d(\partial_{x_i}+\partial_{y_i})\varpi_t^i .
\]
Indeed, the deterministic second-order identities used above are
\[
\Delta_{x,y}\Lambda[u_t]
=
\Lambda[\Delta u_t]
+
2\Upsilon[\Delta u_t],
\]
and
\[
\Delta_{x,y}|\Pi[u_t]|^2
=
2\Pi[u_t]\cdot\Pi[\nabla\Delta u_t]
+
2\Upsilon\!\left[
\operatorname{tr}\big((\nabla^2u_t)^2\big)
\right].
\]
Moreover,
\[
\frac12\Lambda[|\nabla u_t|^2]
=
\left\langle
\nabla_{x,y}\Upsilon[u_t],
\nabla_{x,y}\Lambda[u_t]
\right\rangle
-
|\Pi[u_t]|^2 .
\]
The martingale part gives the quadratic variation term
\[
-\cwn\epsilon_0
\sum_{i,k=1}^d
|\partial_i v_t^k(x)-\partial_i v_t^k(y)|^2,
\]
and the common-noise drift terms reorganize as
\[
-\cwn D^2w_t
-
2\cwn D\cdot\varpi_t
-
\cwn\epsilon_0
\left|
\Pi[\nabla v_t](x,y)+\Pi[\nabla^2u_t](x,y)
\right|_{\mathrm{HS}}^2 ,
\]
where the last term is non-positive and can therefore be discarded. Finally, by Young's inequality and \eqref{ass:Cf_f_g},
\[
-\Lambda[f_t]
+
\epsilon_0
\left\langle
\Pi[u_t],
\Pi[f_t]
\right\rangle
-
|\Pi[u_t]|^2
\leq
-\kappa_0^2|x-y|^2
+
C_0
-
\frac34|\Pi[u_t]|^2 .
\]
The remaining term
\[
\Upsilon\!\left[
2\Delta u_t
-
\epsilon_0\operatorname{tr}\big((\nabla^2u_t)^2\big)
\right]
\]
is bounded above by a constant depending only on \(\epsilon_0\) and \(d\), since
for every symmetric matrix \(A\),
\[
2\operatorname{tr}A-\epsilon_0|A|_{\mathrm{HS}}^2
\leq C_{\epsilon_0,d}.
\]
This proves \eqref{eq:w_super_solution_corrected}. Thus \((w,\sqrt{2\cwn}\varpi)\) is a weak super-solution, in the sense of
Definition \ref{defn:weak_sub_super_solution_BSPDE}, on \(\R^{2d}\), with
\[
S^i=\sqrt{2\cwn}(e_i,e_i),
\qquad i=1,\ldots,d,
\]
\[
V_t(x,y)=\nabla_{x,y}\Upsilon[u_t](x,y)
=
\big(\nabla u_t(x),\nabla u_t(y)\big),
\]
and
\[
A_t(x,y)
=
-\kappa_0^2|x-y|^2
+
C_0
-
\frac34|\Pi[u_t](x,y)|^2 .
\]
Indeed,
\[
-\Delta_{x,y}w_t
-
\frac12\sum_{i=1}^d
\left\langle
\nabla_{x,y}^2w_t S^i,S^i
\right\rangle
=
-\Delta_{x,y}w_t-\cwn D^2w_t,
\]
and
\[
-\sum_{i=1}^d
S^i\cdot\nabla_{x,y}
\big(\sqrt{2\cwn}\varpi_t^i\big)
=
-2\cwn D\cdot\varpi_t .
\]
The regularity assumptions required in Lemma
\ref{lem: stochastic contact lemma} follow from Proposition
\ref{prop: existence and uniqueness of BSHJB with polynomial growth costs}
and the additional regularity assumptions on \(f\) and \(g\). We now prove the lower bound on \(w\). Set
\[
\psi_2(x,y):=\frac{\kappa_0}{2}|x-y|^2 .
\]
We shall prove that
\[
w_t(x,y)-\psi_2(x,y)\geq -C_0
\]
uniformly in \((t,x,y)\). Fix \(m\geq2\), to be chosen large enough, and define
\[
\Theta(x,y):=\langle x\rangle^{2m}+\langle y\rangle^{2m}.
\]
For \(\delta\in(0,1)\) and \(\lambda>0\), set
\[
F_\delta(t,x,y)
:=
w_t(x,y)-\psi_2(x,y)
+
\delta e^{\lambda(T-t)}\Theta(x,y).
\]
Since \(w\) has at most polynomial growth, choosing \(m\) sufficiently large
implies that
\[
F_\delta(t,x,y)\to+\infty
\qquad\text{as } |x|+|y|\to+\infty,
\]
locally uniformly in \(t\in[t_0,T]\). Hence, for each \(t\), the spatial
infimum is attained. Define
\[
Y_t^\delta
:=
\inf_{x,y\in\R^d}F_\delta(t,x,y),
\qquad t\in[t_0,T].
\]

The process \(Y^\delta\) is adapted, since
\[
Y_t^\delta
=
\inf_{(x,y)\in\mathbb Q^{2d}}F_\delta(t,x,y),
\]
and it is continuous because \(F_\delta\) is continuous and confining in
\((x,y)\), locally uniformly in \(t\). Moreover, the polynomial growth bound
and Young's inequality give, for each fixed \(\delta>0\),
\[
\sup_{t_0\leq t\leq T}|Y_t^\delta|
\leq C_{\delta,T,\lambda}
\qquad\text{a.s.}
\]
In particular,
\[
\E\left[\sup_{t_0\leq t\leq T}|Y_t^\delta|\right]<\infty.
\]
The terminal condition gives
\[
w_T(x,y)-\psi_2(x,y)\geq-C_0,
\]
and hence
\[
F_\delta(T,x,y)
\geq
-C_0+\delta\Theta(x,y).
\]
Consequently,
\begin{equation}\label{eq:Y_delta_contraction_terminal}
Y_T^\delta\geq-C_0.
\end{equation}

Let
\(
D:=(\mathbb Q\cap(t_0,T))\cup\{t_0,T\}.
\)
Fix \(r\in D\). By Lemma
\ref{lem:lower_snell_minimum_principle}, there exists
\(\tau=\tau_r^*\in\mathcal T_{r,T}\) such that
\begin{equation}\label{eq:Y_delta_contraction_dynamic_contact}
Y_\tau^\delta
=
\operatorname*{ess\,inf}_{\theta\in\mathcal T_{\tau,T}}
\E\left[
Y_\theta^\delta\mid\mathcal F_\tau
\right]
\qquad\text{a.s.}
\end{equation}
Set
\(
\Omega_\tau:=\{\tau<T\}.
\)
Since the spatial minimum is attained, the measurable selection theorem gives
an \(\mathcal F_\tau\)-measurable random variable \((\xi,\zeta)\) such that
\begin{equation}\label{eq:F_delta_contraction_spatial_minimizer}
F_\delta(\tau,\xi,\zeta)
=
Y_\tau^\delta .
\end{equation}
The confining penalization implies that \((\xi,\zeta)\) has finite moments of
all orders. Indeed, since
\[
F_\delta(\tau,\xi,\zeta)
\leq
F_\delta(\tau,0,0),
\]
and since \(w-\psi_2\) has at most polynomial growth, there exist \(C_T>0\)
and \(q\in\N\) such that
\[
\delta e^{\lambda(T-\tau)}
\big(\langle\xi\rangle^{2m}+\langle\zeta\rangle^{2m}\big)
\leq
C_T
\big(\langle\xi\rangle^q+\langle\zeta\rangle^q\big)
+
C_T .
\]
Taking \(m\) so large that \(2m>q\), we obtain the required moment bounds.
Define
\[
\phi_\delta(t,x,y)
:=
\psi_2(x,y)
-
\delta e^{\lambda(T-t)}\Theta(x,y).
\]
Then \(F_\delta=w-\phi_\delta\). For every
\((\theta,\chi)\in\mathcal A_{\tau,T}(\R^{2d})\), writing
\(\chi=(\chi_1,\chi_2)\), one has
\[
Y_\theta^\delta
\leq
F_\delta(\theta,\chi_1,\chi_2).
\]
It follows from \eqref{eq:Y_delta_contraction_dynamic_contact} and
\eqref{eq:F_delta_contraction_spatial_minimizer} that
\begin{align*}
w_\tau(\xi,\zeta)-\phi_\delta(\tau,\xi,\zeta)
&=
Y_\tau^\delta
\leq
\E\left[
Y_\theta^\delta\mid\mathcal F_\tau
\right]
\leq
\E\left[
w_\theta(\chi_1,\chi_2)
-\phi_\delta(\theta,\chi_1,\chi_2)
\mid\mathcal F_\tau
\right].
\end{align*}
Since \((\tau,(\xi,\zeta))\in\mathcal A_{\tau,T}(\R^{2d})\), this yields
\[
w_\tau(\xi,\zeta)-\phi_\delta(\tau,\xi,\zeta)
=
\operatorname*{ess\,inf}_{(\theta,\chi)\in\mathcal A_{\tau,T}(\R^{2d})}
\E\left[
w_\theta(\chi)-\phi_\delta(\theta,\chi)
\mid\mathcal F_\tau
\right].
\]
We may therefore apply Lemma \ref{lem: stochastic contact lemma} to the weak
super-solution \(w\) with test function \(\phi_\delta\). On \(\Omega_\tau\), we
obtain
\begin{align}
0
\leq&
-\partial_t\phi_\delta(\tau,\xi,\zeta)
-\Delta_{x,y}\phi_\delta(\tau,\xi,\zeta)
-\cwn D^2\phi_\delta(\tau,\xi,\zeta)
\nonumber\\
&\quad
+
\left\langle
\nabla_{x,y}\Upsilon[u_\tau](\xi,\zeta),
\nabla_{x,y}\phi_\delta(\tau,\xi,\zeta)
\right\rangle
-\kappa_0^2|\xi-\zeta|^2
+
C_0
-
\frac34|\Pi[u_\tau](\xi,\zeta)|^2 .
\label{eq:contraction_contact_penalized}
\end{align}

We now compute the terms involving the penalization. Since
\[
\phi_\delta(t,x,y)
=
\psi_2(x,y)
-
\delta e^{\lambda(T-t)}\Theta(x,y),
\]
we have
\[
-\partial_t\phi_\delta
=
-\lambda\delta e^{\lambda(T-t)}\Theta,
\]
\[
-\Delta_{x,y}\phi_\delta
=
-\Delta_{x,y}\psi_2
+
\delta e^{\lambda(T-t)}\Delta_{x,y}\Theta,
\]
\[
-\cwn D^2\phi_\delta
=
-\cwn D^2\psi_2
+
\cwn\delta e^{\lambda(T-t)}D^2\Theta,
\]
and
\[
\left\langle
\nabla_{x,y}\Upsilon[u_t],
\nabla_{x,y}\phi_\delta
\right\rangle
=
\left\langle
\nabla_{x,y}\Upsilon[u_t],
\nabla_{x,y}\psi_2
\right\rangle
-
\delta e^{\lambda(T-t)}
\left\langle
\nabla_{x,y}\Upsilon[u_t],
\nabla_{x,y}\Theta
\right\rangle .
\]
Thus the total error produced by the penalization is
\begin{align}
R_\delta(t,x,y)
:=
\delta e^{\lambda(T-t)}
\bigg(
-\lambda\Theta
+
\Delta_{x,y}\Theta
+
\cwn D^2\Theta
-
\left\langle
\nabla_{x,y}\Upsilon[u_t],
\nabla_{x,y}\Theta
\right\rangle
\bigg).
\label{eq:R_delta_contraction}
\end{align}
Therefore \eqref{eq:contraction_contact_penalized} becomes
\begin{align}
0
\leq&
-\Delta_{x,y}\psi_2(\xi,\zeta)
-\cwn D^2\psi_2(\xi,\zeta)
+
\left\langle
\nabla_{x,y}\Upsilon[u_\tau](\xi,\zeta),
\nabla_{x,y}\psi_2(\xi,\zeta)
\right\rangle
\nonumber\\
&\quad
-\kappa_0^2|\xi-\zeta|^2
+
C_0
-
\frac34|\Pi[u_\tau](\xi,\zeta)|^2
+
R_\delta(\tau,\xi,\zeta).
\label{eq:contraction_contact_after_R}
\end{align}
We now show that \(R_\delta(\tau,\xi,\zeta)\leq0\) by choosing \(\lambda\)
large enough. Since
\[
\Theta(x,y)
=
\langle x\rangle^{2m}+\langle y\rangle^{2m},
\]
there exists \(C_m>0\) such that
\[
|\nabla_{x,y}\Theta(x,y)|
\leq
C_m\big(\langle x\rangle^{2m-1}+\langle y\rangle^{2m-1}\big),
\]
and
\[
|\Delta_{x,y}\Theta(x,y)|
+
|D^2\Theta(x,y)|
\leq
C_m\big(\langle x\rangle^{2m-2}+\langle y\rangle^{2m-2}\big)
\leq
C_m\Theta(x,y).
\]
Moreover, by Theorem \ref{thm:uniform_confinement_BSHJB}, applied after
possibly changing the constants, we have the uniform linear growth estimate
\[
|\nabla u_t(x)|\leq C_0\langle x\rangle,
\qquad
(t,x)\in[t_0,T]\times\R^d .
\]
Hence
\[
\left|
\left\langle
\nabla_{x,y}\Upsilon[u_t](x,y),
\nabla_{x,y}\Theta(x,y)
\right\rangle
\right|
\leq
C_m C_0
\big(\langle x\rangle^{2m}+\langle y\rangle^{2m}\big)
=
C_m C_0\Theta(x,y).
\]
Therefore, from \eqref{eq:R_delta_contraction},
\[
R_\delta(t,x,y)
\leq
\delta e^{\lambda(T-t)}
\Theta(x,y)
\left(
-\lambda+C_m(1+\cwn+C_0)
\right).
\]
By choosing
\(
\lambda\geq 2C_m(1+\cwn+C_0),
\)
we get
\[
R_\delta(t,x,y)\leq0
\]
for every \((t,x,y)\), and in particular
\[
R_\delta(\tau,\xi,\zeta)\leq0.
\]
We now use the explicit form of \(\psi_2\) and \eqref{eq:contraction_contact_after_R} thus gives
\begin{align}
0
\leq&
-2\kappa_0 d
+
\kappa_0\Lambda[u_\tau](\xi,\zeta)
-
\kappa_0^2|\xi-\zeta|^2
+
C_0
-
\frac34|\Pi[u_\tau](\xi,\zeta)|^2 .
\label{eq:contraction_contact_simplified}
\end{align}
At the contact point,
\[
Y_\tau^\delta
=
w_\tau(\xi,\zeta)
-
\psi_2(\xi,\zeta)
+
\delta e^{\lambda(T-\tau)}\Theta(\xi,\zeta),
\]
so
\[
w_\tau(\xi,\zeta)
=
\psi_2(\xi,\zeta)
+
Y_\tau^\delta
-
\delta e^{\lambda(T-\tau)}\Theta(\xi,\zeta).
\]
Since
\[
w_\tau
=
\Lambda[u_\tau]
-
\frac{\epsilon_0}{2}|\Pi[u_\tau]|^2,
\]
we have
\begin{align}
\Lambda[u_\tau](\xi,\zeta)
=
\psi_2(\xi,\zeta)
+
Y_\tau^\delta
-
\delta e^{\lambda(T-\tau)}\Theta(\xi,\zeta)
+
\frac{\epsilon_0}{2}
|\Pi[u_\tau](\xi,\zeta)|^2 .
\label{eq:Lambda_contact_contraction}
\end{align}
Substituting \eqref{eq:Lambda_contact_contraction} into
\eqref{eq:contraction_contact_simplified}, we obtain
\begin{align}
0
\leq
C_0
+
\kappa_0Y_\tau^\delta
-
\kappa_0\delta e^{\lambda(T-\tau)}
\Theta(\xi,\zeta)
-
\frac{\kappa_0^2}{2}|\xi-\zeta|^2
-
\left(
\frac34-\frac{\kappa_0\epsilon_0}{2}
\right)
|\Pi[u_\tau](\xi,\zeta)|^2 .
\end{align}
By our choice of \(\epsilon_0\),
\[
\frac34-\frac{\kappa_0\epsilon_0}{2}\geq\frac12.
\]
Therefore
\[
0
\leq
C_0+\kappa_0Y_\tau^\delta
-
\frac{\kappa_0^2}{2}|\xi-\zeta|^2
-
\frac12|\Pi[u_\tau](\xi,\zeta)|^2 .
\]
In particular,
\begin{equation}\label{eq:Y_delta_contraction_interior}
Y_\tau^\delta\geq-C_0
\qquad\text{on }\{\tau<T\}.
\end{equation}
Since \(r\in D\) was arbitrary, \eqref{eq:Y_delta_contraction_terminal} and
\eqref{eq:Y_delta_contraction_interior} allow us to apply Lemma
\ref{lem:lower_snell_minimum_principle}. We conclude that
\[
\P\left(
Y_t^\delta\geq-C_0
\text{ for every }t\in[t_0,T]
\right)=1.
\]
Hence, outside one null set,
\[
w_t(x,y)-\psi_2(x,y)
+
\delta e^{\lambda(T-t)}\Theta(x,y)
\geq
-C_0
\]
for every \((t,x,y)\in[t_0,T]\times\R^d\times\R^d\). Applying this conclusion
to the countable sequence \(\delta_j=1/j\), \(j\geq2\), and then letting
\(j\to\infty\), we obtain
\[
w_t(x,y)-\frac{\kappa_0}{2}|x-y|^2
\geq
-C_0
\]
simultaneously for every \(t\in[t_0,T]\) and \(x,y\in\R^d\), almost surely.
Equivalently,
\[
\Lambda[u_t](x,y)
-
\frac{\epsilon_0}{2}|\Pi[u_t](x,y)|^2
\geq
\frac{\kappa_0}{2}|x-y|^2-C_0.
\]
Since the second term on the left-hand side is non-positive, we get
\[
\Lambda[u_t](x,y)
\geq
\frac{\kappa_0}{2}|x-y|^2-C_0,
\]
that is,
\[
\left\langle
x-y,\nabla u_t(x)-\nabla u_t(y)
\right\rangle
\geq
\frac{\kappa_0}{2}|x-y|^2-C_0.
\]
This proves \eqref{es:uniform_contraction_of_u_new}. It remains to prove the linear difference bound. From
\[
\Lambda[u_t](x,y)
-
\frac{\epsilon_0}{2}|\Pi[u_t](x,y)|^2
\geq
\frac{\kappa_0}{2}|x-y|^2-C_0,
\]
we obtain
\[
\frac{\epsilon_0}{2}|\Pi[u_t](x,y)|^2
\leq
\Lambda[u_t](x,y)
-
\frac{\kappa_0}{2}|x-y|^2
+
C_0.
\]
Since
\[
\Lambda[u_t](x,y)
\leq
|x-y|\,|\Pi[u_t](x,y)|,
\]
we get
\[
\frac{\epsilon_0}{2}|\Pi[u_t](x,y)|^2
\leq
|x-y|\,|\Pi[u_t](x,y)|+C_0.
\]
Solving this quadratic inequality yields
\[
|\Pi[u_t](x,y)|
\leq
C_0(1+|x-y|),
\]
that is,
\[
|\nabla u_t(x)-\nabla u_t(y)|
\leq
C_0(1+|x-y|).
\]
This proves \eqref{es:uniform_difference_bound_of_Du_new}, and the proof is
complete.
\end{proof}

\begin{thm}[Uniform Lipschitz bound on the gradient]
\label{thm:uniform_semiconvexity_BSHJB}
Let \(t_0<T\). Assume that \(f\) and \(g\) satisfy \eqref{es:assumption_f_confining} and \eqref{es:assumption_g_confining}. Let \((u,v)\) be the strong solution of
\eqref{eq. BSHJB} given by Proposition
\ref{prop: existence and uniqueness of BSHJB with polynomial growth costs}.
Moreover, assume that there exist \(\epsilon_0,\kappa_0,C_0>0\), independent of
\(t_0\) and \(T\), such that, almost surely, with
\[
\mathcal Q_{\epsilon_0}[\phi](x,y)
:=
\left\langle x-y,\nabla\phi(x)-\nabla\phi(y)\right\rangle
-
\frac{\epsilon_0}{2}|\nabla\phi(x)-\nabla\phi(y)|^2
+
\frac{\epsilon_0}{4}\big(\Delta\phi(x)+\Delta\phi(y)\big),
\]
one has, almost surely,
\begin{equation}
\label{ass:Q_f_g_lower}
\mathcal Q_{\epsilon_0}[f_t](x,y)\geq -C_0,
\qquad
\mathcal Q_{\epsilon_0}[g](x,y)\geq -C_0,
\end{equation}
for every \(t\in[t_0,T]\) and \(x,y\in\R^d\). Assume moreover that \(u\) is uniformly
semi-concave, namely there exists \(C_{\mathrm{sc}}>0\), independent of
\(t_0\) and \(T\), such that
\begin{equation}
\label{ass:uniform_semiconcavity_u}
\nabla^2u_t(x)\leq C_{\mathrm{sc}} I_d,
\qquad
(t,x)\in[t_0,T]\times\R^d,
\qquad
\text{a.s.}
\end{equation}
Then, after increasing \(C_0\)
if necessary,
\begin{equation}
\label{es:uniform_hessian_bound_of_u_new}
\normU{\nabla^2u_t}{L^\infty}\leq C_0,
\qquad
t\in[t_0,T],
\qquad
\text{a.s.}
\end{equation}
Equivalently, \(\nabla u_t\) is uniformly Lipschitz in space.
\end{thm}

\begin{proof}
We first propagate a uniform lower bound on the Hessian by a second-order contact argument. Combined with the semiconcavity estimate already obtained in the well-posedness theory, this controls the full Hessian. Integrating the Hessian bound along line segments then gives the global Lipschitz estimate for the gradient.\\

We use the notation of the proof of Theorem
\ref{thm:uniform_contraction_BSHJB}. Define
\[
q_t(x,y)
:=
\Lambda[u_t](x,y)
-
\frac{\epsilon_0}{2}|\Pi[u_t](x,y)|^2
+
\frac{\epsilon_0}{4}\Upsilon[\Delta u_t](x,y).
\]
By assumption \eqref{ass:Q_f_g_lower},
\[
q_T(x,y)=\mathcal Q_{\epsilon_0}[g](x,y)\geq -C_0.
\]
We claim that \(q\) is bounded from below uniformly. To see this, first compute
the equation satisfied by \(q\). The equation for the first two terms is the
one derived in the proof of Theorem
\ref{thm:uniform_contraction_BSHJB}. Moreover, differentiating
\eqref{eq. BSHJB} twice and taking the trace gives, in the weak sense,
\[
d\Delta u_t
=
\big(
-(1+\cwn)\Delta(\Delta u_t)
+
\nabla u_t\cdot\nabla(\Delta u_t)
+
\operatorname{tr}((\nabla^2u_t)^2)
-
\Delta f_t
-
2\cwn\Delta\div(v_t)
\big)\,dt
+
\sqrt{2\cwn}\Delta v_t\cdot dW_t.
\]
Combining this identity with the inequality \eqref{eq:w_super_solution_corrected} for \(w_t\), and using again the
Itô chain-rule Lemma \ref{eq:weak_BSPDE_reference_square}, we find a
progressively measurable martingale coefficient \(\chi_t\) such that
\be\label{eq:q_super_solution}
\begin{aligned}
d q_t
\leq
\bigg(
-\Delta_{x,y}q_t
+&
\left\langle
\nabla_{x,y}\Upsilon[u_t],
\nabla_{x,y}q_t
\right\rangle
-
\mathcal Q_{\epsilon_0}[f_t]
+
\Upsilon\left[
2\Delta u_t
-
\frac{3\epsilon_0}{4}
\operatorname{tr}\big((\nabla^2u_t)^2\big)
\right]
\\
&\quad
-
\frac12|\Pi[u_t]|^2
-\cwn D^2q_t
-
2\cwn D\cdot\chi_t
\bigg)\,dt
+
\sqrt{2\cwn}\chi_t\cdot dW_t .
\end{aligned}
\ee
For every symmetric matrix \(A\),
\[
2\operatorname{tr}(A)
-
\frac{3\epsilon_0}{4}\operatorname{tr}(A^2)
\leq C_{\epsilon_0,d}.
\]
Hence, by \eqref{ass:Q_f_g_lower},
\[
d q_t
\leq
\bigg(
-\Delta_{x,y}q_t
+
\left\langle
\nabla_{x,y}\Upsilon[u_t],
\nabla_{x,y}q_t
\right\rangle
+
C_0
-
\frac12|\Pi[u_t]|^2
-
\cwn D^2q_t
-
2\cwn D\cdot\chi_t
\bigg)\,dt
+
\sqrt{2\cwn}\chi_t\cdot dW_t .
\]
Thus \(q\) is a weak super-solution of \eqref{eq:weak_BSPDE_reference} on
\(\R^{2d}\), with common-noise directions
\[
S^i=\sqrt{2\cwn}(e_i,e_i),
\qquad i=1,\ldots,d.
\]
We now apply the same strategy as before in Theorem \ref{thm:uniform_contraction_BSHJB}. Let
\[
\Theta(x,y):=\langle x\rangle^{2m}+\langle y\rangle^{2m},
\]
where \(m\) is larger than the polynomial-growth order of \(q\), and, for
\(\delta\in(0,1)\), define
\[
F_\delta(t,x,y)
:=
q_t(x,y)
+
\delta e^{\lambda(T-t)}\Theta(x,y),
\qquad
Y_t^\delta
:=
\inf_{x,y\in\R^d}F_\delta(t,x,y).
\]
As in the proof of Theorem \ref{thm:uniform_contraction_BSHJB}, the polynomial
growth of \(q\) and the coercive penalization imply that \(Y^\delta\) is a
continuous adapted process satisfying
\[
\E\left[\sup_{t_0\leq t\leq T}|Y_t^\delta|\right]<\infty.
\]
Moreover, the spatial infimum is attained, and an
\(\mathcal F_\tau\)-measurable spatial minimizer at any stopping time \(\tau\)
has finite moments of all orders. The terminal condition gives
\[
Y_T^\delta\geq-C_0.
\]

Let
\(
D:=(\mathbb Q\cap(t_0,T))\cup\{t_0,T\},
\)
fix \(r\in D\), and let \(\tau=\tau_r^*\in\mathcal T_{r,T}\) be the stopping
time supplied by Lemma \ref{lem:lower_snell_minimum_principle}. Then
\[
Y_\tau^\delta
=
\operatorname*{ess\,inf}_{\theta\in\mathcal T_{\tau,T}}
\E\left[
Y_\theta^\delta\mid\mathcal F_\tau
\right]
\qquad\text{a.s.}
\]
Let \((\xi,\zeta)\) be an \(\mathcal F_\tau\)-measurable spatial minimizer of
\(F_\delta(\tau,\cdot)\), and set
\[
\phi_\delta(t,x,y)
:=
-\delta e^{\lambda(T-t)}\Theta(x,y).
\]
Since \(F_\delta=q-\phi_\delta\), the conditional optimality of \(\tau\) and
the spatial minimality of \((\xi,\zeta)\) imply
\[
q_\tau(\xi,\zeta)-\phi_\delta(\tau,\xi,\zeta)
=
\operatorname*{ess\,inf}_{(\theta,\eta)\in\mathcal A_{\tau,T}(\R^{2d})}
\E\left[
q_\theta(\eta)-\phi_\delta(\theta,\eta)
\mid\mathcal F_\tau
\right].
\]
We may therefore apply Lemma \ref{lem: stochastic contact lemma} to the sharper
super-solution inequality \eqref{eq:q_super_solution}. On \(\{\tau<T\}\), it
gives
\begin{align}
0\leq&
R_\delta(\tau,\xi,\zeta)
-
\mathcal Q_{\epsilon_0}[f_\tau](\xi,\zeta)
\nonumber\\
&\quad
+
\sum_{z\in\{\xi,\zeta\}}
\left(
2\Delta u_\tau(z)
-
\frac{3\epsilon_0}{4}
|\nabla^2u_\tau(z)|_{\mathrm{HS}}^2
\right)
-
\frac12|\Pi[u_\tau](\xi,\zeta)|^2,
\label{eq:q_contact_hessian}
\end{align}
where \(R_\delta\) is the penalization error defined in
\eqref{eq:R_delta_contraction}. As in the proof of Theorem
\ref{thm:uniform_contraction_BSHJB}, the uniform linear growth of \(\nabla u\)
allows us to choose \(\lambda\), independently of \(\delta\), \(r\), \(t_0\),
and \(T\), such that
\[
R_\delta(t,x,y)\leq0
\]
everywhere. Hence, by \eqref{ass:Q_f_g_lower},
\[
0\leq
C_0
+
\sum_{z\in\{\xi,\zeta\}}
\left(
2\Delta u_\tau(z)
-
\frac{3\epsilon_0}{4}
|\nabla^2u_\tau(z)|_{\mathrm{HS}}^2
\right)
-
\frac12|\Pi[u_\tau](\xi,\zeta)|^2.
\]
Since, for every symmetric matrix \(A\),
\[
2\operatorname{tr}(A)
-
\frac{3\epsilon_0}{4}|A|_{\mathrm{HS}}^2
\leq
C_{\epsilon_0,d}
-
\frac{3\epsilon_0}{8}|A|_{\mathrm{HS}}^2,
\]
we obtain
\[
|\nabla^2u_\tau(\xi)|_{\mathrm{HS}}
+
|\nabla^2u_\tau(\zeta)|_{\mathrm{HS}}
+
|\Pi[u_\tau](\xi,\zeta)|
\leq C_0
\qquad\text{on }\{\tau<T\}.
\]
On the other hand, the stronger lower bound established in the proof of
Theorem \ref{thm:uniform_contraction_BSHJB} gives
\[
\Lambda[u_\tau](\xi,\zeta)
-
\frac{\epsilon_0}{2}|\Pi[u_\tau](\xi,\zeta)|^2
\geq
\frac{\kappa_0}{2}|\xi-\zeta|^2-C_0
\geq-C_0.
\]
Consequently,
\[
q_\tau(\xi,\zeta)
=
\Lambda[u_\tau](\xi,\zeta)
-
\frac{\epsilon_0}{2}|\Pi[u_\tau](\xi,\zeta)|^2
+
\frac{\epsilon_0}{4}
\big(\Delta u_\tau(\xi)+\Delta u_\tau(\zeta)\big)
\geq-C_0,
\]
and therefore
\[
Y_\tau^\delta
=
q_\tau(\xi,\zeta)
+
\delta e^{\lambda(T-\tau)}\Theta(\xi,\zeta)
\geq-C_0
\qquad\text{on }\{\tau<T\}.
\]

Since \(r\in D\) was arbitrary, Lemma
\ref{lem:lower_snell_minimum_principle}, together with the terminal estimate
\(Y_T^\delta\geq-C_0\), yields
\[
\P\left(
Y_t^\delta\geq-C_0
\text{ for every }t\in[t_0,T]
\right)=1.
\]
Thus
\[
q_t(x,y)
+
\delta e^{\lambda(T-t)}\Theta(x,y)
\geq-C_0
\]
for every \(t\in[t_0,T]\) and \(x,y\in\R^d\), almost surely. Applying this
conclusion to \(\delta_j=1/j\), \(j\geq2\), and letting \(j\to\infty\), we
obtain, on a single event of probability one,
\begin{equation}
\label{eq:q_lower_bound}
q_t(x,y)\geq -C_0,
\qquad
(t,x,y)\in[t_0,T]\times\R^d\times\R^d.
\end{equation}
Now set \(x=y\) in \eqref{eq:q_lower_bound}. Since
\[
\Lambda[u_t](x,x)=0,
\qquad
\Pi[u_t](x,x)=0,
\]
we get
\[
\frac{\epsilon_0}{2}\Delta u_t(x)\geq -C_0.
\]
Therefore
\begin{equation}
\label{eq:trace_lower_bound}
\Delta u_t(x)\geq -C_0.
\end{equation}
By the uniform semi-concavity assumption
\eqref{ass:uniform_semiconcavity_u}, all eigenvalues of \(\nabla^2u_t(x)\) are
bounded above by \(C_{\mathrm{sc}}\). Combining this with
\eqref{eq:trace_lower_bound}, the smallest eigenvalue satisfies
\[
\lambda_{\min}(\nabla^2u_t(x))
\geq
-C_0-(d-1)C_{\mathrm{sc}}.
\]
Hence
\[
-C_0 I_d
\leq
\nabla^2u_t(x)
\leq
C_{\mathrm{sc}} I_d,
\]
after increasing \(C_0\). This proves
\[
\normU{\nabla^2u_t}{L^\infty}\leq C_0,
\]
uniformly in \(t\in[t_0,T]\), and the proof is complete.
\end{proof}

\begin{rmk}\label{rmk:uniform_semiconcavity_from_costs}
The uniform semiconcavity assumption
\eqref{ass:uniform_semiconcavity_u} follows from the assumptions on the
positive parts of the Hessians of the costs. More precisely, assume that
there exists \(K>0\), independent of \(t_0\) and \(T\), such that
\[
\esssup\sup_{t_0\leq t\leq T}
\normU{(\nabla^2f_t)_+}{L^\infty}
+
\esssup\normU{(\nabla^2g)_+}{L^\infty}
\leq K.
\]
Then there exists \(C_{\mathrm{sc}}>0\), independent of \(t_0\) and \(T\),
such that
\[
\nabla^2u_t(x)\leq C_{\mathrm{sc}}I_d,
\qquad
(t,x)\in[t_0,T]\times\R^d,
\qquad\text{a.s.}
\]

Indeed, the proof of \cite[Lemma 3.11]{CMY25} applies without change to the
shifted equation \eqref{eq. BSHJB_shifted}. To recall the argument, fix
\(h\in\mathbb S^{d-1}\) and set
\[
z_t^h(x):=
\left\langle\nabla^2\shif u_t(x)h,h\right\rangle .
\]
Differentiating \eqref{eq. BSHJB_shifted} twice in the direction \(h\) gives
\[
dz_t^h
=
\left(
-\Delta z_t^h
+
\nabla\shif u_t\cdot\nabla z_t^h
+
|\nabla^2\shif u_t h|^2
-
\partial_{hh}^2\shif f_t
\right)dt
+
dN_t^h .
\]
Since
\[
|\nabla^2\shif u_t h|^2\geq |z_t^h|^2,
\qquad
\partial_{hh}^2\shif f_t\leq K,
\qquad
z_T^h\leq K,
\]
the same comparison argument as in \cite[Lemma 3.11]{CMY25}, with the
constant supersolution \(C_{\mathrm{sc}}:=1+K\), yields
\[
z_t^h(x)\leq C_{\mathrm{sc}}
\]
for every \(t\in[t_0,T]\) and \(x\in\R^d\), almost surely. The argument is
unchanged on \(\R^d\): the finite-horizon estimates of Proposition
\ref{prop: existence and uniqueness of BSHJB with polynomial growth costs}
place \(z^h\) in the class in which the comparison principle applies, and no
compactness of the state space is used in this step. Finally, the random
translation relating \(\shif u\) and \(u\) preserves Hessians and their
eigenvalues. Applying the estimate first to a countable dense subset of
\(\mathbb S^{d-1}\) and then using continuity in \(h\) proves
\[
\nabla^2u_t(x)\leq C_{\mathrm{sc}}I_d
\]
simultaneously for all \((t,x)\), almost surely. Therefore
\eqref{ass:uniform_semiconcavity_u} may be replaced by the preceding uniform
bounds on \((\nabla^2f_t)_+\) and \((\nabla^2g)_+\).
\end{rmk}


\section{Analysis of Mean Field Game Systems with Common White Noise} \label{sec.no_common_noise}


We concentrate here on proving the long time average of the time dependent MFG system with a common noise.


\begin{defn}\label{defn:MFGCN_strong_solution}
Let \(t_0<T\) and \(m_0 \in \mathcal{M}_2(\R^d) \cap \mathcal P_2(\R^d) \) be strongly $\mathcal{F}_{t_0}$-measurable. The triple \((u,m,v)\) is a strong solution to system \eqref{eq.MFGCN}-(i)-(ii) on the time interval $[t_0,T]$ if there hold:
\begin{enumerate}
  \item The process \(m\) is strongly \(\mathbb F\)-progressively measurable
  with values in \(\mathcal M_2(\R^d)\), satisfies
  \[
  m_t\in\mathcal P_2(\R^d), \qquad t\in[t_0,T], \quad \text{a.s.},
  \]
  and has paths continuous with respect to the topology
  \(\sigma(\mathcal M_2,\Hwx{2}{})\). Moreover, \(u\) and \(v\) are
  \(\mathbb F\)-progressively measurable such that,
  \[
  u\in L^\infty\bigl(\Omega;C([t_0,T];\Hwx{2}{})\bigr),
  \qquad
  \nabla u\in L^\infty\bigl(\Omega;C([t_0,T];[\Hwx{1}{}]^d)\bigr),
  \]
  \[
  \esssup_{\omega\in\Omega}\sup_{t_0\le t\le T}
  \normU{\nabla_x^2 u_t}{L^\infty}<\infty,
  \qquad
  v\in L^2\bigl(\Omega\times[t_0,T];H^1_{loc}(\R^d;\R^d)\bigr).
  \]

  \item $(u,v)$ is a strong solution of the backward equation \eqref{eq.MFGCN}--\((i)\) in the sense of Definition \ref{defn:strong_solution_BSHJB}.

  \item $m$ is a weak solution of the forward equation \eqref{eq.MFGCN}--\((ii)\) as defined in Definition \ref{def: weak_solution_SFP}.
\end{enumerate}
Moreover, we say the initial and terminal conditions in \eqref{eq.MFGCN}-(iii) are satisfied if there hold,
\[
m_{t_0}=m_0
\quad\text{in }\mathcal M_2(\R^d),\qquad
u_T(x)=g(x,m_T)
\quad\text{for a.e. }x\in\R^d,\quad \text{a.s. .}
\]
\end{defn}

\subsection{Well-posedness of Mean Field Game Systems with Common White Noise}

For a prescribed measure flow, the backward equation determines the value function and its gradient, and the latter then determines the forward density. The difficulty is to close this procedure at the level of the coupled system. We do so by continuing from a decoupled quadratic model and showing that each sufficiently small increase of the coupling parameter is obtained from a contraction mapping. The monotonicity assumption is used both in this contraction estimate and in the final uniqueness argument.

\begin{thm}\label{thm:MFGCN_wellposedness}
Assume that \((\mathrm{Hfg}\text{-}1)\)--\((\mathrm{Hfg}\text{-}5)\) hold. Let
\(t_0<T\), and let $m_0$ be such that
$$
\normpTV{2}{2}{m_0} < + \infty.
$$
Then the finite-horizon MFG system \((1.1)\)
admits a unique strong solution in the sense of Definition 5.1.
\end{thm}

\begin{proof}

We argue by a continuation argument. Throughout the proof, \(C\) denotes a constant which may change from line to line, but depends only on the structural constants and \(T-t_0\). Define \(\mathcal K_R\) as the set of progressively measurable \(P_2(\R^d)\)-valued flows \(\mu=(\mu_t)_{t\in[t_0,T]}\), with continuous paths in \((P_2,\mathbf d_2)\), such that \(\mu_{t_0}=m_0\) and
\[
\EP{
\sup_{t_0\leq t\leq T}M_2(\mu_t)^2
}
\leq R^2.
\]
We endow \(\mathcal K_R\) with the metric
\[
d_{\mathcal K}(\mu^1,\mu^2)
:=
\EP{
\sup_{t_0\leq t\leq T}
\mathbf d_2(\mu^1_t,\mu^2_t)^2
}^{1/2}.
\]
This is a complete metric space.
Set
\[
\bar f(x):=\kappa_0^2|x|^2,
\qquad
\bar g(x):=\frac{\kappa_0}{2}|x|^2 .
\]
For \(\lambda\in[0,1]\), define
\[
f^\lambda(x,m):=(1-\lambda)\bar f(x)+\lambda f(x,m),
\qquad
g^\lambda(x,m):=(1-\lambda)\bar g(x)+\lambda g(x,m).
\]
The assumptions \((\mathrm{Hfg}\text{-}1)\)--\((\mathrm{Hfg}\text{-}5)\)
are stable under the convex combinations appearing below, with the same
structural constants. Consequently, Theorems
\ref{thm:uniform_confinement_BSHJB} and
\ref{thm:uniform_semiconvexity_BSHJB} imply that the drift
\(V=\nabla u\) associated with any such combination satisfies
\[
x\cdot V_t(x)\geq\frac{\kappa_0}{2}|x|^2-C_0,
\qquad
|V_t(0)|+\normU{\nabla V_t}{L^\infty}\leq C_0,
\]
where the constants are independent of the number of terms, their
coefficients, and the prescribed measure flows. Proposition
\ref{prop: energy_estimates_FSPDE}, applied with \(p=2\), therefore gives
\begin{equation}\label{eq:uniform_second_moment_continuation}
\EP{
\sup_{t_0\leq t\leq T}M_2(m_t)^2
}
\leq
e^{C_{\rm FP}(T-t_0)}
\normpTV{2}{2}{m_0}
\end{equation}
for the forward component of every solution considered below, where
\(C_{\rm FP}\) depends only on the structural constants. We hence fix
\[
R^2
:=
1+
e^{C_{\rm FP}(T-t_0)}
\normpTV{2}{2}{m_0}.
\]
With this choice, every such forward component belongs to
\(\mathcal K_R\).\\

Let \(\Lambda\subset[0,1]\) be the set of all \(\lambda\) with the following property: for every \(N\in\N\), every progressively measurable flows \(\mu^1,\ldots,\mu^N\in\mathcal K_R\), and every \(a_1,\ldots,a_N\geq0\) such that
\(
\lambda+\sum_{j=1}^N a_j\leq1,
\)
the MFG system with running and terminal costs
\[
\left(1-\lambda-\sum_{j=1}^N a_j\right)\bar f(x)
+\lambda f(x,m_t)
+\sum_{j=1}^N a_j f(x,\mu^j_t)
\]
and
\[
\left(1-\lambda-\sum_{j=1}^N a_j\right)\bar g(x)
+\lambda g(x,m_T)
+\sum_{j=1}^N a_j g(x,\mu^j_T),
\]
respectively, admits a unique strong solution in the sense of Definition \ref{defn:MFGCN_strong_solution}.\\

We first prove that \(0\in\Lambda\). Indeed, when \(\lambda=0\), the running and terminal costs are prescribed progressively measurable random functions and do not depend on the unknown measure flow \(m\). Proposition \ref{prop: existence and uniqueness of BSHJB with polynomial growth costs} gives a unique strong solution of the backward equation. By Theorems \ref{thm:uniform_confinement_BSHJB}--\ref{thm:uniform_semiconvexity_BSHJB}, its gradient satisfies the required uniform Lipschitz, confinement, and contraction estimates. Proposition \ref{prop: existence_and_uniqueness_FSPDE_without_source} then gives a unique solution of the forward equation. Thus \(0\in\Lambda\).\\

We now prove the continuation step. Fix \(\lambda_0\in\Lambda\), and let \(\eta>0\) be small enough and such that \(\lambda_0+\eta\leq1\). 
To prove that \(\lambda_0+\eta\in\Lambda\), fix \(N\in\N\), progressively measurable flows \(\widehat\mu^1,\ldots,\widehat\mu^N\in\mathcal K_R\), and \(a_1,\ldots,a_N\geq0\) such that
\[
\lambda_0+\eta+\sum_{j=1}^N a_j\leq1.
\]
For \(\mu\in\mathcal K_R\), let \((u^\mu,m^\mu,v^\mu)\) be the solution of
\be\label{eq.tmp_5_1}
\left\{
\begin{aligned}
du^\mu_t
&=
\Bigg(
-(1+\sigma)\Delta u^\mu_t
+\frac12|\nabla u^\mu_t|^2
-\lambda_0 f(x,m^\mu_t)
-\eta f(x,\mu_t)
-\sum_{j=1}^N a_j f(x,\widehat\mu^j_t)
\\
&\qquad
-\left(1-\lambda_0-\eta-\sum_{j=1}^N a_j\right)\bar f(x)
-2\sigma\dive v^\mu_t
\Bigg)dt
+\sqrt{2\sigma}v^\mu_t\cdot dW_t,
\\
dm^\mu_t
&=
\Big(
(1+\sigma)\Delta m^\mu_t
+\dive(m^\mu_t\nabla u^\mu_t)
\Big)dt
-\sqrt{2\sigma}\nabla m^\mu_t\cdot dW_t,
\\
m^\mu_{t_0}&=m_0,
\\
u^\mu_T(x)
&=
\lambda_0 g(x,m^\mu_T)
+\eta g(x,\mu_T)
+\sum_{j=1}^N a_j g(x,\widehat\mu^j_T)
+\left(1-\lambda_0-\eta-\sum_{j=1}^N a_j\right)\bar g(x).
\end{aligned}
\right.
\ee
By the definition of \(\lambda_0\in\Lambda\), applied to the prescribed
flows \(\mu,\widehat\mu^1,\ldots,\widehat\mu^N\) with coefficients
\(\eta,a_1,\ldots,a_N\), system \eqref{eq.tmp_5_1} is well-posed. Its running
and terminal costs are convex combinations of the type considered above and
therefore satisfy the structural assumptions with constants independent of
\(\mu\), \(N\), \(a_1,\ldots,a_N\), and
\(\widehat\mu^1,\ldots,\widehat\mu^N\). Hence
\eqref{eq:uniform_second_moment_continuation}, which follows from
Proposition \ref{prop: energy_estimates_FSPDE}, gives
\[
\EP{
\sup_{t_0\leq t\leq T}M_2(m^\mu_t)^2
}
\leq
e^{C_{\rm FP}(T-t_0)}
\normpTV{2}{2}{m_0}
\leq R^2.
\]
Thus
\[
\Gamma:\mathcal K_R\longrightarrow\mathcal K_R,
\qquad
\Gamma(\mu):=m^\mu,
\]
is well-defined.\\

Let \(\mu^1,\mu^2\in\mathcal K_R\), and write
\[
(u^i,m^i,v^i):=(u^{\mu^i},m^{\mu^i},v^{\mu^i}),
\qquad i=1,2.
\]
Set
\[
w:=u^1-u^2,
\qquad
\rho:=m^1-m^2,
\qquad
z:=v^1-v^2.
\]
Then \(\rho_{t_0}=0\), and
\[
d\rho_t
=
\left(
(1+\sigma)\Delta\rho_t
+\dive(\rho_t\nabla u^1_t)
+\dive(m^2_t\nabla w_t)
\right)dt
-\sqrt{2\sigma}\nabla\rho_t\cdot dW_t.
\]
Moreover,
\[
\begin{aligned}
dw_t
&=
\Big(
-(1+\sigma)\Delta w_t
+\frac12\bigl(|\nabla u^1_t|^2-|\nabla u^2_t|^2\bigr)
-\lambda_0\bigl(f(x,m^1_t)-f(x,m^2_t)\bigr)
\\
&\qquad
-\eta\bigl(f(x,\mu^1_t)-f(x,\mu^2_t)\bigr)
-2\sigma\dive z_t
\Big)dt
+\sqrt{2\sigma}z_t\cdot dW_t,
\end{aligned}
\]
with terminal condition
\[
w_T(x)
=
\lambda_0\bigl(g(x,m^1_T)-g(x,m^2_T)\bigr)
+
\eta\bigl(g(x,\mu^1_T)-g(x,\mu^2_T)\bigr).
\]

Applying Lemma \ref{lem: stochastic integration by parts} to \(\int_{\R^d}w_t\,d\rho_t\), using \(\rho_{t_0}=0\), and using the Lasry--Lions monotonicity of \(f\) and \(g\), we obtain
\[
\begin{aligned}
&\EP{
\int_{t_0}^T
\inte
|\nabla w_t|^2(x)(m^1_t+m^2_t)(dx)\,dt
}
\\
&\leq
C\eta
\EP{
\int_{t_0}^T
\mathbf d_2(\mu^1_t,\mu^2_t)
\mathbf d_2(m^1_t,m^2_t)\,dt
+
\mathbf d_2(\mu^1_T,\mu^2_T)
\mathbf d_2(m^1_T,m^2_T)
}.
\end{aligned}
\]
Using Cauchy's inequality and the definition of \(d_{\mathcal K}\), we get
\[
\EP{
\int_{t_0}^T
\inte
|\nabla w_t|^2(x)(m^1_t+m^2_t)(dx)\,dt
}
\leq
C\eta\,
d_{\mathcal K}(\mu^1,\mu^2)\,
d_{\mathcal K}(m^1,m^2).
\]
On the other hand, applying Corollary \ref{cor:d2_stability_FSPDE} to the two forward equations and using \(m^1_{t_0}=m^2_{t_0}=m_0\), we obtain
\[
\begin{aligned}
d_{\mathcal K}(m^1,m^2)^2
&\leq
C
\EP{
\int_{t_0}^T
\inte
|\nabla u^1_t-\nabla u^2_t|^2(x)m^2_t(dx)\,dt
}
\\
&\leq
C\eta\,
d_{\mathcal K}(\mu^1,\mu^2)\,
d_{\mathcal K}(m^1,m^2).
\end{aligned}
\]
The constant in the preceding duality estimate depends only on the constant
in \((\mathrm{Hfg}\text{-}1)\) and on \(T-t_0\). The constant in Corollary
\ref{cor:d2_stability_FSPDE} depends only on \(T-t_0\) and on the uniform
confinement and Lipschitz bounds for \(\nabla u^1\) and \(\nabla u^2\).
As observed above, these bounds follow from Theorems
\ref{thm:uniform_confinement_BSHJB} and
\ref{thm:uniform_semiconvexity_BSHJB} with constants independent of
\(\lambda_0\), \(\eta\), \(N\), \(a_1,\ldots,a_N\), and the prescribed
flows \(\widehat\mu^1,\ldots,\widehat\mu^N\). In particular, all the
regularity and integrability requirements of Lemma
\ref{lem: stochastic integration by parts} are satisfied uniformly in these
quantities. Consequently, there exists \(C_*>0\), depending only on the
structural constants and \(T-t_0\), such that
\[
d_{\mathcal K}(\Gamma(\mu^1),\Gamma(\mu^2))
\leq
C_*\eta\,d_{\mathcal K}(\mu^1,\mu^2).
\]
Set
\[
\eta_*:=1\wedge\frac{1}{2C_*}.
\]
Then \(\Gamma\) is a contraction for every \(0<\eta\leq\eta_*\), uniformly
in \(\lambda_0\), \(N\), \(a_1,\ldots,a_N\), and the prescribed flows.
Banach's fixed point theorem therefore gives a unique fixed point
\(m\in\mathcal K_R\). For this fixed point, \(\mu=m\), and \eqref{eq.tmp_5_1} is precisely the perturbed MFG system at parameter \(\lambda_0+\eta\), with the prescribed flows \(\widehat\mu^1,\ldots,\widehat\mu^N\) and coefficients \(a_1,\ldots,a_N\). Hence \(\lambda_0+\eta\in\Lambda\).\\

Since \(\eta_*\) is independent of \(\lambda_0\), finitely many iterations starting from \(0\in\Lambda\) yield \(1\in\Lambda\). Taking \(N=0\) gives existence for the original system. Finally, uniqueness follows from the standard Lasry--Lions monotonicity argument: applying Lemma \ref{lem: stochastic integration by parts} to the duality pairing between the difference of two value functions and the difference of the corresponding measures, all terms have the correct sign by \((\mathrm{Hfg}\text{-}2)\). Hence the two solutions coincide.
\end{proof}

\begin{lem}
\label{lem:MFGCN_uniform_estimates_u}
Assume that \((\mathrm{Hfg}\text{-}1)\)--\((\mathrm{Hfg}\text{-}5)\) hold.
Let
\((u^T,m^T,v^T)\) be any strong solution of \eqref{eq.MFGCN} on \([t_0,T]\) such that
$$
\normpTV{2}{2}{m_{t_0}} < + \infty.
$$
There exists \(C_0>0\), independent of \(t_0\) and \(T\), such that almost
surely,
\begin{equation}
\label{eq:MFG_u_uniform_confining}
\left\langle x,\nabla u^T_t(x)\right\rangle
\geq
\frac{\kappa_0}{2}|x|^2-C_0,
\qquad \forall ~ (t,x) \in [t_0,T] \times \R^d,
\end{equation}
\begin{equation}
\label{eq:MFG_u_uniform_contracting}
\left\langle x-y,\nabla u^T_t(x)-\nabla u^T_t(y)\right\rangle
\geq
\frac{\kappa_0}{2}|x-y|^2-C_0,
\qquad \forall ~ (t,x,y) \in [t_0,T] \times \R^d \times \R^d,
\end{equation}
and
\begin{equation}
\label{eq:MFG_u_uniform_lipschitz}
\normxHw{1}{\nabla u^T_t} + \normU{\nabla^2 u^T_t}{L^\infty}\leq C_0
\qquad \forall ~ t \in [t_0,T] .
\end{equation}
Moreover, for every \(p\in[1,\infty)\) and \(k\geq 2\), there exist constants
\(\lambda_{p,k}>0\) and \(C_{p,k}>0\), independent of \(t_0\) and \(T\), such
that, 
\begin{equation}
\label{eq:MFG_m_uniform_weighted_moment_decay}
\normpTV{k}{p}{m^T_t}
\leq
e^{-\lambda_{p,k}(t-t_0)}
\normpTV{k}{p}{m^T_{t_0}}
+
C_{p,k},
\qquad t\in[t_0,T].
\end{equation}
\end{lem}

\begin{proof}
For the unique MFG flow \((m^T_t)_{t\in[t_0,T]}\), set
\[
f^T_t(x):=f(x,m^T_t),
\qquad
g^T(x):=g(x,m^T_T).
\]
Since \((\mathrm{Hfg}\text{-}3)\), \((\mathrm{Hfg}\text{-}4)\), and
\((\mathrm{Hfg}\text{-}5)\) are imposed uniformly in
\(m\in\mathcal P_2(\R^d)\), the pair \((f^T,g^T)\) satisfies the assumptions of
Theorems
\ref{thm:uniform_confinement_BSHJB},
\ref{thm:uniform_contraction_BSHJB}, and
\ref{thm:uniform_semiconvexity_BSHJB}, with constants independent of
\(t_0,T\). Applying these three theorems to the BSHJB equation solved by
\((u^T,v^T)\) gives
\eqref{eq:MFG_u_uniform_confining}--\eqref{eq:MFG_u_uniform_lipschitz}. It remains to prove the estimate on \(m^T\). The forward equation in \eqref{eq.MFGCN}
can be written as
\[
dm^T_t
=
\Big((1+\cwn)\Delta m^T_t+\dive(m^T_t\nabla u^T_t)\Big)\,dt
-\sqrt{2\cwn}\nabla m^T_t\cdot dW_t .
\]
We apply Proposition~\ref{prop: energy_estimates_FSPDE} to this equation with \(V_t=\nabla u^T_t\).
Indeed, by \eqref{eq:MFG_u_uniform_confining} and
\eqref{eq:MFG_u_uniform_lipschitz}, there holds,
\[
\left\langle x,V_t(x)\right\rangle
\geq
\frac{\kappa_0}{2}|x|^2-C_0,
\qquad
|V_t(0)|+\normU{\nabla V_t}{L^\infty}\leq C_0 .
\]
Thus the constants in the forward weighted-moment estimate depend only on
\(p,k,d,\cwn,\kappa_0\), and \(C_0\), and not on \(t_0,T\). Therefore, for every
\(t\in[t_0,T]\),
\[
\normpTV{k}{p}{m^T_t}
\leq
e^{-\lambda_{p,k}(t-t_0)}
\normpTV{k}{p}{m^T_{t_0}}
+
C_{p,k}\normpTV{0}{p}{m^T_{t_0}} .
\]
Since \(m^T_{t_0}\) is a probability measure, \(\normpTV{0}{p}{m^T_{t_0}}=1\).
This gives \eqref{eq:MFG_m_uniform_weighted_moment_decay}. 
\end{proof}

\subsection{Long-Time Average of Mean Field Game Systems with Common White Noise}

We now turn to the long-time behavior. The first step is a two-sided stability estimate for two finite-horizon equilibria: the forward component loses memory of the initial condition, while the backward component loses memory of the terminal condition. The interaction between these two effects is resolved by a two-sided Gronwall lemma. We then solve the system on expanding symmetric intervals and use this stability estimate to construct a stationary adapted limit. Comparing an arbitrary finite-horizon solution with this stationary pair gives the turnpike estimate, and an integration-by-parts identity identifies the limiting averaged cost.\\

We now prove the long-time behavior of the solution of system \eqref{eq.MFGCN}.

\begin{lem}\label{lem.keyuniqueCT}
Assume that \((\mathrm{Hfg}\text{-}1)\)--\((\mathrm{Hfg}\text{-}5)\) hold and fix $t_0$, $T$ with \(T-t_0>4\). Let \((u_i,m_i,v_i)\), \(i=1,2\), be any two strong solutions of \eqref{eq.MFGCN}-(i)-(ii) on \([t_0,T]\) such that,
\[
\normpTV{2}{2}{m_{i,t_0}}
+
\seminormpHw{2}{2}{u_{i,T}}
\le R_0,
\qquad i=1,2,
\]
and the estimates of Lemma~\ref{lem:MFGCN_uniform_estimates_u} are satisfied with constant \(C_0\). Then there exists a universal constant \(a>0\) and a constant \(C>0\), depending only on \(d\), \(\cwn\), \(\kappa_0\), \(\epsilon_0\), \(C_0\), and \(R_0\), such that, for every \(t\in[t_0,T]\),
\be\label{es: main_result_1}
\begin{aligned}
\normpTV{2}{2}{(m_1-m_2)_t}
&+
\normpHw{2}{2}{\nabla(u_1-u_2)_t}
+
\seminormpHw{2}{2}{(u_1-u_2)_t}
\\
&\le
C\Big((1+t-t_0)^{-a}+(1+T-t)^{-a}\Big).
\end{aligned}
\ee
\end{lem}

\begin{proof}
The proof combines one forward and one backward estimate. We compare the given equilibrium with a fixed auxiliary equilibrium having uniformly controlled boundary data. The forward estimate bounds the density difference in terms of the gradient difference, while the backward estimate bounds the value-function difference in terms of the density difference. Monotonicity controls the coupling terms, and a two-sided Gronwall lemma then yields decay from both endpoints.\\

By translating time, it is enough to prove the estimate for \(t_0=0\). We first compare an arbitrary solution \((u,m,v)\) satisfying the assumptions of the lemma with a fixed auxiliary solution. Consider \((\bar u,\bar m,\bar v)\) the corresponding solution of \eqref{eq.MFGCN}-(i)-(ii) on \([0,T]\) with initial and terminal conditions as follows,
\[
\bar m_0(dx) \propto \exp(-\langle x\rangle^2) dx \in \mathcal{P}_2, \qquad
\bar u_T = \kappa_0\langle x\rangle^2.
\] 
By Lemma \ref{lem:MFGCN_uniform_estimates_u}, this solution satisfies the estimates \eqref{eq:MFG_u_uniform_confining}-\eqref{eq:MFG_u_uniform_lipschitz} and \eqref{eq:MFG_m_uniform_weighted_moment_decay}, with $C_0$ and $C_{p,k,R}$ depending only on $d$, $\cwn$, $p$, $k$, and $f$, thus independent of the choice of $T$. Set
\[
w:=u-\bar u,\qquad \mu:=m-\bar m,\qquad \zeta:=v-\bar v,
\]
and define
\[
\alpha(t):=\EP{\seminormxHw{2}{w_t}^{2}},\qquad
\beta(t):=\EP{\int_{\R^d}|\nabla w_t|^2(m_t+\bar m_t)\,dx},\qquad
\gamma(t):=\EP{\normxTV{2}{\mu_t}^{2}}.
\]
Applying the stochastic integration by parts formula in Lemma \ref{lem: stochastic integration by parts} to \(\inte w_t(x) \mu_t(dx)\), using the two equations and the Lasry--Lions monotonicity of \(f\), gives, for every \(0\le t_1\le t_2\le T\),
\[
\EP{\int_{\R^d}w_{t_2}\,d\mu_{t_2}}
-
\EP{\int_{\R^d}w_{t_1}\,d\mu_{t_1}}
\le
-\frac12\int_{t_1}^{t_2}\beta(s)\,ds .
\]
Since \(\mu_t(\R^d)=0\), we thus derive that for any constant $c \in \R$, 
\[
\left|\int_{\R^d}w_t\,d\mu_t\right|
=
\left|\int_{\R^d}(w_t-c)\,d\mu_t\right|
,
\]
and therefore,
\[
\left|\int_{\R^d}w_t\,d\mu_t\right| \le \seminormxHw{2}{w_t}\normxTV{2}{\mu_t}.
\]
Hence,
\[
\int_{t_1}^{t_2}\beta(s)\,ds
\le
C\Big(\sqrt{\alpha(t_1)\gamma(t_1)}+\sqrt{\alpha(t_2)\gamma(t_2)}\Big).
\]
Next, \(\mu\) solves
\[
d\mu_t
=
\Big((1+\cwn)\Delta\mu_t+\dive(\mu_t\nabla u_t)+\dive(\bar m_t\nabla w_t)\Big)\,dt
-\sqrt{2\cwn}\nabla\mu_t\cdot dW_t .
\]
We apply Corollary~\ref{cor: convergence_FSPDE_source_correct} on \([t_1,t_2]\) with
\[
V=\nabla u,\qquad \Psi=\nabla w,\qquad m=\bar m .
\]
By taking \(p=2\) and fixed \(r>2\) in Corollary~\ref{cor: convergence_FSPDE_source_correct}, we obtain from estimate \eqref{eq:convergence_FSPDE_source_terminal_correct} that,
\[
\normpTV{2}{2}{\mu_{t_2}}
\le
C e^{-\lambda(t_2-t_1)}\normpTV{2}{2}{\mu_{t_1}}
+
C\left(\int_{t_1}^{t_2}\beta(s)\,ds\right)^{1/r}.
\]
where $C$ only depends on $r$, $C_0$, and $C_{k,p,R}$. After squaring and changing \(\lambda\), this gives
\[
\gamma(t_2)
\le
C e^{-\lambda(t_2-t_1)}\gamma(t_1)
+
C\left(\int_{t_1}^{t_2}\beta(s)\,ds\right)^{2/r}.
\]
On the other hand, the estimate \eqref{eq:convergence_FSPDE_source_Lr_correct} in Corollary~\ref{cor: convergence_FSPDE_source_correct} gives
\[
\int_{t_1}^{t_2}\gamma(s)^{r/2}\,ds
=
\int_{t_1}^{t_2}\normpTV{2}{2}{\mu_s}^{r}\,ds
\le
C\gamma(t_1)^{r/2}
+
C\int_{t_1}^{t_2}\beta(s)\,ds .
\]
We now estimate the backward source. The function \((w, \zeta)\) solves \eqref{eq.stochastic_fokker_planck_dual} with
\[
V_t:=\frac{\nabla u_t+\nabla\bar u_t}{2},
\qquad
A_t(x):=f(x,m_t)-f(x,\bar m_t).
\]
By \((\mathrm{Hfg}\text{-}1)\), applied with the same spatial point \(x\),
\[
|A_t(x)|
\le
C\bigl(1+|x|+M_2(m_t)+M_2(\bar m_t)\bigr)d_2(m_t,\bar m_t).
\]
Dividing by \(\langle x\rangle^2\) and taking the supremum over \(x\),
\[
\normxHw{2}{A_t}
\le
C\bigl(1+M_2(m_t)+M_2(\bar m_t)\bigr)d_2(m_t,\bar m_t).
\]
Thanks to \cite[Theorem 6.15]{V08}, we have,
\[
d_2(m_t,\bar m_t)^2\le C\normxTV{2}{\mu_t}.
\]
Hence, by 
\[ 
M_2(m_t)=d_2(m_t,\delta_0), 
\] 
we derive that
\be\label{es:estimate_on_A}
\begin{aligned}
\EP{\normxHw{2}{A_t}^{2}}
&
\le
C\EP{(1 + M_2(\bar m_t) + M_2(m_t))^4}^{1/2}
\EP{d_2(m_t,\bar m_t)^4}^{1/2}\\
&
\le
C \EP{( 1 + \normxTV{2}{m_t}^{2} + \normxTV{2}{\bar m_t}^{2} )}^{1/2}
\EP{\normxTV{2}{\mu_t}^{2}}^{1/2}
\end{aligned}
\ee
Consequently, for $C$ depending only on $C_{p,k,R}$ and $R_0$, we have,
\[
\EP{\normxHw{2}{A_t}^{2}}\le C\gamma(t)^{1/2}.
\]
Applying Corollary~\ref{cor: convergence_BSPDE} to the equation for \(w\), with terminal datum \(w_{t_2}\) on \([t_1,t_2]\), gives
\[
\sqrt{\alpha(t_1)}
\le
C e^{-\lambda(t_2-t_1)}\sqrt{\alpha(t_2)}
+
C\int_{t_1}^{t_2}e^{-\lambda(s-t_1)}\normpHw{2}{2}{A_s}\,ds .
\]
Using the previous estimate on \(A\), squaring, and using the integrability of the exponential kernel, we get
\[
\alpha(t_1)
\le
C e^{-\lambda(t_2-t_1)}\alpha(t_2)
+
C\sup_{t_1\le s\le t_2}\gamma(s)^{1/2}.
\]
The four estimates above are exactly the hypotheses of Lemma~\ref{lem.expodecay}. Hence, there exist \(a_r>0\), depending only on \(r\) and the constants in the four estimates above, and \(C>0\), depending only on the same constants, such that, for every \(t\in[0,T]\),
\[
\alpha(t)+\gamma(t)
\le
C\Big((1+t)^{-a_r}+(1+T-t)^{-a_r}\Big)
\bigl(1+\alpha(T)+\gamma(0)\bigr).
\]
By the assumptions on \(m_0,u_T\), together with the fixed bounds on \(\bar m_0,\bar u_T\), we have
\[
\alpha(T)+\gamma(0)\le C.
\]
Therefore, after decreasing \(a_r\) if necessary,
\[
\normpTV{2}{2}{m_t-\bar m_t}
+
\seminormpHw{2}{2}{u_t-\bar u_t}
\le
C\Big((1+t)^{-a_r}+(1+T-t)^{-a_r}\Big).
\]
It remains to estimate the gradient. Applying estimate \eqref{es:first_derivate_bound_with_second_and_zero} from Lemma \ref{lem:first_derivate_bound_with_second_and_zero} to \(\phi=w_t=u_t-\bar u_t\) with $k=2$, thanks to the uniform Lipschitz bound on $\nabla u$ and $\nabla \bar u$, we have,
\[
\normxHw{2}{\nabla w_t}^{2}
\le
C \left(\seminormxHw{2}{w_t} + \seminormxHw{2}{w_t}^2\right).
\]
Taking expectations and using Cauchy's inequality gives
\[
\normpHw{2}{2}{\nabla w_t}^2
=
\mathbb E\big[\normxHw{2}{\nabla w_t}^{2}\big]
\le
C\mathbb E\big[\seminormxHw{2}{w_t} + \seminormxHw{2}{w_t}^2\big]
\le
C\left(\alpha(t)^{1/2} + \alpha(t)\right).
\]
Since
\[
\alpha(t)
\le
C\Big((1+t)^{-a_r}+(1+T-t)^{-a_r}\Big),
\]
we obtain, after decreasing \(a_r\) if necessary,
\[
\normpHw{2}{2}{\nabla(u-\bar u)_t}^2
\le
C\Big((1+t)^{-a_r}+(1+T-t)^{-a_r}\Big).
\]
Hence, we derive,
\[
\normpTV{2}{2}{m_t-\bar m_t}
+
\normpHw{2}{2}{\nabla(u-\bar u)_t}
\le
C\Big((1+t)^{-a_r}+(1+T-t)^{-a_r}\Big).
\]
Applying this estimate to \(u_1-\bar u\) and \(u_2-\bar u\), and using the
triangle inequality, we get
\[
\normpTV{2}{2}{(m_1-m_2)_t}
+
\normpHw{2}{2}{\nabla(u_1-u_2)_t}
\le
C\Big((1+t)^{-a_r}+(1+T-t)^{-a_r}\Big).
\]
Restoring \(t_0\) proves the result. 
\end{proof}

The decay rate in the above stability estimate is subexponential. This loss is mainly due to the relatively weak regularity assumptions imposed on the coupling functions, which only provide an integrated control of the source terms arising in the forward--backward system. Under stronger regularity and coercivity assumptions, one may expect to upgrade the argument to an exponential turnpike estimate, in the spirit of the exponential convergence results obtained in \cite{EJP25}.

\begin{lem}\label{lem.stationary_solution_MFG}
There exists a stationary process $(\bar{\mathcal{V}}, \bar{\mu})_{t \in\R}$, adapted to the filtration $(\mathcal F_t)_{t\in \R}$ and taking values in $C(\R, [\Hwx{1}{1}]^d ) \times C(\R, \mathcal{P}_2 \cap \LxLo{2} )$, with
\begin{equation*}
\begin{array}{c}
\essinf \inf\limits_{(t, x) \in \R \times \R^d} \mathfrak{Cf}_{\epsilon_0, \kappa_0}[\bar{\mathcal{V}}_t](x) + \essinf \inf\limits_{(t, x, y) \in \R \times \R^{2d}} \mathfrak{Ct}_{\epsilon_0, \kappa_0}[\bar{\mathcal{V}}_t](x,y) \geq - C_0, \\[3ex]
\esssup \sup_{t\in\R} \normU{\nabla \bar{\mathcal{V}}_t}{BC} \leq C_0, \qquad \sup_{t\in\R} \normpLo{k}{p}{\bar \mu_t} \leq C_{k,p},
\end{array}
\end{equation*}
where $p\in[1,\infty)$ and $k \in \N$, while $\kappa_0$, $\epsilon_0$, $C_0$ and $C_{\nu,p}$ depend only on $f$, $d$, $k$, $p$, and $\cwn$, with operators $\mathfrak{Cf}$ and $\mathfrak{Ct}$ as defined in Definition \ref{def:confinement-contraction-operators}, such that $\bar{\mathcal{V}}$ is a gradient for any $t$ and a.s.. Moreover, for any $t_0<T$, the unique strong solution of $(w,m,z)$ to \eqref{eq.MFGCN}-(i)-(ii) on the time interval $[t_0,T]$ with initial condition $m_{t_0} = \bar \mu_{t_0}$ and terminal condition $w_T = \bar w_T$, where $\bar w_T$ is defined such that $\nabla \bar w_T = \bar{\mathcal{V}}_T$ and $\bar w_T(0)=0$, satisfies $\nabla w_t = \bar{\mathcal{V}}_t$ and $m_t = \bar \mu_t$ for any $t\in[t_0,T]$ a.s..
\end{lem}

\begin{proof}
The stationary pair is constructed as a local limit of solutions posed on expanding symmetric intervals. The two-sided stability estimate makes these solutions Cauchy on every compact time interval, independently of the remote initial and terminal data. We pass separately to the limits in the backward gradient and in the forward density, use the equations to obtain continuous versions, and finally exploit invariance under the Brownian shift to prove stationarity.\\

\noindent{\bf Step 1. Construction of the stationary pair.}\\
We fix a deterministic reference measure and a deterministic terminal datum
\[
\mu_\star(dx) \propto \exp(-\langle x\rangle^2) \, dx \in \mathcal P,
\qquad
\phi_\star(x):=\kappa_0 \langle x\rangle^2.
\]
For \(S>1\), let
\(
(w^S,\mu^S,z^S)
\)
be the unique weak solution of \eqref{eq.MFGCN}--\((i)\)--\((ii)\) on the interval
\([-S,S]\), with initial and terminal condition
\[
\mu^S_{-S}=\mu_\star,
\qquad
w^S_S=\phi_\star.
\]
By Lemma \ref{lem:MFGCN_uniform_estimates_u}, there exists a constant
\(C_0>0\), independent of \(S\), such that, almost surely,
\[
\esssup_{-S\leq t\leq S}
\left(
\normU{\nabla w^S_t}{BC_{\langle x\rangle^{-1}}}
+
\normU{\nabla^2 w^S_t}{BC}
\right)
\leq C_0,
\]
and
\[
\essinf_{(t,x)\in[-S,S]\times\R^d}
\mathfrak{Cf}_{\epsilon_0,\kappa_0}[\nabla w^S_t](x)
+
\essinf_{(t,x,y)\in[-S,S]\times\R^d\times\R^d}
\mathfrak{Ct}_{\epsilon_0,\kappa_0}[\nabla w^S_t](x,y)
\geq -C_0.
\]
Moreover, for every \(p\in[1,\infty)\) and \(k\in\N\),
\[
\sup_{S>1}\sup_{-S\leq t\leq S}
\normpLo{k}{p}{\mu^S_t}
\leq C_{k,p}.
\]
We now prove that \((\nabla w^S,\mu^S)\) is Cauchy on every compact time interval.
Let \(R>0\) be fixed and let \(S_2>S_1>R+2\). Restricting the solutions
\((w^{S_1},\mu^{S_1},z^{S_1})\) and \((w^{S_2},\mu^{S_2},z^{S_2})\) to the common interval \([-S_1,S_1]\), we may apply Lemma \ref{lem.keyuniqueCT}. Since the initial moments and terminal quotient norms are uniformly bounded, there exist \(a>0\) and \(C>0\), independent of
\(S_1,S_2\), such that, for every \(t\in[-R-1,R+1]\),
\[
\begin{aligned}
\normpLo{2}{2}{\mu^{S_1}_t-\mu^{S_2}_t}
&+
\normpHw{2}{2}{\nabla w^{S_1}_t-\nabla w^{S_2}_t}
\\
&\qquad
\leq
C\left(
(1+S_1+t)^{-a}
+
(1+S_1-t)^{-a}
\right)
\leq C_R(1+S_1-R)^{-a}.
\end{aligned}
\]
We now construct the limits together with the convergence. Fix \(R>0\). From the previous estimate, we first get
\[
\lim_{S_1,S_2\to\infty}\int_{-R-1}^{R+1}\E\left[\normxLo{2}{\mu^{S_1}_s-\mu^{S_2}_s}^2\right]ds=0.
\]
Hence, since \(\LxLo{2}\) is separable, there exists
\[
\bar\mu\in L^2(\Omega\times[-R-1,R+1];\LxLo{2})
\]
such that
\[
\lim_{S\to\infty}\int_{-R-1}^{R+1}\E\left[\normxLo{2}{\mu^S_s-\bar\mu_s}^2\right]ds=0.
\]
Similarly, applying Lemma \ref{lem.keyuniqueCT}, for every \(q\in\Q^d\),
\[
\lim_{S_1,S_2\to\infty}\int_{-R-1}^{R+1}\E\left[|\nabla w^{S_1}_s(q)-\nabla w^{S_2}_s(q)|^2\right]ds=0.
\]
Thus, for every \(q\in\Q^d\), there exists an \(L^2(\Omega\times[-R-1,R+1])\)-limit, denoted by \(\bar{\mathcal V}(\cdot,q)\), such that
\[
\lim_{S\to\infty}\int_{-R-1}^{R+1}\E\left[|\nabla w^S_s(q)-\bar{\mathcal V}_s(q)|^2\right]ds=0.
\]
By a diagonal extraction over \(q\in\Q^d\), we may assume that, for a.e. \((s,\omega)\in[-R-1,R+1]\times\Omega\),
\[
\nabla w^S_s(\omega,q)\to \bar{\mathcal V}_s(\omega,q),\qquad q\in\Q^d.
\]
Since
\[
\sup_S\sup_{s\in[-R-1,R+1]}\normU{\nabla^2 w^S_s}{BC}\leq C,
\]
the map \(q\mapsto\bar{\mathcal V}_s(\omega,q)\) is Lipschitz on \(\Q^d\), for a.e. \((s,\omega)\). We still denote by \(\bar{\mathcal V}_s(\omega,\cdot)\) its unique continuous extension to \(\R^d\). Then, for a.e. \((s,\omega)\) and every \(x\in\R^d\),
\[
\nabla w^S_s(\omega,x)\to \bar{\mathcal V}_s(\omega,x).
\]
The same construction at the fixed time \(R+1\), which is only needed for the terminal term in the representation formula, gives, after the same diagonal extraction,
\[
\nabla w^S_{R+1}(\omega,x)\to\bar{\mathcal V}_{R+1}(\omega,x),\qquad x\in\R^d,\quad\text{a.s.}
\]
The constructions for different \(R\)'s are compatible on overlaps by uniqueness of the above \(L^2\)-limits. Hence, by taking \(R\in\N\) and using a diagonal argument, \((\bar{\mathcal V},\bar\mu)\) is constructed on the whole time line, together with the above local convergence properties.\\

\noindent{\bf Step 2. Regularity of $\bar{\mathcal{V}}_t$.}\\
Thanks to Proposition \ref{prop: existence and uniqueness of BSHJB with polynomial growth costs}, for every \(S>R+1\), \(t\in[-R,R]\), and \(x\in\R^d\),
\[
\nabla w^S_t (x) = \EPt{ \Gamma_{R+1-t} \ast \tau_{R+1,t} \sharp \nabla w^S_{R+1} - \int_{t}^{R+1} \nabla \Gamma_{s-t} \ast \tau_{s,t} \sharp (\tfrac{1}{2} |\nabla w^S_s|^2 - f(\cdot,\mu^S_s) ) ds } (x).
\]
Moreover, the uniform estimates give
\[
|\nabla w^S_s(x)|+|\bar{\mathcal V}_s(x)|\leq C\langle x\rangle .
\]
Therefore, by the continuity and quadratic-growth assumptions on \(f\), together with the convergence of \(\mu^S\) to \(\bar\mu\), for a.e. \((s,\omega)\) and every \(x\in\R^d\),
\[
\frac12|\nabla w^S_s(x)|^2-f(x,\mu^S_s)\to \frac12|\bar{\mathcal V}_s(x)|^2-f(x,\bar\mu_s),
\]
with a bound \(C\langle x\rangle^2\), independent of \(S\). Hence, by dominated convergence, and using Lemmas \ref{lem: continuity_volterra_singular_source} and \ref{lem: continuity_volterra_hessian_singular_source} exactly as in the proof of Proposition \ref{prop: existence and uniqueness of BSHJB with polynomial growth costs}, we may pass to the limit in the representation formula. We obtain, for almost every $t \in [-R, R]$ and every \(x\in\R^d\),
\[
\bar{\mathcal V}_t(x)=\EPt{ \Gamma_{R+1-t} \ast \tau_{R+1,t} \sharp \bar{\mathcal V}_{R+1} - \int_{t}^{R+1} \nabla \Gamma_{s-t} \ast \tau_{s,t} \sharp (\tfrac{1}{2} |\bar{\mathcal V}_s|^2 - f(\cdot,\bar\mu_s) ) ds } (x).
\]
Now define the right-hand side for every \(t\in[-R,R]\). The same regularity argument as in Proposition \ref{prop: existence and uniqueness of BSHJB with polynomial growth costs}, based on Lemmas \ref{lem: continuity_volterra_singular_source} and \ref{lem: continuity_volterra_hessian_singular_source}, gives a version such that
\[
\bar{\mathcal V}\in C([-R,R];[\Hwx{2}{1}]^d)
\quad\text{a.s.}
\]
This version coincides with the previously constructed \(\bar{\mathcal V}\) for a.e. \(t\), and we replace \(\bar{\mathcal V}\) by it. Since \(R>0\) is arbitrary, the versions are compatible on overlaps, and the uniform estimates on \(\nabla w^S\) yield
\[
\bar{\mathcal V}\in C(\R;[\Hwx{1}{1}]^d)
\quad\text{a.s.}
\]
Moreover,
\[
\essinf \inf_{(t,x)\in\R\times\R^d}\mathfrak{Cf}_{\epsilon_0,\kappa_0}[\bar{\mathcal V}_t](x)
+
\essinf \inf_{(t,x,y)\in\R\times\R^{2d}}\mathfrak{Ct}_{\epsilon_0,\kappa_0}[\bar{\mathcal V}_t](x,y)
\geq -C_0,
\]
and
\[
\esssup\sup_{t\in\R}\normU{\nabla\bar{\mathcal V}_t}{BC}\leq C_0.
\]
Since each \(\nabla w^S_t\) is a gradient field, and since the convergence holds pointwise on \(\Q^d\) with a uniform Lipschitz bound, \(\bar{\mathcal V}_t\) is also a gradient field for every \(t\), after the above continuous modification. \\

\noindent{\bf Step 3. Regularity of $\bar{\mu}_t$.}\\
We next pass to the limit in the forward equation. For every \(\varphi\in C_c^\infty(\R^d)\), every \(S>R+1\), and every \(t\in[-R-1,R+1]\),
\[
\begin{aligned}
\langle \varphi,\mu^S_t\rangle
=&
\langle \varphi,\mu^S_{-R-1}\rangle
+
\int_{-R-1}^t
\left\langle
(1+\cwn)\Delta\varphi-\nabla\varphi\cdot\nabla w^S_s,\mu^S_s
\right\rangle ds 
+
\sqrt{2\cwn}\int_{-R-1}^t
\langle \nabla\varphi,\mu^S_s\rangle\cdot dW_s .
\end{aligned}
\]
Using the convergence just constructed, the uniform estimates, and BDG for the stochastic integral, we obtain
\[
\begin{aligned}
\langle \varphi,\bar\mu_t\rangle
=&
\langle \varphi,\bar\mu_{-R-1}\rangle
+
\int_{-R-1}^t
\left\langle
(1+\cwn)\Delta\varphi-\nabla\varphi\cdot\bar{\mathcal V}_s,\bar\mu_s
\right\rangle ds 
+
\sqrt{2\cwn}\int_{-R-1}^t
\langle \nabla\varphi,\bar\mu_s\rangle\cdot dW_s .
\end{aligned}
\]
Indeed,
\[
\E\left[\sup_{t\in[-R-1,R+1]}\left|\int_{-R-1}^t\langle \nabla\varphi,\mu^S_s-\bar\mu_s\rangle\cdot dW_s\right|^2\right]
\leq C_\varphi\int_{-R-1}^{R+1}\E\left[\normxLo{2}{\mu^S_s-\bar\mu_s}^2\right]ds\to0.
\]
Thus \(\bar\mu\) is the weak solution on \([-R-1,R+1]\) of the forward equation with drift \(\bar{\mathcal V}\) and initial condition \(\bar\mu_{-R-1}\). By Proposition \ref{prop: existence_and_uniqueness_FSPDE_without_source},
\[
\bar\mu\in C([-R-1,R+1];\mathcal P_2\cap\LxLo{2})
\quad\text{a.s.}
\]
Again the versions are compatible on overlaps, and therefore
\[
\bar\mu\in C(\R;\mathcal P_2\cap\LxLo{2})
\quad\text{a.s.}
\]
Finally, by Fatou's lemma and the uniform estimates on \(\mu^S\),
\[
\sup_{t\in\R}\normpLo{k}{p}{\bar\mu_t}\leq C_{k,p}.
\]
\medskip

\noindent{\bf Step 4. Stationarity.}
Recall the Brownian shift \((\theta_h)_{h\in\R}\) defined as follows,
\[
\theta_h\omega(\cdot)=\omega(\cdot+h)-\omega(h).
\]
Fix \(h\in\R\). For \(S>|h|+1\), define
\(
(w^{S,h},\mu^{S,h},z^{S,h})
\)
as the weak solution on \([-S-h,S-h]\) with initial condition \(\mu_\star\) at time
\(-S-h\) and terminal condition \(\phi_\star\) at time \(S-h\).
By uniqueness and the invariance of the equation under the Brownian shift,
\[
\mu^{S,h}_t(\omega)=\mu^S_{t+h}(\theta_h\omega),
\qquad
\nabla w^{S,h}_t(\omega)=\nabla w^S_{t+h}(\theta_h\omega).
\]
On every compact interval contained in the overlap of \([-S,S]\) and \([-S-h,S-h]\), Lemma \ref{lem.keyuniqueCT} gives
\[
\begin{aligned}
\normpTV{2}{2}{\mu^S_t-\mu^S_{t+h}\circ\theta_h}
&+
\normpHw{2}{2}{\nabla w^S_t-\nabla w^S_{t+h}\circ\theta_h}
\\
&\qquad\leq
C\left(
(1+S+t-|h|)^{-a}
+
(1+S-t-|h|)^{-a}
\right).
\end{aligned}
\]
Letting \(S\to\infty\), we obtain
\[
\bar\mu_t(\omega)=\bar\mu_{t+h}(\theta_h\omega),
\qquad
\bar{\mathcal V}_t(\omega)=\bar{\mathcal V}_{t+h}(\theta_h\omega),
\]
for every \(t,h\in\R\), up to the usual indistinguishable modification. Therefore
\(
(\bar{\mathcal V},\bar\mu)
\)
is stationary.\\

\noindent{\bf Step 5. Identification by finite-horizon problems.}\\
Fix \(t_0<T\). Let \(\bar w_T\) be the potential of \(\bar{\mathcal V}_T\),
normalized by
\[
\nabla \bar w_T=\bar{\mathcal V}_T,
\qquad
\bar w_T(0)=0.
\]
We first solve the backward equation with frozen measure flow \(\bar\mu\):
\[
\left\{
\begin{aligned}
d\widetilde w_t
&=
\left(
-(1+\cwn)\Delta\widetilde w_t
+\frac12|\nabla\widetilde w_t|^2
-f(x,\bar\mu_t)
-2\cwn\div \widetilde z_t
\right)dt
+\sqrt{2\cwn}\,\widetilde z_t\cdot dW_t,
\\
\widetilde w_T&=\bar w_T.
\end{aligned}
\right.
\]
By the well-posedness theory for the backward stochastic
Hamilton--Jacobi equation, this equation admits a unique strong solution
\((\widetilde w,\widetilde z)\) on \([t_0,T]\). We claim that
\[
\nabla\widetilde w_t=\bar{\mathcal V}_t,
\qquad t\in[t_0,T].
\]
Let \(S>|t_0|+|T|+2\). We compare
\((\widetilde w,\widetilde z)\) with the finite-horizon solution
\((w^S,\mu^S,z^S)\), restricted to \([t_0,T]\). Set
\[
a^S_t:=\widetilde w_t-w^S_t,
\qquad
b^S_t:=\widetilde z_t-z^S_t.
\]
Then \((a^S,b^S)\) is a weak solution of
\eqref{eq.stochastic_fokker_planck_dual} with
\[
V_t=V^S_t:=\frac{\nabla\widetilde w_t+\nabla w^S_t}{2},
\qquad
A_t=A^S_t:=f(\cdot,\bar\mu_t)-f(\cdot,\mu^S_t).
\]
The vector field \(V^S\) satisfies the same confinement, contraction, and
Lipschitz bounds, uniformly in \(S\). Therefore, by
Corollary \ref{cor: convergence_BSPDE}, for every \(t\in[t_0,T]\),
\[
\seminormpHw{3}{2}{a^S_t}
\le
C e^{-\lambda(T-t)}\seminormpHw{3}{2}{a^S_T}
+
C\int_t^T e^{-\lambda(s-t)}
\normpHw{3}{2}{A^S_s}\,ds .
\]
Moreover, by \eqref{es:estimate_on_A}, for every \(s\in[t_0,T]\), we have
\[
\normpHw{3}{2}{A^S_s}
\le
\normpHw{2}{2}{A^S_s}
\le
C
\EP{
1+\normxTV{2}{\bar{\mu}_s}^2+\normxTV{2}{\mu^S_s}^2
}^{1/4}
\EP{
\normxTV{2}{\bar{\mu}_s-\mu^S_s}^2
}^{1/4}.
\]
Hence, by the convergence of \(\mu^S\) to \(\bar\mu\), together with the
uniform moment bounds, we obtain
\[
\sup_{t_0\le s\le T}\normpHw{3}{2}{A^S_s}
\longrightarrow 0.
\]
On the other hand, for the terminal condition,
\[
\seminormpHw{3}{2}{a^S_T}
\le
\normpHw{3}{2}{\nabla a^S_T}
=
\normpHw{2}{2}{\bar{\mathcal V}_T-\nabla w^S_T}.
\]
Thus, by the convergence of \(\nabla w^S_T\) to \(\bar{\mathcal V}_T\), we have
\[
\seminormpHw{3}{2}{a^S_T}
\longrightarrow 0.
\]
Returning to the stability estimate above, we deduce that
\[
\sup_{t_0\le t\le T}\seminormpHw{3}{2}{a^S_t}
\longrightarrow 0.
\]
Finally, using the uniform Lipschitz bounds on
\(\bar{\mathcal V}\) and \(\nabla w^S\), which follow from
Theorem \ref{thm:uniform_semiconvexity_BSHJB}, and applying
\eqref{es:first_derivate_bound_with_second_and_zero}, we obtain
\[
\sup_{t_0\le t\le T}
\normpHw{3}{2}{\nabla\widetilde w_t-\nabla w^S_t}
\longrightarrow 0.
\]
Combining this with the convergence of \(\nabla w^S\) to
\(\bar{\mathcal V}\), we conclude that
\[
\nabla\widetilde w=\bar{\mathcal V}
\qquad\text{on }[t_0,T].
\]
Finally, as shown in Step 3, \(\bar\mu\) is a weak solution of
\eqref{eq.stochastic_fokker_planck} with drift
\(V=\bar{\mathcal V}\). This completes the proof of the lemma.
\end{proof}

We can now state the main turnpike result. The stationary pair constructed above provides the reference regime, while the two-sided stability estimate separates the influence of the initial condition from that of the terminal condition. As a consequence, any finite-horizon equilibrium remains close to the stationary regime in the interior of a long time interval, with polynomial boundary layers near \(t_0\) and \(T\). The same argument, combined with the stationary integration-by-parts identity, also identifies the long-time average of the value function with the averaged stationary cost.

\begin{thm}\label{thm:main_turnpike}
Fix $C_0>0$ and $t_0,T\in \R$. Let $(\bar{\mathcal{V}}, \bar{\mu})$ be the stationary solution as defined in Lemma \ref{lem.stationary_solution_MFG} and, for $T>t_0$, let $(u^T, m^T, v^T)$ be a strong solution to \eqref{eq.MFGCN} on the time interval $[t_0,T]$ with deterministic initial condition $m _{t_0}^T = \hat m_0\in\mathcal{P}_2$.
Then, for any $p \in [1, +\infty)$ and $\delta \in (0,1]$, there exists $C_{p,\delta}$, depending only on $\hat m_0$, $\kappa_0$, $\epsilon_0$, $C_0$, $f$, and $d$ only, with $a_{p,\delta}>0$ depending only on $p$ and $\delta$, such that,
\begin{equation}
\normpTV{2}{p}{(m^T-\bar \mu)_t} + \normpHw{1-\delta}{p}{(\nabla u^T - \bar{\mathcal{V}})_t} \leq C_{p,\delta} ( (t - t_0 + 1)^{-a_{p,\delta}} + (T - t + 1)^{-a_{p,\delta}} ),
\end{equation}
for any $ t \in [t_0 +2, T-2]$. Moreover, for any fixed $t>t_0$,
\be
\lim_{T \to \infty} \normxHw{2}{\tfrac{1}{T} \uT - \bar \lambda} = 0, \qquad \text{in } L^p(\Omega),
\ee
for any $p\in[1,+\infty)$, where,
\begin{align*}
\bar \lambda = \EP{\inte \left( \tfrac{1}{2} |\bar{\mathcal{V}}_t(x)|^2 + f (x, \bar \mu_t) \right) \bar \mu_t(x) dx }.
\end{align*}
\end{thm}

\begin{proof}
The proof has two parts. We first compare the finite-horizon equilibrium with the realization of the stationary pair on the same interval. The stability estimate gives convergence away from the initial and terminal layers. We then integrate the MFG system against the density and use stationarity to identify the averaged running cost. The ergodic theorem for the Brownian shift yields the deterministic constant appearing in the long-time average of the value function.\\

\noindent{\bf Step 1. Convergence of the finite-horizon solution to the stationary pair.}

Fix \(T>t_0+4\). Let \(\bar w_T\) be the potential of
\(\bar{\mathcal V}_T\), normalized by
\[
\nabla \bar w_T=\bar{\mathcal V}_T,
\qquad
\bar w_T(0)=0.
\]
Let \((\widetilde w^T,\bar\mu,\widetilde z^T)\) be the solution on
\([t_0,T]\) obtained in Lemma~\ref{lem.stationary_solution_MFG}, namely the solution to
\[
\left\{
\begin{aligned}
d\widetilde w^T_t
&=
\left(
-(1+\cwn)\Delta \widetilde w^T_t
+\frac12|\nabla \widetilde w^T_t|^2
-f(x,\bar\mu_t)
-2\cwn\div \widetilde z^T_t
\right)dt
+\sqrt{2\cwn}\,\widetilde z^T_t\cdot dW_t,
\\
\widetilde w^T_T&=\bar w_T,
\end{aligned}
\right.
\]
and
\[
\nabla\widetilde w^T_t=\bar{\mathcal V}_t,
\qquad
t\in[t_0,T].
\]
Moreover, \(\bar\mu\) solves the forward equation with drift
\(\bar{\mathcal V} = \nabla\widetilde w^T\). We compare \((u^T,m^T,v^T)\) with
\((\widetilde w^T,\bar\mu,\widetilde z^T)\) on \([t_0,T]\).
By Lemma~\ref{lem.keyuniqueCT}, applied to these two solutions, there exist
\(a>0\) and \(C>0\), independent of \(T\), such that for every
\(t\in[t_0+2,T-2]\),
\[
\begin{aligned}
\normpTV{2}{2}{m^T_t-\bar\mu_t}
+
\normpHw{2}{2}{\nabla u^T_t-\bar{\mathcal V}_t}
&+
\seminormpHw{2}{2}{u^T_t-\widetilde w^T_t}\\
&\leq
C\Big(
(t-t_0+1)^{-a}
+
(T-t+1)^{-a}
\Big).
\end{aligned}
\]
Indeed, the assumptions of Lemma~\ref{lem.keyuniqueCT} are satisfied uniformly
in \(T\): the initial datum \(\hat m_0\) has finite second moment, the stationary
measure \(\bar\mu_{t_0}\) has uniformly bounded weighted moments, and the
terminal data \(g\) and \(\bar w_T\) have uniformly bounded weighted
semi-norms. The latter follows from the normalization \(\bar w_T(0)=0\), the
linear growth of \(\bar{\mathcal V}_T\), and the uniform Lipschitz bound on
\(\bar{\mathcal V}\).\\

This proves the estimate for \(p=2\) and weight \(2\). The estimate for general
\(p\in[1,\infty)\) follows by interpolation. More precisely, the uniform moment
bounds on \(m^T\) and \(\bar\mu\) imply that, for every \(q<\infty\),
\[
\sup_{T>t_0+4}\sup_{t_0\leq t\leq T}
\normpTV{2}{q}{m^T_t-\bar\mu_t}<\infty.
\]
Interpolating between the \(L^2_\omega\)-decay above and this uniform
\(L^q_\omega\)-bound gives, after decreasing the exponent \(a\) if necessary,
\[
\normpTV{2}{p}{m^T_t-\bar\mu_t}
\leq
C_p\Big(
(t-t_0+1)^{-a_p}
+
(T-t+1)^{-a_p}
\Big).
\]
Similarly, since
\[
\sup_{T>t_0+4}\sup_{t_0\leq t\leq T}
\left(
\normxHw{1}{\nabla u^T_t}
+
\normxHw{1}{\bar{\mathcal V}_t}
\right)
\leq C
\qquad\text{a.s.},
\]
the weighted interpolation inequality
\[
\normxHw{1-\delta}{F}
\leq
C_\delta
\normxHw{2}{F}^{\delta}
\normxHw{1}{F}^{1-\delta},
\qquad
\delta\in(0,1],
\]
applied to
\[
F=\nabla u^T_t-\bar{\mathcal V}_t,
\]
together with the preceding \(L^2_\omega\)-estimate and interpolation in
\(\omega\), yields
\[
\normpHw{1-\delta}{p}{\nabla u^T_t-\bar{\mathcal V}_t}
\leq
C_{p,\delta}
\Big(
(t-t_0+1)^{-a_{p,\delta}}
+
(T-t+1)^{-a_{p,\delta}}
\Big).
\]
Therefore,
\[
\normpTV{2}{p}{m^T_t-\bar\mu_t}
+
\normpHw{1-\delta}{p}{\nabla u^T_t-\bar{\mathcal V}_t}
\leq
C_{p,\delta}
\Big(
(t-t_0+1)^{-a_{p,\delta}}
+
(T-t+1)^{-a_{p,\delta}}
\Big),
\]
for every \(t\in[t_0+2,T-2]\).

\medskip

\noindent{\bf Step 2. Identification of the long-time average.}

Fix \(t>t_0\). We first prove the long-time average for the stationary
finite-horizon solution \(\widetilde w^T\). Set
\[
Y^T_s:=\int_{\R^d}\widetilde w^T_s(x)\,\bar\mu_s(dx),
\qquad
s\in[t,T],
\]
and
\[
\ell_s
:=
\int_{\R^d}
\left(
\frac12|\bar{\mathcal V}_s(x)|^2
+
f(x,\bar\mu_s)
\right)
\bar\mu_s(dx).
\]
We claim that
\[
Y^T_t
=
\EPt{
Y^T_T+\int_t^T \ell_s\,ds
}.
\]
Indeed, applying the stochastic integration by parts formula to
\[
\int_{\R^d}\widetilde w^T_s(x)\,\bar\mu_s(dx),
\]
and using the equations satisfied by \(\widetilde w^T\) and \(\bar\mu\), all
second-order terms and common-noise correction terms cancel. Since
\(\nabla\widetilde w^T_s=\bar{\mathcal V}_s\), the drift is
\[
-\int_{\R^d}
\left(
\frac12|\bar{\mathcal V}_s(x)|^2
+
f(x,\bar\mu_s)
\right)
\bar\mu_s(dx)
=
-\ell_s.
\]
Thus
\[
dY^T_s=-\ell_s\,ds+dM_s
\]
for some martingale \(M\), and the claim follows by integrating from \(t\) to
\(T\) and taking conditional expectation with respect to \(\mathcal F_t\). By the uniform linear growth of \(\bar{\mathcal V}\), the normalization
\(\bar w_T(0)=0\), and the uniform second-moment bound on \(\bar\mu_T\), we have
\[
\sup_{T>t}\EP{|Y^T_T|^p}<\infty.
\]
for any $p\in[1,+\infty)$. From now on, we always write $p$ to denote an arbitrary $p$. Hence
\[
\frac{1}{T}Y^T_T\longrightarrow0
\qquad\text{in }L^p(\Omega).
\]
Moreover, the process \((\bar{\mathcal V},\bar\mu)\) is stationary, and therefore
\((\ell_s)_{s\in\R}\) is stationary. Since \(\ell_0\in L^1(\Omega)\), the
ergodic theorem gives
\[
\frac1T\int_t^T \ell_s\,ds
\longrightarrow
\EP{\ell_0}
=
\bar\lambda
\qquad
\text{a.s. and in }L^p(\Omega),
\]
where
\[
\bar\lambda
:=
\EP{
\int_{\R^d}
\left(
\frac12|\bar{\mathcal V}_0(x)|^2
+
f(x,\bar\mu_0)
\right)
\bar\mu_0(dx)
}.
\]
By stationarity, the same value is obtained if \(0\) is replaced by any
\(t\in\R\). Since \(\bar\lambda\) is deterministic, conditional expectation
preserves the \(L^1\)-limit, and thus
\[
\frac{Y^T_t}{T}
\longrightarrow
\bar\lambda
\qquad
\text{in }L^p(\Omega).
\]
We now pass from the \(\bar\mu_t\)-average of \(\widetilde w^T_t\) to the
function \(\widetilde w^T_t\) itself. Since
\(\nabla\widetilde w^T_t=\bar{\mathcal V}_t\) and
\(\bar{\mathcal V}_t\) has linear growth, for every \(x,y\in\R^d\),
\[
|\widetilde w^T_t(x)-\widetilde w^T_t(y)|
\leq
C(1+|x|+|y|)|x-y|
\leq
C\bigl(\langle x\rangle^2+\langle y\rangle^2\bigr).
\]
Therefore,
\[
\normxHw{2}{\widetilde w^T_t-Y^T_t}
\leq
C\left(1+\normxTV{2}{\bar\mu_t}\right).
\]
Taking expectation and using the uniform moment bound on \(\bar\mu_t\), we get
\[
\frac1T
\normpHw{2}{p}{\widetilde w^T_t-Y^T_t}
\longrightarrow0.
\]
Consequently,
\[
\normpHw{2}{p}{\frac{\widetilde w^T_t}{T}-\bar\lambda}
\longrightarrow0.
\]
It remains to compare \(u^T\) with \(\widetilde w^T\). By the comparison
principle for the backward stochastic Hamilton--Jacobi equation,
\[
\normpHw{2}{p}{u^T_t-\widetilde w^T_t}
\leq
C
+
C\int_t^T
\normpHw{2}{p}{f(\cdot,m^T_s)-f(\cdot,\bar\mu_s)}
\,ds.
\]
Here the first constant comes from the uniformly bounded weighted norm of the
terminal difference \(g-\bar w_T\). Recall the estimate on \(f\),
\[
\normxHw{2}{f(\cdot,m^T_s)-f(\cdot,\bar\mu_s)}
\leq
C\bigl(
1+M_2(m^T_s)+M_2(\bar\mu_s)
\bigr)
d_2(m^T_s,\bar\mu_s).
\]
Using the uniform moment bounds and the estimate from Step 1, we obtain, after
possibly decreasing \(a_p\),
\[
\normpHw{2}{p}{f(\cdot,m^T_s)-f(\cdot,\bar\mu_s)}
\leq
C
\Big(
(s-t_0+1)^{-a_p}
+
(T-s+1)^{-a_p}
\Big)
\]
for \(s\in[t_0+2,T-2]\), while the same quantity is uniformly bounded on the two
end intervals. Hence, for fixed \(t>t_0\),
\[
\frac1T
\normpHw{2}{p}{u^T_t-\widetilde w^T_t}
\leq
\frac{C}{T}
+
\frac{C}{T}
\int_t^T
\Big(
(s-t_0+1)^{-a_p}
+
(T-s+1)^{-a_p}
\Big)\,ds
\longrightarrow0.
\]
Combining this with the convergence of \(\widetilde w^T_t/T\), we conclude that
\[
\normpHw{2}{p}{\frac{u^T_t}{T}-\bar\lambda}
\longrightarrow0.
\]
This completes the proof.
\end{proof}




\appendix

\section{A two-sided Gronwall-type argument}
\label{sec:AppendExpo}

Let \(r>2\), \(\lambda>0\), and \(C_0>0\). We denote by
\(\mathcal E_r(T)=\mathcal E_r(T,\lambda,C_0)\) the set of nonnegative maps
\(\alpha,\beta,\gamma\in L^1([0,T])\), with \(\alpha,\gamma\) c\`adl\`ag, such that, for every
\(0\le t_1\le t_2\le T\),
\begin{equation}
\label{hypexpo1}
\int_{t_1}^{t_2}\beta(t)\,dt
\le
C_0\Big(\sqrt{\alpha(t_1)\gamma(t_1)}+\sqrt{\alpha(t_2)\gamma(t_2)}\Big),
\end{equation}
\begin{equation}
\label{hypexpo2}
\gamma(t_2)
\le
C_0e^{-\lambda(t_2-t_1)}\gamma(t_1)
+
C_0\left(\int_{t_1}^{t_2}\beta(t)\,dt\right)^{2/r},
\end{equation}
\begin{equation}
\label{hypexpo3}
\int_{t_1}^{t_2}\gamma(t)^{r/2}\,dt
\le
C_0\gamma(t_1)^{r/2}
+
C_0\int_{t_1}^{t_2}\beta(t)\,dt,
\end{equation}
and
\begin{equation}
\label{hypexpo4}
\alpha(t_1)
\le
C_0e^{-\lambda(t_2-t_1)}\alpha(t_2)
+
C_0\sup_{t_1\le t\le t_2}\gamma(t)^{1/2}.
\end{equation}

\begin{lem}
\label{lem.expodecay}
Let \(r>2\). There exist constants \(a_r>0\) and \(C>0\), depending only on
\(r,\lambda,C_0\), such that, for every \(T\ge1\), every
\((\alpha,\beta,\gamma)\in\mathcal E_r(T)\), and every \(t\in[0,T]\),
\begin{equation}
\label{eq:general_twosided_decay}
\alpha(t)+\gamma(t)
\le
C\Big((1+t)^{-a_r}+(1+T-t)^{-a_r}\Big)
\bigl(1+\alpha(T)+\gamma(0)\bigr).
\end{equation}
One may take \(a_r=1/r^2\).
\end{lem}

\begin{proof}
Set \(M:=1+\alpha(T)+\gamma(0)\). Replacing
\((\alpha,\beta,\gamma)\) by \((\alpha/M,\beta/M,\gamma/M)\), we may assume
\[
\alpha(T)+\gamma(0)\le1.
\]
The four assumptions \eqref{hypexpo1}--\eqref{hypexpo4} are preserved, with the same constant \(C_0\), since \(M\ge1\), \(2/r<1\), and \(r/2>1\). Let 
\[
B:=\int_0^T\beta(t)\,dt.
\] 
By \eqref{hypexpo2}, for every \(t\in[0,T]\),
\[
\gamma(t)\le C+C B^{2/r}.
\]
By \eqref{hypexpo4}, applied on \([t,T]\), we also get
\[
\alpha(t)\le C+C\sup_{t\le s\le T}\gamma(s)^{1/2}\le C+C B^{1/r}.
\]
Using \eqref{hypexpo1} on \([0,T]\), we obtain
\[
B\le C\Big(\sqrt{\alpha(0)\gamma(0)}+\sqrt{\alpha(T)\gamma(T)}\Big)
\le C\bigl(1+B^{1/(2r)}+B^{1/r}\bigr).
\]
Since \(r>2\), this implies \(B\le C\). Hence
\begin{equation}
\label{eq:appendix_uniform_bound}
\sup_{0\le t\le T}\bigl(\alpha(t)+\gamma(t)\bigr)\le C.
\end{equation}
Moreover, by \eqref{hypexpo3} on \([0,T]\),
\begin{equation}
\label{eq:appendix_gamma_integral_bound}
\int_0^T\gamma(t)^{r/2}\,dt\le C.
\end{equation}

We now prove the decay estimate. If \(T<2\), \eqref{eq:general_twosided_decay} follows directly from \eqref{eq:appendix_uniform_bound}. Assume \(T\ge2\), and fix \(1\le\tau\le T/2\). By \eqref{eq:appendix_gamma_integral_bound}, we may choose
\(s_1\in(0,\tau/2)\) and \(s_2\in(T-\tau/2,T)\) such that
\[
\gamma(s_1)+\gamma(s_2)\le C\tau^{-2/r}.
\]
Then \eqref{hypexpo1} and \eqref{eq:appendix_uniform_bound} give
\begin{equation}
\label{eq:appendix_beta_middle_bound}
\int_{\tau/2}^{T-\tau/2}\beta(t)\,dt
\le
\int_{s_1}^{s_2}\beta(t)\,dt
\le
C\bigl(\gamma(s_1)^{1/2}+\gamma(s_2)^{1/2}\bigr)
\le
C\tau^{-1/r}.
\end{equation}
For every \(t\in[\tau,T-\tau/2]\), applying \eqref{hypexpo2} on \([\tau/2,t]\), and then using
\eqref{eq:appendix_uniform_bound} and \eqref{eq:appendix_beta_middle_bound}, yields
\[
\gamma(t)
\le
Ce^{-\lambda(t-\tau/2)}
+
C\left(\int_{\tau/2}^{t}\beta(s)\,ds\right)^{2/r}
\le
C e^{-\lambda\tau/2}+C\tau^{-2/r^2}
\le
C(1+\tau)^{-2/r^2}.
\]
Hence, for every \(t\in[\tau,T-\tau]\), applying \eqref{hypexpo4} on
\([t,T-\tau/2]\), we obtain
\[
\alpha(t)
\le
Ce^{-\lambda(T-\tau/2-t)}
+
C\sup_{t\le s\le T-\tau/2}\gamma(s)^{1/2}
\le
C e^{-\lambda\tau/2}+C(1+\tau)^{-1/r^2}
\le
C(1+\tau)^{-1/r^2}.
\]
Therefore, for every \(t\in[\tau,T-\tau]\),
\begin{equation}
\label{eq:appendix_middle_decay}
\alpha(t)+\gamma(t)\le C(1+\tau)^{-1/r^2}.
\end{equation}

Finally, take \(\tau=t\wedge(T-t)\) when \(t\wedge(T-t)\ge1\), and use
\eqref{eq:appendix_middle_decay}. When \(t\wedge(T-t)<1\), use instead the uniform bound
\eqref{eq:appendix_uniform_bound}. In both cases,
\[
\alpha(t)+\gamma(t)
\le
C\Big((1+t)^{-1/r^2}+(1+T-t)^{-1/r^2}\Big).
\]
Rescaling back by \(M=1+\alpha(T)+\gamma(0)\) proves
\eqref{eq:general_twosided_decay}.
\end{proof}

\section{Lemmas related to Measurability, Regularity, and Integrability}

\begin{lem}\label{lem: progressive-measurability-measure-valued}
Let \(S\subset \mathcal{M}_2(\R^d)\) be separable with respect to the norm
\(\normxTV{2}{\cdot}\). Set \(X=(X_t)_{t\ge0}\) be an \(S\)-valued adapted process on a filtered probability space
\((\Omega,\mathcal F,(\mathcal F_t)_{t\ge0},\P)\).
Assume that for every \(\omega\in\Omega\), the path
\[
t\longmapsto X_t(\omega)
\]
is continuous on \([0,\infty)\) for the topology \(\sigma(\mathcal{M}_2(\R^d),\Hwx{2}{})\). Then \(X\) is $\mathbb{F}$-progressively measurable with respect to the Borel \(\sigma\)-field
\(\mathcal B(S)\) induced by the norm \(\normxTV{2}{\cdot}\) on \(S\).
\end{lem}

\begin{proof}
Since \(\R^d\) is a Polish space, there exists a countable family
\((g_n)_{n\ge1}\subset BC\) which separates finite signed measures on \(\R^d\).
Define
\[
f_n(x):=(1+|x|^2)g_n(x),\qquad x\in\R^d,\ n\ge1.
\]
Then \(f_n\in \Hwx{2}{}\) for every \(n\), and the family \((f_n)_{n\ge1}\)
separates points of \(\mathcal{M}_2\). 
Indeed, if \(\mu,\nu\in \mathcal{M}_2(\R^d)\) and
\[
\int_{\R^d} f_n\,d\mu=\int_{\R^d} f_n\,d\nu
\qquad\text{for all }n\ge1,
\]
then, setting
\[
d\tilde\mu:=(1+|x|^2)\,d\mu,
\qquad
d\tilde\nu:=(1+|x|^2)\,d\nu,
\]
we get
\[
\int_{\R^d} g_n\,d\tilde\mu=\int_{\R^d} g_n\,d\tilde\nu
\qquad\text{for all }n\ge1.
\]
Hence \(\tilde\mu=\tilde\nu\), and therefore \(\mu=\nu\).
For each \(n\ge1\), define the real-valued process
\[
\mathcal{Y}_t^n:=\int_{\R^d} f_n(x)\,X_t(dx),\qquad t\ge0.
\]
Since \(f_n\in \Hwx{2}{}\), the map
\[
(\mathcal{M}_2, \normxTV{2}{\cdot}) \ni \mu\longmapsto \int_{\R^d} f_n\,d\mu \in \R
\]
is continuous, hence Borel on \(S\).
Because \(X_t\) is \(\mathcal F_t\)-measurable, each \(\mathcal{Y}_t^n\) is \(\mathcal F_t\)-measurable,
so \(\mathcal{Y}^n\) is adapted. Moreover, by the pathwise \(\sigma(\mathcal{M}_2,\Hwx{2}{})\)-continuity of \(X\), for every \(\omega\),
the map
\[
t\longmapsto \mathcal{Y}_t^n(\omega)
=
\int_{\R^d} f_n\,dX_t(\omega)
\]
is continuous on \([0,\infty)\).
Therefore each \(\mathcal{Y}^n\) is a real-valued adapted continuous process, hence progressively measurable. Now define
\[
\mathcal{Y}:=\bigl(\mathcal{Y}^{(1)},\mathcal{Y}^{(2)},\dots\bigr)\in\R^{\N},\qquad t\ge0.
\]
Since each coordinate process \(\mathcal{Y}^n\) is progressively measurable, the \(\R^{\N}\)-valued process \(\mathcal{Y}\) is progressively measurable with respect to the product Borel \(\sigma\)-field on \(\R^{\N}\). Next define
\[
\varDelta :S\to\R^{\N},\qquad
\varDelta(\mu):=\left(\int_{\R^d} f_n\,d\mu\right)_{n\ge1}.
\]
Because \((f_n)\) separates points of \(\mathcal{M}_2(\R^d)\), the map \(\varDelta\) is injective on \(S\).
Each coordinate of \(\varDelta\) is \(\mathcal B(S)\)-measurable, hence \(\varDelta\) is \(\mathcal B(S)\)-measurable.
Since \(S\) is a separable metric space, \((S,\mathcal B(S))\) is a standard Borel space.
By the Kuratowski theorem \cite[Corollary 3.3]{Pa05}, \(\varDelta(S)\) is a Borel subset of \(\R^{\N}\) and the inverse map
\(
\varDelta^{-1}:\varDelta(S)\to S
\)
is Borel measurable. Finally, for every \(t\ge0\),
\[
X_t=\varDelta^{-1}(\mathcal{Y}_t),
\]
since \(\mathcal{Y}_t=\varDelta(X_t)\) and \(X_t\in S\).
Therefore, for every \(T>0\), the map
\[
(\omega,t)\longmapsto X_t(\omega)=\varDelta^{-1}(\mathcal{Y}_t(\omega)),
\qquad (\omega,t)\in\Omega\times[0,T],
\]
is \(\mathcal F_T\otimes\mathcal B([0,T])/\mathcal B(S)\)-measurable, because
\((\omega,t)\mapsto \mathcal{Y}_t(\omega)\) is progressively measurable and \(\varDelta^{-1}\) is Borel on \(\varDelta(S)\). Hence \(X\) is progressively measurable as an \(S\)-valued process.
\end{proof}

\medskip

\begin{lem}[A reinforced de la Vall\'ee--Poussin function]\label{lem: reinforced_delaValleePoussin}
Let \(\mu\) be a finite nonnegative measure on \(\mathbb{R}^d\) such that
\[
\int_{\mathbb{R}^d} \langle x\rangle^2 \,\mu(dx)<\infty.
\]
Then there exists an even convex function
\[
\Phi\in C^2(\mathbb{R};[1,\infty))
\]
such that
\[
\Phi'(0)=0,
\qquad
\frac{\Phi(r)}{1+r^2}\longrightarrow +\infty
\quad\text{as }r\to\infty,
\qquad
\int_{\mathbb{R}^d}\Phi(|x|)\,\mu(dx)<\infty,
\]
and, for all \(r\ge0\),
\begin{equation}\label{eq:reinforced_dvp_derivative_bound}
|\Phi'(r)|+|\Phi''(r)|
\le
C_\Phi \frac{\Phi(r)}{1+r},
\end{equation}
for some constant \(C_\Phi>0\).
\end{lem}

\begin{proof}
This is a strengthened version of the de la Vallée--Poussin
construction. Choose \(R_{n+1}\ge 4R_n\ge 4\) such that
\[
 \int_{\{|x|\ge R_n\}}\langle x\rangle^2\,\mu(dx)\le 2^{-n},
\]
and let \(\chi\in C^\infty([0,\infty);[0,1])\) be nondecreasing,
with \(\chi=0\) on \([0,1]\) and \(\chi=1\) on \([2,\infty)\). Set
\[
 \theta(r):=1+\sum_{n\ge1}\chi(r/R_n),
 \qquad
 \Phi(r):=1+\int_0^{|r|}2s\theta(s)\,ds.
\]
The separation \(R_{n+1}\ge4R_n\) implies
\[
 r\theta'(r)\le C,
 \qquad
 \theta(r/2)\ge \theta(r)-1,
\]
and, since \(\theta\ge1\), also
\[
 \theta(r/2)\ge \frac12\theta(r).
\]
Consequently,
\[
 \Phi(r)\ge c r^2\theta(r),
 \qquad
 \Phi'(r)=2r\theta(r),
 \qquad
 \Phi''(r)=2\theta(r)+2r\theta'(r)
 \quad (r>0).
\]
It follows that \(\Phi(r)/(1+r^2)\to\infty\) and
\[
 |\Phi'(r)|+|\Phi''(r)|
 \le C_\Phi\frac{\Phi(r)}{1+r},
 \qquad r\ge0.
\]
Moreover,
\[
 \Phi(|x|)
 \le 1+|x|^2
   +\sum_{n\ge1}|x|^2\mathbf 1_{\{|x|\ge R_n\}},
\]
so that
\[
 \int_{\mathbb R^d}\Phi(|x|)\,\mu(dx)
 \le \mu(\mathbb R^d)
   +\int_{\mathbb R^d}|x|^2\,\mu(dx)
   +\sum_{n\ge1}2^{-n}<\infty.
\]
Finally, since \(\theta=1\) near the origin, \(\Phi(r)=1+r^2\)
there; hence its even extension belongs to \(C^2(\mathbb R)\).
\end{proof}

\medskip

\begin{lem}\label{lem: conditional_expectation_random_measure_pairing}
Let $k\in \N$ and $\mathcal F\subset \mathcal G$ be a sub-$\sigma$-field. Let
\(
\mu:\Omega\to \mathcal M_k(\R^d)
\)
be strongly $\mathcal F$-measurable, and let
\(
g:\Omega\times \R^d\to \R
\)
be jointly $\mathcal G\otimes \mathcal B(\R^d)$-measurable such that
\(
g(\omega,\cdot)\in \Hwx{k}{}
\)
almost surely. Assume moreover that
\[
\normxHw{k}{g} \cdot \normxTV{k}{\mu} 
\in L^1(\Omega).
\]
Let $f$ be an $\mathcal F\otimes \mathcal B(\R^d)$-measurable function such that, for every fixed $x\in\R^d$,
\[
f(x)=\E\!\left[g(x)\middle|\mathcal F\right]
\qquad \text{a.s.},
\]
and such that
\(
f(\omega,\cdot)\in \Hwx{k}{}(\R^d)
\)
almost surely. Then
\[
\E\left[\int_{\R^d} g(x)\,\mu(dx)\,\middle|\,\mathcal F\right]
=
\int_{\R^d} f(x)\,\mu(dx),
\qquad \text{a.s. .}
\]
\end{lem}

\begin{proof}
Fix a countable dense subset $D\subset \R^d$. For every $q\in D$, since
\[
f(q)=\E\!\left[g(q)\middle|\mathcal F\right]
\qquad \text{a.s.},
\]
we have
\[
|f(q)|
\le
\E\!\left[|g(q)| \middle| \mathcal F\right]
\le
\langle q\rangle^k \E\!\left[\normxHw{k}{g}\middle|\mathcal F\right]
\qquad \text{a.s.}
\]
Intersecting over all $q\in D$, we find a null set $\mathcal N$ such that for every $\omega \notin \mathcal N$ and every $q\in D$,
\[
\frac{|f(\omega,q)|}{\langle q\rangle^k}
\le
\E\!\left[\normxHw{k}{g}\middle|\mathcal F\right](\omega).
\]
Now fix $\omega\notin \mathcal N$. Since $f(\omega,\cdot)\in \Hwx{k}{}(\R^d)$, the function
\(
x\longmapsto {f(\omega,x)}\cdot{\langle x\rangle^{-k}}
\)
is continuous on $\R^d$. By density of $D$ in $\R^d$, the above inequality extends to every $x\in\R^d$. Therefore,
\[
\normxHw{k}{f}
\le
\E\!\left[\normxHw{k}{g}\middle|\mathcal F\right]
\qquad \text{a.s.}
\]
Since $\mu$ is strongly $\mathcal F$-measurable, it follows that
\[
\normxHw{k}{f} \cdot \normxTV{k}{\mu}
\le
\E\!\left[\normxHw{k}{g}\middle|\mathcal F\right] \cdot
\normxTV{k}{\mu}
\in L^1(\Omega).
\]
Hence both pairings
\[
\int_{\R^d} g(x)\,\mu(dx),
\qquad
\int_{\R^d} f(x)\,\mu(dx)
\]
are well-defined and belong to $L^1(\Omega)$. Now, set
\[
\theta:=\normxTV{k}{\mu},
\qquad
u:=
\begin{cases}
\mu/\theta, & \theta>0,\\
0, & \theta=0.
\end{cases}
\]
Then $u$ is strongly $\mathcal F$-measurable and
\(
\normxTV{k}{u} \le 1
\)
almost surely. Since $u$ is strongly $\mathcal F$-measurable, there exists a sequence of $\mathcal F$-simple random variables
\(
u_n=\sum_{j=1}^{N_n}\mathbf 1_{E_j^n}\,\nu_j^n
\)
with $E_j^n\in\mathcal F$ and $\nu_j^n\in \mathcal M_k(\R^d)$ deterministic, such that
\(
\normxTV{k}{u_n-u} \to 0
\)
almost surely. Replacing $u_n$ by a subsequence if necessary, we may moreover assume
\[
\normxTV{k}{u_n-u} \le 1
\qquad \text{a.s. for every }n,
\]
and therefore
\[
\normxTV{k}{u_n} \le 2
\qquad \text{a.s. for every }n.
\]
Define
\[
\mu_n:=\theta\,u_n
=
\sum_{j=1}^{N_n}\xi_j^n\,\nu_j^n,
\qquad
\xi_j^n:=\theta\,\mathbf 1_{E_j^n}.
\]
Then $\mu_n$ is $\mathcal F$-simple, and
\[
\normxTV{k}{\mu_n-\mu}
=
\theta\,\normxTV{k}{u_n-u}
\to 0
\qquad \text{a.s.},
\]
while
\[
\normxTV{k}{\mu_n-\mu}
\le 2\theta=2\normxTV{k}{\mu},
\qquad
\normxTV{k}{\mu_n}
\le 2\theta=2\normxTV{k}{\mu}.
\]
Fix a bounded $\mathcal F$-measurable random variable $H$. Since
\[
\int g\,d\mu_n
=
\sum_{j=1}^{N_n}\xi_j^n\int g\,d\nu_j^n,
\qquad
\int f\,d\mu_n
=
\sum_{j=1}^{N_n}\xi_j^n\int f\,d\nu_j^n,
\]
it suffices to compare the expectations term by term. For each $j$, by the estimate
\[
\left|\xi_j^n\int g\,d\nu_j^n\right|
\le
|\xi_j^n|\,\normxHw{k}{g} \, \normxTV{k}{\nu_j^n},
\]
and the fact that
\[
\sum_{j=1}^{N_n} |\xi_j^n|\,\normxTV{k}{\nu_j^n}
=
\theta\sum_{j=1}^{N_n}\mathbf 1_{E_j^n} \normxTV{k}{\nu_j^n}
=
\theta\, \normxTV{k}{u_n}
\le
2\theta,
\]
we get
\[
\sum_{j=1}^{N_n}
\E\left[
|H|\,|\xi_j^n|\int_{\R^d}|g(x)|\,|\nu_j^n|(dx)
\right]
\le
2\|H\|_{L^\infty}\,
\E\!\left[
\normxHw{k}{g} \,\normxTV{k}{\mu}
\right]
<\infty.
\]
Hence Fubini's theorem applies, and we obtain
\begin{align*}
\E\left[H\int g\,d\mu_n\right]
&=
\sum_{j=1}^{N_n}
\E\left[
H\xi_j^n \int_{\R^d} g(x)\,\nu_j^n(dx)
\right]
=
\sum_{j=1}^{N_n}
\int_{\R^d}
\E\left[H\xi_j^n g(x)\right]\nu_j^n(dx).
\end{align*}
Since $H\xi_j^n$ is $\mathcal F$-measurable, for every fixed $x$,
\[
\E\left[H\xi_j^n g(x)\right]
=
\E\left[H\xi_j^n\,\E[g(x)\mid \mathcal F]\right]
=
\E\left[H\xi_j^n f(x)\right].
\]
Therefore,
\begin{align*}
\E\left[H\int g\,d\mu_n\right]
&=
\sum_{j=1}^{N_n}
\int_{\R^d}
\E\left[H\xi_j^n f(x)\right]\nu_j^n(dx)
=
\sum_{j=1}^{N_n}
\E\left[
H\xi_j^n \int_{\R^d} f(x)\,\nu_j^n(dx)
\right]
=
\E\left[H\int f\,d\mu_n\right].
\end{align*}
Thus
\[
\E\left[\int g\,d\mu_n\middle|\mathcal F\right]
=
\int f\,d\mu_n
\qquad \text{a.s.}
\]
Finally, we have,
\[
\left|\int g\,d(\mu_n-\mu)\right|
\le
\normxHw{k}{g} \,
\normxTV{k}{\mu_n-\mu}
\le
2 \normxHw{k}{g} \, \normxTV{k}{\mu} ,
\]
and the right-hand side is integrable. Since
\(
\normxTV{k}{\mu_n-\mu} \to 0
\)
a.s., dominated convergence yields
\[
\int g\,d\mu_n \to \int g\,d\mu
\qquad\text{in }L^1(\Omega).
\]
Similarly, using the bound,
\[
\left|\int f\,d(\mu_n-\mu)\right| \le \normxHw{k}{f} \, \normxTV{k}{\mu_n-\mu} \le 2\normxHw{k}{f} \, \normxTV{k}{\mu},
\]
and the right-hand side is integrable, so
\[
\int f\,d\mu_n \to \int f\,d\mu
\qquad\text{in }L^1(\Omega).
\]
In particular, since each $\int f\,d\mu_n$ is $\mathcal F$-measurable, so is $\int f\,d\mu$. Now let $H$ be any bounded $\mathcal F$-measurable random variable. Then
\begin{align*}
\E\left[H\int g\,d\mu\right]
&=
\lim_{n\to\infty}\E\left[H\int g\,d\mu_n\right]
=
\lim_{n\to\infty}\E\left[H\int f\,d\mu_n\right]
=
\E\left[H\int f\,d\mu\right].
\end{align*}
Therefore
\[
\E\left[\int_{\R^d} g(x)\,\mu(dx)\middle|\mathcal F\right]
=
\int_{\R^d} f(x)\,\mu(dx),
\qquad \text{a.s.}
\]
This concludes the proof.
\end{proof}

\begin{lem}\label{lem: continuity_volterra_singular_source}
Fix \(k\in\N\), \(0 \leq \alpha < 1\), and \(T>0\). Let \( H:(0,T]\times\R^d\to\R \)
be measurable and assume that
\[
\normxLinftyw{k}{H(s,\cdot)}\le \frac{M}{\sqrt{s}},
\qquad s\in(0,T].
\]
For \(\tau\in[0,T]\), define
\[
U_\tau(x):=
\int_0^\tau\int_{\R^d}\nabla\Gamma_{\tau-s}(x-z)\,H(s,z)\,dz\,ds.
\]
Then the following hold:
\begin{itemize}
\item[(i)] For every \(\tau\in(0,T]\),
\begin{equation}\label{eq:volterra_borderline_growth}
\normxxHw{k}{0,\alpha}{U_\tau}
\le
C_{\alpha} M\, \tau^{-\alpha/2}.
\end{equation}

\item[(ii)] For every \(0<\delta<T\), the map
\(
[\delta,T]\ni \tau \longmapsto U_\tau
\)
is continuous in the weighted H\"older space underlying the norm \(\normxxHw{k}{0,\alpha}{\cdot}\). Specially, the map 
\(
[\delta,T] \times \R^d \ni (\tau,x) \longmapsto U_\tau(x)
\)
is a continuous function.
\end{itemize}
\end{lem}

\begin{proof}
We use the standard heat-semigroup
Schauder estimate
\[
\normxxHw{k}{0,\alpha}{\nabla \Gamma_t \ast f}
 \le C t^{-(1+\alpha)/2}\normxLinftyw{k}{f},
\]
see \cite[(1.12), (1.14) and Section~4.1]{LR21}.
Its polynomially weighted version follows from the same Gaussian-kernel
argument, using
\(\langle x\rangle^k\lesssim
\langle x-z\rangle^k\langle z\rangle^k\).
Consequently,
\[
 \normxxHw{k}{0,\alpha}{U_\tau}
 \le C \int_0^\tau
 (\tau-s)^{-(1+\alpha)/2}s^{-1/2}\,ds
 =C
 \tau^{-\alpha/2}.
\]
Continuity for \(\tau\ge\delta\) follows by splitting the integral near
\(s=\tau\), using continuity of the heat semigroup on the remaining
part and the integrability of
\((\tau-s)^{-(1+\alpha)/2}\) on the short terminal interval.
\end{proof}

\begin{lem}\label{lem: continuity_volterra_hessian_singular_source}
Fix \(k\in\N\), \(0<\alpha<1\), \(0\le \alpha'<\alpha\), and \(T>0\). Let
\(
H:(0,T]\times\R^d\to\R
\)
be measurable and assume that
\[
\normxxHw{k}{0,\alpha}{H(s,\cdot)}
\le
\frac{M}{s^{(1+\alpha)/2}},
\qquad s\in(0,T].
\]
For \(\tau\in[0,T]\), define
\[
V_\tau(x):=
\int_0^\tau\int_{\R^d}\nabla^2\Gamma_{\tau-s}(x-z)\,H(s,z)\,dz\,ds.
\]
Then the following hold:
\begin{itemize}
\item[(i)] For every \(\tau\in(0,T]\),
\begin{equation}\label{eq:volterra_hessian_borderline_growth}
\normxxHw{k}{0,\alpha'}{V_\tau}
\le
C_{\alpha,\alpha'} M\, \tau^{-(1+\alpha')/2}.
\end{equation}

\item[(ii)] For every \(0<\delta<T\), the map
\(
[\delta,T]\ni \tau \longmapsto V_\tau
\)
is continuous in the weighted H\"older space underlying the norm \(\normxxHw{k}{0,\alpha'}{\cdot}\). In particular, the map
\(
[\delta,T]\times\R^d\ni (\tau,x)\longmapsto V_\tau(x)
\)
is continuous.
\end{itemize}
\end{lem}

\begin{proof}
Using the heat-semigroup Schauder estimate
\[
\normxxHw{k}{0,\alpha'}{\nabla^2 \Gamma_t \ast f}
 \le
 C t^{-1+(\alpha-\alpha')/2}
 \normxxHw{k}{0,\alpha}{f},
\]
which follows from \cite[(1.14) and Section~4.1]{LR21}
and interpolation (the weighted version follows from the same
Gaussian-kernel argument), we obtain
\[
\normxxHw{k}{0,\alpha'}{V_\tau}
 \le C \int_0^\tau
 (\tau-s)^{-1+(\alpha-\alpha')/2}
 s^{-(1+\alpha)/2}\,ds
 =
 C
 \tau^{-(1+\alpha')/2}.
\]
The same cutoff argument near \(s=\tau\), followed by dominated
convergence away from the diagonal, proves continuity on
\([\delta,T]\). Notice that \(\alpha'<\alpha\) is precisely what makes
the terminal singularity integrable.
\end{proof}

\begin{lem}\label{lem: unified_duality_criterion_random_fields_random_measures}
Fix $k\in\N$. Let
\(
X_0
:=
\{
\nu\in\mathcal M_k:\ \langle \nu,\mathbf 1\rangle=0
\},
\)
endowed with the norm \(\normxTV{k}{\cdot}\).
Assume that there exists a sequence \((\nu_n)_{n\ge1}\subset X_0\) such that
\[
\normxTV{k}{\nu_n}\le 1
\qquad
\forall n\ge1,
\]
and such that for every continuous function \(f:\R^d\to\R\) with
\(\seminormxHw{k}{f}<\infty\),
\begin{equation}\label{eq:countable_norming_family_fixed_unified}
\seminormxHw{2}{f}
=
\sup_{n\ge1} |\langle f,\nu_n\rangle|.
\end{equation}
Assume moreover that for every \(\nu\in X_0\),
\begin{equation}\label{eq:dual_characterization_X0_unified}
\normxTV{k}{\nu}
=
\sup\Bigl\{
|\langle f,\nu\rangle|:\ f\in C(\R^d),\ \seminormxHw{k}{f}\le 1
\Bigr\}.
\end{equation}

Let \(1\le r<\infty\), and let \(q:=r^*\), with the convention \(q=\infty\) if \(r=1\).
Then the following hold.

\begin{itemize}
\item[(i)]
Let \(Z:\Omega\times\R^d\to\R\) be such that, for almost every \(\omega\),
\[
Z(\omega,\cdot)\in C(\R^d),
\qquad
\seminormxHw{k}{Z(\omega)}<\infty,
\]
and such that for every deterministic \(\nu\in X_0\), the map
\(
\omega\mapsto \langle Z(\omega),\nu\rangle
\)
is measurable.
Assume that there exists \(C\ge0\) such that
\begin{equation}\label{eq:duality_bound_Z_to_eta_unified}
\bigl|\E[\langle Z,\eta\rangle]\bigr|
\le
C\,\normpTV{k}{r}{\eta}
\end{equation}
for every measurable
\(
\eta:\Omega\to \{ \nu_n \}_{n \in \N}
\)
such that
\(
\eta\in L^r(\Omega;X_0).
\)
Then
\(
\omega\longmapsto \seminormxHw{k}{Z(\omega)}
\)
is measurable and belongs to \(L^q(\Omega)\). More precisely,
\begin{equation}\label{eq:Z_bound_unified}
\seminormpHw{k}{q}{Z}\le C.
\end{equation}

\item[(ii)]
Let \(\eta:\Omega\to X_0\) be strongly measurable such that
\(
\eta\in L^r(\Omega;X_0).
\)
Assume that there exists \(C\ge0\) such that for every random field
\(Z:\Omega\times\R^d\to\R\) satisfying
\[
Z(\omega,\cdot)\in C(\R^d),
\qquad
\seminormxHw{k}{Z(\omega)}<\infty
\qquad\text{for a.e. }\omega,
\]
for every deterministic \(\nu\in X_0\), the map
\(
\omega\mapsto \langle Z(\omega),\nu\rangle
\)
is measurable, and
\(
\seminormpHw{k}{\infty}{Z}<\infty,
\)
one has
\begin{equation}\label{eq:duality_bound_eta_to_Z_unified}
|\E[\langle Z,\eta\rangle]|
\le
C\,\seminormpHw{k}{q}{Z}.
\end{equation}
Then
\begin{equation}\label{eq:eta_bound_unified}
\normpTV{k}{r}{\eta}\le C.
\end{equation}
\end{itemize}
\end{lem}

\begin{proof}
\noindent{\bf Step 1.}
We first prove (i). For \(N\ge1\), set
\[
h_N(\omega):=\max_{1\le n\le N} |\langle Z(\omega),\nu_n\rangle|.
\]
Since \(\omega\mapsto \langle Z(\omega),\nu_n\rangle\) is measurable for every \(n\), \(h_N\) is measurable. By \eqref{eq:countable_norming_family_fixed_unified},
\[
h_N(\omega)\uparrow \seminormxHw{k}{Z(\omega)}
\qquad\text{for a.e. }\omega,
\]
so \(\omega\mapsto \seminormxHw{k}{Z(\omega)}\) is measurable. Define
\[
n_N(\omega):=\min\Bigl\{1\le n\le N:\ |\langle Z(\omega),\nu_n\rangle|=h_N(\omega)\Bigr\},
\]
and
\[
\sigma_N(\omega):=
\begin{cases}
1,& \langle Z(\omega),\nu_{n_N(\omega)}\rangle\ge0,\\
-1,& \langle Z(\omega),\nu_{n_N(\omega)}\rangle<0.
\end{cases}
\]

Assume first that \(1<r<\infty\), so \(1<q<\infty\). For \(M\ge1\), let
\[
\eta_{N,M}(\omega):=(h_N(\omega)\wedge M)^{q-1}\sigma_N(\omega)\nu_{n_N(\omega)}.
\]
Since \(\eta_{N,M}\) is strongly measurable and \((q-1)r=q\), we have that,
\[
\|\eta_{N,M}\|_{L^r(\Omega;X_0)}^r\le \E[(h_N\wedge M)^q]<\infty,
\]
hence \(\eta_{N,M}\in L^r(\Omega;X_0)\). By \eqref{eq:duality_bound_Z_to_eta_unified},
\[
|\E[\langle Z,\eta_{N,M}\rangle]|\le C\,\|\eta_{N,M}\|_{L^r(\Omega;X_0)}.
\]
On the other hand,
\[
\langle Z(\omega),\eta_{N,M}(\omega)\rangle
=
h_N(\omega)(h_N(\omega)\wedge M)^{q-1}
\ge (h_N(\omega)\wedge M)^q,
\]
so
\[
\|h_N\wedge M\|_{L^q_\omega}^q
=
\E[(h_N\wedge M)^q]
\le
\E[\langle Z,\eta_{N,M}\rangle]
\le
C\,\|\eta_{N,M}\|_{L^r(\Omega;X_0)}
\le
C\,\|h_N\wedge M\|_{L^q_\omega}^{q-1}.
\]
Thus \(\|h_N\wedge M\|_{L^q_\omega}\le C\) for all \(N,M\). Letting \(M\to\infty\) and then \(N\to\infty\), monotone convergence gives
\[
\seminormpHw{k}{q}{Z}
=
\lim_{N\to\infty}\|h_N\|_{L^q_\omega}
\le C.
\]
If \(r=1\), then \(q=\infty\). For \(\epsilon>0\), set
\[
A_{N,\epsilon}:=\{\omega:\ h_N(\omega)>C+\epsilon\},
\qquad
\eta_{N,\epsilon}(\omega):=\mathbf 1_{A_{N,\epsilon}}(\omega)\sigma_N(\omega)\nu_{n_N(\omega)}.
\]
Then
\[
\|\eta_{N,\epsilon}\|_{L^1(\Omega;X_0)}\le \P(A_{N,\epsilon}),
\]
while
\[
\langle Z(\omega),\eta_{N,\epsilon}(\omega)\rangle=\mathbf 1_{A_{N,\epsilon}}(\omega)h_N(\omega).
\]
Hence
\[
(C+\epsilon)\P(A_{N,\epsilon})
\le
\E[\langle Z,\eta_{N,\epsilon}\rangle]
\le
|\E[\langle Z,\eta_{N,\epsilon}\rangle]|
\le
C\,\P(A_{N,\epsilon}),
\]
so \(\P(A_{N,\epsilon})=0\). Therefore \(h_N\le C\) a.s. for every \(N\), and letting \(N\to\infty\), we derive that
\[
\seminormpHw{k}{\infty}{Z}\le C.
\]
\noindent{\bf Step 2.}
We now prove (ii). Since \(\eta\) is strongly measurable, after modification on a null set we may assume that \(\eta(\omega)\in E\) for all \(\omega\), where \(E\subset X_0\) is a separable closed subspace. Let \((\mu_j)_{j\ge1}\) be dense in the unit sphere of \(E\). For each \(j,k\ge1\), by \eqref{eq:dual_characterization_X0_unified}, choose \(f_{j,k}\in C(\R^d)\) such that
\[
\seminormxHw{k}{f_{j,k}}\le1,
\qquad
|\langle f_{j,k},\mu_j\rangle|\ge1-2^{-k}.
\]
Enumerate \((f_{j,k})_{j,k\ge1}\) as \((f_n)_{n\ge1}\). Then
\begin{equation}\label{eq:countable_norming_family_on_E_unified_short}
\normxTV{k}{\nu}=\sup_{n\ge1}|\langle f_n,\nu\rangle|,
\qquad \forall \nu\in E.
\end{equation}
Indeed, for \(\nu\in E\) with \(\normxTV{k}{\nu}=1\), choose \(j(k)\) such that \(\normxTV{k}{\nu-\mu_{j(k)}}\le 2^{-k}\); then
\[
|\langle f_{j(k),k},\nu\rangle|
\ge
|\langle f_{j(k),k},\mu_{j(k)}\rangle|-|\langle f_{j(k),k},\nu-\mu_{j(k)}\rangle|
\ge
1-2^{-k}-2^{-k},
\]
and letting \(k\to\infty\) gives \(\sup_n |\langle f_n,\nu\rangle|=1\). Now define
\[
h_N(\omega):=\max_{1\le n\le N} |\langle f_n,\eta(\omega)\rangle|,
\qquad
n_N(\omega):=\min\Bigl\{1\le n\le N:\ |\langle f_n,\eta(\omega)\rangle|=h_N(\omega)\Bigr\},
\]
and
\[
\sigma_N(\omega):=
\begin{cases}
1,& \langle f_{n_N(\omega)},\eta(\omega)\rangle\ge0,\\
-1,& \langle f_{n_N(\omega)},\eta(\omega)\rangle<0.
\end{cases}
\]
Then \(h_N\) is measurable and, by \eqref{eq:countable_norming_family_on_E_unified_short},
\[
h_N(\omega)\uparrow \normxTV{k}{\eta(\omega)}
\qquad\text{for every }\omega.
\]
Assume first that \(1<r<\infty\). For \(M\ge1\), let
\[
Z_{N,M}(\omega,x):=(h_N(\omega)\wedge M)^{r-1}\sigma_N(\omega)f_{n_N(\omega)}(x).
\]
Since \(Z_{N,M}\) is admissible in \eqref{eq:duality_bound_eta_to_Z_unified} and \((r-1)q=r\), we have that,
\[
\seminormpHw{k}{q}{Z_{N,M}}^q\le \E[(h_N\wedge M)^r],
\qquad
\seminormpHw{k}{q}{Z_{N,M}}\le \|h_N\wedge M\|_{L^r_\omega}^{r-1}.
\]
Moreover,
\[
\langle Z_{N,M}(\omega),\eta(\omega)\rangle
=
h_N(\omega)(h_N(\omega)\wedge M)^{r-1}
\ge
(h_N(\omega)\wedge M)^r.
\]
Therefore,
\[
\|h_N\wedge M\|_{L^r_\omega}^r
=
\E[(h_N\wedge M)^r]
\le
|\E[\langle Z_{N,M},\eta\rangle]|
\le
C\,\seminormpHw{k}{q}{Z_{N,M}}
\le
C\,\|h_N\wedge M\|_{L^r_\omega}^{r-1},
\]
hence \(\|h_N\wedge M\|_{L^r_\omega}\le C\) for all \(N,M\). Letting \(M\to\infty\) and then \(N\to\infty\), monotone convergence yields
\[
\normpTV{k}{r}{\eta}
=
\lim_{N\to\infty}\|h_N\|_{L^r_\omega}
\le C.
\]
If \(r=1\), define
\[
Z_N(\omega,x):=\sigma_N(\omega)f_{n_N(\omega)}(x).
\]
Then \(Z_N\) is admissible in \eqref{eq:duality_bound_eta_to_Z_unified} and hence
\(
\seminormxHw{k}{Z_N(\omega)} \le 1
\)
almost surely, 
so 
\[
\seminormpHw{k}{\infty}{Z_N}\le1,
\qquad 
\langle Z_N(\omega),\eta(\omega)\rangle=h_N(\omega).
\]
Hence
\[
\E[h_N]
=
\E[\langle Z_N,\eta\rangle]
\le
|\E[\langle Z_N,\eta\rangle]|
\le
C.
\]
Letting \(N\to\infty\), monotone convergence gives
\[
\normpTV{k}{1}{\eta}
=
\E[\normxTV{k}{\eta}]
=
\lim_{N\to\infty}\E[h_N]
\le C.
\]
\end{proof}

\begin{lem}\label{lem:first_derivate_bound_with_second_and_zero}
Fix $k \in \N$ and consider any $\phi \in \Hwx{k}{2} $, we have the following inequality,
\be\label{es:first_derivate_bound_with_second_and_zero}
\normxHw{k}{\nabla \phi}
\le
C\bigl(1+\normxHw{k}{\nabla^2\phi}\bigr)
\left( \sqrt{\seminormxHw{k}{\phi}} + \seminormxHw{k}{\phi} \right).
\ee
\end{lem}

\begin{proof}
By subtracting an arbitrary constant, it is enough to prove the estimate
with \(\normxHw{k}{\phi}\) on the right-hand side. Fix \(x\in\mathbb R^d\),
\(\xi\in \mathbb S^{d-1}\), and \(0<h\le 1\). Taylor's formula gives
\[
\partial_\xi \phi(x)
=
\frac{\phi(x+h\xi)-\phi(x)}{h}
-
\frac1h
\int_0^h (h-s)\xi\cdot \nabla^2\phi(x+s\xi)\xi\,ds .
\]
Since \(h\le 1\), we have
\[
\langle x+h\xi\rangle^k \le C_k\langle x\rangle^k,
\qquad
\langle x+s\xi\rangle^k \le C_k\langle x\rangle^k ,
\]
and therefore
\[
\frac{|\partial_\xi\phi(x)|}{\langle x\rangle^k}
\le
C\frac{\normxHw{k}{\phi}}{h}
+
C h \normxHw{k}{\nabla^2\phi}.
\]
Optimizing in \(h\in(0,1]\), we obtain
\[
\normxHw{k}{\nabla\phi}
\le
C\bigl(1+\normxHw{k}{\nabla^2\phi}\bigr)
\left( \sqrt{\normxHw{k}{\phi}} + \normxHw{k}{\phi} \right).
\]
Taking the infimum over all additive constants in \(\phi\) yields the desired result.
\end{proof}

\begin{lem}
\label{lem:lower_snell_minimum_principle}
Assume that the filtration
\((\mathcal F_t)_{t\in[t_0,T]}\) satisfies the usual conditions.
Let \(Y=(Y_t)_{t\in[t_0,T]}\) be a continuous adapted process such that
\begin{equation}\label{eq:optimal_stopping_integrability}
\E\left[
\sup_{t_0\le t\le T}|Y_t|
\right]
<\infty.
\end{equation}

Then, for every deterministic \(t\in[t_0,T]\), there exists
\(\tau_t^*\in\mathcal T_{t,T}\) such that
\begin{equation}\label{eq:optimal_stopping_at_t}
\E\left[
Y_{\tau_t^*}\mid\mathcal F_t
\right]
=
\operatorname*{ess\,inf}_{\tau\in\mathcal T_{t,T}}
\E\left[
Y_\tau\mid\mathcal F_t
\right]
\qquad\text{a.s.},
\end{equation}
and
\begin{equation}\label{eq:dynamic_contact_at_optimal_time}
Y_{\tau_t^*}
=
\operatorname*{ess\,inf}_{\theta\in\mathcal T_{\tau_t^*,T}}
\E\left[
Y_\theta\mid\mathcal F_{\tau_t^*}
\right]
\qquad\text{a.s.}
\end{equation}

Let \(D\subset[t_0,T]\) be a countable dense set containing \(T\), and let
\(L\in\mathbb R\). Suppose that
\begin{equation}\label{eq:terminal_barrier_for_Y}
Y_T\ge L
\qquad\text{a.s.},
\end{equation}
and that, for every \(t\in D\),
\begin{equation}\label{eq:interior_optimal_contact_barrier}
Y_{\tau_t^*}\ge L
\qquad\text{on }\{\tau_t^*<T\}.
\end{equation}
Then
\begin{equation*}
\P\left(
Y_s\ge L
\text{ for every }s\in[t_0,T]
\right)
=1.
\end{equation*}
\end{lem}

\begin{proof}
Apply \cite[Theorem~2.2]{PS06} to the gain process
\(
G:=-Y.
\)
The assumptions of that theorem are satisfied because \(Y\) is continuous
and satisfies \eqref{eq:optimal_stopping_integrability}.
Let
\[
S_s
:=
\operatorname*{ess\,sup}_{\tau\in\mathcal T_{s,T}}
\E\left[
-Y_\tau\mid\mathcal F_s
\right]
\]
be the upper Snell envelope of \(-Y\). By
\cite[Theorem~2.2]{PS06}, the stopping time
\[
\tau_t^*
:=
\inf\left\{
s\in[t,T]:
S_s=-Y_s
\right\}
\]
is optimal and satisfies
\[
S_t
=
\E\left[
-Y_{\tau_t^*}\mid\mathcal F_t
\right].
\]
Since
\[
-S_t
=
\operatorname*{ess\,inf}_{\tau\in\mathcal T_{t,T}}
\E\left[
Y_\tau\mid\mathcal F_t
\right],
\]
this proves \eqref{eq:optimal_stopping_at_t}.
We next prove \eqref{eq:dynamic_contact_at_optimal_time}. Let
\(\theta\in\mathcal T_{\tau_t^*,T}\). Since \(S\) is a supermartingale,
\(S\ge -Y\), and
\[
S_{\tau_t^*}=-Y_{\tau_t^*},
\]
the optional sampling theorem gives
\[
-Y_{\tau_t^*}
=
S_{\tau_t^*}
\ge
\E\left[
S_\theta\mid\mathcal F_{\tau_t^*}
\right]
\ge
\E\left[
-Y_\theta\mid\mathcal F_{\tau_t^*}
\right].
\]
Taking the essential infimum over
\(\theta\in\mathcal T_{\tau_t^*,T}\), and then choosing
\(\theta=\tau_t^*\), proves
\eqref{eq:dynamic_contact_at_optimal_time}.
Finally, fix \(t\in D\). On \(\{\tau_t^*<T\}\), assumption
\eqref{eq:interior_optimal_contact_barrier} gives
\(Y_{\tau_t^*}\ge L\), while on \(\{\tau_t^*=T\}\), this follows from
\eqref{eq:terminal_barrier_for_Y}. Hence
\[
Y_{\tau_t^*}\ge L
\qquad\text{a.s.}
\]
Since \(\tau=t\) is admissible in the essential infimum,
\eqref{eq:optimal_stopping_at_t} gives
\[
Y_t
\ge
\operatorname*{ess\,inf}_{\tau\in\mathcal T_{t,T}}
\E\left[
Y_\tau\mid\mathcal F_t
\right]
=
\E\left[
Y_{\tau_t^*}\mid\mathcal F_t
\right]
\ge L
\qquad\text{a.s.}
\]
Because \(D\) is countable, this holds simultaneously for every \(t\in D\)
outside one null set. The continuity of \(Y\) then yields
\[
Y_s\ge L
\qquad\text{for every }s\in[t_0,T]
\]
outside the same null set.
\end{proof}

\section{Analysis of the Pathwise Shifted System and the Dual System}

\begin{lem}\label{lem: well-posedness_FP}
Fix $t_0, T \in \R$. Assume that $V_t \in C([t_0,T]; \Hwx{1}{})$ satisfies condition \eqref{a-priori: V of FSPDE 0}. Consider the following deterministic Fokker-Planck equation,
\be\label{eq.FP}
\left\{
\begin{array}{ll}
\partial_t \mu_t = \Delta \mu_t + \dive (\mu_t V_t), & \text{ in } (t_0,T) \times \R^d \Omega, \\
\mu_{t_0} = \mu_0
\end{array}
\right.
\ee
where $\mu_0 \in \mathcal{M}_2$. Then system \eqref{eq.FP} has a unique solution $\mu \in C([t_0,T]; \mathcal{M}_2)$ in the weak sense as defined in Definition \ref{def: weak_solution_SFP} when $\cwn=0$, where the continuity is understood with respect to the topology $\sigma(\mathcal{M}_2,\Hwx{2}{})$.
\end{lem}

\begin{proof}
Let $\mu_0=\mu_0^+-\mu_0^-$ be the Jordan decomposition of $\mu_0$, and set
$m_\pm:=\normU{\mu_0^\pm}{TV}$.. Fix $i\in\{+,-\}$. If $m_i>0$, let
$(\Omega^B,\mathcal F^B,\mathbb F^B,\P^B)$ carry a $d$-dimensional Brownian motion $B$, and let
$X^i_{t_0}$ be an $\mathcal F^B_{t_0}$-measurable random variable such that
\[
\mathcal L(X^i_{t_0})={\mu_0^i}/m_i.
\]
Let $X^i$ solve
\[
dX^i_t=-V_t(X^i_t)\,dt+\sqrt2\,dB_t,\qquad t\in[t_0,T].
\]
Since $V$ is uniformly Lipschitz in $x$ and has at most linear growth, this SDE admits a unique strong solution. Define
\[
\nu^i_t:=\mathcal L(X^i_t),\qquad t\in[t_0,T].
\]
If $m_i=0$, we simply set $\nu^i_t\equiv 0$. Finally define
\[
\mu_t:=m_+ \nu^+_t - m_- \nu^-_t,\qquad t\in[t_0,T].
\]
We first verify the weak formulation. For every $\varphi\in C_c^\infty(\R^d)$, It\^o's formula gives, when $m_i>0$,
\[
d\varphi(X^i_t)
=
\Bigl(\Delta\varphi(X^i_t)-V_t(X^i_t)\cdot\nabla\varphi(X^i_t)\Bigr)\,dt
+\sqrt2\,\nabla\varphi(X^i_t)\cdot dB_t .
\]
Taking expectation with respect to $B$, we obtain
\[
\left<\varphi,\nu^i_t\right>
=
\left<\varphi,\nu^i_{t_0}\right>
+
\int_{t_0}^t
\left<\Delta\varphi-\nabla\varphi\cdot V_s,\nu^i_s\right>\,ds .
\]
Multiplying by $m_i$ and subtracting the two identities corresponding to $i=+$ and $i=-$, we get
\[
\left<\varphi,\mu_t\right>
=
\left<\varphi,\mu_0\right>
+
\int_{t_0}^t
\left<\Delta\varphi-\nabla\varphi\cdot V_s,\mu_s\right>\,ds .
\]
Thus $\mu$ solves \eqref{eq.FP} in the weak sense. We now prove the continuity with respect to
$\sigma(\mathcal M_2,\Hwx{2}{})$ of the constructed solution. It is enough to prove it for each non-negative component. Fix $i\in\{+,-\}$ with $m_i>0$, and fix $\varphi\in\Hwx{2}{}$. Let $\chi_R\in C_c^\infty(\R^d)$ be such that $0\leq\chi_R\leq1$, $\chi_R=1$ on $B_R$, and $\chi_R=0$ outside $B_{R+1}$. Then, for any $s,t\in[t_0,T]$,
\begin{align*}
\left|
\left<\varphi,\nu^i_t-\nu^i_s\right>
\right|
&\leq
\left|
\left<\varphi\chi_R,\nu^i_t-\nu^i_s\right>
\right| 
+
\normxHw{2}{\varphi}
\int_{\{|x|\geq R\}}
\langle x\rangle^2
\bigl(\nu^i_t+\nu^i_s\bigr)(dx) .
\end{align*}
For fixed $R$, since $\varphi\chi_R$ is bounded and continuous and since
$X^i_t\to X^i_s$ $\P^B$-a.s. as $t\to s$, dominated convergence gives
\[
\left<
\varphi\chi_R,\nu^i_t
\right>
=
\E^B[\varphi\chi_R(X^i_t)]
\longrightarrow
\E^B[\varphi\chi_R(X^i_s)]
=
\left<
\varphi\chi_R,\nu^i_s
\right>.
\]
It remains to prove that
\[
\sup_{r\in[t_0,T]}
\int_{\{|x|\geq R\}}\langle x\rangle^2\nu^i_r(dx)
\longrightarrow 0,
\qquad R\to\infty .
\]
By Lemma~\ref{lem: reinforced_delaValleePoussin}, applied to $\nu^i_{t_0}$, there exists a convex function
$\Phi\in C^2(\R_+;\R_+)$ such that
\[
\Phi'(0)=\Phi''(0)=0,\qquad
|\Phi'(r)|+|\Phi''(r)|\leq K_\Phi\frac{\Phi(r)}{1+r},
\]
\[
\int_{\R^d}\Phi(|x|)\nu^i_{t_0}(dx)<\infty,
\qquad
\lim_{r\to\infty}\frac{\Phi(r)}{1+r^2}=+\infty .
\]
For $N\geq1$, define
\[
\Phi_N(x):=
N\left(1-\exp\left(-\frac{\Phi(|x|)}{N}\right)\right).
\]
Then $\Phi_N\in C_b^2(\R^d)$ and $\Phi_N\uparrow \Phi(|\cdot|)$. Moreover, by the linear growth of $V$, there exists a constant $C_\Phi>0$, independent of $N$, such that
\[
|\Delta\Phi_N(x)|
+
|V_t(x)\cdot\nabla\Phi_N(x)|
\leq
C_\Phi\bigl(1+\Phi_N(x)\bigr),
\qquad
(t,x)\in[t_0,T]\times\R^d .
\]
Applying It\^o's formula to $\Phi_N(X^i_r)$ gives
\[
d\Phi_N(X^i_r)
=
\Bigl(\Delta\Phi_N(X^i_r)-V_r(X^i_r)\cdot\nabla\Phi_N(X^i_r)\Bigr)\,dr
+\sqrt2\,\nabla\Phi_N(X^i_r)\cdot dB_r .
\]
Taking expectation and using the previous bound, we get
\[
\int_{\R^d}\Phi_N(x)\nu^i_r(dx)
\leq
\int_{\R^d}\Phi_N(x)\nu^i_{t_0}(dx)
+
C_\Phi
\int_{t_0}^r
\left(
1+
\int_{\R^d}\Phi_N(x)\nu^i_\ell(dx)
\right)d\ell .
\]
By Gronwall's inequality,
\[
\sup_{t_0\leq r\leq T}
\int_{\R^d}\Phi_N(x)\nu^i_r(dx)
\leq
e^{C_\Phi(T-t_0)}
\left(
1+
\int_{\R^d}\Phi_N(x)\nu^i_{t_0}(dx)
\right).
\]
Letting $N\to\infty$ and using monotone convergence, we obtain
\[
\sup_{t_0\leq r\leq T}
\int_{\R^d}\Phi(|x|)\nu^i_r(dx)
\leq
e^{C_\Phi(T-t_0)}
\left(
1+
\int_{\R^d}\Phi(|x|)\nu^i_{t_0}(dx)
\right)
<+\infty .
\]
Since $\Phi(r)/(1+r^2)\to+\infty$, this implies
\[
\sup_{t_0\leq r\leq T}
\int_{\{|x|\geq R\}}\langle x\rangle^2\nu^i_r(dx)
\longrightarrow 0,
\qquad R\to\infty .
\]
Therefore, for every $\varphi\in\Hwx{2}{}$ and every $s\in[t_0,T]$,
\[
\left<\varphi,\nu^i_t\right>
\longrightarrow
\left<\varphi,\nu^i_s\right>,
\qquad t\to s .
\]
The case $m_i=0$ is trivial, and by linearity the same conclusion holds for
$\mu_t=m_+\nu^+_t-m_-\nu^-_t$. Hence
\(
\mu\in C([t_0,T];\mathcal M_2)
\)
with respect to the topology $\sigma(\mathcal M_2,\Hwx{2}{})$. It remains to prove uniqueness. Let $\mu^1$ and $\mu^2$ be two weak solutions with the same initial condition, and set $\rho:=\mu^1-\mu^2$. Fix $t\in[t_0,T]$ and $\varphi\in C_c^\infty(\R^d)$. Let $u_s:=P_{s,t}\varphi$ be the solution of the backward equation
\[
\partial_s u_s+\Delta u_s-V_s\cdot\nabla u_s=0,
\qquad
u_t=\varphi .
\]
Testing the weak equation for $\rho$ against $u_s$ gives
\[
\left<\varphi,\rho_t\right>
=
\left<u_{t_0},\rho_{t_0}\right>
=0 .
\]
Since $C_c^\infty(\R^d)$ separates finite signed measures, $\rho_t=0$ for every
$t\in[t_0,T]$. This proves uniqueness.
\end{proof}

\begin{lem}\label{lem: regularization_BPDE_general_n}
Fix \(t_0,T\in\R\) such that \(0<T-t_0\le 1\), and let \(k\in\N\).
Assume that \(V_t \in L^\infty(\Omega; C([t_0,T];\Hwx{k}{}))\) satisfies condition \eqref{a-priori: V of FSPDE 0}. Let \( A:[t_0,T]\times\R^d\times\Omega\to\R \) be an \(\mathbb F\)-progressively measurable function such that \(A(\omega)\in C([t_0,T]\times\R^d)\) and \( \sup_{t_0\le t\le T}\normxHw{k}{A_t}<\infty \) for almost every \(\omega\). Let \(g:\R^d\times\Omega\to\R\) be \(\mathcal F_T\)-measurable such that
\(g(\omega)\in C(\R^d)\) and \(\seminormxHw{k}{g(\omega)}<\infty\) almost surely. Fix \(\tau\in(0,T-t_0]\), and consider, \(\omega\)-wise, the equation
\begin{equation}\label{eq.fokker_planck_shifted_dual}
\begin{cases}
\partial_t \tilde{\shif v}^{\tau}_t
=
-\Delta \tilde{\shif v}^{\tau}_t
+
\shif V_t^\tau\cdot \nabla \tilde{\shif v}^{\tau}_t
+
\shif A_t^\tau
\qquad &,(t,x)\in (T-\tau,T)\times\R^d,\\[4pt]
\tilde{\shif v}^{\tau}_T=\shif g^\tau
\qquad &,x\in\R^d,
\end{cases}
\end{equation}
where
\[
\shif V_t^\tau:=\tau_{T-\tau,t}\sharp V_t,
\qquad
\shif A_t^\tau:=\tau_{T-\tau,t}\sharp A_t,
\qquad
\shif g^\tau:=\tau_{T-\tau,T}\sharp g.
\]
For \(\omega\in\Omega\), define
\[
R_{\tau,t}(\omega):=
1+\sup_{t \le s\le T}|W_s-W_{T-\tau}|(\omega).
\]
Then, almost surely, there exists a unique viscosity solution \( \tilde{\shif v}^{\tau} \in C([T-\tau,T];\Hwx{k}{}) \) to \eqref{eq.fokker_planck_shifted_dual}, such that $\tilde{\shif v}^{\tau}_t(x)$ is an $\mathcal{F}_T$-measurable random variable for any fixed $(t,x)$. In fact, we have the following representation theorem,
\begin{equation}
\tilde{\shif v}^\tau_{t}(x) = \left< \boldsymbol{\mu}_T^{\tau, t, x}, \shif g^\tau \right> + \int_{t}^T \left< \boldsymbol{\mu}_s^{\tau, t, x}, \shif A_s^\tau \right> ds,
\end{equation}
where $ \boldsymbol{\mu}^{\tau, t, x} $ is the unique solution of the following SPDE,
\begin{equation*}
\begin{cases}
\partial_s \boldsymbol{\mu}^{\tau, t, x}_s = \Delta \boldsymbol{\mu}^{\tau, t, x}_s + \dive (\boldsymbol{\mu}^{\tau, t, x}_s \shif V_s^\tau) & {\rm, in} \; (t,T) \times \R^d \times \Omega,
\\
\boldsymbol{\mu}^{\tau, t, x}_{t} = \delta_x & {\rm, on} \;   \R^d \times \Omega.
\end{cases}
\end{equation*}
Moreover, there exists a polynomial \( P_k:[1,\infty)\to [1,\infty) \) with positive coefficients, depending only on \(d,\kappa_0,K_0,C_0,k\), which may change from line to line from now on, such that for every \(t\in[T-\tau,T)\),
\begin{equation}\label{eq:weighted_grad_estimate_general_n}
\normxHw{k}{\nabla \tilde{\shif v}^{\tau}_t} \le \frac{P_k(R_{\tau,t})}{\sqrt{T-t}} \bigg( \seminormxHw{k}{g} + \sup_{t \le s\le T}\normxHw{k}{A_s} \bigg).
\end{equation}
\end{lem}

\begin{proof}
We work pathwisely. Set
\[
u_t:=\tilde{\shif v}^{\tau}_t(\omega,\cdot),\qquad
b_t:=\shif V_t^\tau(\omega,\cdot),\qquad
f_t:=\shif A_t^\tau(\omega,\cdot),\qquad
h:=\shif g^\tau(\omega,\cdot).
\]
Fix \(\omega\) outside a null set on which all the assumptions hold, and omit \(\omega\) from the notation. Then \(u\) solves
\begin{equation}\label{eq:pathwise_shifted_backward_equation_general_n}
\begin{cases}
\partial_t u_t =-\Delta u_t+b_t\cdot \nabla u_t+f_t &,(t,x)\in (T-\tau,T)\times\R^d,\\[4pt]
u_T = h &, x \in \R^d.
\end{cases}
\end{equation}

The existence and uniqueness of a viscosity solution to \eqref{eq:pathwise_shifted_backward_equation_general_n}, as well as its classical regularity under the additional H\"older assumptions, follow from standard deterministic linear parabolic theory. We therefore focus on the a priori estimates. Suppose without loss of generality that $\seminormxHw{k}{g}=\normxHw{k}{g}$. Indeed, we can always add a constant to the solution without changing its derivatives.\\

\noindent\textbf{Step 1: Elementary weighted bounds.}
Set
\(
\rho_k(x):=\langle x\rangle^k=(1+|x|^2)^{k/2}.
\)
We first record the standard estimates
\begin{equation}\label{eq:rho_n_derivatives}
|\nabla \rho_k(x)|\le C_k \langle x\rangle^{k-1},
\qquad
|\Delta \rho_k(x)|\le C_k \langle x\rangle^{k-2},
\qquad
\rho_k(x+y)\le C_k \rho_k(x)\langle y\rangle^k.
\end{equation}
By \eqref{eq:rho_n_derivatives}, we have
\begin{equation}\label{eq:shifted_g_A_bounds_general_k}
\normxHw{k}{h} + \sup_{t \le s \le T}\normxHw{k}{f_s} \le C_k R^k_{\tau,t} \bigg( \seminormxHw{k}{g} + \sup_{t \le s\le T}\normxHw{k}{A_s} \bigg).
\end{equation}
For the drift, the assumptions on \(V\) imply
\[
|V_t(x)|\le K_0(1+|x|),
\qquad
x\cdot V_t(x)\ge \frac{\kappa_0}{2}|x|^2-C_0.
\]
Therefore,
\begin{equation}\label{eq:shifted_drift_growth_general_n}
|b_t(x)|\le C(1+|x|)R_{\tau,t},
\qquad
\sup_{t \le s \le T}\|b_s\|_{\Hwx{1}{}}\le C R_{\tau,t}.
\end{equation}
Moreover, exactly as in the case \(n=2\),
\begin{align}
x\cdot b_t(x)
&=
x\cdot V_t(x)+x\cdot\bigl(b_t(x)-V_t(x)\bigr)\notag\\
&\ge
\frac{\kappa_0}{2}|x|^2-C_0-K_0|x|\bigl(1+|W_t-W_{T-\tau}|\bigr)
\ge
\frac{\kappa_0}{4}|x|^2-C R_{\tau,t}^2.
\label{eq:shifted_drift_contracting_general_n}
\end{align}
Using \eqref{eq:shifted_drift_contracting_general_n} and the fact that \( \langle x\rangle^{k-2}|x|^2 = \langle x\rangle^k-\langle x\rangle^{k-2} \), we get
\[
b_t(x)\cdot \nabla \rho_k(x) \ge \frac{k\kappa_0}{4}\rho_k(x)-C(1+R_{\tau,t}^2)\langle x\rangle^{k-2}.
\]
Now, for every \(\varepsilon>0\),
\begin{equation}\label{eq:lower_order_absorption_general_n}
(1+R_{\tau,t}^2)\langle x\rangle^{k-2} \le \varepsilon \rho_k(x) + C_{\varepsilon,k}(1+R_{\tau,t}^k).
\end{equation}
Choosing \(\varepsilon>0\) sufficiently small and combining \eqref{eq:rho_n_derivatives}, \eqref{eq:shifted_drift_contracting_general_n}, and \eqref{eq:lower_order_absorption_general_n}, we infer that
\begin{equation}\label{eq:rho_n_barrier_lower_bound}
-\Delta \rho_k(x)+b_t(x)\cdot \nabla \rho_k(x)
\ge
c_k \rho_k(x)-C_k(1+R_{\tau,t}^k),
\end{equation}
for some deterministic constants \(c_k,C_k>0\).\\

\noindent\textbf{Step 2: Weighted \(L^\infty\)-bound for \(u\).}
Fix $t_0\in[T-\tau,T]$ from now on. Set
\[
G_{k,t_0} := R_{\tau,t_0}^k \bigg( \seminormxHw{k}{g} + \sup_{t \le s \le T}\normxHw{k}{A_s} \bigg).
\]
By \eqref{eq:shifted_g_A_bounds_general_k},
\begin{equation}\label{eq:data_bound_Gk}
|h(x)|\le C_k G_{k,t_0} \rho_k(x),
\qquad
|f_t(x)|\le C_k G_{k,t_0} \rho_k(x).
\end{equation}
Choose \(B_k\ge 1\) so large that \( B_k c_k - C_k \ge 1 \), where \(c_k\) is the constant in \eqref{eq:rho_n_barrier_lower_bound}. Define
\[
\phi(t,x):= -A_k (t-T)+ B_k G_{k,t_0} \rho_k(x),
\]
where
\(
A_k:= C_k B_k G_{k,t_0} (1+R_{\tau,t_0}^k).
\)
By construction and using \eqref{eq:rho_n_barrier_lower_bound} with \eqref{eq:data_bound_Gk}, there holds
\(
\phi(T,\cdot)\ge h(\cdot)
\),
and that,
\begin{align*}
-\Delta \phi + b_t\cdot \nabla \phi + f_t
&=
B_k G_{k,t_0}\bigl(-\Delta \rho_k+b_t\cdot \nabla \rho_k\bigr)+f_t \\
&\ge
B_k G_{k,t_0}\bigl(c_k \rho_k-C_k(1+R_{\tau,t}^k)\bigr)-C_k G_{k,t_0} \rho_k \ge
-A_k
=
\partial_t \phi.
\end{align*}
Hence \(\phi\) is a supersolution. By the same argument, \(-\phi\) is a subsolution. The comparison principle yields
\(
|u_t(x)|\le \phi(t,x)
\)
for any $\forall (t,x)\in [t_0,T]\times\R^d$. Therefore,
\begin{equation}\label{eq:weighted_sup_u_general_n}
\sup_{t_0 \le t \le T}\normxHw{n}{u_t}
\le
C_k (1+R_{\tau,t_0}^k)G_{k,t_0}
\le
P_k(R_{\tau,t_0})
\bigg(
\seminormxHw{k}{g}
+
\sup_{t_0 \le s \le T}\normxHw{k}{A_s}
\bigg).
\end{equation}\\

\noindent\textbf{Step 3: Weighted gradient estimate.}
Define
\(
w_t(x):=\tfrac{u_t(x)}{\rho_k(x)}.
\)
A direct computation gives
\begin{equation}\label{eq:equation_for_w_general_n}
\partial_t w_t
=
-\Delta w_t
+
\beta_t\cdot \nabla w_t
+
h_t,
\end{equation}
where
\[
\beta_t:= b_t - 2\frac{\nabla \rho_k}{\rho_k},
\qquad
h_t:=
\Bigl(
b_t\cdot \frac{\nabla \rho_k}{\rho_k}
-
\frac{\Delta \rho_k}{\rho_k}
\Bigr)w_t
+
\frac{f_t}{\rho_k}.
\]
Using \eqref{eq:rho_n_derivatives}, \eqref{eq:shifted_drift_growth_general_n}, \eqref{eq:weighted_sup_u_general_n}, and \eqref{eq:data_bound_Gk}, we obtain
\begin{equation}\label{eq:h_t_bound_general_n}
\sup_{t_0 \le t \le T}\|h_t\|_\infty
\le
P_k(R_{\tau,t_0})
\bigg(
\seminormxHw{k}{g}
+
\sup_{t_0 \le s \le T}\normxHw{k}{A_s}
\bigg).
\end{equation}
Similarly,
\begin{equation}\label{eq:w_T_bound_general_n}
\|w_T\|_\infty
\le
P_k(R_{\tau,t_0})
\bigg(
\seminormxHw{k}{g}
+
\sup_{t_0 \le s \le T}\normxHw{k}{A_s}
\bigg).
\end{equation}
Fix \(t\in[t_0,T)\). Applying \cite[Theorem~3.11]{PP13} on the interval \([t,T]\) to \eqref{eq:equation_for_w_general_n}, and using \eqref{eq:h_t_bound_general_n}--\eqref{eq:w_T_bound_general_n}, we find
\begin{align*}
\|\nabla w_t\|_\infty
\le
C\bigg(
(T-t)^{-1/2}\|w_T\|_\infty
& +
\sqrt{T-t}\sup_{t_0\le s\le T}\|h_s\|_\infty
\bigg)\\
& \le
\frac{P_k(R_{\tau,t_0})}{\sqrt{T-t}}
\bigg(
\seminormxHw{k}{g}
+
\sup_{t_0 \le s \le T}\normxHw{k}{A_s}
\bigg).
\end{align*}
Since \( \nabla u_t = \rho_k \nabla w_t + w_t \nabla \rho_k \) and \(|\nabla \rho_k|\le C_k \rho_k\), thanks to the regularizing effect of the Laplacian, it follows that
\[
\normxHw{k}{\nabla u_t}
\le
C_k \bigl(\|\nabla w_t\|_\infty+\|w_t\|_\infty\bigr),
\]
whence \eqref{eq:weighted_grad_estimate_general_n} by taking $t=t_0$.\\

\medskip

\noindent{\bf Step 4: Measurability.}
It remains to prove that, for every fixed $(t,x)\in [T-\tau,T]\times\R^d$, the random variable
$\tilde{\shif v}^{\tau}_t(x)$ is $\mathcal F_T$-measurable. To this end, let $(\Omega^B,\mathcal F^B,\mathbb F^B,\P^B)$ be an auxiliary filtered probability space carrying a $d$-dimensional Brownian motion $B$, independent of $(\Omega,\mathcal F,\mathbb F,\P)$, and work on the product space
\[
(\bar\Omega,\bar{\mathcal F},\bar{\mathbb F},\bar\P)
:=
(\Omega\times\Omega^B,\mathcal F\otimes\mathcal F^B,\mathbb F\otimes\mathbb F^B,\P\otimes\P^B).
\]
For fixed $(t,x)$, consider the SDE on $\bar\Omega$,
\[
\begin{cases}
dX_s^{\tau,x}
=
-\shif V_s^\tau(\omega,X_s^{\tau,x})\,ds+\sqrt2\,dB_s,
\qquad s\in[T-\tau,T],\\
X^{\tau,x}_{T-\tau}=x.
\end{cases}
\]
Since $\shif V^\tau$ is $\bar{\mathbb F}$-progressively measurable and uniformly Lipschitz in the space variable, this SDE admits a unique strong solution $X^{t,x}$ adapted to $\bar{\mathbb F}$. Now define
\[
\bar v^{\tau}_t(x)
:=
\E^B\!\left[
\shif g^\tau\bigl(X_T^{\tau,x}\bigr)
+
\int_t^T \shif A_s^\tau\bigl(X_s^{\tau,x}\bigr)\,ds
\right].
\]
Since $\shif g^\tau$ is $\mathcal F_T$-measurable and $\shif A^\tau$ is $\mathbb F$-progressively measurable, while $X^{t,x}$ is $\bar{\mathbb F}$-adapted, it follows that
\[
\shif g^\tau(X_T^{\tau,x})
\quad\text{and}\quad
\int_t^T \shif A_s^\tau(X_s^{\tau,x})\,ds
\]
are $\bar{\mathcal F}_T$-measurable. Therefore, by taking expectation with respect to $B$, we infer that $\bar v^{\tau}_t(x)$ is $\mathcal F_T$-measurable. It remains to identify $\bar v^{\tau}$ with $\tilde{\shif v}^{\tau}$. For each fixed $\omega$, the map
\[
(t,x)\mapsto \bar v^{\tau}_t(\omega,x)
\]
is the Feynman--Kac representation of the deterministic backward equation
\[
\partial_t u_t
=
-\Delta u_t+\shif V_t^\tau(\omega,\cdot)\cdot \nabla u_t+\shif A_t^\tau(\omega,\cdot),
\qquad
u_T=\shif g^\tau(\omega,\cdot).
\]
Hence, by the verification argument based on It\^o's formula, $\bar v^{\tau}(\omega,\cdot)$ is a viscosity solution of \eqref{eq.fokker_planck_shifted_dual}. By the uniqueness already proved in Step~1, we conclude that
\[
\bar v^{\tau}_t(x)=\tilde{\shif v}^{\tau}_t(x),
\qquad \text{for every }(t,x)\in [T-\tau,T]\times\R^d,
\]
and thus $\tilde{\shif v}^{\tau}_t(x)$ is $\mathcal F_T$-measurable.
\end{proof}


\end{document}